\documentclass[reqno]{amsart}

\usepackage[T1]{fontenc}
\usepackage[type1,tt=false]{libertine}
\usepackage[margin=1.2in]{geometry}
\usepackage{amsthm,amsmath,amsfonts,amssymb,mathtools}
\usepackage[dvipsnames]{xcolor}
\usepackage{bookmark}
\usepackage[varbb]{newpxmath}
\let\savedbigtimes\bigtimes
\let\bigtimes\relax
\usepackage{mathabx}
\let\bigtimes\savedbigtimes
\usepackage{mathrsfs}
\usepackage{anyfontsize}
\usepackage{tikz}
\usetikzlibrary{arrows.meta,patterns,calc,positioning}
\allowdisplaybreaks
\hypersetup{
  colorlinks=true, citecolor=OliveGreen, linkcolor=NavyBlue, urlcolor=black,
  pdftitle={Global Dynamics of One-Dimensional Compressible Navier--Stokes Flows with Degenerate Viscosity and a Physical Vacuum Boundary},
  pdfauthor={Lintao Liu}, bookmarksnumbered=true, bookmarksopen=true,
  bookmarksopenlevel=1, bookmarksdepth=2
}
\theoremstyle{plain}
\newtheorem{theorem}{Theorem}[section]
\newtheorem{lemma}[theorem]{Lemma}
\newtheorem{definition}[theorem]{Definition}
\newtheorem{proposition}[theorem]{Proposition}
\newtheorem{corollary}[theorem]{Corollary}
\theoremstyle{remark}
\newtheorem{remark}[theorem]{Remark}
\numberwithin{equation}{section}
\newcommand{\dd}{\,\mathrm d}

\makeatletter
\renewcommand{\subsubsection}{\@startsection{subsubsection}{3}%
  \z@{.55\linespacing\@plus.3\linespacing}{-.5em}{\normalfont\bfseries}}
\makeatother
\title[Navier--Stokes flows with a physical vacuum boundary]
{Global Dynamics of One-Dimensional Compressible\\
Navier--Stokes Flows with Degenerate Viscosity\\
and a Physical Vacuum Boundary}
\author[L. Liu]{Lintao Liu}
\address{The Institute of Mathematical Sciences, The Chinese University of Hong Kong, Hong Kong}
\email{ltliu@math.cuhk.edu.hk}
\date{}

\begin{document}
\begin{abstract}
This paper studies classical solutions to the vacuum free boundary problem for the one-dimensional isentropic compressible Navier--Stokes equations with degenerate viscosity under the physical vacuum condition in the weak dissipation range, where viscous dissipation near the boundary is too weak to control pressure nonlinearities uniformly in the viscosity coefficient $\epsilon$, while the distinct degeneracy rates of pressure and viscosity make it difficult to determine an exact background solution. To overcome these difficulties, we first introduce a weighted projection that decomposes the Lagrangian flow map into affine and orthogonal components and yields a coupled PDE--ODE system, where the geometric damping provides extra decay for the energy.

For a class of smooth initial data which need not be affine, we can thus prove the global well-posedness of classical solutions in the whole weak dissipation range. In particular, the asymptotic behavior of the solution determines a second-order autonomous ODE, from which one can determine the limiting positions of the free boundaries relative to the expanding scale and their asymptotic velocities, thus giving the large-time behavior of the actual solution. Finally, we also justify the vanishing viscosity limit as $\epsilon$ tends to zero and the initial data converge in $C^1$. We prove that the solutions converge strongly on any finite time interval to the corresponding solution of the vacuum free boundary problem for the compressible Euler equations, where the above asymptotic quantities converge to their inviscid counterparts, and the large-time and vanishing viscosity limits commute, suggesting the lack of a strong boundary layer.
\end{abstract}
\maketitle
\vspace{-1.65\baselineskip}

\pdfbookmark[1]{Contents}{contents}
\begingroup
\small
\setlength{\baselineskip}{10.5pt}
\makeatletter
\def\l@section{\@secpenalty=-\@highpenalty\relax\@tocline{1}{1.25pt}{1pc}{}{}}
\def\l@subsection{\@secpenalty=\@M\relax\@tocline{2}{0pt}{3pc}{4pc}{}}
\makeatother
\tableofcontents
\par\removelastskip
\endgroup

\section{Introduction}

In this paper, we study the free expansion of a one-dimensional isentropic compressible
viscous gas into vacuum and are mainly concerned with the global well-posedness of
classical solutions to the vacuum free boundary problem, the vanishing viscosity limit
and the large-time behavior of the solutions when the density-dependent viscosity
degenerates at the boundary.
Suppose that at time $t$ the gas surrounded by vacuum occupies the interval
$I(t)=(x_-(t),x_+(t))$. Then the model under consideration is described by the following
compressible Navier--Stokes equations
\begin{equation}\label{eq:eulerian-cns}
\begin{cases}
 \partial_t\rho+\partial_y(\rho u)=0, & y\in I(t),\quad t>0,\\
 \partial_t(\rho u)+\partial_y(\rho u^2+\rho^\gamma)
       =\epsilon\partial_y(\rho^\alpha\partial_y u), & y\in I(t),\quad t>0,\\
 \rho>0, & y\in I(t),\quad t\geqslant0,\\
 \rho=0,\quad \rho^\gamma-\epsilon\rho^\alpha\partial_y u=0,
       & y=x_\pm(t),\quad t\geqslant0,\\
 \dot x_\pm(t)=u(t,x_\pm(t)), & t\geqslant0,\\
 (\rho,u)|_{t=0}=(\rho_0,u_0), & y\in I(0).
\end{cases}
\end{equation}
Here $\rho$ and $u$ denote the density and the velocity of the gas, respectively,
$p(\rho)=\rho^\gamma$ is the pressure, $\gamma>1$ is the adiabatic exponent, and
$\epsilon\rho^\alpha$ is the viscosity coefficient, where $\epsilon\geqslant0$ and
$\alpha>0$.
Since the vacuum outside the gas does not exert stress on the gas, the normal stress
on the gas side of the interface is zero, and hence we have the stress condition in
$\eqref{eq:eulerian-cns}_4$. Since the two end points move with the outermost particles
of the gas, their positions $x_\pm(t)$ are also to be determined.
For smooth solutions, it follows from the conservation of mass
$\eqref{eq:eulerian-cns}_1$ and the kinematic condition $\eqref{eq:eulerian-cns}_5$ that
if the initial density vanishes at the two end points, then $\rho(t,x_\pm(t))=0$.
Moreover, when $\epsilon=0$, \eqref{eq:eulerian-cns} reduces to the corresponding vacuum
free boundary problem for the compressible Euler equations.

Vacuum free boundary problems arise naturally in the study of the expansion of gases
into vacuum, the motion of gaseous stars and shallow water waves, etc., see
\cite{liwangxin2026saintvenant1d,luozengxin2016laneemden,serre2015expansion}.
For the Navier--Stokes equations derived from the Boltzmann equation by the
Chapman--Enskog expansion, the viscosity coefficient generally depends on the
temperature.
Since the temperature of an isentropic ideal gas is proportional to $\rho^{\gamma-1}$,
it is quite reasonable to consider the case when the viscosity coefficient vanishes as
the density tends to zero, see \cite{liuxinyang1998vacuum}.
Different vacuum conditions give rise to different difficulties. In the past few
decades, the notion of the so-called physical vacuum condition has been
introduced. Let us first consider the inviscid case. Note that the pressure always
vanishes at the interface between the gas and vacuum, while the positive pressure inside
the gas may give rise to an outward acceleration of the free boundary.
Denote by $c=\sqrt{p'(\rho)}$ the sound speed and assume that the following limits make
sense. Then it follows from the momentum equation and the kinematic condition that
\begin{equation*}
 \ddot x_\pm(t)
 =\lim_{\substack{y\to x_\pm(t)\\ y\in I(t)}}(\partial_t u+u\partial_y u)
 =-\lim_{\substack{y\to x_\pm(t)\\ y\in I(t)}}\frac{\partial_y p(\rho)}{\rho}
 =-\frac{1}{\gamma-1}\partial_y c^2(t,x_\pm(t)).
\end{equation*}
If the sound speed is smooth up to the vacuum boundary, then, since $c$ vanishes on the
boundary and consequently $\partial_y c^2=2c\partial_y c=0$ there, we conclude that both
end points in fact move with constant velocities.
Conversely, if a particle on the boundary has a finite nonzero acceleration, the above
equality shows that the sound speed must be singular at the boundary, see
\cite{liuyang2000physical,serre2015expansion}.

In his study of the compressible Euler equations with damping, Liu
\cite{liu1996damping} introduced the physical vacuum condition. In the explicit
solutions constructed there, $u$ is linear in $y$, while $c^2$ is a quadratic
polynomial in $y$ with a simple zero at each end point. More generally, for
$c_0^2=\gamma\rho_0^{\gamma-1}\in C^1(\overline{I(0)})$, the physical vacuum
condition reads
\begin{equation}\label{eq:physical-vacuum}
 -\infty<\partial_n c_0^2(y)<0,\qquad y\in\partial I(0),
\end{equation}
where $n$ is the unit outward normal to $I(0)$. In fact, putting
$d(y)=\operatorname{dist}(y,\partial I(0))$, we have, as $y\to x_\pm(0)$
from the interior of $I(0)$,
\begin{equation*}
 \frac{\gamma\rho_0^{\gamma-1}(y)}{d(y)}
 =\frac{c_0^2(y)-c_0^2(x_\pm(0))}{|y-x_\pm(0)|}
 \longrightarrow-\partial_n c_0^2(x_\pm(0))>0.
\end{equation*}
Consequently, near either end point,
\begin{equation*}
 \rho_0^{\gamma-1}\sim d,\qquad c_0\sim d^{1/2},\qquad
 |\partial_y c_0|=\frac{|\partial_y(c_0^2)|}{2c_0}\sim d^{-1/2},
\end{equation*}
where, here and below, $f\sim g$ means that $C^{-1}g\leqslant f\leqslant Cg$
for some constant $C\geqslant1$.
Thus, even if the initial velocity is smooth, the two characteristic speeds $u\pm c$ of
the Euler equations already coincide at the vacuum boundary and their spatial
derivatives are unbounded, so that the usual local well-posedness theory for symmetric
hyperbolic systems fails here. This phenomenon also occurs in the study of the stability
of stationary stars of Lane--Emden type, where the pressure gradient force per unit mass
of the gas has to balance the gravitational force at the surface of the star, see
\cite{luoxinzeng2014motion}.
In particular, for the model \eqref{eq:eulerian-cns} under consideration, since the
coefficients of the time derivative and the highest order spatial derivative in the
momentum equation degenerate simultaneously, how to obtain the regularity of the
velocity $u$ up to the vacuum boundary is one of the main difficulties in this paper.

For the early works on the formation of vacuum and the motion of the vacuum interface,
one may refer to
\cite{liusmoller1980,liuxinyang1998vacuum,liuyang1997vacuum,liuyang2000physical}.
When the initial density is compactly supported, Makino, Ukai and Kawashima
\cite{makinoukaikawashima1986} proved the local existence of classical solutions to the
Cauchy problem for the compressible Euler equations by extending the sound speed and the
velocity smoothly into the vacuum region.
It's worth pointing out that the above extension is incompatible with the physical
vacuum condition. For the well-posedness and ill-posedness of the problem when the sound
speed vanishes at different rates near the boundary, see Jang and Masmoudi
\cite{jang2012wellill}. Under the physical vacuum condition, Jang and Masmoudi
\cite{jangmasmoudi2009,jang2015physical} studied the local well-posedness of the
isentropic compressible Euler equations in one and three space dimensions, respectively,
by the weighted energy method.
Coutand, Lindblad and Shkoller \cite{coutandlindbladshkoller2010} also established a
priori estimates in three space dimensions, and Coutand and Shkoller
\cite{coutandshkoller2011,coutandshkoller2012} proved the local well-posedness of the
compressible Euler equations in one and three space dimensions by the vanishing
viscosity method.
With or without self-gravitation, Luo, Xin and Zeng \cite{luoxinzeng2014motion} proved
the uniqueness of three-dimensional classical solutions and the local existence of
spherically symmetric solutions. For the Euler--Poisson equations, see also
\cite{gu2012eulerpoisson,gu2016eulerpoisson}.
The above works were mainly carried out in Lagrangian coordinates. What's more, Ifrim
and Tataru \cite{ifrimtataru2024} established a low-regularity local well-posedness
theory for the isentropic Euler equations directly in Eulerian coordinates. For the
non-isentropic case, see Liu and Luo \cite{liuluo2024physical}. However, to obtain
global solutions, one has to overcome the difficulties at the vacuum boundary and also
to rule out the formation of shocks in the interior of the gas, where the expansion of
the gas plays an important role.
For the Euler equations with linear damping, when the pressure gradient is balanced by
the damping term, it follows from $\partial_y p=-\rho u$ and the continuity equation
that the density satisfies the porous medium equation
$\partial_t\rho=\partial_y^2\rho^\gamma$.
The Barenblatt solutions to this equation satisfy precisely the physical vacuum
condition. Liu \cite{liu1996damping} proved that the above explicit solutions are
asymptotically equivalent to the Barenblatt solutions of the same mass. For the case of
bounded entropy solutions, see \cite{huang2005barenblatt}.
In the one-dimensional case, Luo and Zeng \cite{luo2016global} proved the global
existence of smooth solutions and the above asymptotic equivalence for small
perturbations of the Barenblatt solutions, and gave the precise rate
$(1+t)^{1/(\gamma+1)}$ at which the two free boundaries expand outwards. For the
three-dimensional spherically symmetric case and the general multidimensional case, see
Zeng \cite{zeng2017physical,zeng2026barenblatt}.
In the absence of external damping, the rate of expansion of the gas is quite different
from that in the above case. Sideris \cite{sideris2014spreading,sideris2017affine}
studied the expansion of the vacuum free boundary and constructed a class of
three-dimensional affine solutions for which the diameter of the support grows linearly
in time.
When $1<\gamma\leqslant5/3$, Had\v{z}i\'c and Jang \cite{jang2018expanding} proved the
nonlinear stability of such expanding affine motions and later, Shkoller and Sideris
\cite{shkollersideris2019} extended the global existence result near affine motions to
any $\gamma>1$.
Parmeshwar, Had\v{z}i\'c and Jang \cite{parmeshwarhadzicjang2021} also obtained global expanding solutions for a class of initial data with sufficiently small
initial density and outward-pointing initial velocity without 
prescribing the background solution in advance.

As for the compressible Navier--Stokes equations with density-dependent viscosity, Liu, Xin
and Yang \cite{liuxinyang1998vacuum} studied the effect of viscosity on the motion of
the vacuum interface and Luo, Xin and Yang \cite{luoxin2000interface} studied the regularity of
solutions near the interface when the density tends continuously to zero at the vacuum interface. For weak solutions to the one-dimensional and the
three-dimensional spherically symmetric problems, see
\cite{vongyangzhu2003,yangzhao2002vacuum,yangzhu2002degenerate} and
\cite{guojiuxin2008} respectively.
In the multidimensional case, we can use Bresch--Desjardins entropy estimate
\cite{breschdesjardins2003,breschdesjardins2006,breschdesjardinslin2003} to control spatial derivatives of the density.
This estimate and the Mellet--Vasseur estimate \cite{melletvasseur2007} play an
important role in the global existence theory of weak solutions, see
\cite{breschvasseuryu2022,lixin2015,vasseuryu2016}. However, with the regularity of weak
solutions alone, it is in general difficult to determine the large-time behavior of the
vacuum interface. For viscous gaseous stars, Jang \cite{jang2010viscous} studied the
local well-posedness of spherically symmetric solutions, and Luo, Xin and Zeng
\cite{luozengxin2016laneemden,luoxinzeng2016laneemden_degenerate} proved the nonlinear
asymptotic stability of the Lane--Emden equilibria under spherically symmetric
perturbations for the cases of constant and degenerate viscosities, respectively. In the
absence of self-gravitation, for the local well-posedness of the vacuum free boundary
problems for the three-dimensional isentropic and full compressible Navier--Stokes
equations, see \cite{guiwangwang2019} and \cite{chenhuangwangwei2021}, respectively. For
the case of vacuum in the far field, see
\cite{duanxinzhu2023,xinzhuadv2021,xinzhujmpa2021}, and for the case of large
spherically symmetric initial data, see \cite{caolizhu2024,chenzhangzhu2025}.

Coming back to problem \eqref{eq:eulerian-cns}, we note that the extent to which the
viscous dissipation can control the nonlinear pressure terms depends on how fast the
pressure and the viscosity coefficient vanish relative to each other near the vacuum
boundary.
When $0<\alpha\leqslant\gamma$, we have $\rho^\gamma\leqslant\rho^\alpha$ near vacuum,
which we call the strong dissipation case.
For instance, when $\gamma=2$ and $\alpha=1$, \eqref{eq:eulerian-cns} reduces to the
one-dimensional viscous Saint-Venant equations, where $\rho$ denotes the water depth and
the free boundary is the shoreline.
Li, Wang and Xin proved the local well-posedness of classical solutions to the vacuum
free boundary problem for the viscous Saint-Venant equations in one
\cite{liwangxin2026saintvenant1d} and two \cite{liwangxin2025saintvenant2d} space
dimensions. For the three-dimensional problem with degenerate viscosity, see
\cite{li20253d}.
Xin, Zhang and Zhu \cite{xinzhangzhu2025saintvenant} proved the global well-posedness of
classical solutions to the one-dimensional viscous Saint-Venant equations for a class of
large initial data including the case of physical vacuum. When the viscosity coefficient
is proportional to the density, Chen, Zhang and Zhu \cite{chenzhangzhu2026spherical}
obtained global solutions for large spherically symmetric initial data in two and three
space dimensions.
For the global existence of solutions in one space dimension, we refer to
Zeng \cite{zeng2015global} for constant viscosity and to Ou and Zeng
\cite{ouzeng2015} for degenerate viscosity in the presence of gravity.
When $\gamma\geqslant\alpha>1$, Yang, Zhao and Zhou
\cite{yangzhaozhou2025global} proved the global existence and uniqueness of
classical solutions, where a lower bound for the density was obtained by
applying the comparison principle to a parabolic equation for the viscosity
coefficient. For $\alpha>0$ and $\gamma\geqslant1+\alpha$, the same authors studied
global existence and regularity up to the vacuum boundary in
\cite{yangzhaozhou2026global}.
As for the free surface problem, uniform estimates in conormal Sobolev
spaces enabled Masmoudi and Rousset \cite{masmoudirousset2017} and Mei,
Wang and Xin \cite{meiwangxin2018} to justify the vanishing viscosity
limit for incompressible and compressible flows, respectively. See also \cite{wang2016} for the initial-boundary value problem
in a fixed domain, \cite{alexandrewangxuyang2015} for the Prandtl equation
and \cite{chenchenzhu2022vanishing,genglizhu2019} for the Cauchy problem
with vacuum.
Recently, for viscosities proportional to $\rho^\alpha$ with $\alpha>1$,
Zhang, Zhao and Zhu \cite[Theorems~1.2 and~1.4]{zhangzhaozhu2026}
proved the global well-posedness of classical solutions to the three-dimensional
vacuum free boundary problem for a class of small initial densities and
initial velocities close to an expanding affine velocity field. Under
additional assumptions on the initial data they also justified the vanishing
viscosity limit along a subsequence on any finite time interval.
It should be pointed out that the initial sound speed is required there to
belong to $H^s$ for some integer $s\geqslant3$, while under \eqref{eq:physical-vacuum}
we have $|\partial_y c_0|\sim d^{-1/2}$ near either end point and hence
$\partial_y c_0\notin L^2(I(0))$.
Closely related to the present paper
is the work of Hu, Xin and Yuan \cite{huxinyuan2026}. When the viscosity coefficient and
the pressure are proportional to the same power of the density, they constructed exact
affine solutions depending on the viscosity parameter in the three-dimensional
spherically symmetric case, and proved the global existence of strong solutions near
such expanding solutions and justified the vanishing viscosity limit on any finite time
interval.

Now we come back to the problem under consideration in this paper. We consider the case
when the viscosity coefficient degenerates faster than the pressure, which we call the
weak dissipation case. In what follows, let
\begin{equation}\label{eq:exponent-range}
 \alpha>\gamma>1,\qquad \theta=\frac{1}{\gamma-1},\qquad
 \delta=\frac{\alpha-\gamma}{\gamma-1}.
\end{equation}
It follows from the physical vacuum condition \eqref{eq:physical-vacuum} that near the
initial vacuum boundary, even for fixed $\epsilon>0$, we still have
\begin{equation*}
 \rho_0^\gamma\sim d^{\theta+1},\qquad
 \rho_0^\alpha\sim d^{\theta+1+\delta},\qquad
 \frac{\epsilon\rho_0^\alpha}{\rho_0^\gamma}
 \sim\epsilon d^\delta\longrightarrow0.
\end{equation*}
In this case, whether one can make use of the expansion of the gas to obtain global
classical solutions with estimates uniform in $\epsilon$ becomes a very difficult and
thus also a very interesting problem.

The first difficulty we encounter is how to choose a background solution. To illustrate
this, we introduce the Lagrangian coordinate $x\in I=(-L,L)$. Denote by $\eta(t,x)$ the
position of the particle $x$ at time $t$, i.e.,
\begin{equation*}
 \partial_t\eta(t,x)=u(t,\eta(t,x)),\qquad
 \eta(0,x)=\eta_0(x).
\end{equation*}
Given $\bar B>0$, we take
\begin{align*}
 \sigma(x)&=\frac{\bar B}{2(\theta+1)}(L^2-x^2),\\
 \int_{x_-(0)}^{\eta_0(x)}\rho_0(y)\dd y
 &=\int_{-L}^x\sigma^\theta(z)\dd z,
\end{align*}
where $\eta_0(\pm L)=x_\pm(0)$ and $L$ is uniquely determined by the total mass of the
gas. By the conservation of mass, $\rho(t,\eta)\partial_x\eta=\sigma^\theta$, and hence
the momentum equation can be written as
\begin{align*}
 \sigma^\theta\partial_t^2\eta
 &=-\partial_x(\sigma^{\theta+1}\mathcal F),\\
 \mathcal F&=(\partial_x\eta)^{-\gamma}
 -\epsilon\sigma^\delta(\partial_x\eta)^{-\alpha-1}\partial_t\partial_x\eta.
\end{align*}
As in the above works on affine motions, we would like to choose an exact solution of
the form $\eta(t,x)=A(t)x$. Substituting it into the above equation and making use of
$\partial_x(\sigma^{\theta+1})=-\bar Bx\sigma^\theta$, we obtain, for $0<|x|<L$,
\begin{equation*}
 \ddot A=\bar B A^{-\gamma}
 -\epsilon\frac{\alpha}{\gamma}\bar B
 \sigma^\delta(x)A^{-\alpha-1}\dot A.
\end{equation*}
When $\epsilon=0$ or $\alpha=\gamma$, the above equality gives the ordinary differential
equation which determines the affine motion. However, when $\epsilon>0$ and
$\alpha>\gamma$, letting $x\to L$ gives $\ddot A=\bar B A^{-\gamma}$, while taking
$x=L/2$ then yields $\dot A\equiv0$, a contradiction. Moreover, when $\epsilon=0$,
\begin{equation*}
 \dot A^2(t)+\frac{2\bar B}{\gamma-1}A^{1-\gamma}(t)
 =\dot A^2(0)+\frac{2\bar B}{\gamma-1}A^{1-\gamma}(0).
\end{equation*}
Since $\ddot A=\bar B A^{-\gamma}>0$, it follows that for any $A(0)>0$ and
$\dot A(0)\in\mathbb R$, we have $A(t)\sim1+t$. This suggests that in the weak
dissipation case, instead of looking for an exact affine background solution to the
viscous equations in advance, we may directly make use of the geometric damping due to
the expansion of the gas to study the global well-posedness of the problem.

Since we are also concerned with the vanishing viscosity limit, a natural question is
how to obtain estimates uniform in the viscosity parameter $\epsilon$.
In the center of mass frame, we consider a class of smooth solutions $\eta^{(0)}$ to the
compressible Euler equations such that $\partial_x\eta^{(0)}\sim1+t$ and the spatial
derivatives of $\partial_x\eta^{(0)}/(1+t)$ of all orders are uniformly bounded. Here we
do not require that $\eta^{(0)}$ be close to any affine motion. However, even when
$\epsilon$ is sufficiently small, one encounters some technical difficulties in treating
the viscous term directly as a small perturbation of the Euler equations. In fact, when
$0<\delta<1$,
\begin{equation*}
 \partial_x\sigma^\delta=\delta\sigma^{\delta-1}\sigma'
\end{equation*}
is already unbounded near the vacuum boundary. If one takes higher order spatial
derivatives of the momentum equation directly and requires that all the derivatives
falling on $\sigma^\delta$ be bounded, then one has to impose further restrictions on
the relation between $\alpha$ and $\gamma$.\footnote{If one differentiates the momentum
equation $l$ times with respect to the spatial variable, at most $l+1$ derivatives fall
on $\sigma^\delta$. A sufficient condition for all these derivatives to be bounded is
\begin{equation}\label{eq:previous-range}
 (\alpha-1)\theta\geqslant l+2,\qquad\text{or equivalently}\qquad \delta\geqslant l+1 .
\end{equation}}
On the other hand, if one wants to make use of the viscous dissipation to control the
nonlinear pressure terms, since the former has an extra factor $\epsilon\sigma^\delta$
which vanishes at the vacuum boundary, it is also difficult to obtain estimates uniform
in $\epsilon$ directly.

Our idea is to make full use of the pressure term to obtain the spatial regularity.
Noting that $\sigma$ is independent of time, we first take the difference of the two
momentum equations and then differentiate the resulting equation with respect to time to
obtain from the pressure term the weighted energy estimates for
$\partial_x(\eta-\eta^{(0)})$ and its time derivatives. Integrating the momentum
equation from the vacuum boundary, we then obtain a first order differential equation in
time for $\partial_x\eta$, which becomes an algebraic equation when $\epsilon=0$. Making
use of this equation and the weighted Hardy inequality, we obtain the
estimates for the first order spatial derivatives up to the vacuum boundary and then the
weighted estimates for the higher order spatial derivatives, where we do not need a uniform positive
lower bound for the viscosity coefficient. In this way, we obtain the a priori
estimates on any given finite time interval.

To further obtain global solutions, we need to make use of the decay due to the
expansion of the gas. In fact, let
\begin{equation*}
 W=\frac{\eta-\eta^{(0)}}{1+t}.
\end{equation*}
It follows from the momentum equation that
\begin{equation*}
 \sigma^\theta\left(\partial_t^2W+\frac{2}{1+t}\partial_tW\right)
 =-\frac{1}{1+t}\partial_x
 \left\{\sigma^{\theta+1}
 \left[\mathcal F-(\partial_x\eta^{(0)})^{-\gamma}\right]\right\}.
\end{equation*}
Thus, even in the inviscid case, there still appears a damping term in the above
equation. Making use of this damping term and carrying out time-weighted energy
estimates for $W$, we can obtain extra decay for its time derivative. In particular, in
the highest order estimates, the extra decay factor $(1+t)^{1-\gamma}$ just compensates
for the factor $(1+t)^{\gamma-1}$ arising in recovering the spatial derivatives from the
momentum equation. Finally, combining these estimates with those on finite time
intervals, we can improve the a priori assumption \eqref{eq:bootstrap-assumption-proof}
to \eqref{eq:bootstrap-improvement} provided that the initial perturbation and
$\epsilon$ are sufficiently small. By a bootstrap argument and the continuation
criterion for local solutions, we obtain the global existence of classical solutions
with
\begin{equation*}
 \sup_{t\geqslant0}\left\{
 \frac{\lVert\partial_x\eta-\partial_x\eta^{(0)}\rVert_\infty}{1+t}
 +\lVert\partial_t\partial_x\eta-
 \partial_t\partial_x\eta^{(0)}\rVert_\infty
 \right\}\ll1.
\end{equation*}
In particular, since $\partial_x\eta^{(0)}\sim1+t$, the above estimate ensures that
$\partial_x\eta\sim1+t$.

As mentioned earlier, we are also concerned with the large-time behavior of the free
boundaries, which brings an additional difficulty to our analysis.
Although we have proved that $(\eta-\eta^{(0)})/(1+t)$ is sufficiently small for all
time, we cannot conclude from this that it tends to zero as time goes to infinity. Let
us take the inviscid case as an example. In fact, it follows from the energy equality
for the affine motion given above that
\begin{equation*}
 \lim_{t\to\infty}\dot A(t)
 =\left(\dot A^2(0)+\frac{2\bar B}{\gamma-1}A^{1-\gamma}(0)\right)^{1/2}.
\end{equation*}
Thus, an arbitrarily small perturbation of the initial velocity may cause the difference
of two affine solutions to grow linearly in time, even though both solutions remain
affine for all time. This suggests that we look at the motion of the gas from another
point of view and consider separately the change in the rate of expansion of the gas as
a whole and the change in its shape.

To this end, in the center of mass frame, denote by $\mathbb{P}$ the orthogonal
projection in $L^2(I,\sigma^\theta\dd x)$ onto the one-dimensional subspace spanned by
the function $x$, and let
\begin{gather*}
 \mathbb{P}\eta=b(t)x,\qquad
 \eta=b(t)x+\zeta(t,x),\\
 \int_I\sigma^\theta x\zeta(t,x)\dd x=0.
\end{gather*}
Multiplying the momentum equation by $x$ and integrating over $I$, one obtains, after
integration by parts,
\begin{align*}
 \ddot b\int_I\sigma^\theta x^2\dd x
 &=\int_I\sigma^{\theta+1}\mathcal F\dd x,\\
 \int_I\sigma^{\theta+1}\partial_x\zeta\dd x
 &=\bar B\int_I\sigma^\theta x\zeta\dd x=0.
\end{align*}
It follows from the second equality that $b$ is just the average of $\partial_x\eta$
with respect to the weight $\sigma^{\theta+1}$. In particular, expanding
$(b+\partial_x\zeta)^{-\gamma}$ with respect to $\partial_x\zeta$, we find that the
linear term makes no contribution to the equation for $b$. Thus, in the coupled PDE--ODE
system obtained by the projection, the contribution of the deformation to the pressure
term in the equation for the overall expansion starts with the quadratic term. On the
other hand, since $\zeta$ itself may also grow with the expansion of the gas, we further
consider
\begin{equation*}
 Z=\frac{\zeta}{b},\qquad U=b\partial_t Z.
\end{equation*}
It follows from $\partial_x\eta\sim1+t$ and the above weighted average formula that
$b\sim1+t$. Making further use of the time-weighted energy estimates obtained above, one
can prove that both $U$ and its first order spatial derivative decay as a negative power
of $1+t$. Hence $\partial_t Z=U/b\in L^1(0,\infty;C^1(\overline I))$ and
\begin{equation*}
 Z(t,\cdot)=Z(0,\cdot)+\int_0^t\frac{U(s,\cdot)}{b(s)}\dd s
 \longrightarrow Z_\infty\quad\hbox{in } C^1(\overline I),
\end{equation*}
where $Z_\infty$ need not be zero.

Substituting $\eta=b(x+Z)$ into the above equation for $b$, we use the fact
$\partial_x\eta\sim b$ and $\partial_t\partial_x\eta$ is bounded to obtain
\begin{align*}
 b^\gamma\ddot b\int_I\sigma^\theta x^2\dd x
 &=\int_I\sigma^{\theta+1}(1+\partial_x Z)^{-\gamma}\dd x
       +O(\epsilon b^{\gamma-\alpha-1})\\
 &\longrightarrow\int_I\sigma^{\theta+1}(1+\partial_x Z_\infty)^{-\gamma}\dd x
 \geqslant\bar B\int_I\sigma^\theta x^2\dd x .
\end{align*}
Here equality holds if and only if $\partial_x Z_\infty\equiv0$, since
$s^{-\gamma}$ is strictly convex and
$\int_I\sigma^{\theta+1}\partial_x Z_\infty\dd x=0$.
Thus $\ddot b$ is integrable and $\dot b$ tends to a positive limit $c_\infty$. Next, to see what $b(t)$ is, we need to integrate the equation for $\ddot b$
twice in time, and then expand the pressure term in powers of $b^{1-\gamma}$
until the remainder is absolutely integrable after multiplying by $t$.
The viscous term satisfies this property since $\alpha>1$.
Let $P_\gamma(b)$ denote the sum of the terms retained in $\ddot b$
(see \eqref{eq:weak-phase-expansion}). We can show that there exists
a unique expanding solution $a_\gamma$ for all sufficiently large $t$ such that
\begin{equation*}
 \ddot a_\gamma=P_\gamma(a_\gamma),\qquad
 |b-a_\gamma|+t|\dot b-\dot a_\gamma|\longrightarrow0.
\end{equation*}
Since the above ODE is autonomous, its expanding solutions may still
differ by a time translation even if the limiting velocity $c_\infty$
is given. It is the condition $b(t)-a_\gamma(t)\to0$ that uniquely determines
this time translation and hence the asymptotic phase.
It then follows from $\eta=b(x+Z)$ and $\partial_t\eta=\dot b(x+Z)+U$ that the
limiting positions of the two free boundaries relative to this expanding scale and their
asymptotic velocities are given by
\begin{align*}
 \frac{x_\pm(t)}{a_\gamma(t)}
 &\longrightarrow\pm L+Z_\infty(\pm L),\\
 \dot x_\pm(t)
 &\longrightarrow c_\infty\big(\pm L+Z_\infty(\pm L)\big).
\end{align*}

In conclusion, in the whole weak dissipation range $\alpha>\gamma>1$, we prove that near
a class of smooth expanding Euler flows which need not be affine, the vacuum free
boundary problem \eqref{eq:eulerian-cns} admits a unique global classical solution
provided that the initial data satisfy suitable compatibility and regularity conditions
and that the initial perturbation and the viscosity parameter $\epsilon$ are
sufficiently small, see Theorems~\ref{thm:all} and~\ref{thm:two-x}.

To complete this section, we finally give some remarks. First, we do not require that
the gas be expanding initially. In fact, when $\dot b(0)<0$, $b$ first decreases and
then increases, and attains its strictly positive minimum at only one instant of time.
Even with the total mass of the gas and the length of the initial interval fixed, the
initial rate of contraction $-\dot b(0)$ can be arbitrarily large, see
Theorem~\ref{thm:main-incoming}. More interestingly, we also construct a family of
global classical solutions such that
\begin{equation*}
 \dot b(0)\longrightarrow-\infty,\qquad
 \dot x_+(0)-\dot x_-(0)>0,
\end{equation*}
see Theorem~\ref{thm:splice-large}. In these examples, the upper bound for the
admissible viscosity parameter depends on the initial data. Second, due to the
degeneracy of the viscosity coefficient at the vacuum boundary, a given set of smooth
initial data need not satisfy the compatibility conditions for every sufficiently small
$\epsilon$. To this end, under the assumptions of Theorem~\ref{thm:collar-prep}, we give
a way of modifying the initial data near the vacuum boundary while keeping unchanged the
values and the first derivatives of the initial position and velocity at both end points
as well as $b(0)$ and $\dot b(0)$. Finally, within the family of solutions considered
above, as $\epsilon\to0$ and the initial position and velocity converge in
$C^1(\overline I)$, for any $T>0$, both the flow map and the velocity converge strongly
in $C([0,T];C^1(\overline I))$ to those of the corresponding Euler solution. This also
shows that there is no strong boundary layer near the vacuum boundary in the sense of
the velocity and its first order spatial derivative. Since the above large-time
estimates are also uniform in $\epsilon$, the limiting rate of expansion, the limiting
deformation, the coefficients of the asymptotic equation and the phase all converge to
their inviscid counterparts. In particular, for
\begin{equation*}
 \dot b,\qquad \frac{\eta}{a_\gamma},\qquad \partial_t\eta,
\end{equation*}
the large-time and vanishing viscosity limits commute, see
Corollary~\ref{cor:weak-phase-inviscid} and Theorem~\ref{thm:two-x}.

The rest of this paper is organized as follows. In Section~\ref{sec:form}, we give the
equations obtained by the projection and discuss the compatibility of the initial data.
In Section~\ref{sec:main}, we state the main results.
In Sections~\ref{sec:est} and~\ref{sec:end}, we establish the a priori estimates uniform
in $\epsilon$, prove the global existence and construct solutions with large initial
rates of contraction.
In Sections~\ref{sec:weak-phase} and~\ref{sec:limits}, we study the large-time behavior
and the vanishing viscosity limit, respectively.
The local existence and continuation theorems are proved in
Appendix~\ref{app:local}. In Appendix~\ref{sec:visc-wave} we give an example
of interior compression for which $\dot b(0)>0$ and the classical Euler
solution has an arbitrarily short lifespan.

\smallskip\noindent\textbf{Notation.}\quad
We write $s_+=\max\{s,0\}$. We denote by $\mathbf 1_A$ the indicator of $A$.
Unless otherwise stated, $L^p=L^p(I,\dd x)$ and
$\lVert\cdot\rVert_\infty=\lVert\cdot\rVert_{L^\infty(I)}$.
For $q\in\mathbb R$, $1\leqslant p<\infty$ and an integer $k\geqslant0$, we write
\begin{gather*}
 (v,w)_{\sigma^q}=\int_I vw\,\sigma^q\dd x,\qquad
 \lVert v\rVert_{L^p(\sigma^q\dd x)}^p=\int_I |v|^p\sigma^q\dd x,\\
 \lVert v\rVert_{H^k_{\sigma^q}}^2=\sum_{i=0}^k\lVert\partial_x^iv\rVert_{L^2(\sigma^{q+i}\dd x)}^2.
\end{gather*}
We call $v$ centered if $(v,1)_{\sigma^\theta}=0$.
In the H\"older estimates we write $\omega_0=\min(1,\delta)$.

\section{Lagrangian formulation and affine projection}\label{sec:form}

\subsection{Mass coordinate and affine projection}
Let $\mathcal M$ be the total mass of the gas. For given $\mathcal M>0$
and $\bar B>0$, we determine $L$ by
\begin{align}
 \mathcal M&=\int_{-L}^L\sigma^\theta\dd x
 =\left(\frac{\bar B}{2(\theta+1)}\right)^\theta L^{2\theta+1}
   \int_{-1}^1(1-s^2)^\theta\dd s,
 \qquad \sigma(x)=\frac{\bar B(L^2-x^2)}{2(\theta+1)},\label{eq:sigma-weight}\\
 \partial_x(\sigma^{\theta+1})&=-\bar Bx\sigma^\theta,\qquad
 \sigma(x)\sim\operatorname{dist}(x,\partial I),\quad x\in I=(-L,L).
 \label{eq:affine-profile-identity}
\end{align}
Take $\eta_0$ as in Section~1 and put $v_0=u_0\circ\eta_0$.
Differentiating the mass identity in $x$ gives
$\rho_0(\eta_0)\eta_0'=\sigma^\theta$.
Since
\[
 \partial_t\big(\rho(t,\eta)\partial_x\eta\big)
 =\big(\partial_t\rho+\partial_y(\rho u)\big)(t,\eta)\partial_x\eta=0,
\]
it follows that
\begin{equation}\label{eq:reconstruction}
 \rho(t, \eta(t, x)) = \frac{\sigma(x)^{\theta}}{\partial_{x} \eta(t, x)}, \qquad
 u(t, \eta(t, x)) = \partial_{t} \eta(t, x), \qquad x_{\pm}(t) = \eta(t, \pm L).
\end{equation}
Recalling that $\theta\gamma=\theta+1$, $\theta\alpha=\theta+1+\delta$, we get
\begin{align*}
 (\partial_y u)(t,\eta)&=\frac{\partial_t\partial_x\eta}{\partial_x\eta},\\
 (\rho^\gamma-\epsilon\rho^\alpha\partial_y u)(t,\eta)
 &=\sigma^{\theta+1}\left((\partial_x\eta)^{-\gamma}
 -\epsilon\sigma^\delta(\partial_x\eta)^{-\alpha-1}\partial_t\partial_x\eta\right)
 =\sigma^{\theta+1}\mathcal F .
\end{align*}
Multiplying the momentum equation along the particle path by
$\partial_x\eta$, we obtain
\begin{equation}\label{eq:lagrangian-cns}
\left\{\begin{alignedat}{2}
 &\sigma^{\theta} \partial_{t}^{2} \eta + \partial_{x}(\sigma^{\theta + 1} \mathcal{F}) = 0,
            &\qquad &x \in I,\ t > 0,\\
 &\sigma^{\theta + 1} \mathcal{F} = 0,
            &&x \in \partial I,\ t > 0,\\
 &(\eta, \partial_{t} \eta)(0, x) = (\eta_{0}, v_{0})(x), &&x \in I.
\end{alignedat} \right.
\end{equation}
If $\partial_x\eta$ is continuous and positive on $\overline I$,
then \eqref{eq:reconstruction} gives, at $\pm L$,
\begin{equation*}
 \partial_{y}(\rho^{\gamma - 1})(t, \eta(t, \pm L))
  = \lim_{x \to \pm L} \frac{\sigma(x)(\partial_{x} \eta(t, x))^{1 - \gamma}}{\eta(t, x) - \eta(t, \pm L)}
  = \sigma'(\pm L)(\partial_{x} \eta(t, \pm L))^{-\gamma}.
\end{equation*}
Thus the physical vacuum condition holds at both ends.

To express the equation for $\partial_x\eta$, put
\[
 \mathcal K f=\partial_x(\bar Bxf-\sigma\partial_x f)
    =-\sigma\partial_x^2 f-(\theta+2)\sigma'\partial_x f+\bar Bf .
\]
Dividing the first equation of \eqref{eq:lagrangian-cns} by $\sigma^\theta$
and then differentiating it in $x$, we get
\begin{equation}\label{eq:main-map}
 \partial_t^2\eta=\bar Bx\mathcal F-\sigma\partial_x\mathcal F,\qquad
 \partial_t^2\partial_x\eta=\mathcal K\mathcal F.
\end{equation}
Since $\partial_t(\partial_x\eta)^{-\alpha}
=-\alpha(\partial_x\eta)^{-\alpha-1}\partial_t\partial_x\eta$, we also have
\begin{equation}\label{eq:jets-stress}
 \mathcal F=(\partial_x\eta)^{-\gamma}
      +\frac{\epsilon}{\alpha}\sigma^\delta\partial_t(\partial_x\eta)^{-\alpha}.
\end{equation}
Multiplying the first equation of \eqref{eq:lagrangian-cns} by $w\in C^1(\overline I)$
and integrating by parts over $I$, we obtain
\begin{equation*}
 (\partial_{t}^{2} \eta, w)_{\sigma^{\theta}} = -[\sigma^{\theta + 1} \mathcal{F} w]_{-L}^{L}
      + (\mathcal{F}, \partial_{x} w)_{\sigma^{\theta + 1}} = (\mathcal{F}, \partial_{x} w)_{\sigma^{\theta + 1}}.
\end{equation*}
Taking $w=1$ and integrating twice in time gives
$(\eta,1)_{\sigma^\theta}=(\eta_0+tv_0,1)_{\sigma^\theta}$.
Taking $w=\partial_t\eta$ and noting that
$\partial_t(\partial_x\eta)^{1-\gamma}
=(1-\gamma)(\partial_x\eta)^{-\gamma}\partial_t\partial_x\eta$, we get
\begin{equation}\label{eq:mechanical-balance}
 \frac{d}{dt} \left\{
 \tfrac{1}{2} \lVert \partial_{t} \eta \rVert_{L^{2}(\sigma^{\theta} \dd x)}^{2} +
 \frac{((\partial_{x} \eta)^{1 - \gamma}, 1)_{\sigma^{\theta + 1}}}{\gamma - 1} \right\}
  + \epsilon \lVert (\partial_{x} \eta)^{-(\alpha + 1)/2} \partial_{t} \partial_{x} \eta \rVert_{L^{2}(\sigma^{\theta + 1 + \delta} \dd x)}^{2} = 0.
\end{equation}
In what follows we work in the center of mass frame, so that
$(\eta_0,1)_{\sigma^\theta}=(v_0,1)_{\sigma^\theta}=0$ and hence
$(\eta,1)_{\sigma^\theta}=0$. Recalling the projection in Section~1, we write
\begin{equation}\label{eq:affine-projection-operator}
 \mathbb P v=\frac{(v,x)_{\sigma^\theta}}{(x,x)_{\sigma^\theta}}\,x,\qquad
 \mathbb P\eta=bx,\qquad \zeta=\eta-bx,\qquad
 (\zeta,1)_{\sigma^\theta}=(\zeta,x)_{\sigma^\theta}=0.
\end{equation}
It follows from \eqref{eq:affine-profile-identity} and integration by parts that
\begin{align*}
 (1,1)_{\sigma^{\theta+1}}&=\bar B(x,x)_{\sigma^\theta},\qquad
 (\partial_x\zeta,1)_{\sigma^{\theta+1}}=\bar B(\zeta,x)_{\sigma^\theta}=0,\\
 b=\frac{(\eta,x)_{\sigma^\theta}}{(x,x)_{\sigma^\theta}}
 &=\frac{(\partial_x\eta,1)_{\sigma^{\theta+1}}}{(1,1)_{\sigma^{\theta+1}}}>0 .
\end{align*}
Taking $w=x$ above and applying
$1-\mathbb P$ to the first equation in \eqref{eq:main-map}, we obtain
the following coupled PDE--ODE system for $\zeta$ and $b$,
\begin{equation}\label{eq:first-projection}
 \left\{\begin{aligned}
  &\partial_t^2\zeta=(1-\mathbb P)(\bar Bx\mathcal F-\sigma\partial_x\mathcal F),
    \qquad \ddot b=\frac{(\mathcal F,1)_{\sigma^{\theta+1}}}{(x,x)_{\sigma^\theta}},\\
  &(b,\dot b)(0)=\frac{\big((\eta_0,x)_{\sigma^\theta},(v_0,x)_{\sigma^\theta}\big)}
                       {(x,x)_{\sigma^\theta}},\qquad
    (\zeta,\partial_t\zeta)(0)=(1-\mathbb P)(\eta_0,v_0).
 \end{aligned}\right.
\end{equation}
Here $\partial_x\eta=b+\partial_x\zeta$ in \eqref{eq:jets-stress}.
Dividing $\zeta$ by $b$ as in Section~1, we have
\begin{equation}\label{eq:ZU-relative-spatial-def}
 Z=\frac{\zeta}{b},\qquad U=b\partial_t Z=\partial_t\zeta-\dot b Z,\qquad
 \partial_x\eta=b(1+\partial_x Z),\qquad \partial_t\eta=\dot b(x+Z)+U.
\end{equation}
A classical solution on $[0, T]$ satisfies the equation, boundary and initial conditions
in \eqref{eq:lagrangian-cns} pointwise, with $\min_{[0, T] \times \overline{I}} \partial_{x} \eta > 0$ and
\begin{equation*}
 \eta \in C^{1}([0, T]; C^{1}(\overline{I})) \cap C^{2}([0, T]; C(\overline{I}))
  \cap C^{1}([0, T]; C^{2}_{\mathrm{loc}}(I)).
\end{equation*}
We do not require $\partial_x^2\eta$ or $\partial_t\partial_x^2\eta$ to be bounded at the vacuum boundary.
\subsection{Initial data and compatibility}\label{sec:graph}
In order to estimate the time derivatives of $\eta$, we first compute
their initial values from the equation. Since the coefficient
$\epsilon\sigma^\delta$ need not be differentiable at the two ends,
we use the following weighted norm,
\[
 \|v\|_{C_\sigma^k}=\sum_{i=0}^k\|(\sigma\partial_x)^iv\|_\infty,
 \qquad k=0,1,\ldots .
\]
Let $C_\sigma^k$ be the completion of the polynomials in this norm.
Then
\begin{equation*}
 C_{\sigma}^{k} = \Bigl\{v \in C(\overline{I}) \cap C^{k}(I):
 (\sigma \partial_{x})^{i} v \in C(\overline{I}),\;
 \bigl((\sigma \partial_{x})^{i} v \bigr)(\pm L) = 0\ \ (1 \leqslant i \leqslant k) \Bigr\}.
\end{equation*}
Since the convergence in $C_\sigma^k$ implies the convergence in
$C^k$ on any compact subinterval of $I$, and since
$(\sigma\partial_x)^i v$ vanishes at both ends for every polynomial
$v$ and $i\geqslant1$, we have the inclusion from left to right.
Conversely, take a smooth cutoff function $\chi$ on $[0,\infty)$
which is one on $[0,1]$ and zero on $[2,\infty)$. At either end,
we have
\begin{align*}
 &\left\|\chi\left(\frac{|x\mp L|}{r}\right)(v-v(\pm L))\right\|_{C_\sigma^k}\\
 &\quad\leqslant C_k
 \sum_{i=0}^k\sup_{|x\mp L|\leqslant 2r}
 \left|(\sigma\partial_x)^i(v-v(\pm L))\right|
 \sum_{j=0}^k\sup_{|x\mp L|\leqslant 2r}(\sigma/r)^j
 \longrightarrow 0\qquad (r\to0),
\end{align*}
since $\sigma(x)\leqslant C|x\mp L|$ and
$(\sigma\partial_x)^i(v-v(\pm L))\to0$ as $x\to \pm L$ for $0\leqslant i\leqslant k$.
Subtracting the above two terms from $v$, we get a $C^k$ function
which is constant near both ends. We approximate its $k$th derivative
uniformly by polynomials and then integrate $k$ times from $0$,
keeping the derivatives of orders $0\leqslant i<k$ at $0$.

In particular, products and negative powers of positive functions
can be estimated in the same space. Indeed, by the product rule we have
\[
 \|fg\|_{C_\sigma^k}\leqslant C_k\|f\|_{C_\sigma^k}\|g\|_{C_\sigma^k}.
\]
For $\min_{\overline I}f>0$ and $p>0$ we also have
\begin{align*}
 \sigma\partial_x(f^{-p})&=-pf^{-p-1}\sigma\partial_x f,\\
 (f+g)^{-p}-f^{-p}+pf^{-p-1}g
 &=p(p+1)g^2\int_0^1(1-s)(f+sg)^{-p-2}\dd s,
\end{align*}
and it's clear that $f\mapsto f^{-p}$
is differentiable with derivative $g\mapsto-pf^{-p-1}g$. For $\|g\|_{C_\sigma^k}$ sufficiently small, the last integral is bounded in $C_\sigma^k$ by repeated use of the first equality, and replacing $p$ by $p+1,p+2,\ldots$ gives smoothness.

In this subsection we write $\mu=\epsilon\sigma^\delta$ and also allow $\mu$ to vary in
$C_\sigma^k$ when approximating the data. Starting with $\eta_0,v_0$, we compute the time derivatives at $t=0$ from the equations. By \eqref{eq:jets-stress},
\begin{equation}\label{eq:graph-stress}
 (\partial_t^j\mathcal F)(0) = \left.\partial_{t}^{j}((\partial_{x} \eta)^{-\gamma}) \right|_{0} +
     \frac{\mu}{\alpha} \left.\partial_{t}^{j + 1}((\partial_{x} \eta)^{-\alpha}) \right|_{0},
  \qquad j\geqslant 0.
\end{equation}
For any real $p$, differentiating $\partial_{t} (\partial_{x} \eta)^{-p} = -p(\partial_{x} \eta)^{-p - 1} \partial_{t} \partial_{x} \eta$ another $j - 1$ times, we obtain
\begin{equation}\label{eq:jets-powers}
 \partial_{t}^{j} (\partial_{x} \eta)^{-p}
  = -p(\partial_{x} \eta)^{-p - 1} \partial_{t}^{j} \partial_{x} \eta
  - p \sum_{i = 1}^{j - 1} \tbinom{j - 1}{i}
     (\partial_{t}^{i} (\partial_{x} \eta)^{-p - 1})\,\partial_{t}^{j - i} \partial_{x} \eta, \qquad j \geqslant 1.
\end{equation}
Thus $(\partial_t^j\mathcal F)(0)$ depends only on $\mu$ and $(\partial_t^i\partial_x\eta)(0)$ for $0\leqslant i\leqslant j+1$. By \eqref{eq:main-map},
$(\partial_t^{j+2}\eta)(0)=(\bar Bx-\sigma\partial_x)(\partial_t^j\mathcal F)(0)$.
\begin{definition}\label{def:intrinsic}
Let $N,k\geqslant2$ be integers. For centered data
$\eta_0,v_0\in C^1(\overline I)$ with $\min_{\overline I}\eta_0'>0$,
we compute recursively
\begin{equation}\label{eq:graph-direct}
 (\partial_t^{j+2}\partial_x\eta)(0)=\mathcal K(\partial_t^j\mathcal F)(0)\quad\text{in } I,\qquad
 0\leqslant j\leqslant N-2.
\end{equation}
We say that the data are compatible of order $(N,k)$ if
$(\partial_t^j\partial_x\eta)(0)\in C_\sigma^k$ for all $0\leqslant j\leqslant N$.
\end{definition}

Note that even for smooth initial data $(\partial_t^2\partial_x\eta)(0)$ may be unbounded
near the vacuum boundary. In fact, taking $\eta_0(x)=v_0(x)=x$ and
$\mu=\epsilon\sigma^\delta$, we get
\begin{align*}
 \mathcal F(0)&=1-\epsilon\sigma^\delta,\\
 (\partial_t^2\partial_x\eta)(0)&=\mathcal K(1-\epsilon\sigma^\delta)
 =\bar B-\epsilon\frac{\alpha}{\gamma}\bar B
       \partial_x(x\sigma^\delta).
\end{align*}
Since $\partial_x(x\sigma^\delta)=\sigma^\delta+
\delta x\sigma^{\delta-1}\sigma'$, this is unbounded at both ends
if $\epsilon>0$ and $0<\delta<1$.

Thus, when $\mu$ varies, we may solve \eqref{eq:graph-direct} for
$(\partial_t^i\partial_x\eta)(0)$, $0\leqslant i\leqslant N$, together, keeping $b(0),\dot b(0)$ fixed.
Since $(\sigma\partial_x)^i\sigma^\delta$ is $\sigma^\delta$ times a
smooth function on $\overline I$ for each $i\geqslant0$, we see that
$\sigma^\delta\in C_\sigma^k$. To approximate it, we fix an integer $\ell_\chi>\delta$ and set
\begin{equation}\label{eq:reg}
 \chi_\kappa=\sigma^{\ell_\chi}(\sigma+\kappa)^{\delta-\ell_\chi}
 \quad(\kappa>0),\qquad
 \chi_{0} = \sigma^{\delta}.
\end{equation}

\begin{proposition}\label{prop:graph}
Let the centered data $(\eta_0,v_0)$ be compatible of order $(N,k)$
for $\mu=\epsilon\sigma^\delta$, $\epsilon\geqslant0$, then the following hold.
\begin{enumerate}
\item For fixed $\mu,b(0),\dot b(0)$, the vectors $\big((\partial_t^i\partial_x\eta)(0)\big)_{i=0}^N$
satisfying \eqref{eq:graph-direct} and the two moment conditions
\[
 \frac{((\partial_t^i\partial_x\eta)(0),1)_{\sigma^{\theta+1}}}{(1,1)_{\sigma^{\theta+1}}}
 =(\partial_t^i b)(0),\qquad i=0,1,
\]
form a smooth Banach submanifold of $(C_\sigma^k)^{N+1}$ locally.
Also, there is a local projection onto it, which depends smoothly on the
vector and $\mu,b(0),\dot b(0)$.
\item For $\mu=\epsilon\chi_\kappa$ we can choose smooth centered data
on $\overline I$ with the same initial moments. Computing the derivatives of $\eta^\kappa$ at $t=0$ from these data with
$\epsilon\chi_\kappa$ in place of $\epsilon\sigma^\delta$, we have
\[
 \sum_{j=0}^N\|(\partial_t^j\partial_x(\eta^\kappa-\eta))(0)\|_{C_\sigma^k}\longrightarrow0
 \qquad(\kappa\to0).
\]
\item For any smooth centered Euler data with $\eta_0'>0$ on $\overline I$
and for sufficiently small $\epsilon>0$ we can choose compatible
viscous data of the same order with the same initial moments. Locally they
depend smoothly on the Euler data $\big((\partial_t^i\partial_x\eta)(0)\big)_{i=0}^N$ and on
$\epsilon$, and the difference of each component is $O(\epsilon)$
in $C_\sigma^k$. The Euler data can be arbitrarily large and the
upper bound for $\epsilon$ may depend on the data.
\end{enumerate}
\end{proposition}
\begin{remark}\label{rem:graph-input}
For two sets of centered compatible data of order $(N,k)$ we have
$((\partial_t^j(\eta-\widetilde\eta))(0),1)_{\sigma^\theta}=0$ for $0\leqslant j\leqslant N$.
Indeed, this holds for $j=0,1$ by assumption and for $j\geqslant2$ by
\[
 ((\partial_t^j\eta)(0),1)_{\sigma^\theta}
 =-[\sigma^{\theta+1}(\partial_t^{j-2}\mathcal F)(0)]_{-L}^L=0 .
\]
Hence $(\partial_t^j(\eta-\widetilde\eta))(0)$ vanishes somewhere on $\overline I$,
and integration gives
\begin{equation}\label{eq:graph-size}
 \lVert (\partial_t^j(\eta-\widetilde\eta))(0) \rVert_{C^{1}}
  \leqslant (1 + 2L) \lVert (\partial_t^j\partial_x(\eta-\widetilde\eta))(0) \rVert_{\infty}, \qquad 0 \leqslant j \leqslant N.
\end{equation}
\end{remark}
\begin{corollary}\label{cor:length}
In Proposition~\ref{prop:graph}(iii), $\int_{I} \eta_{0}' \dd x$ can also be preserved.
\end{corollary}

For the proof of Proposition~\ref{prop:graph} we first show that $\mathcal K$ has a compact inverse on $C_\sigma^k$.
Then, without differentiating $\mu$, we can write \eqref{eq:graph-direct} as
\begin{equation}\label{eq:graph-bounded}
 (\partial_t^j\mathcal F)(0)=\mathcal K^{-1}(\partial_t^{j+2}\partial_x\eta)(0),\qquad 0\leqslant j\leqslant N-2 .
\end{equation}
In fact, by \eqref{eq:affine-profile-identity},
\[
 \mathcal K u=-\sigma\partial_x^2u-(\theta+2)\sigma'\partial_xu+\bar Bu
 =-\sigma^{-\theta-1}\partial_x(\sigma^{\theta+2}\partial_x u)+\bar Bu .
\]
For each $i$, $\mathcal K$ maps the polynomials of degree at most $i$
into the same space. Let $g=\mathcal K u$ for such a polynomial $u$. At a maximum of $u^2$ on $\overline I$,
$\sigma u\partial_x^2 u\leqslant0$ and $\sigma'u\partial_xu\leqslant0$,
also when the maximum is attained at either end. Consequently
\[
 \bar B\|u\|_\infty\leqslant\|g\|_\infty,
\]
and $\mathcal K$ is invertible on each of these finite dimensional spaces.
Writing $x=\pm(L-d)$, $0 \leqslant d \leqslant L$,
and integrating from $0$ to $d$, we obtain
\begin{align}\label{eq:graph-kernel}
 \partial_{d} u(d)&= \sigma(L-d)^{-\theta - 2}
 \int_{0}^{d} \sigma(L-y)^{\theta + 1}(\bar{B} u - g)(y) \dd y \notag\\
 &= \frac{2(\theta + 1)}{\bar{B}(2L - d)}
 \int_{0}^{1} \left(\frac{v(2L - vd)}{2L - d} \right)^{\theta + 1}
 (\bar{B} u - g)(vd) \dd v,
\end{align}
where we regard $u,g$ as functions of $d$ and use
$\sigma(x)=\sigma(L-d)=\bar B d(2L-d)/(2(\theta+1))$. Differentiating \eqref{eq:graph-kernel}
and using $d\partial_d$ on either half of $I$, we have
\begin{align*}
 (d\partial_d)^i[(\bar Bu-g)(vd)]&=[(y\partial_y)^i(\bar Bu-g)](vd),\\
 \left\lvert (d \partial_{d})^{i} \frac{(2L - vd)^{\theta + 1}}{(2L - d)^{\theta + 2}} \right \rvert &\leqslant C,\\
 \lVert \partial_{x} u \rVert_{C_{\sigma}^{i}}
 &\leqslant C(\lVert u \rVert_{C_{\sigma}^{i}} + \lVert g \rVert_{C_{\sigma}^{i}})
  \leqslant C' \lVert g \rVert_{C_{\sigma}^{i}},\\
 \lVert \partial_{x}(\sigma \partial_{x})^{i} u \rVert_{\infty}
 &= \lVert (\sigma \partial_{x} + \sigma')^{i} \partial_{x} u \rVert_{\infty} \leqslant C'' \lVert g \rVert_{C_{\sigma}^{i}},
  \qquad 0 \leqslant i \leqslant k.
\end{align*}
Here $2L-vd\geqslant2L-d\geqslant L$. The first equality follows from the
chain rule. Since $\sigma(L-d)/d$ is smooth and bounded away from zero,
the norms defined by $d\partial_d$ and $\sigma\partial_x$ are equivalent
on either half of $I$. To estimate $\|\partial_xu\|_{C_\sigma^i}$
in terms of $\|g\|_{C_\sigma^i}$, we used the maximum estimate first and then
$\|\sigma\partial_xu\|_{C_\sigma^{i-1}}\leqslant C\|\partial_xu\|_{C_\sigma^{i-1}}$
for $1\leqslant i\leqslant k$. The last equality follows from
$\partial_x(\sigma\partial_x)=(\sigma\partial_x+\sigma')\partial_x$.
By polynomial approximation we can thus extend $\mathcal K^{-1}$ to $C_\sigma^k$.
For bounded $g$ in $C_\sigma^k$, $(\sigma\partial_x)^iu$, $0\leqslant i\leqslant k$,
are uniformly bounded and equicontinuous on $\overline I$. The
Arzel\`a--Ascoli theorem then gives the compactness of $\mathcal K^{-1}$.
Also, by differentiating the second integral in \eqref{eq:graph-kernel},
we get $u\in C^{i+1}(\overline I)$ for $g\in C^i(\overline I)$.

We also need \eqref{eq:graph-kernel} for a bounded solution of
$\mathcal K u=g$ in $I$ for $g\in C_\sigma^k$. In fact, at either end we have
\begin{align*}
 \partial_{d}(\sigma^{\theta + 2} \partial_{d} u)&= \sigma^{\theta + 1}(\bar{B} u - g) = O(d^{\theta + 1}),\\
 \sigma^{\theta + 2} \partial_{d} u&= \lim_{y \to 0} \sigma(L-y)^{\theta + 2} \partial_{y} u(y)
  + O(d^{\theta + 2}) = O(d^{\theta + 2}),
\end{align*}
where the limit in the second equality has to be zero, since otherwise
$|u|\sim d^{-\theta-1}$, and integrating from the end point gives
\eqref{eq:graph-kernel}. When $g=0$, we obtain
\begin{equation*}
 0=(u,\mathcal K u)_{\sigma^{\theta+1}}
  = \lVert \partial_{x} u \rVert_{L^{2}(\sigma^{\theta + 2} \dd x)}^{2}
  + \bar{B} \lVert u \rVert_{L^{2}(\sigma^{\theta + 1} \dd x)}^{2},
\end{equation*}
by multiplying the
equation with $\sigma^{\theta+1}u$ and integrating by parts,
which proves uniqueness and hence the equivalence of
\eqref{eq:graph-direct} and \eqref{eq:graph-bounded}.
\begin{proof}[Proof of Proposition~\ref{prop:graph}] 
\underline{\textbf{Step 1.}} Since $\min_{\overline I}\eta_0'>0$, the equations
\eqref{eq:graph-bounded} and the two moment conditions are smooth
in $(\partial_t^i\partial_x\eta)(0)$, $0\leqslant i\leqslant N$, and $\mu,b(0),\dot b(0)$. We write $B=(B_{ji})$, where $B_{ji}$ is the derivative of $(\partial_t^j\mathcal F)(0)$ with respect to $(\partial_t^i\partial_x\eta)(0)$, and linearize in $V\in(C_\sigma^k)^{N+1}$ to obtain
\[
 \mathscr L V=\left(
 \left(\sum_{i=0}^N B_{ji}V_i-\mathcal K^{-1}V_{j+2}\right)_{j=0}^{N-2},
 \left(\frac{(V_i,1)_{\sigma^{\theta+1}}}{(1,1)_{\sigma^{\theta+1}}}\right)_{i=0,1}
 \right).
\]
By \eqref{eq:graph-stress} and \eqref{eq:jets-powers}, $B_{ji}=0$ for
$i>j+1$ and $B_{j,j+1}=-\mu(\eta_0')^{-\alpha-1}$ and hence
\begin{equation}\label{eq:graph-minors}
\begin{aligned}
 \det(B_{j,i+1})_{0\leqslant j,i\leqslant N-2}
 &=\big[-\mu(\eta_0')^{-\alpha-1}\big]^{N-1}\ne0
       &&\text{if }\mu(x)\ne0,\\
 \det(B_{ji})_{0\leqslant j,i\leqslant N-2}
 &=\big[-\gamma(\eta_0')^{-\gamma-1}\big]^{N-1}\ne0
       &&\text{if }\mu(x)=0 .
\end{aligned}
\end{equation}

Take the prescribed moments as constants $V_0,V_1$. For $g\in(C_\sigma^k)^{N-1}$ and $\tau>0$,
choose polynomials $V_{j+2}$ in increasing order of $j$ such that
\[
 \left\|\sum_{i=0}^N B_{ji}V_i-\mathcal K^{-1}V_{j+2}-g_j\right\|_{C_\sigma^k}
 =\left\|\sum_{i=0}^{j+1}B_{ji}V_i-g_j-\mathcal K^{-1}V_{j+2}\right\|_{C_\sigma^k}<\tau .
\]
This is possible since $\mathcal K^{-1}V_{j+2}$ ranges over all polynomials and $V_{j+2}$
does not occur in the preceding equations. Letting $\tau\to0$ gives density
in $(C_\sigma^k)^{N-1}\times\mathbb R^2$.

\underline{\textbf{Step 2.}} By \eqref{eq:graph-minors}, we see that $BB^\top$ is invertible on $\overline I$, hence we can pick a polynomial matrix $P$ approximating $B^\top(BB^\top)^{-1}$ uniformly on $\overline I$ such that
\[
 \|BP-\mathrm{Id}\|_\infty<1/2,\qquad
 (BP)^{-1}=\frac{\operatorname{adj}(BP)}{\det(BP)}
         \in(C_\sigma^k)^{(N-1)\times(N-1)}.
\]
Since $BP$ also invertible on $\overline I$, $\ker(w\mapsto(BPw,0,0))=0$ and $\operatorname{ran}(w\mapsto(BPw,0,0))$ is the closed subspace $(C_\sigma^k)^{N-1}\times\{(0,0)\}$ of codimension $2$. Note that $\mathcal K^{-1}$ is compact and the last two components are scalar moments of finite rank, the difference $w\mapsto\mathscr L(Pw)-(BPw,0,0)$ then is a compact operator. It follows from Fredholm theory that $\mathscr LP$ still has Fredholm index $-2$ with its range $\operatorname{ran}(\mathscr LP)$ is closed and satisfies
\[
 \operatorname{codim}\operatorname{ran}(\mathscr LP)
 =2+\dim\ker(\mathscr LP)<\infty.
\]

By density in Step~1, choose polynomial vectors whose images under $\mathscr L$ form a basis of the finite dimensional quotient by $\operatorname{ran}(\mathscr LP)$.
For $p$ in their span and $w$ in a closed complement of $\ker(\mathscr LP)$, $(w,p)\mapsto\mathscr L(Pw+p)$ is onto $(C_\sigma^k)^{N-1}\times\mathbb R^2$ and one-to-one since
\[
 \mathscr L(Pw+p)=0
 \quad\Longrightarrow\quad \mathscr L(Pw)=\mathscr Lp=0
 \quad\Longrightarrow\quad w=0,\quad p=0,
\]
hence we get the estimate that
\[
 \|w\|_{(C_\sigma^k)^{N-1}}+\|p\|_{(C_\sigma^k)^{N+1}}
 \leqslant C\|\mathscr L(Pw+p)\|_{(C_\sigma^k)^{N-1}\times\mathbb R^2},
\]
where we used the open mapping theorem to the linear bijection $(w,p)\mapsto\mathscr L(Pw+p)$.

Next, inserting $V+Pw+p$ into \eqref{eq:graph-bounded} and the two moment conditions, and differentiating with respect to $(w,p)$ at the given data and $w=p=0$, we can recover the above linear isomorphism; it therefore follows from the implicit function theorem that (i) holds with the local projection $V\mapsto V+Pw+p$.

\underline{\textbf{Step 3.}} To prove (ii), we keep both moments fixed, take $\mu=\epsilon\chi_\kappa$, and approximate the vector in (i) by polynomial vectors $V_\kappa$ in $(C_\sigma^k)^{N+1}$. For every $x\in I$ and $0\leqslant i\leqslant k$, it follows from \eqref{eq:reg} that
\begin{align*}
 \sigma^{\delta} - \chi_{\kappa}
 &= (\ell_\chi - \delta) \int_{0}^{\kappa} \sigma^{\ell_\chi}(\sigma + s)^{\delta - \ell_\chi - 1} \dd s,\\
 \lvert (\sigma \partial_{x})^{i}(\sigma^{\delta} - \chi_{\kappa}) \rvert
 &\leqslant C \int_{0}^{\kappa} \sigma^{\ell_\chi}(\sigma + s)^{\delta - \ell_\chi - 1} \dd s
  \leqslant C'\min (\sigma^{\delta}, \kappa \sigma^{\delta - 1})
  \leqslant C''\kappa^{\min (1, \delta)},
\end{align*}
since $\sigma \partial_{x} \frac{\sigma}{\sigma + s} = \sigma'\frac{\sigma}{\sigma + s} \frac{s}{\sigma + s}$. By part~(i), we then obtain the convergence of the projected vectors $V_\kappa+Pw+p$. Next, to show that these functions are smooth up to the vacuum boundary, we use \eqref{eq:graph-stress} with these components and $\mu=\epsilon\chi_\kappa$ in
\begin{equation*}
 (\partial_t^j\mathcal F)(0) = \mathcal K^{-1}(V_{\kappa} + Pw + p)_{j+2}, \qquad 0 \leqslant j \leqslant N - 2 .
\end{equation*}
As $w$ and $p$ tend to zero when $\kappa\to0$, the Jacobian matrix of the left-hand side with respect to $w$ converges uniformly on $\overline I$ to $BP$, and hence it is invertible on $\overline I$ for $\kappa>0$ sufficiently small. If $w\in C^i(\overline I)$,
the right hand side belongs to $C^{i+1}(\overline I)$ by
\eqref{eq:graph-kernel}. Since $V_\kappa,P,p$ are polynomials and
$\chi_\kappa$ is smooth for $\kappa>0$, we get
$w\in C^{i+1}(\overline I)$ by implicit differentiation, and
by induction starting from $i=0$, we see that $w$ is smooth on $\overline I$. Next, we integrate the first two components and choose the integration constants so that $(\eta_0^\kappa,1)_{\sigma^\theta}=(v_0^\kappa,1)_{\sigma^\theta}=0$, this gives the desired initial position and velocity and, it follows from \eqref{eq:graph-bounded} that they give back the corrected vector while the two moment conditions ensure that they have the prescribed moments $b(0)$ and $\dot b(0)$.

Finally, to prove (iii), we apply part~(i) with $V=\big((\partial_t^i\partial_x\eta)(0)\big)_{i=0}^N$, $\mu$ varying from $0$ to $\epsilon\sigma^\delta$, and the same two moments
to obtain
\[
 \|w\|_{(C_\sigma^k)^{N-1}}+\|p\|_{(C_\sigma^k)^{N+1}}
 \leqslant C\|\epsilon\sigma^\delta\|_{C_\sigma^k}\leqslant C'\epsilon,
\]
and this completes the proof.
\end{proof}
\begin{proof}[Proof of Corollary~\ref{cor:length}]
For $s$ sufficiently close to zero, we apply Proposition~\ref{prop:graph}(iii) to the pair $(\eta_0+s(1-\mathbb P)x^3,v_0)$ and denote the resulting initial position by $\eta_0^{s,\epsilon}$. Since $(1-\mathbb P)x^3$ is odd and orthogonal
to $x$, we know that the center and the two moments remain the same. Hence
\begin{align*}
 \partial_{x} \eta_{0}^{s, 0}&= \eta_{0}' + s \partial_{x}[(1 - \mathbb{P})x^{3}],\\
 \left.\frac{d}{ds} \int_{I} \partial_{x} \eta_{0}^{s, 0} \dd x \right|_{s = 0}
 &= \big[(1 - \mathbb{P})x^{3} \big]_{-L}^{L}
  = 2L \left(L^{2} - \frac{(x^{3}, x)_{\sigma^{\theta}}}{(x, x)_{\sigma^{\theta}}} \right)\\
 &= \frac{2L}{(x, x)_{\sigma^{\theta}}} \int_{I} \sigma^{\theta} x^{2}(L^{2} - x^{2}) \dd x > 0.
\end{align*}
We can therefore choose $s=s(\epsilon)=O(\epsilon)$ by the implicit
function theorem so that $\int_I\partial_x\eta_0^{s,\epsilon}\dd x
=\int_I\eta_0'\dd x$. By Proposition~\ref{prop:graph}(iii) and the
choice of $s$, the change in each component is still $O(\epsilon)$.
\end{proof}

With these approximations we shall prove the following local result
in Theorem~\ref{thm:general-continuation}. For $N\geqslant10+2\lceil\theta\rceil$
and $k\geqslant2$, the problem \eqref{eq:lagrangian-cns} is locally
well-posed for centered compatible data of order $(N,k)$ of any size.
To continue the solution beyond a finite time $T$, it suffices that
\begin{equation}\label{eq:continuation-norm}
 \sup_{0 \leqslant t < T} \big(\lVert \partial_{x} \eta(t) \rVert_{\infty} +
            \lVert (\partial_{x} \eta(t))^{-1} \rVert_{\infty} + \lVert \partial_{t} \partial_{x} \eta(t) \rVert_{\infty} \big) < \infty.
\end{equation}

\section{Main results}\label{sec:main}
\subsection{Global stability and the inviscid limit}\label{sec:energy}
Let $\alpha > \gamma > 1$. In what follows, $\eta^{(0)}$ denotes a smooth centered
solution of the Euler equations on $[0, \infty)$ such that
\begin{equation}\label{eq:ref}
 \partial_{x} \eta^{(0)} \sim 1 + t, \qquad
 \lVert \partial_{x} \eta^{(0)}(t) \rVert_{C^{i}(\overline{I})} \leqslant C_{i}(1 + t)
  \quad (i \geqslant 1),
\end{equation}
where we shall use finitely many of the constants $C_i$.
The superscript $(0)$ denotes quantities corresponding to this Euler flow.
The two flows need not have the same $b(0)$ or $\dot b(0)$.

Fix $M\in4\mathbb N$ with $M\geqslant8(\lceil\theta\rceil+5)$.
For centered initial data that are compatible of order $(2M+1,2M+2)$, we define the perturbation size by
\begin{equation}\label{eq:strong-size}
 y_j=\partial_t^j\partial_x(\eta-\eta^{(0)}),\qquad
 \mathcal I_{2M+1}=\epsilon+\sum_{j=0}^{2M+1}\|y_j(0)\|_{C_\sigma^{2M+2}}.
\end{equation}
Notice that the integral $\int_1^\infty t^{-(n+1)/\theta}\dd t$ diverges precisely when $n+1\leqslant\theta$, so when we integrate the equation for $\ddot b$ twice in time, we need to retain $m_*=\max\{1,N_\theta\}$ terms with $N_\theta=\lfloor\theta\rfloor$, where the leading term is still kept in the case $\gamma>2$.

\begin{theorem}[Global stability and asymptotic phase]\label{thm:all}
Let \eqref{eq:ref} hold and let $0 < \lambda_{*} < \min (2, \gamma-1)$. Suppose that the initial data are centered and satisfy the compatibility conditions of order $(2M + 1, 2M + 2)$. Then, provided $\mathcal I_{2M + 1}$ defined in
\eqref{eq:strong-size} is sufficiently small, the following assertions hold.
The constants and the smallness condition depend only on
$\eta^{(0)}, \sigma, M, \alpha, \gamma, \lambda_{*}$ and are uniform in $\epsilon$.
\begin{enumerate}
\item Problem~\eqref{eq:lagrangian-cns} has a unique global classical solution
in the sense of Section~\ref{sec:form}. The physical vacuum condition holds for all time,
\[
 \partial_y(\rho^{\gamma-1})(t,x_\pm(t))
   =\sigma'(\pm L)(\partial_x\eta(t,\pm L))^{-\gamma}\ne0
       \qquad(t\geqslant0).
\]
Moreover,
\begin{gather}
 b \sim 1 + t, \qquad \partial_{x} \eta \sim b, \qquad
   \lvert \dot{b} \rvert \leqslant C, \qquad \ddot{b} \sim b^{-\gamma},\label{eq:all-geometry}\\
 \frac{\lVert \partial_{x} \eta - \partial_{x} \eta^{(0)} \rVert_{\infty}}{1 + t} + \lVert \partial_{t} \partial_{x} \eta - \partial_{t} \partial_{x} \eta^{(0)} \rVert_{\infty}
    + (1 + t)^{\lambda_{*}/2} \lVert \partial_{x} U - \partial_{x} U^{(0)} \rVert_{\infty} \leqslant C \mathcal I_{2M + 1}.\label{eq:all-closeness}
\end{gather}
On $[T, \infty)$ for a common $T > 0$,
\begin{equation*}
 \inf_{[T, \infty) \times I} \partial_{t} \partial_{x} \eta(t, x) > 0, \qquad
 \inf_{[T, \infty)} \dot{b}(t) > 0.
\end{equation*}
If $\dot b(0)<0$, then $b$ takes its minimum at the unique zero of $\dot b$.
If $\dot b(0)\geqslant0$, then $\dot b(t)>0$ for $t>0$.

\item The limit $c_\infty=\lim_{t\to\infty}\dot b(t)$ is positive.
Let $\nu_n$ be the coefficients in the expansion \eqref{eq:weak-phase-expansion}
of the pressure moment. Then $\nu_0>0$ and, increasing the common $T$
in (i) if necessary, there is a unique positive increasing function
$a_\gamma$ on $[T,\infty)$ satisfying
\begin{equation*}
 \ddot{a}_{\gamma} = \sum_{n = 0}^{m_{*} - 1} \nu_{n}
     a_{\gamma}^{-\gamma - n/\theta}, \qquad
 \lvert b - a_{\gamma} \rvert + (1 + t) \lvert \dot{b} - \dot{a}_{\gamma} \rvert \longrightarrow 0.
\end{equation*}
The estimates of Theorem~\ref{thm:weak-phase} hold.
There exists a centered function $Z_\infty$ such that
\begin{equation}\label{eq:full-Z}
\begin{aligned}
 &\lVert Z-Z_\infty\rVert_{W^{1,\infty}}+\lVert U\rVert_{W^{1,\infty}}\\
 &\quad+\sum_{i=2}^{m_*+1}\left(\lVert\partial_x^i(Z-Z_\infty)\rVert_{L^2(\sigma^{\theta+i}\dd x)}
        +\lVert\partial_x^i U\rVert_{L^2(\sigma^{\theta+i}\dd x)}\right)
 \leqslant C(1+t)^{-\lambda_*/2},
\end{aligned}
\end{equation}
with right side $C\mathcal I_{2M + 1}(1 + t)^{-\lambda_{*}/2}$ for affine references. In particular
\begin{equation*}
 \frac{x_{\pm}(t)}{a_{\gamma}(t)} \longrightarrow
         \pm L + Z_{\infty}(\pm L), \qquad
 \dot{x}_{\pm}(t) \longrightarrow c_{\infty} \big(\pm L + Z_{\infty}(\pm L) \big).
\end{equation*}
\item Within this family $\eta$ depends continuously on $(\epsilon,\eta_0,v_0)\in\mathbb R\times C^1\times C^1$ in the following norms
for all finite $T$ and $0 < \omega \leqslant \omega_0$,
\begin{gather*}
 \sup_{0 \leqslant t \leqslant T}
 \big(\lVert \eta \rVert_{C^{1, \omega}} +
       \lVert \partial_{t} \eta \rVert_{C^{1, \omega}} \big),\\
 \sup_{t \geqslant 0} \left(
 \frac{\lVert \eta \rVert_{W^{1, \infty}}}{1 + t}
  + \lVert \partial_{t} \eta \rVert_{W^{1, \infty}} \right).
\end{gather*}
Here $C^{1, 1}$ means that the first derivative is Lipschitz. Moreover,
the same holds for $c_\infty$, $\nu_n$ $(0\leqslant n<m_*)$ and for $Z_\infty$ in $W^{1,\infty}$.
The corresponding phases also converge. In particular, if the limiting
solution is the Euler flow, one may take the limits $t \to \infty$ and
$\epsilon \to 0$ in either order for $(\dot{b}, \eta/a_{\gamma}, \partial_{t} \eta)$,
as in Corollary~\ref{cor:weak-phase-inviscid}.
\end{enumerate}
\end{theorem}

For the affine Euler flow $\eta^{(0)} = A(t)x$, multiplying $\ddot A = \bar{B} A^{-\gamma}$ by $2\dot A$ gives
\begin{equation}\label{eq:reference-affine}
 \dot A(t)^2+2\theta\bar B A(t)^{1-\gamma}
 =\dot A(0)^2+2\theta\bar B A(0)^{1-\gamma},\qquad A(0)>0.
\end{equation}
Thus $1/A$ and $\lvert \dot A \rvert$ are bounded uniformly on compact sets of initial values
in $(0, \infty) \times \mathbb{R}$. Until $A = 2A(0)$ we have
$A \geqslant A(0) + \dot A(0) t + \bar{B}(2A(0))^{-\gamma} t^{2}/2$, so the first hitting time
is bounded. Thereafter \eqref{eq:reference-affine} gives
$\dot A \geqslant [2\theta\bar B A(0)^{1-\gamma}(1-2^{1-\gamma})]^{1/2}$, proving \eqref{eq:ref}
even for $\dot A(0) < 0$. Smooth centered data $(\eta_{0}, cV)$ with $\eta_{0}', V' > 0$
on $\overline{I}$ also give \eqref{eq:ref} for large $c$
(Proposition~\ref{prop:fast-euler}). For fixed $c$, Corollary~\ref{cor:length}
gives $\mathcal I_{2M + 1} = O(\epsilon)$ at fixed length and moments.

The coefficient of $|\eta_0'-(\partial_x\eta^{(0)})(0)|^2$ in the second variation
of the internal energy at the reference flow is
$\gamma((\partial_x\eta^{(0)})(0))^{-\gamma-1}\sim1$. We may therefore measure
the initial perturbation in the following norm, provided the higher
derivatives are bounded.
\begin{corollary}[Smallness in the mechanical energy norm]\label{cor:bounded}
Assume \eqref{eq:ref} and take $M$ as in Theorem~\ref{thm:all}.
Suppose the centered data are compatible of order $(M+2,\max(2,m_*))$ and
\[
 \|1/\eta_0'\|_\infty+
 \sum_{j=0}^{M+2}\|(\partial_t^j\partial_x\eta)(0)\|_{C_\sigma^{\max(2,m_*)}}\leqslant B_0.
\]
Set
\begin{equation}\label{eq:weakdata}
 d_{\rm in} = \epsilon + \lVert y_0(0) \rVert_{L^{2}(\sigma^{\theta + 1} \dd x)}
      + \lVert v_{0} - (\partial_t\eta^{(0)})(0) \rVert_{L^{2}(\sigma^{\theta} \dd x)}.
\end{equation}
Let $\omega_{M+2}=4/((2M+1)(\theta+4)(2+\max(2,m_*)))$.
If $d_{\rm in}$ is sufficiently small depending on $B_0$, then
the conclusions of Theorem~\ref{thm:all} hold with $C\mathcal I_{2M+1}$ replaced by
$C_{B_0}d_{\rm in}^{\omega_{M+2}}$ in \eqref{eq:all-closeness} and, for affine references, also in \eqref{eq:full-Z}.
In \eqref{eq:weakdata} one can also use
$\lVert \eta_0-\eta^{(0)}(0) \rVert_{L^{2}(\sigma^{\theta} \dd x)}^{1/2}$ in place of the strain norm with possibly different constants.
\end{corollary}

Under the smallness condition on $d_{\rm in}$ and the bound of order
$(M,2)$ in Theorem~\ref{thm:two-x}, we can still prove the global
existence and give the expansion of the particle positions. In fact,
we get the two highest derivatives from the stress.
For the sum in \eqref{eq:full-Z} we use the order $(M+2,\max\{2,m_*\})$.

\subsection{Large initial contraction}
For $\dot b(0)<0$ denote by $t_*$ the unique time at which $\dot b=0$.
The next theorem gives solutions for which most of the gas is initially
contracting while the particles near one end are moving apart.
\begin{theorem}[Large contraction with an expanding region]\label{thm:main-incoming}
Let $\alpha > \gamma > 1$, fix the mass and let $n > \theta + 20$ be an integer.
For any smooth centered function $V$ satisfying $V(\pm L) = \pm L$,
$(1 - \mathbb{P})V \ne 0$ and $\lVert V - x \rVert_{C^{n + 2 N_\theta + 4}}$ sufficiently small,
there are $c_{R} \to \infty$, positive viscosities tending to zero as $R \to \infty$ and compatible
data of the given mass and length $2L$ such that the corresponding classical
solutions exist globally and satisfy
\begin{align}
 &\eta_{0} \to V\ \text{in }C^{1}, \qquad
        v_{0}/c_{R} \to - V\ \text{uniformly}, \qquad
        \dot{b}(0)/c_{R} \to - (V, x)_{\sigma^{\theta}}/(x, x)_{\sigma^{\theta}} < 0,
        \notag\\
 &\frac{\lVert (1 - \mathbb{P})v_{0} \rVert_{L^{2}(\sigma^{\theta} \dd x)}^{2}}{2c_{R}^{2}}
  \longrightarrow \tfrac{1}{2} \lVert (1 - \mathbb{P})V \rVert_{L^{2}(\sigma^{\theta} \dd x)}^{2} > 0,
        \label{eq:main-incoming}\\
 &\frac{v_{0}'}{c_{R} \eta_{0}'} \to - 1 \quad \text{locally uniformly in }I,
  \qquad \frac{v_{0}'(-L)}{c_{R} \eta_{0}'(-L)} \to 1, \qquad
 c_{R} t_{*} \to 1, \quad \partial_{x} \eta(t_{*}, x) \sim c_{R}^{-2 \theta}.\notag
\end{align}
The interval of expansion at the left end may shrink to zero.
For each fixed $R$, the data can be included in a compatible family for
which the conclusions on the phase and the inviscid limit in
Theorem~\ref{thm:all} hold uniformly for all sufficiently small viscosities.
The upper bound on the viscosity may depend on $R$.
\end{theorem}

The construction \eqref{eq:incoming-data} uses $N_\theta$ pressure corrections
before the endpoint modification. Thus for $\gamma > 2$ one may start with
$u_0(y)=-c_Ry$. For the limiting velocity profile see Proposition~\ref{prop:reflection}.

For arbitrarily small initial strain at the left end and the comparison of
affine approximations in $x$ and $y$, see Corollaries~\ref{cor:shift-compression}
and~\ref{cor:physical}. Theorem~\ref{thm:splice-large} gives both signs of
the velocity gradient on sets of uniformly positive mass, even at fixed mass,
length and sufficiently small $b(0) > 0$. There $\max \rho_{0} \sim n \to \infty$,
$b(0) - b(t_{*}) \sim n^{-1}$, and the contraction rate and both errors of affine
approximation are of order $n^{(\gamma-1)/2}$.
\begin{remark}[Compression in the interior]\label{rem:compression-scope}
Proposition~\ref{prop:visc-wave} gives smooth physical vacuum data compatible
at every $\epsilon \geqslant 0$ with $\dot b(0) > 0$. Along the Euler characteristics in the center of the wave, up to the first singular time $T$,
\begin{equation*}
 \rho \sim 1, \qquad
 \frac{\partial_{t} \partial_{x} \eta}{\partial_{x} \eta} = \partial_{y} u = -\frac{2}{(\gamma + 1)(T - t)} \qquad (0 \leqslant t < T).
\end{equation*}
For $0 \leqslant s < T$, Theorem~\ref{thm:general-continuation} yields
\begin{equation*}
 \liminf_{\epsilon \to 0} \sup_{0 \leqslant t \leqslant s}
 \left\lVert \frac{\partial_{t} \partial_{x} \eta^{\epsilon}}{\partial_{x} \eta^{\epsilon}} \right \rVert_{\infty}
  \geqslant \frac{2}{(\gamma + 1)(T - s)}
 \xrightarrow[s \uparrow T]{} \infty.
\end{equation*}
Thus we cannot have such a bound up to $T$ uniformly in $\epsilon$.
The above argument leaves open the lifespan at each fixed $\epsilon > 0$.
\end{remark}

For $v_\infty=c_\infty(x+Z_\infty)$, $\eta-tv_\infty$ converges in
$C^1(\overline I)$ after subtraction of the terms of order $t^{1-j/\theta}$,
$1\leqslant j<\theta$, and a logarithmic term for integral $\theta$,
see Sections~\ref{sec:leading-accel} and~\ref{sec:all-displacement}.
For the case of fixed initial data and for perturbations localized near the two endpoints, we refer to Proposition~\ref{prop:common-data} and Theorem~\ref{thm:collar-prep}, while Theorem~\ref{thm:pair} gives a comparison of the limiting velocities corresponding to two different pairs of initial data and viscosities.

\section{Energy estimates}\label{sec:est}

Throughout this section, let $\alpha,\gamma,M$, and $\eta^{(0)}$ be chosen as in Section~\ref{sec:energy}, and on the time interval $[0,t_1]$ we consider a smooth solution to \eqref{eq:lagrangian-cns} in which the weight $\sigma^\delta$ is replaced by $\chi_\kappa$ from \eqref{eq:reg}. Unless stated otherwise, the generic constants in the estimates below depend only on the exponents, derivative orders, total mass, $\bar B$, and the reference flow (or a compact set of affine data), and do not depend on $t_1$, $\epsilon$, or $\kappa$.

Here $\mathcal F^{(0)}=(\partial_x\eta^{(0)})^{-\gamma}$ and $y_j$ is as in \eqref{eq:strong-size}.

To control the Jacobian and its first two time derivatives, let
\begin{equation}\label{eq:bootstrap_B}
 \mathcal B(t)=\sup_{0\leqslant \tau\leqslant t}
 \left\{\frac{\lVert y_0(\tau)\rVert_{C_\sigma^1}}{1+\tau}
       +\lVert y_1(\tau)\rVert_{C_\sigma^1}
       +(1+\tau)\lVert y_2(\tau)\rVert_\infty\right\}.
\end{equation}
We assume that
\begin{equation}
 \mathcal B(t_1)\leqslant\tfrac12
 \min \left\{1, \inf_{t \geqslant 0,\,x \in I}
    \frac{\partial_{x} \eta^{(0)}(t, x)}{1 + t} \right\}.\label{eq:bootstrap-assumption-proof}
\end{equation}
Hence $\partial_x\eta^{(0)}/2\leqslant\partial_x\eta\leqslant3\partial_x\eta^{(0)}/2$.
We need the last two terms in \eqref{eq:bootstrap_B} to apply
the continuation criterion \eqref{eq:fixed-cutoff-criterion}.

The relations \eqref{eq:ZU-relative-spatial-def} give
\begin{equation}\label{eq:projected-differences}
 \begin{aligned}
  y_0 &= (1 + \partial_{x} Z^{(0)})(b - b^{(0)}) + b\,(\partial_{x} Z - \partial_{x} Z^{(0)}),\\
  y_1 &= (1 + \partial_{x} Z^{(0)})(\dot{b} - \dot{b}^{(0)}) + \dot{b}\,(\partial_{x} Z - \partial_{x} Z^{(0)}) + (\partial_{x} U - \partial_{x} U^{(0)}).
 \end{aligned}
\end{equation}
In particular, $Z^{(0)} = U^{(0)} = 0$ if $\eta^{(0)}$ is affine.
In the general case we do not assume that $\partial_{x} Z^{(0)}$ is small.

Since $\lVert \partial_{t}^{2} \partial_{x} \eta^{(0)} \rVert_{C_{\sigma}^{1}}
  = \lVert \mathcal K((\partial_{x} \eta^{(0)})^{-\gamma}) \rVert_{C_{\sigma}^{1}} \leqslant C(1+t)^{-\gamma}$
and $\int_{0}^{\infty} (1+t)^{-\gamma} \dd t = \theta$, projection and \eqref{eq:projected-differences} give
\begin{align}
 & \partial_{x} \eta \sim b = \frac{(\partial_{x} \eta, 1)_{\sigma^{\theta + 1}}}{(1, 1)_{\sigma^{\theta + 1}}} \sim 1+t, \qquad
 (1+t)^{-1} \lVert \partial_{x} \eta \rVert_{C_{\sigma}^{1}} + \lVert \partial_{t} \partial_{x} \eta \rVert_{C_{\sigma}^{1}} + (1+t) \lVert \partial_{t}^{2} \partial_{x} \eta \rVert_{\infty} \leqslant C,
 \label{eq:bootstrap-geometry}\\
 & \frac{\lvert b - b^{(0)} \rvert}{1+t} + \lvert \dot{b} - \dot{b}^{(0)} \rvert +
 \lVert \partial_{x} Z - \partial_{x} Z^{(0)} \rVert_{C_{\sigma}^{1}} + \lVert \partial_{x} U - \partial_{x} U^{(0)} \rVert_{C_{\sigma}^{1}}
 \nonumber\\ &\qquad \leqslant C \big((1+t)^{-1} \lVert y_{0} \rVert_{C_{\sigma}^{1}} +
  \lVert y_{1} \rVert_{C_{\sigma}^{1}} \big) \leqslant C \mathcal{B}(t_{1}).\nonumber
\end{align}

\subsection{Energy and pointwise estimates on bounded time intervals}\label{sec:finite}

To estimate the pressure difference, put
\begin{equation*}
  a_{0} = \gamma \int_{0}^{1} (\partial_{x} \eta^{(0)} + \tau y_{0})^{-\gamma - 1} \dd \tau, \qquad
  a_{j} = \gamma (\partial_{x} \eta)^{-\gamma - 1} \quad (j \geqslant 1).
\end{equation*}
Then $(\partial_{x} \eta)^{-\gamma} - (\partial_{x} \eta^{(0)})^{-\gamma} = -a_{0} y_{0}$, while for $j \geqslant 1$ the highest
derivative in $\partial_{t}^{j} ((\partial_{x} \eta)^{-\gamma} - (\partial_{x} \eta^{(0)})^{-\gamma})$ occurs in $ - a_{j} y_{j}$.
In either case $a_j\sim(1+t)^{-\gamma-1}$. Put
\begin{equation}\label{eq:time-energy}
 \mathcal E(t)=\frac12\sum_{j=0}^M
 \left\{\|\partial_t^{j+1}(\eta-\eta^{(0)})\|_{L^2(\sigma^\theta\dd x)}^2
          +(a_jy_j,y_j)_{\sigma^{\theta+1}}\right\}.
\end{equation}

We first estimate $\mathcal E$ on a bounded interval and then use the equation for $W$ to improve \eqref{eq:bootstrap-assumption-proof}.

Fix $T_0>0$. For $0\leqslant t\leqslant\min\{T_0,t_1\}$ the constants
may also depend on $T_0$. Subtracting the Euler equation from
\eqref{eq:main-map} and differentiating $j$ times in $t$ gives
\begin{equation}\label{eq:finite-equations}
 \begin{gathered} \partial_{t}^{j + 2} (\eta - \eta^{(0)}) = (\bar Bx-\sigma\partial_x) \partial_{t}^{j} (\mathcal{F} - \mathcal{F}^{(0)}), \qquad
 \mathcal K \partial_{t}^{j} (\mathcal{F} - \mathcal{F}^{(0)}) = y_{j + 2},\\
 \mathcal{F} - \mathcal{F}^{(0)} = -a_{0} y_{0} - \epsilon \chi_{\kappa} (\partial_{x} \eta)^{-\alpha - 1} \partial_{t} \partial_{x} \eta.\end{gathered}
\end{equation}
Multiplying the first equation in \eqref{eq:finite-equations} by
$\sigma^{\theta}\partial_{t}^{j+1}(\eta-\eta^{(0)})$ and integrating over $I$,
we have, after integration by parts,
\begin{equation*}
 \frac{1}{2} \frac{d}{dt} \lVert \partial_{t}^{j + 1}(\eta - \eta^{(0)}) \rVert_{L^{2}(\sigma^{\theta} \dd x)}^{2}
  = (\partial_{t}^{j}(\mathcal{F} - \mathcal{F}^{(0)}), y_{j + 1})_{\sigma^{\theta + 1}} .
\end{equation*}
Here $\sigma^{\theta+1}\partial_{t}^{j}(\mathcal F-\mathcal F^{(0)})$ vanishes at both end points.
For $j=0$, using $y_1=\partial_t y_0$ in the pressure term and integrating
by parts in $x$ in the term containing $\partial_t\partial_x\eta^{(0)}$, we get
\begin{align}
 &\tfrac{1}{2} \frac{d}{dt} \big(\lVert \partial_{t} \eta - \partial_{t} \eta^{(0)} \rVert_{L^{2}(\sigma^{\theta} \dd x)}^{2} + (a_{0} y_{0}, y_{0})_{\sigma^{\theta + 1}} \big)
     + \epsilon(\chi_{\kappa} (\partial_{x} \eta)^{-\alpha - 1} y_{1}, y_{1})_{\sigma^{\theta + 1}} \notag\\
 &= \tfrac{1}{2}((\partial_{t} a_{0})y_{0}, y_{0})_{\sigma^{\theta + 1}}
   + \epsilon((\sigma\partial_x-\bar Bx)(\chi_{\kappa} (\partial_{x} \eta)^{-\alpha - 1} \partial_{t} \partial_{x} \eta^{(0)}), \partial_{t} \eta - \partial_{t} \eta^{(0)})_{\sigma^{\theta}} \notag\\
 &\leqslant C(\lVert y_{0} \rVert_{L^{2}(\sigma^{\theta + 1} \dd x)}^{2} + \lVert \partial_{t} \eta - \partial_{t} \eta^{(0)} \rVert_{L^{2}(\sigma^{\theta} \dd x)}^{2} + \epsilon^{2}).\label{eq:basic-relative}
\end{align}
Here $a_{0} \sim 1$, $\lvert \partial_{t} a_{0} \rvert + \lVert (\sigma\partial_x-\bar Bx)(\chi_{\kappa} (\partial_{x} \eta)^{-\alpha - 1} \partial_{t} \partial_{x} \eta^{(0)}) \rVert_{L^{2}(\sigma^{\theta} \dd x)} \leqslant C$, since
\begin{equation*}
 \sigma \chi_{\kappa}' = \sigma' \big(\ell_\chi + (\delta - \ell_\chi) \sigma/(\sigma + \kappa) \big) \chi_{\kappa}, \qquad
 \lvert (\sigma \partial_{x})^{i} \chi_{\kappa} \rvert \leqslant C_{i} \chi_{\kappa}.
\end{equation*}

On either side of $I$ take overlapping intervals of length comparable to
$r^2$ on which $\sigma\sim r^2$, where $r=1,1/2,1/4,\ldots$.
Include the middle of $I$ for $r=1$ and choose the covering with bounded
multiplicity. Denote by $|u|_{r,i}$ the largest $H^i(0,1)$ norm of $u$
after a linear change of variables on the intervals of size $r^2$.
Writing $|u|_r=|u|_{r,2}$, we obtain by a change of variables and Sobolev embedding
\begin{alignat*}{2}
 &\lvert u \rvert_{r, i} \sim r^{-1} \sum_{j = 0}^{i} \lVert (\sigma \partial_{x})^{j} u \rVert_{L^{2}(\sigma \sim r^{2})}, \qquad
 &&\lVert u \rVert_{L^{2}(\sigma^{q} \dd x)}^{2} \sim \sum_{r} r^{2q + 2} \lvert u \rvert_{r, 0}^{2},\\
 &\sup_{\sigma \sim r^{2}}(\lvert u \rvert + \lvert \sigma \partial_{x} u \rvert) \leqslant C \lvert u \rvert_{r}, \qquad
 &&\lvert uv \rvert_{r} \leqslant C \lvert u \rvert_{r} \lvert v \rvert_{r}.
\end{alignat*}
In particular, if $u, v \geqslant c > 0$ and $\lvert u \rvert_{r} + \lvert v \rvert_{r} \leqslant C$, then
$\lvert u^{-p} - v^{-p} \rvert_{r} \leqslant C \lvert u - v \rvert_{r}$ by writing the difference as
$-p(u-v)\int_0^1(v+s(u-v))^{-p-1}\dd s$. For $2\leqslant k\leqslant M$
we measure the initial difference by $d_0=d_0(M,k)$, where
\begin{equation}\label{eq:finite-data}
\begin{aligned}
 d_0&=\epsilon+\max_{0\leqslant j\leqslant M}
 \big(\|(\partial_t^{j+1}(\eta-\eta^{(0)}))(0)\|_{L^2(\sigma^\theta\dd x)}
    +\|y_j(0)\|_{L^2(\sigma^{\theta+1}\dd x)}\big)\\
 &\quad+\sup_{r,\,j\leqslant M-2}|y_j(0)|_r
       +\max_{\substack{i\leqslant k\\i+j\leqslant M/2}}
             \|(\sigma\partial_x)^i y_j(0)\|_\infty .
\end{aligned}
\end{equation}
By \eqref{eq:time-energy}, the first maximum is comparable to $\mathcal{E}(0)^{1/2}$.
By \eqref{eq:graph-size} and $\lvert u \rvert_{r} \leqslant C \lVert u \rVert_{C_{\sigma}^{2}}$,
$d_0(2M, 2M) \leqslant C\mathcal I_{2M + 1} + o_{\kappa \to 0}(1)$ for the approximations
in Theorem~\ref{thm:all}.

\begin{lemma}[Finite-time estimates]\label{lem:finite}
Let $\ell_\chi > 10M + \delta$ and $d_0$ be sufficiently small depending on $T_{0}$.
For integers $0 \leqslant l \leqslant \lceil \theta \rceil$ and $0 \leqslant t \leqslant \min (T_{0}, t_{1})$,
\begin{align}
 \left(\mathcal E(t)+\epsilon\sum_{j=0}^M\int_0^t
  \|\sqrt{\chi_\kappa}(\partial_x\eta)^{-(\alpha+1)/2}y_{j+1}\|_{L^2(\sigma^{\theta+1}\dd x)}^2\dd\tau\right)^{1/2}
 &\leqslant C_{T_0}d_0,\label{eq:finite-energy}\\
 \sup_{r,\,j \leqslant 3M/4} \lvert y_{j} \rvert_{r} +
 \max_{i \leqslant k,\,i + j \leqslant M/2} \lVert (\sigma \partial_{x})^{i} y_{j} \rVert_{\infty}
 &\leqslant C_{T_{0}} d_0,\label{eq:finite-sup}\\
 \sup_{r,\,j \leqslant M - 2 - 2l} r^{(\theta - l)_{+}} \lvert y_{j} \rvert_{r}
 &\leqslant C_{T_{0}} d_0.\label{eq:finite-shell}
\end{align}
\end{lemma}
\begin{proof}
\underline{\textbf{Step 1.}} We first prove \eqref{eq:finite-energy} under the following assumption,
which holds at $t=0$ by \eqref{eq:finite-data},
\begin{equation}\label{eq:finite-bootstrap}
 \sup_{0 \leqslant \tau \leqslant t,\,r,\,j \leqslant 3M/4} \lvert y_{j}(\tau) \rvert_{r} \leqslant 1.
\end{equation}
If we differentiate the last equality in \eqref{eq:finite-equations} with respect to $t$ and use the relation $\partial_t y_j=y_{j+1}$, we obtain for $0\leqslant j\leqslant M$ that
\begin{align*}
 \partial_t^j(\mathcal F-\mathcal F^{(0)})
 &=-a_jy_j-\epsilon\chi_\kappa(\partial_x\eta)^{-\alpha-1}y_{j+1}
       +\mathcal R_j,\\
 \mathcal R_0&=-\epsilon\chi_\kappa(\partial_x\eta)^{-\alpha-1}
                    \partial_t\partial_x\eta^{(0)},\\
 \mathcal R_{j+1}
 &=\partial_t\mathcal R_j-(\partial_t a_j)y_j
       +(a_{j+1}-a_j)y_{j+1}
       -\epsilon\chi_\kappa\big(\partial_t(\partial_x\eta)^{-\alpha-1}\big)y_{j+1}
          \quad (j<M).
\end{align*}
Here we have $a_{j+1}=a_j$ whenever $j\geqslant1$. In the case $j=0$, we differentiate $-a_0y_0=(\partial_x\eta)^{-\gamma}-(\partial_x\eta^{(0)})^{-\gamma}$ once with respect to $t$ and add $a_1y_1$ to both sides to get
\[
 (a_1-a_0)y_1-(\partial_ta_0)y_0
 =\gamma\big((\partial_x\eta^{(0)})^{-\gamma-1}
         -(\partial_x\eta)^{-\gamma-1}\big)\partial_t\partial_x\eta^{(0)} .
\]
It follows that the pressure part in $\mathcal R_1$ does not involve $y_1$ and is bounded by $C|y_0|$.
For the other orders we use \eqref{eq:jets-powers} and write the
difference of two products as
\[
 \prod_i u_i-\prod_i u_i^{(0)}
    =\sum_i(u_i-u_i^{(0)})\prod_{i'<i}u_{i'}\prod_{i'>i}u_{i'}^{(0)}.
\]
For $p=0,1$, it follows that
\begin{align*}
 |\partial_t^p\mathcal R_j|
 &\leqslant C\sum_{i<j+p}|y_i|
       + C\epsilon\chi_\kappa\left(1+\sum_{i\leqslant j+p}|y_i|\right),\\
 |y_j\partial_t\mathcal R_j|
 &\leqslant C\left(\epsilon^2+\sum_{i\leqslant j}y_i^2\right)
             + C\epsilon\chi_\kappa |y_{j+1}y_j|\\
 &\leqslant \tfrac{\epsilon}{2}\chi_\kappa(\partial_x\eta)^{-\alpha-1} y_{j+1}^2
          +C\left(\epsilon^2+\sum_{i\leqslant j}y_i^2\right).
\end{align*}
Here in each product the sum of the orders of the time derivatives
is at most $j+2<2(3M/4+1)$. Hence there is at most one factor of
order higher than $3M/4$. For this factor we write
$\partial_t^i\partial_x\eta=y_i+\partial_t^i\partial_x\eta^{(0)}$,
and for all the others we have used \eqref{eq:finite-bootstrap}.
In the last inequality we used Cauchy's inequality for the term
containing $y_{j+1}$.

Substituting the expression for $\partial_t^j(\mathcal F-\mathcal F^{(0)})$
in the equality for the kinetic energy and integrating
$(\mathcal R_j,\partial_t y_j)_{\sigma^{\theta+1}}$ by parts in $t$,
we obtain
\begin{align*}
 &\frac{d}{dt}
 \left[\tfrac{1}{2} \lVert \partial_{t}^{j + 1} (\eta - \eta^{(0)}) \rVert_{L^{2}(\sigma^{\theta} \dd x)}^{2}
     + \tfrac{1}{2}(a_{j} y_{j}, y_{j})_{\sigma^{\theta + 1}} - (\mathcal R_j, y_{j})_{\sigma^{\theta + 1}} \right]\\
 &\quad + \epsilon(\chi_{\kappa} (\partial_{x} \eta)^{-\alpha - 1} y_{j + 1}, y_{j + 1})_{\sigma^{\theta + 1}}\\
 &= \tfrac{1}{2}((\partial_{t} a_{j})y_{j}, y_{j})_{\sigma^{\theta + 1}}
        - (\partial_t\mathcal R_j, y_{j})_{\sigma^{\theta + 1}}\\
 &\leqslant \tfrac{\epsilon}{2}(\chi_{\kappa} (\partial_{x} \eta)^{-\alpha - 1} y_{j + 1}, y_{j + 1})_{\sigma^{\theta + 1}}
    + C \Big(\epsilon^{2} + \sum_{i \leqslant j} \lVert y_{i} \rVert_{L^{2}(\sigma^{\theta + 1} \dd x)}^{2} \Big),\\
 &\lvert (\mathcal R_j, y_{j})_{\sigma^{\theta + 1}} \rvert
  \leqslant (\tfrac{1}{8} + C \epsilon)(a_{j} y_{j}, y_{j})_{\sigma^{\theta + 1}}
    + C \Big(\epsilon^{2} + \sum_{i < j} \lVert y_{i} \rVert_{L^{2}(\sigma^{\theta + 1} \dd x)}^{2} \Big).
\end{align*}
After moving half of the dissipation term to the left-hand side, we take $\epsilon$ small enough so that $C\epsilon\leqslant1/8$ in the bound for $(\mathcal R_j,y_j)_{\sigma^{\theta+1}}$, and then we choose a constant $0<\omega<1$ small enough so that $C\sum_{j>i}\omega^j\leqslant C\omega^{i+1}/(1-\omega)\leqslant\omega^i\inf_{[0,t]\times I}a_i/8$. Because $a_i\sim1$, the same choice of $\omega$ works uniformly for all $t\leqslant\min(T_0,t_1)$. Multiplying by $\omega^j$, summing
over $j$ and integrating from $0$ to $t$, we obtain, by
$|\partial_ta_j|\leqslant C$,
\begin{equation*}
 \mathcal E(t)+\epsilon\sum_{j=0}^M\int_0^t
 \|\sqrt{\chi_\kappa}(\partial_x\eta)^{-(\alpha+1)/2}y_{j+1}\|_{L^2(\sigma^{\theta+1}\dd x)}^2\dd\tau
  \leqslant C_{T_{0}} \left(d_0^2 + \int_{0}^{t} \mathcal{E}(\tau) \dd \tau \right),
\end{equation*}
which gives \eqref{eq:finite-energy} by Gronwall's inequality.

\underline{\textbf{Step 2.}} To estimate the stress by the second equation in
\eqref{eq:finite-equations}, we first show that for smooth $u$,
\begin{equation}\label{eq:Y}
 \begin{aligned}
 &\|(\sigma\partial_x-\bar Bx)u\|_{L^2(\sigma^\theta\dd x)}
    +\|\mathcal K u\|_{L^2(\sigma^{\theta+1}\dd x)}\\
 &\quad\sim\left(\sum_r r^{2\theta}|u|_r^2\right)^{1/2}
    \sim\sum_{i=0}^2\|(\sigma\partial_x)^iu\|_{L^2(\sigma^{\theta-1}\dd x)}
    \leqslant C\|\mathcal K u\|_{L^2(\sigma^{\theta+1}\dd x)} .
 \end{aligned}
\end{equation}
Indeed, $\mathcal K u=-\sigma\partial_x^2u-(\theta+2)\sigma'\partial_xu+\bar Bu$,
squaring and integrating by parts, we find that
\begin{equation*}
 \int_{I} \sigma^{\theta + 1} \lvert \mathcal K u \rvert^{2} \dd x
  = \int_{I} \sigma^{\theta + 1} \big\{\sigma^{2} \lvert \partial_{x}^{2} u \rvert^{2} +
 [2 \bar{B} - (\theta + 2) \sigma''] \sigma \lvert \partial_{x} u \rvert^{2} + \bar{B}^{2} u^{2} \big\}\dd x ,
\end{equation*}
where $(\theta + 2) \partial_{x}(\sigma^{\theta + 2} \sigma')$ cancels the term in $(\sigma')^{2}$
and the boundary terms vanish since $\sigma = 0$ at both ends.
We then use the results in \cite[(3.4)--(3.5)]{luo2016global} with exponents $\theta + 1, \theta + 3$ to get
\begin{align*}
 \int_{I}(\sigma^{\theta - 1} u^{2} + \sigma^{\theta + 1} \lvert \partial_{x} u \rvert^{2}) \dd x
 &\leqslant C \int_{I} \sigma^{\theta + 1}
 (u^{2} + \sigma^{2} \lvert \partial_{x} u \rvert^{2} + \sigma^{2} \lvert \partial_{x}^{2} u \rvert^{2}) \dd x\\
 &\leqslant C'\int_{I} \sigma^{\theta + 1} \lvert \mathcal K u \rvert^{2} \dd x .
\end{align*}

We shall also need an estimate of $u$ on the intervals nearer
to the vacuum boundary. For $0<R\leqslant1$ and
$0\leqslant\omega\leqslant\theta$, suppose, by homogeneity, that
\begin{equation}\label{eq:gainstart}
 \lvert u \rvert_{r} + R^{2} \lvert \mathcal K u \rvert_{r} \leqslant (R/r)^{\omega} \quad (r \leqslant R), \qquad
 \lvert u \rvert_{r} \leqslant 1 \quad (r \sim R),
\end{equation}
where $r$ denotes the size of $\sqrt{\sigma}$ on the interval.
Using \eqref{eq:graph-kernel} with $g=\mathcal K u$ for the first
derivative, the equation for the second one and then integrating
from $d\sim R^2$ to $d\sim r^2$, we have
\begin{align}
 \lvert \sigma \partial_{x} u \rvert &\leqslant C R^{\omega - 2} d^{-\theta - 1} \int_{0}^{d} s^{\theta + 1 - \omega/2} \dd s
  \leqslant C(r/R)^{2 - \omega}, \nonumber\\
 \lvert (\sigma \partial_{x})^{2} u \rvert &= \lvert -\sigma \mathcal K u - (\theta + 1) \sigma' \sigma \partial_{x} u + \bar{B} \sigma u \rvert
  \leqslant C(r/R)^{2 - \omega}, \nonumber\\
 \lvert u \rvert_{r} &\leqslant C \Big(1 + (r/R)^{2 - \omega} + \int_{r/R}^{1} v^{1 - \omega} \dd v \Big)
  \leqslant C(R/r)^{(\omega - 1)_{+}}.\label{eq:gain}
\end{align}

\underline{\textbf{Step 3.}} On each interval of length comparable to $r^2$ consider
\begin{equation*}
 \mu(s,x)\,\partial_{s} u + Au = G, \qquad
 A\geqslant C^{-1},\quad |A|_r\leqslant C.
\end{equation*}
Here $\mu=0$ or $\mu/\chi_\kappa$ is the product of a positive function of time and
a function bounded in $|\cdot|_r$ with a uniform positive lower bound. Let
$0<w(v,r)\leqslant e^{\lambda(s-v)}w(s,r)$ for $0\leqslant v\leqslant s$,
$\lambda\geqslant0$. For $\mu>0$ and fixed $s$ put
\[
 \Lambda(v)=\int_v^s\inf_x\frac{A(y,x)}{\mu(y,x)}\dd y ,
\]
where the infimum is taken on the interval in question. Since
$\sigma\sim r^2$ and $|(\sigma\partial_x)^i\chi_\kappa|\leqslant C\chi_\kappa$ for $i=0,1,2$,
we get, by \eqref{eq:reg},
\begin{align*}
 \left|\frac{A}{\mu}(v)\right|_r
 &\leqslant C\inf_x\frac{A}{\mu}(v,x)=-C\Lambda'(v),\\
 \left|\exp\left(-\int_v^s\frac{A}{\mu}(y)\dd y\right)\right|_r
 &\leqslant C e^{-\Lambda(v)}
     \left(1+\int_v^s\left|\frac{A}{\mu}(y)\right|_r\dd y\right)^2\\
 &\leqslant C'(1+\Lambda(v)^2)e^{-\Lambda(v)}.
\end{align*}
In the second inequality we differentiated twice on the interval
rescaled to $(0,1)$. If $\lambda>0$, take $\sup \mu$ so small that
$A/\mu\geqslant2\lambda$. Thus $2\lambda(s-v)\leqslant\Lambda(v)$.
Integrating the equation for $u$ and changing variables from $v$ to
$\Lambda(v)$, we obtain
\begin{align}
 u(s)&=\exp\left(-\int_0^s\frac{A}{\mu}\dd y\right)u(0)
       +\int_0^s\exp\left(-\int_v^s\frac{A}{\mu}\dd y\right)
        \frac{G}{\mu}(v)\dd v,\notag\\
 \frac{|u(s)|_r}{w(s,r)}
 &\leqslant C\left(1+\int_0^\infty(1+\Lambda^2)e^{-\Lambda/2}\dd\Lambda\right)
 \left(\frac{|u(0)|_r}{w(0,r)}
       +\sup_{0\leqslant v\leqslant s}\frac{|G(v)|_r}{w(v,r)}\right).\label{eq:scalar}
\end{align}
For $\mu=0$ the last estimate follows from $u=G/A$, and we do not need smallness of $\mu$ when $w$ is nondecreasing.

\underline{\textbf{Step 4.}} For $j \leqslant M - 2$, by \eqref{eq:finite-equations}, \eqref{eq:finite-energy}, \eqref{eq:Y}, and \eqref{eq:finite-bootstrap},
\begin{align*}
 r^{\theta} \lvert \partial_{t}^{j} (\mathcal{F} - \mathcal{F}^{(0)}) \rvert_{r}
 &\leqslant C \lVert \mathcal K \partial_{t}^{j} (\mathcal{F} - \mathcal{F}^{(0)}) \rVert_{L^{2}(\sigma^{\theta + 1} \dd x)}
  = C \lVert y_{j + 2} \rVert_{L^{2}(\sigma^{\theta + 1} \dd x)}
  \leqslant C d_0,\\
 \epsilon \chi_{\kappa} (\partial_{x} \eta)^{-\alpha - 1} \partial_{t} y_{j} + a_{j} y_{j}
 &= -\partial_{t}^{j} (\mathcal{F} - \mathcal{F}^{(0)}) + \mathcal R_j,\\
 |\mathcal R_j|_r
 &\leqslant C \sum_{i < j} \lvert y_{i} \rvert_{r} + C \epsilon(1 + \lvert y_{j} \rvert_{r}).
\end{align*}
For the estimate of $\mathcal R_j$ above, we have applied the same product expansion in $H^2(0,1)$. By setting $w=1$ in \eqref{eq:scalar}, we can estimate $|y_j|_r$ step by step as $j$ increases; choosing $\epsilon$ sufficiently small so that $C\epsilon\leqslant1/2$, we absorb the term $C\epsilon\sup_{\tau\leqslant t}|y_j(\tau)|_r$ into the left-hand side and thus obtain \eqref{eq:finite-shell} for $l=0$. For the induction
from $l$ to $l + 1$ take $j \leqslant M - 2 - 2(l + 1)$. The preceding step bounds
both $\partial_t^j(\mathcal F-\mathcal F^{(0)})$ and
$\mathcal K\partial_t^j(\mathcal F-\mathcal F^{(0)})=y_{j+2}$,
by $C d_0\,r^{-(\theta - l)_{+}}$ in $\lvert \cdot \rvert_{r}$.
Hence \eqref{eq:gain} with $R = 1$ and then \eqref{eq:scalar} give
\begin{equation*}
 \lvert \partial_{t}^{j}(\mathcal{F} - \mathcal{F}^{(0)}) \rvert_{r} + \lvert y_{j} \rvert_{r}
  \leqslant C d_0\,r^{-(\theta - l - 1)_{+}}.
\end{equation*}
Taking $l = \lceil \theta \rceil$ in \eqref{eq:finite-shell}, we have
\begin{equation*}
 \sup_{0 \leqslant \tau \leqslant t,\,r,\,j \leqslant 3M/4} \lvert y_{j}(\tau) \rvert_{r}
  \leqslant C_{T_{0}} d_0 \leqslant \tfrac{1}{2},
\end{equation*}
since $M - 2 - 2 \lceil \theta \rceil \geqslant 3M/4$.
This improves \eqref{eq:finite-bootstrap} by continuity, using
$\lvert u \rvert_{r} \leqslant C \lVert u \rVert_{C_{\sigma}^{2}}$.

\underline{\textbf{Step 5.}} It remains to estimate the derivatives of order $2\leqslant i\leqslant k$,
$i+j\leqslant M/2$. Write $w=(\sigma\partial_x)^i\partial_t^j(\partial_x\eta)^{-\alpha}$.
For $i\geqslant2$, by \eqref{eq:main-map},
\begin{equation}\label{eq:stress-conormal}
 (\sigma \partial_{x})^{i} \partial_{t}^{j} \mathcal{F}
  = (\sigma \partial_{x})^{i - 2} \left[-\sigma \partial_{t}^{j + 2} \partial_{x} \eta
       - (\theta + 1) \sigma' \sigma \partial_{x} \partial_{t}^{j} \mathcal{F}
       + \bar{B} \sigma \partial_{t}^{j} \mathcal{F} \right].
\end{equation}
For $i\geqslant1$, applying $(\sigma\partial_x)^{i-1}\partial_t^j$ to
$\sigma\partial_x\mathcal F$ and using
$\partial_x(\partial_x\eta)^{-\gamma}
 =(\gamma/\alpha)(\partial_x\eta)^{\alpha-\gamma}\partial_x(\partial_x\eta)^{-\alpha}$, we have
\begin{equation}\label{eq:strain-conormal}
\begin{aligned}
 \frac{\epsilon\chi_\kappa}{\alpha} \partial_{t} w + \frac{\gamma}{\alpha} (\partial_{x} \eta)^{\alpha - \gamma} w
 &= (\sigma \partial_{x})^{i} \partial_{t}^{j} \mathcal{F}
  - \frac{\epsilon}{\alpha} \sum_{i' = 1}^{i} \tbinom{i}{i'}((\sigma \partial_{x})^{i'} \chi_\kappa)(\sigma \partial_{x})^{i - i'} \partial_{t}^{j + 1} (\partial_x\eta)^{-\alpha}\\
 &\quad - \frac{\gamma}{\alpha}
 \sum_{\substack{0 \leqslant i' < i,\ 0 \leqslant j' \leqslant j\\ i'+j' \geqslant 1}}
 \tbinom{i - 1}{i'} \tbinom{j}{j'}
  ((\sigma \partial_{x})^{i'} \partial_{t}^{j'} (\partial_{x} \eta)^{\alpha - \gamma})(\sigma \partial_{x})^{i - i'} \partial_{t}^{j - j'} (\partial_x\eta)^{-\alpha}.
\end{aligned}
\end{equation}
Subtracting the corresponding identities for the Euler flow and
proceeding first in $i$ and then in $j$, starting with $i=0,1$
by \eqref{eq:finite-shell} and \eqref{eq:jets-powers}, we find
\begin{gather*}
 \lvert (\sigma \partial_{x})^{i} \partial_{t}^{j}(\mathcal{F} - \mathcal{F}^{(0)}) \rvert
  \leqslant C \sum_{i' = 0}^{i - 2} \lvert (\sigma \partial_{x})^{i'} y_{j + 2} \rvert
  + C \sum_{i' = 0}^{i - 1} \lvert (\sigma \partial_{x})^{i'} \partial_{t}^{j}(\mathcal{F} - \mathcal{F}^{(0)}) \rvert
  \leqslant C' d_0,\\
 \frac{\epsilon\chi_\kappa}{\alpha} \partial_{t}(w - w^{(0)}) +
 \frac \gamma \alpha(\partial_{x} \eta)^{\alpha - \gamma}(w - w^{(0)})
  = O(d_0),\\
 \lvert w - w^{(0)} \rvert \leqslant \lvert w(0) - w^{(0)}(0) \rvert + C d_0
  \leqslant C' d_0.
\end{gather*}
Indeed $\epsilon\chi_\kappa \partial_{t} w^{(0)} = O(\epsilon)$. In the first sum of \eqref{eq:strain-conormal},
$\lvert (\sigma \partial_{x})^{i'} \chi_\kappa \rvert \leqslant C_{i'} \chi_\kappa$, $i - i' < i$ and $i - i' + j + 1 \leqslant i + j$.
In the second, $i' < i$ and either $i - i' < i$ or $j - j' < j$.
In particular, all the factors in either sum have already been
estimated. Since $(\gamma/\alpha)(\partial_x\eta)^{\alpha-\gamma}
\geqslant c>0$ by \eqref{eq:bootstrap-geometry}, comparison at fixed $x\in I$
for $\epsilon>0$ and division for $\epsilon=0$ give the last inequality, in view of
\eqref{eq:finite-data}. Applying \eqref{eq:jets-powers} with $p=1/\alpha$ to $(\partial_x\eta)^{-\alpha}$ gives \eqref{eq:finite-sup}.
\end{proof}
\subsection{Time-weighted energy during expansion}\label{sec:tail}

Set $s=\log(1+ct)/(2\theta)$, where $c=1$ in Theorem~\ref{thm:all} and $c>0$ is the velocity factor in Proposition~\ref{prop:fast-euler}.
Substituting $\partial_t=c[2\theta(1+ct)]^{-1}\partial_s$ into \eqref{eq:finite-equations} and using $(1+ct)^{1-\gamma}=e^{-2s}$ and $(1+ct)^{\gamma-\alpha-1}=e^{-2(\theta+\delta)s}$, we obtain
\begin{align*}
 &W=\frac{\eta-\eta^{(0)}}{1+ct},\qquad g=\frac{\partial_x\eta^{(0)}}{1+ct},\qquad
 f=\frac{\partial_x\eta}{1+ct}=g+\partial_x W,\qquad
 \partial_t\partial_x\eta=c\big(f+\tfrac1{2\theta}\partial_s f\big),\\
 &F=(1+ct)^\gamma(\mathcal F-\mathcal F^{(0)})
 =f^{-\gamma}-g^{-\gamma}-\tfrac{\epsilon c}{2\theta} e^{-2(\theta+\delta)s}\chi_\kappa f^{-\alpha-1}(\partial_s f+2\theta f),\\
 &\partial_s(\partial_s+2\theta)W=-\tfrac{4\theta^2}{c^2}e^{-2s}(\sigma\partial_x-\bar Bx)F,\qquad
 \partial_s(\partial_s+2\theta)g=\tfrac{4\theta^2}{c^2}e^{-2s}\mathcal K(g^{-\gamma}).
\end{align*}
For $i\geqslant0$ put $\lambda_{2i}=2i$, $\lambda_{2i+1}=2i+2\theta$.
Define $P_0=1$ and $P_{j+1}(z)=(z+\lambda_j)P_j(z)$. Writing $P_j$ for
$P_j(\partial_s)$ when it acts on a function, we set
\[
 z_j=\partial_x P_j W=P_j(f-g).
\]
As $P_{j + 2}(\partial_{s}) = P_{j}(\partial_{s} + 2) \partial_{s}(\partial_{s} + 2 \theta)$ and $P_{j}(\partial_{s} + 2)e^{-2s} = e^{-2s} P_{j}(\partial_{s})$,
\begin{align}
 (\partial_{s} + \lambda_{j + 1})P_{j+1}W &= -\tfrac{4\theta^2}{c^2}e^{-2s} (\sigma\partial_x-\bar Bx) P_jF, \qquad
 \mathcal K P_jF  = \tfrac{c^2}{4\theta^2} e^{2s} z_{j + 2},\label{eq:tail-eq}\\
 \frac{y_0}{1+ct} &= f-g, \quad y_{1} = c(f-g + z_{1}/(2 \theta)), \quad
 (1+ct)y_2 = \tfrac{c^2}{4\theta^2} z_{2}.\label{eq:first-three}
\end{align}
We choose $0 < \beta < \min (\theta, 2)$ such that $\theta+\beta \notin \mathbb{Z}$
and take $0 < 4 \xi < \min \{\beta, \theta - \beta,\operatorname{dist}(\theta+\beta, 2 \mathbb{Z})\}$,
so that $2\theta+2\delta > \theta+\beta + 4 \xi$ and those $\lambda_{i}$ less than $\theta+\beta$ are distinct even integers.
Let $j_{*}$ be the least even integer greater than $\theta + 6$. Since
$j_{*} \leqslant \theta + 8$ and $m_{*} \leqslant \lceil \theta \rceil$, we have
\begin{equation}\label{eq:time-order-count}
 j_{*} + m_{*} \leqslant M/2, \qquad M/2 + 4 \leqslant M, \qquad
 M - 3 - 2 \lceil \theta \rceil \geqslant M/2.
\end{equation}
To start the estimates at $s=S>0$, set
\begin{equation}\label{eq:expansion-data}
\begin{aligned}
 D(S)&=\tfrac{\epsilon c}{2\theta}+\sup_{0\leqslant s\leqslant S}e^{(\theta+\beta+2)s}
       \Big(e^{s}\|P_{M+1}W\|_{L^2(\sigma^\theta\dd x)}
       +\max_{j\leqslant M}\|z_j\|_{L^2(\sigma^{\theta+1}\dd x)}\\
 &\qquad\qquad
       +\max_{l\leqslant\lceil\theta\rceil}
         \sup_{r,\,j\leqslant M-2-2l}r^{(\theta-l)_+}|z_j|_r\Big).
\end{aligned}
\end{equation}
On $[0, S]$ the coefficients of $P_{j}(\partial_{s})$ in $\partial_{t}$ are bounded by $C_{S,c}$.
By centering and Lemma~\ref{lem:finite} with $k = 2$,
\begin{equation}\label{eq:transfer-size}
 D(S) \leqslant C_{S,c} d_0, \qquad
 \lvert z_{j} \rvert_{r} \leqslant D(S) e^{-\beta s}
 \begin{cases}
 (e^{-s}/r)^{(\theta - l)_{+}}, & r < e^{-s},\\
 (e^{-s}/r)^{\theta}, &r \geqslant e^{-s}
 \end{cases}
  \quad (j \leqslant M - 2 - 2l).
\end{equation}
Write $w_{k}(s, r) = e^{-\beta s} \min \{1, (e^{-s}/r)^{\theta - k}\}$ for $0 \leqslant k \leqslant \theta$.
Constants may depend on upper and positive lower bounds for $c$.

\begin{proposition}[Estimates during expansion]\label{prop:tail}
For fixed $c>0$, $t_{1} \geqslant (e^{2\theta S}-1)/c$, take $S$ sufficiently large and then $D(S)$
sufficiently small. Uniformly in $\kappa$ on $[0, t_{1}]$,
\begin{align}
 \lVert z_{M} \rVert_{L^{2}(\sigma^{\theta + 1} \dd x)} &\leqslant C D(S)\,e^{-(\theta+\beta+2)s},\label{eq:top-z}\\
 \lvert z_{j} \rvert_{r} &\leqslant C D(S)
 \begin{cases}
 1, &j = 0,\\
 e^{-\beta s}, &1 \leqslant j < j_{*},\\
 w_{0}, &j_{*} \leqslant j \leqslant M/2.
 \end{cases}\label{eq:tail-low}
\end{align}
\end{proposition}
\begin{proof}
\underline{\textbf{Step 1.}} Choose $K>1$ independently of $S$. Since $\eta=\eta^{(0)}$
when $D(S)=0$, we may suppose $D(S)>0$. Take $K^2D(S)$ so small
that $\lVert f-g \rVert_{\infty} \leqslant \inf g/4$ under the following assumptions
\begin{align}
 e^{(\theta+\beta+2)s} \lVert z_{M} \rVert_{L^{2}(\sigma^{\theta + 1} \dd x)} &\leqslant K D(S),\label{eq:boot-m}\\
 \max \left\{\lvert f-g \rvert_{r},\ e^{\beta s} \max_{1 \leqslant j \leqslant M/2} \lvert z_{j} \rvert_{r}, \
 r^{\theta} e^{(\theta+\beta)s} \max_{j_{*} \leqslant j \leqslant M - 2} \lvert z_{j} \rvert_{r} \right\}
 &\leqslant K^2D(S).\label{eq:boot-shell}
\end{align}
Both inequalities are strict on $[0, S]$ by \eqref{eq:expansion-data}.
Assume they hold up to $s\geqslant S$. Integrating
$(\partial_s+\lambda_j)z_j=z_{j+1}$ gives the identity below for
$0\leqslant j<M$. Since $\min_{j_*\leqslant j<M}\lambda_j>\theta+\beta+2$,
descending from $M-1$ to $j_*$ gives the estimate
\begin{equation}\label{eq:descent}
 z_{j} = e^{-\lambda_{j} s} z_{j}(0) + \int_{0}^{s} e^{-\lambda_{j}(s - y)} z_{j + 1}(y) \dd y,
  \qquad \lVert z_{j} \rVert_{L^{2}(\sigma^{\theta + 1} \dd x)} \leqslant C K D(S) e^{-(\theta+\beta+2)s} \quad (j_{*} \leqslant j \leqslant M).
\end{equation}

We separate the terms containing $z_j$ in the pressure and $z_{j+1}$
in the viscosity. Since $z_{j+1}=(\partial_s+\lambda_j)z_j$ and
$\partial_s e^{-2(\theta+\delta)s}=-2(\theta+\delta)e^{-2(\theta+\delta)s}$, we define $L_j$ and $V_j$ recursively by
\begin{align}
 L_1&=\gamma(g^{-\gamma-1}-f^{-\gamma-1})\partial_s g,\qquad
 V_0=f^{-\alpha-1}(\partial_s g+2\theta f),\notag\\
 L_{j+1}&=(\partial_s+\lambda_j)L_j-\gamma(\partial_s f^{-\gamma-1})z_j\qquad(j\geqslant1),\label{eq:power-tail}\\
 V_{j+1}&=(\partial_s+\lambda_j-2\theta-2\delta)V_j+
 [(\partial_s+\lambda_j-2\theta-2\delta-\lambda_{j+1})f^{-\alpha-1}]z_{j+1}\qquad(j\geqslant0).\label{eq:visc-tail}
\end{align}
Then by induction, applying $\partial_s+\lambda_j$ to $P_jF$, we obtain
\[
 P_jF=-\gamma f^{-\gamma-1}z_j+L_j
         -\tfrac{\epsilon c}{2\theta} e^{-2(\theta+\delta)s}\chi_\kappa(f^{-\alpha-1}z_{j+1}+V_j),\qquad j\geqslant1 .
\]
Putting $z_i=0$ for $i>M/2$ in the above products and keeping
all $P_i g$, we denote the two sums by $L_j^0,V_j^0$. Let
\[
 L_M^1=L_M-L_M^0,\qquad V_M^1=V_M-V_M^0,\qquad G=L_M^0-\tfrac{\epsilon c}{2\theta} e^{-2(\theta+\delta)s}\chi_\kappa V_M^0.
\]
To remove $(G, z_{M + 1})_{\sigma^{\theta + 1}}$, put
\begin{equation}\label{eq:velocity-correction}
 (\partial_{s} + M+2\theta)S_{1} = -\tfrac{4\theta^2}{c^2}e^{-2s} (\sigma\partial_x-\bar Bx)G, \qquad S_{1}(S) = 0, \qquad
 Y = P_{M+1}W - S_{1}.
\end{equation}
Multiplying $(\partial_{s} + M+2\theta)Y = -\tfrac{4\theta^2}{c^2}e^{-2s} (\sigma\partial_x-\bar Bx)(P_MF - G)$ by $\sigma^{\theta} Y$
and integrating over $I$, we obtain
\begin{align*}
 \tfrac{1}{2} \frac{d}{ds} \lVert Y \rVert_{L^{2}(\sigma^{\theta} \dd x)}^{2} + (M+2\theta) \lVert Y \rVert_{L^{2}(\sigma^{\theta} \dd x)}^{2}
 &= \tfrac{4\theta^2}{c^2}e^{-2s}(P_MF - G, \partial_{x} Y)_{\sigma^{\theta + 1}},\\
 \partial_{x} Y &= (\partial_{s} + M)z_{M} - \partial_{x} S_{1} = z_{M + 1} - \partial_{x} S_{1}.
\end{align*}
Here the boundary term $[\sigma^{\theta + 1}(P_MF - G)Y]_{-L}^{L}$ vanishes.
In view of the factor $(\partial_{s} + M)z_{M}$ in the pressure term, we set
\begin{equation}\label{eq:expansion-energy}
 \mathcal{E}_{M}(s) = \tfrac{1}{2} \lVert Y \rVert_{L^{2}(\sigma^{\theta} \dd x)}^{2} +
  \tfrac{4\theta^2}{c^2}e^{-2s} \left\{\tfrac{1}{2}(\gamma f^{-\gamma - 1} z_{M}, z_{M})_{\sigma^{\theta + 1}} - (L_{M}^{1}, z_{M})_{\sigma^{\theta + 1}} \right\}.
\end{equation}
Since $z_{M+1}=(\partial_s+M)z_M$ and $\partial_s e^{-2s}=-2e^{-2s}$, we have
\begin{align*}
 e^{-2s} f^{-\gamma - 1} z_{M} z_{M + 1}
 &= \tfrac{1}{2}\partial_s(e^{-2s} f^{-\gamma - 1} z_{M}^{2})
  + e^{-2s} \big[(M+1)f^{-\gamma - 1} - \tfrac{1}{2} \partial_{s}(f^{-\gamma - 1}) \big]z_{M}^{2},\\
 e^{-2s} L_{M}^{1} z_{M + 1}
 &= \partial_s(e^{-2s} L_{M}^{1} z_{M})
  + e^{-2s} \big[(M+2)L_{M}^{1} - \partial_{s} L_{M}^{1} \big]z_{M} .
\end{align*}
Substituting in the equality for $Y$ yields
\begin{align}
 &\frac{d}{ds} \mathcal{E}_{M} + (M+2\theta) \lVert Y \rVert_{L^{2}(\sigma^{\theta} \dd x)}^{2} \notag\\
 &\quad + \tfrac{4\theta^2}{c^2}e^{-2s} \big[(M+1)(\gamma f^{-\gamma - 1} z_{M}, z_{M})_{\sigma^{\theta + 1}}
  + (\tfrac{\epsilon c}{2\theta} e^{-2(\theta+\delta)s}\chi_\kappa f^{-\alpha - 1} z_{M + 1}, z_{M + 1})_{\sigma^{\theta + 1}} \big] \notag\\
 &= \tfrac{4\theta^2}{c^2}e^{-2s} \Big\{\tfrac{\gamma}{2}(\partial_{s}(f^{-\gamma - 1})z_{M}, z_{M})_{\sigma^{\theta + 1}}
  + ((M+2)L_{M}^{1} - \partial_{s} L_{M}^{1}, z_{M})_{\sigma^{\theta + 1}} \notag\\
 &\qquad + (\gamma f^{-\gamma - 1} z_{M} - L_{M}^{1}, \partial_{x} S_{1})_{\sigma^{\theta + 1}}
  + (\tfrac{\epsilon c}{2\theta} e^{-2(\theta+\delta)s}\chi_\kappa f^{-\alpha - 1} z_{M + 1}, \partial_{x} S_{1})_{\sigma^{\theta + 1}} \notag\\
 &\qquad - (\tfrac{\epsilon c}{2\theta} e^{-2(\theta+\delta)s}\chi_\kappa V_{M}^{1}, z_{M + 1} - \partial_{x} S_{1})_{\sigma^{\theta + 1}} \Big\}.\label{eq:energy-final}
\end{align}
Multiplying \eqref{eq:energy-final} by $e^{2(\theta+\beta+3)s}$ and using
\[
 e^{2(\theta+\beta+3)s}\frac{d}{ds}\mathcal E_M
 =\frac{d}{ds}\big(e^{2(\theta+\beta+3)s}\mathcal E_M\big)
     -2(\theta+\beta+3)e^{2(\theta+\beta+3)s}\mathcal E_M,
\]
we get $M+\theta-\beta-3$ and $M-\theta-\beta-2$ in place of $M+2\theta$
and $M+1$, respectively, and $M-2\theta-2\beta-4$ in place of $M+2$ in the term
containing $L_M^1$. Both coefficients on the left are positive by
\eqref{eq:time-order-count} and $\beta<2$.
Take $S$ so large that $2|\partial_s(f^{-\gamma-1})|\leqslant
(M-\theta-\beta-2)f^{-\gamma-1}$ for $s\geqslant S$ as long as
\eqref{eq:boot-m} and \eqref{eq:boot-shell} hold. By Cauchy's inequality,
\begin{align*}
 &\tfrac{\epsilon c}{2\theta} e^{-2(\theta+\delta)s}\chi_\kappa(\lvert f^{-\alpha - 1} z_{M + 1} \partial_{x} S_{1} \rvert + \lvert V_{M}^{1}(z_{M + 1} - \partial_{x} S_{1}) \rvert)\\
 &\quad \leqslant (\tfrac{1}{4} + \tfrac{1}{4})\tfrac{\epsilon c}{2\theta} e^{-2(\theta+\delta)s}\chi_\kappa f^{-\alpha - 1} z_{M + 1}^{2}
  + C c\epsilon e^{-2(\theta+\delta)s}(\lvert \partial_{x} S_{1} \rvert^{2} + \lvert V_{M}^{1} \rvert^{2}),\\
 &\lvert ((M-2\theta-2\beta-4)L_{M}^{1} - \partial_{s} L_{M}^{1} + \gamma f^{-\gamma - 1} \partial_{x} S_{1})z_{M} - L_{M}^{1} \partial_{x} S_{1} \rvert\\
 &\quad \leqslant \tfrac{1}{4}(M-\theta-\beta-2) \gamma f^{-\gamma - 1} z_{M}^{2}
  + C(\lvert L_{M}^{1} \rvert^{2} + \lvert \partial_{s} L_{M}^{1} \rvert^{2} + \lvert \partial_{x} S_{1} \rvert^{2}),\\
 &\lvert L_{M}^{1} z_{M} \rvert \leqslant \tfrac{1}{8} \gamma f^{-\gamma - 1} z_{M}^{2} + C \lvert L_{M}^{1} \rvert^{2}.
\end{align*}
Here $\chi_\kappa\leqslant C$, and the constants are independent of $c$ for
fixed bounds on $f, f^{-1}$. We use the last inequality at the two ends of
the time interval. Substituting the first two estimates in the weighted equality gives
\begin{align*}
 &\frac{d}{ds}(e^{2(\theta+\beta+3)s} \mathcal{E}_{M})
  + (M+\theta-\beta-3)e^{2(\theta+\beta+3)s} \lVert Y \rVert_{L^{2}(\sigma^{\theta} \dd x)}^{2}\\
 &\quad + \tfrac{2\theta^2}{c^2} e^{2(\theta+\beta+2)s} \int_{I} \sigma^{\theta + 1}
 \big((M-\theta-\beta-2) \gamma f^{-\gamma - 1} z_{M}^{2} + \tfrac{\epsilon c}{2\theta} e^{-2(\theta+\delta)s}\chi_\kappa f^{-\alpha - 1} z_{M + 1}^{2} \big) \dd x\\
 &\leqslant C\tfrac{4\theta^2}{c^2} e^{2(\theta+\beta+2)s} \int_{I} \sigma^{\theta + 1}
 \big(\lvert L_{M}^{1} \rvert^{2} + \lvert \partial_{s} L_{M}^{1} \rvert^{2} + \lvert \partial_{x} S_{1} \rvert^{2}
  + \tfrac{\epsilon c}{2\theta} e^{-2(\theta+\delta)s}(\lvert V_{M}^{1} \rvert^{2} + \lvert \partial_{x} S_{1} \rvert^{2}) \big) \dd x .
\end{align*}

\underline{\textbf{Step 2.}} We estimate $\mathcal K G$. By \eqref{eq:jets-powers},
$\partial_{s} P_{i} = P_{i + 1} - \lambda_{i} P_{i}$ and $(\partial_{s} + \lambda_{j})(uP_{j} g) = uP_{j + 1} g + (\partial_{s} u)P_{j} g$,
\begin{equation*}
 \begin{array}{c|c|c|c}
 &\text{largest perturbation index}&\text{total order}&
                      \text{positive indices}\\ \hline
 L_{j} - \gamma(g^{-\gamma - 1} - f^{-\gamma - 1})P_{j} g
 &\leqslant j - 1 &\leqslant j &\geqslant 2\\
 V_{j} - 2 \theta P_{j}(-2\theta-2\delta)f^{-\alpha}
 &\leqslant j &\leqslant j + 1 &\geqslant 1
 \end{array}
\end{equation*}
Each pressure difference contains a perturbation factor. Since
$2(M/2 + 1) > M + 1$, at most one index is larger than $M/2$.
We first expand $g$. In any fixed $C^{i}$ norm, \eqref{eq:ref} gives
\begin{equation*}
 \partial_{s} g = e^{-2\theta s}(\partial_{s} g)(0)
  + \tfrac{4\theta^2}{c^2} \int_{0}^{s} e^{-2 \theta(s - y) - 2y} \mathcal K(g^{-\gamma})(y) \dd y
  = O((1 + s)e^{-\min(2,2\theta)s}).
\end{equation*}
Thus $g_0=\lim_{s\to\infty}g(s)>0$. The equation gives the same
bound as for $\partial_s g$ for every positive order time derivative.
For Section~\ref{sec:all-displacement} we need the expansion of $g$
up to $O(e^{-\tau s})$, $0 < \tau < 4 \theta$, $\tau \ne \lambda_{j}$. Using $P_{2} g = O(e^{-2s})$ for $\tau < 2$, we proceed from $\tau - 2 \lfloor \tau/2 \rfloor$
in steps of two. Applying Taylor's expansion, we have
\begin{equation*}
 \left\lVert g^{-\gamma} - \sum_{i = 0}^{l - 1} \binom{-\gamma}{i}
 g_{0}^{-\gamma - i}(g - g_{0})^{i} \right \rVert_{C^{j}}
  \leqslant C_{j}(1 + s)^{l} e^{-l\min(2,2\theta)s} = o(e^{-\tau s})
\end{equation*}
whenever $l\min(2,2\theta)>\tau$. Notice that each action of $\tfrac{4\theta^2}{c^2}e^{-2s}\mathcal K$ increases the power of $e^{-s}$ by two, while
\begin{equation*}
 P_{2}(e^{-\lambda s} A(s)) = e^{-\lambda s}(\partial_{s} - \lambda)(\partial_{s} + 2 \theta - \lambda)A(s).
\end{equation*}
Therefore, below the order $\tau$, only terms of the form $e^{-\lambda_j s}$ and, in the case of repeated exponents, $s e^{-\lambda_j s}$ can appear, because for $\lambda>0$ the polynomial degree in $s$ can increase only when $\lambda=2\theta$, whereas any sum of two exponents not less than $2\theta$ is already at least $4\theta$. For the differentiated remainder term, we estimate
\begin{equation*}
 e^{-2\theta s} \begin{cases}
 \int_{0}^{s} e^{(2 \theta - \tau)y} \dd y, & \tau < 2 \theta,\\
 \int_{s}^{\infty} e^{(2 \theta - \tau)y} \dd y, & \tau > 2 \theta
 \end{cases}
  \leqslant e^{-\tau s}/ \lvert 2 \theta - \tau \rvert,
\end{equation*}
where, in the case $\tau>2\theta$, the integral over $(0,\infty)$ is absorbed into the coefficient of $e^{-2\theta s}$, and integrating from infinity then yields an error of order $O(e^{-\tau s})$. To bound the time derivatives of the remainders, we use the equation together with \eqref{eq:jets-powers}, which requires two additional spatial derivatives at each step. For $\tau = \theta+\beta + 2 \xi < 2 \theta$ this gives
\begin{equation}\label{eq:g-exp}
 g = g_{0} + \sum_{0 < \lambda < \theta+\beta,\ \lambda\ {\rm even}} g_{\lambda} e^{-\lambda s} + O(e^{-(\theta+\beta+2\xi)s}),
  \qquad g_{\lambda} = O(c^{-2}) \quad (\lambda > 0),
\end{equation}
with the corresponding bounds for $\partial_{s}^{j} g$ in $C^{k}$ for fixed $j, k \geqslant 0$, uniformly for $c$ bounded away from zero and bounds on $g, g^{-1}, (\partial_s g)(0)$ in the spatial norms used in the expansion. For $\theta < 1$,
\begin{gather*}
 \partial_s g = O\Big(e^{-2\theta s}+\tfrac{4\theta^2}{c^2}\int_0^s e^{-2\theta(s-y)-2y}\dd y\Big)
 =O(e^{-2\theta s}),\\
 P_{j} g = \tfrac{4\theta^2}{c^2}e^{-2s} \mathcal K P_{j - 2}(g^{-\gamma}) = O(e^{-2s}) \quad (j \geqslant 2).
\end{gather*}

\underline{\textbf{Step 3.}} We now prove
\begin{equation}\label{eq:slowprod}
 \lvert L_{j}^{0} \rvert_{r} \leqslant C K^2D(S) e^{-\xi s} w_{0}, \qquad j_{*} \leqslant j \leqslant M.
\end{equation}
For $r < e^{-s}$, we have $w_{0} = e^{-\beta s}$, so \eqref{eq:g-exp} and \eqref{eq:boot-shell} give
\begin{equation*}
 \lvert L_{j}^{0} \rvert_{r} \leqslant C K^2D(S)(e^{-2\beta s} + e^{-(\theta+\beta+2\xi)s}) \leqslant C K^2D(S) e^{-\xi s} w_{0}.
\end{equation*}

To treat $r \geqslant e^{-s}$, for integers $0 \leqslant k \leqslant \theta$, set
\begin{equation*}
 Q_{k}(\partial_{s}) = \prod_{0 \leqslant \lambda < \theta+\beta - k,\ \lambda\ {\rm even}}(\partial_{s} + \lambda).
\end{equation*}
On a rescaled interval or at a point, suppose $n \geqslant j_{*}$ and
\begin{equation}\label{eq:conormal-scalar}
 \lvert (\partial_{s}^{i} u)(0) \rvert_{r} \leqslant B \quad (0 \leqslant i \leqslant n), \qquad
 \lvert P_{j}(\partial_{s})u \rvert_{r} \leqslant B w_{k} \quad (j_{*} \leqslant j \leqslant n).
\end{equation}
For each factor $\partial_{s} + \lambda$ of $P_{j_{*}}/Q_{k}$, let $(\partial_{s} + \lambda)v = G$.
Then by \eqref{eq:descent},
\begin{align*}
 \frac{\lvert v(s) \rvert_{r}}{w_{k}(s, r)}
 &\leqslant \frac{e^{-\lambda s}}{w_{k}(s, r)} \lvert v(0) \rvert_{r} +
 \int_{0}^{s} e^{-\lambda(s - y)} \frac{w_{k}(y, r)}{w_{k}(s, r)}
 \frac{\lvert G(y) \rvert_{r}}{w_{k}(y, r)} \dd y\\
 &\leqslant e^{-(\lambda-\theta-\beta+k)s} \lvert v(0) \rvert_{r} +
 \frac1{\lambda-\theta-\beta+k} \sup_{0 \leqslant y \leqslant s} \frac{\lvert G(y) \rvert_{r}}{w_{k}(y, r)},
\end{align*}
where $w_{k}(0, r) = 1$, $w_{k}(y, r)/w_{k}(s, r) \leqslant e^{(\theta+\beta - k)(s - y)}$ and $\lambda > \theta+\beta - k$.
Removing one factor at a time and adjoining $P_{j_{*} + 1}, \ldots, P_{n}$ gives monic
multiples of $Q_{k}$ of all degrees from $\deg Q_{k}$ to $n$. Hence
$\lvert \partial_{s}^{i} Q_{k}(\partial_{s})u \rvert_{r} \leqslant CBw_{k}$ for $0 \leqslant i \leqslant n - \deg Q_{k}$.
Interpolating at the roots of $Q_{k}$ gives
\begin{equation*}
 u = \sum_{\lambda} u_{\lambda}, \qquad
 u_{\lambda} = \frac{1}{Q_{k}'(-\lambda)} \left(\frac{Q_{k}(\partial_{s})}{\partial_{s} + \lambda} \right)u, \qquad
 (\partial_{s} + \lambda)u_{\lambda} = \frac{Q_{k}(\partial_{s})u}{Q_{k}'(-\lambda)}.
\end{equation*}
Here $\lvert u_{0} \rvert_{r} \leqslant CB(1 + 1/\beta)$ since $w_{k} \leqslant e^{-\beta s}$.
For $\beta < \lambda < \theta+\beta - k$ the homogeneous part is $O(B e^{-\lambda s})$. With $v = e^{-y}$,
the integral for the remaining part is bounded by $CB$ times
\begin{align*}
 \int_{0}^{s} e^{-\lambda(s - y)} w_{k}(y, r) \dd y
 &= e^{-\lambda s} \Big(\int_{\max (r, e^{-s})}^{1} v^{\beta - \lambda - 1} \dd v
  + \mathbf{1}_{\{e^{-s} < r\}} r^{k - \theta} \int_{e^{-s}}^{r} v^{\theta+\beta - k - \lambda - 1} \dd v \Big)\\
 &\leqslant \left(\frac1{\lambda - \beta} + \frac1{\theta+\beta - k - \lambda} \right)
 e^{-\lambda s} \max (r, e^{-s})^{\beta - \lambda}.
\end{align*}
Divide $\partial_{s}^{i}$ by $Q_{k}$ and interpolate the remainder at $ - \lambda$.
The quotient applied to $Q_{k}(\partial_{s})u$ is $O(Bw_{k})$ by the preceding bound. Hence
\begin{align}
 \lvert u_{\lambda} \rvert_{r} &\leqslant CB e^{-\beta s} \min (1, (e^{-s}/r)^{\lambda - \beta}) \quad (\lambda > 0),\label{eq:conormal-coef}\\
 \partial_{s}^{i} u &= \sum_{\lambda} (-\lambda)^{i} u_{\lambda} + O(B w_{k}), \qquad 0 \leqslant i \leqslant n,
 \label{eq:conormal-jet}
\end{align}
with zero error for $i = 0$ and $\lvert \partial_{s}^{i} u \rvert_{r} \leqslant CB e^{-\beta s}$ for $1 \leqslant i \leqslant n$.

\underline{\textbf{Step 4.}} For $u = f - g$ use \eqref{eq:boot-shell} in \eqref{eq:conormal-scalar}
with $k = 0$, $n = M/2$, $B = CK^2D(S)$. For $r \geqslant e^{-s}$, \eqref{eq:conormal-jet}
and \eqref{eq:g-exp} give
\begin{align*}
 z_{i}&= \sum_{\lambda} P_{i}(-\lambda)u_{\lambda} + O(K^2D(S)w_{0}) \qquad (1 \leqslant i \leqslant M/2),\\
 P_{i} g&= \sum_{\lambda > 0} P_{i}(-\lambda)g_{\lambda} e^{-\lambda s} + O(e^{-(\theta+\beta+2\xi)s}) \qquad (i \geqslant 1).
\end{align*}
Since both sums vanish for $i \geqslant j_{*}$, setting $z_{i} = 0$ for $i > M/2$ leaves
the polynomials unchanged. Here the error in $L_{j}^{0}$ satisfies
\begin{equation*}
 CK^2D(S)(e^{-\beta s} w_{0} + e^{-(\theta+\beta+2\xi)s}) \leqslant CK^2D(S) e^{-\xi s} w_{0},
\end{equation*}
because the contribution from $P_jg$ is of order $O(K^2D(S)e^{-(\theta+\beta+2\xi)s})$, while in every other pressure product following \eqref{eq:energy-final} there is a second positive index which supplies a factor $e^{-\beta s}$. Let $A(\tau)$ be either component of
\begin{equation*}
 (f,g)+\sum_{0<\lambda<\theta+\beta,\,\lambda\ {\rm even}}
 (g_\lambda e^{-\lambda s}+u_\lambda,g_\lambda e^{-\lambda s})(e^{-\lambda\tau}-1).
\end{equation*}
Since $A(\tau) - A(0) = O(\tau)$, Taylor expansion of $A^{-\gamma}$ at $A(0)$ then gives
\begin{equation*}
 P_{j}(\partial_{\tau})A^{-\gamma} \big|_{0}
  = \sum_{l = 0}^{j} \tbinom{-\gamma}{l} A(0)^{-\gamma - l}
  P_{j}(\partial_{\tau}) [A(\tau)-A(0)]^{l} \Big|_{0}.
\end{equation*}
For even $0<j_i<\theta+\beta$ $(1\leqslant i\leqslant l)$, repeated or not, we have
\begin{equation*}
 P_{j}(\partial_{\tau}) \prod_{i = 1}^{l} (e^{-j_i \tau} - 1) \Big|_{0}
  = \sum_{B \subseteq \{1, \ldots, l\}} (-1)^{l - \lvert B \rvert} P_{j} \Big(-\sum_{i \in B} j_i \Big).
\end{equation*}
For $\sum_{i\in B}j_i<\theta+\beta$ the polynomial vanishes by evenness of the sum.
Otherwise $l\geqslant2$ and $\Lambda=\sum_{i=1}^l j_i\geqslant\sum_{i\in B}j_i\geqslant \theta+\beta+4\xi$. On subtracting the
corresponding expression for $g$, the coefficient difference $u_\lambda$ estimated in \eqref{eq:conormal-coef}
or the difference $f^{-\gamma - l} - g^{-\gamma - l}$ gives a factor $K^2D(S)$. Hence each difference is bounded by
\begin{equation*}
 CK^2D(S) r^{l \beta}(e^{-s}/r)^{\Lambda} \leqslant CK^2D(S) r^{\beta + \xi}(e^{-s}/r)^{\theta+\beta + \xi}
  = CK^2D(S) e^{-\xi s} w_{0},
\end{equation*}
which proves \eqref{eq:slowprod}.

\underline{\textbf{Step 5.}} Noting that $\sum_{r \geqslant e^{-s}} 1 \leqslant C(1 + s)$ and $\lvert V_{M}^{0} \rvert_{r} \leqslant C$,
we have by \eqref{eq:Y} and \eqref{eq:velocity-correction}
\begin{align}
 &\sum_{r} r^{2 \theta} \lvert G \rvert_{r}^{2}
 \leqslant CK^4 D(S)^2 \Big(e^{-2(\beta+\xi)s} \sum_{r < e^{-s}} r^{2 \theta}
  + e^{-2(\theta+\beta+\xi)s} \sum_{r \geqslant e^{-s}} 1 \Big) + C c^2\epsilon^2 e^{-4(\theta+\delta)s} \notag\\
 &\quad\leqslant CK^4 D(S)^2(1 + s)e^{-2(\theta+\beta+\xi)s}, \nonumber\\
 &\lVert \mathcal K G \rVert_{L^{2}(\sigma^{\theta + 1} \dd x)} + \lVert (\sigma\partial_x-\bar Bx)G \rVert_{L^{2}(\sigma^{\theta} \dd x)}
 \leqslant C K^2D(S) e^{-(\theta+\beta+\xi/2)s},\label{eq:G}\\
 &\lVert S_{1} \rVert_{L^{2}(\sigma^{\theta} \dd x)} + \lVert \partial_{x} S_{1} \rVert_{L^{2}(\sigma^{\theta + 1} \dd x)}
 \leqslant C K^2D(S) \int_{S}^{s} e^{-(M+2\theta)(s - v) - (\theta+\beta + 2 + \xi/2)v} \dd v \notag\\
 &\quad\leqslant C K^2D(S) e^{-(\theta+\beta+2+\xi/2)s}.\label{eq:correctionS}
\end{align}
In $L_{M}^{1}$ the index $i > M/2$ satisfies $i \leqslant M - 1$ and the other
indices have sum in $[1, M - i]$. Even after applying $\partial_{s}$ they have sum
at most $M/2$, so contribute $O(e^{-\beta s})$. In $V_{M}^{1}$ the corresponding bounds
are $i \leqslant M$ and $0 \leqslant M + 1 - i \leqslant M/2$.
By \eqref{eq:descent} and $\partial_{s} z_{i} = z_{i + 1} - \lambda_{i} z_{i}$,
\begin{equation}\label{eq:high-errors}
 \lVert L_{M}^{1} \rVert_{L^{2}(\sigma^{\theta + 1} \dd x)} + \lVert \partial_{s} L_{M}^{1} \rVert_{L^{2}(\sigma^{\theta + 1} \dd x)} \leqslant C K D(S) e^{-(\theta+2\beta+2)s},
  \qquad \lVert V_{M}^{1} \rVert_{L^{2}(\sigma^{\theta + 1} \dd x)} \leqslant C K D(S) e^{-(\theta+\beta+2)s}.
\end{equation}
The choice of $S$ following \eqref{eq:energy-final} is possible
since $\lvert \partial_{s} f \rvert \leqslant C e^{-\beta s}$. By \eqref{eq:correctionS}
and \eqref{eq:high-errors}, the right hand side of the last inequality of Step~1 is bounded by
\begin{equation*}
 C K^2D(S)^2 \big(e^{-2\beta s} + K^{2} e^{-\xi s} + \tfrac{\epsilon c}{2\theta} e^{-2(\theta+\delta)s}(1 + K^{2} e^{-\xi s}) \big)
  \leqslant C K^4 D(S)^2 e^{-\xi s} .
\end{equation*}
Integrating from $S$ to $s$, using $Y(S) = (P_{M+1}W)(S)$, the bound for
$L_{M}^{1} z_{M}$ at both ends and $\int_{S}^{\infty} e^{-\xi v} \dd v = e^{-\xi S}/\xi$, we obtain
\begin{align}
 &e^{2(\theta+\beta+3)s}(\lVert Y \rVert_{L^{2}(\sigma^{\theta} \dd x)}^{2} + e^{-2s} \lVert z_{M} \rVert_{L^{2}(\sigma^{\theta + 1} \dd x)}^{2}) \notag\\
 &\quad + \int_{S}^{s} e^{2(\theta+\beta+3)v} \big[\lVert Y \rVert_{L^{2}(\sigma^{\theta} \dd x)}^{2} + e^{-2v} \lVert z_{M} \rVert_{L^{2}(\sigma^{\theta + 1} \dd x)}^{2}
  + \tfrac{\epsilon c}{2\theta}e^{-2(1+\theta+\delta)v}(\chi_\kappa f^{-\alpha - 1}, z_{M + 1}^2)_{\sigma^{\theta + 1}} \big] \dd v \notag\\
 &\qquad\leqslant C\big(1+K^4e^{-\xi S/2}\big)D(S)^2.\label{eq:topclosed}
\end{align}

\underline{\textbf{Step 6.}} For $j_{*} \leqslant j \leqslant M - 2$, \eqref{eq:Y}, \eqref{eq:tail-eq} and \eqref{eq:descent} yield
$r^{\theta} \lvert P_jF \rvert_{r} \leqslant C \tfrac{c^2}{4\theta^2} e^{2s} \lVert z_{j + 2} \rVert_{L^{2}(\sigma^{\theta + 1} \dd x)}
  \leqslant C \tfrac{c^2}{4\theta^2} K D(S) e^{-(\theta+\beta)s}$. In
\begin{equation}\label{eq:tail-scalar}
 \tfrac{\epsilon c}{2\theta} e^{-2(\theta+\delta)s}\chi_\kappa f^{-\alpha - 1}(\partial_{s} + \lambda_{j})z_{j} + \gamma f^{-\gamma - 1} z_{j} = -P_jF + L_{j} - \tfrac{\epsilon c}{2\theta} e^{-2(\theta+\delta)s}\chi_\kappa V_{j}
\end{equation}
the shift adds $\lambda_{j} \tfrac{\epsilon c}{2\theta} e^{-2(\theta+\delta)s}\chi_\kappa f^{-\alpha - 1} \geqslant 0$ to the coefficient of $z_{j}$, and
\begin{align*}
 \lvert L_{j} - L_{j}^{0} \rvert_{r} &\leqslant C e^{-\beta s}\!\!\sum_{M/2 < i < j} \lvert z_{i} \rvert_{r}
  \leqslant C K^2D(S) e^{-2\beta s}(e^{-s}/r)^{\theta},\\
 \lvert V_{j} \rvert_{r} &\leqslant C \left(1 + \sum_{M/2 < i \leqslant j} \lvert z_{i} \rvert_{r} \right)
  \leqslant C \big(1 + K^2D(S) e^{-\beta s}(e^{-s}/r)^{\theta} \big).
\end{align*}
By \eqref{eq:slowprod}, $2\theta+2\delta > \theta+\beta + 4 \xi$ and \eqref{eq:scalar} on $[S, s]$,
\begin{equation}\label{eq:inner-start}
 \lvert z_{j} \rvert_{r} + \lvert P_jF \rvert_{r} \leqslant C K D(S)(1 + K e^{-\xi S}) e^{-\beta s}(e^{-s}/r)^{\theta}.
\end{equation}
For $s \leqslant S$ the estimate follows from \eqref{eq:expansion-data} and \eqref{eq:Y}.
Suppose \eqref{eq:inner-start} holds on $r < e^{-s}$ through order $k \leqslant M - 2$ with
$\omega$ in place of $\theta$. Recalling \eqref{eq:tail-eq} and applying \eqref{eq:gain}
for $j_{*} \leqslant j \leqslant k - 2$, we get
\begin{align*}
 \lvert P_jF \rvert_{r} + e^{-2s} \lvert \mathcal K P_jF \rvert_{r}
 &= \lvert P_jF \rvert_{r} + \tfrac{c^2}{4\theta^2} \lvert z_{j + 2} \rvert_{r} \leqslant C K D(S)(1 + K e^{-\xi S})e^{-\beta s}(e^{-s}/r)^{\omega},\\
 \lvert P_jF \rvert_{r} &\leqslant C K D(S)(1 + K e^{-\xi S})w, \qquad
 w = e^{-\beta s} \min \{(e^{-s}/r)^{(\omega - 1)_{+}}, (e^{-s}/r)^{\theta}\}.
\end{align*}
Since $\lvert \partial_{s} \log w \rvert \leqslant \theta+\beta$ a.e., applying the estimate for
\eqref{eq:scalar} with the initial bound \eqref{eq:transfer-size} gives,
with the suprema taken over $[S, s]$,
\begin{equation*}
 (1 - C \tfrac{\epsilon c}{2\theta}) \sup \frac{\lvert z_{j} \rvert_{r}}{w} \leqslant C K D(S)(1 + Ke^{-\xi S})
  + C \sum_{M/2 < i < j} \sup \frac{\lvert z_{i} \rvert_{r}}{w}.
\end{equation*}
Take $C \tfrac{\epsilon c}{2\theta} \leqslant 1/2$ and proceed in increasing order of $j$. After
$\lceil \theta \rceil$ steps we have $\omega = 0$ through order
$M - 2 - 2 \lceil \theta \rceil \geqslant M/2$. For $j < j_{*}$ use \eqref{eq:descent},
$\lambda_{j} > \beta$ for $j \geqslant 1$ and $\int_{0}^{\infty} e^{-\beta s} \dd s = 1/\beta$.
Combining with \eqref{eq:topclosed}, we get
\begin{align*}
 e^{(\theta+\beta+2)s} \lVert z_{M} \rVert_{L^{2}(\sigma^{\theta + 1} \dd x)}
 &\leqslant C(1+K^2e^{-\xi S/4})D(S)\leqslant\tfrac12 K D(S),\\
 \max \left\{\lvert f-g \rvert_{r},\ e^{\beta s} \max_{1 \leqslant j \leqslant M/2} \lvert z_{j} \rvert_{r}, \
 r^{\theta} e^{(\theta+\beta)s} \max_{j_{*} \leqslant j \leqslant M - 2} \lvert z_{j} \rvert_{r} \right\}
 &\leqslant C(1+Ke^{-\xi S})K D(S)\leqslant\tfrac12 K^2D(S).
\end{align*}
Here we chose first $K \geqslant 1$ with $C/K \leqslant 1/4$, then $S$ with
$C Ke^{-\xi S/4} \leqslant 1/4$, and finally $K^{2} D(S)$ small enough for
\eqref{eq:scalar} and the bound on $f-g$. Thus the right hand sides of
\eqref{eq:boot-m} and \eqref{eq:boot-shell} can both be divided by two.
By continuity as in Lemma~\ref{lem:finite},
we obtain \eqref{eq:top-z} and \eqref{eq:tail-low}.
\end{proof}
\subsection{Higher spatial derivatives of the Jacobian}\label{sec:conormal-recovery}

By the definition of $\mathcal K$ and the formula for $w_k$,
with $r=\min(1,\sqrt{\sigma(x)})$, we have
\begin{equation}\label{eq:conormal-ell}
 (\sigma \partial_{x})^{2} F = -\sigma \mathcal K F
  - (\theta + 1)(\partial_{x} \sigma \sigma \partial_{x} F + \sigma \partial_{x}^{2} \sigma F), \qquad
 \max (1, r e^s)^{2} w_{k - 2} = w_{k} \quad (2 \leqslant k \leqslant \theta).
\end{equation}
In this subsection we measure $s$ from $S_0$. Thus the two coefficients in $P_2W$ and $F$ are now
\[
 \frac{4\theta^2}{c^2}e^{-2(s+S_0)},\qquad
 \frac{\epsilon c}{2\theta}e^{-2(\theta+\delta)(s+S_0)},
\]
with $f,g,z_j,P_jF$ and $1+ct$ evaluated at the original time.
By \eqref{eq:g-exp}, uniformly in $S_0,\kappa$ for the orders below,
\begin{align*}
e^{-2(s+S_0)} + e^{-(\theta+\beta+2\xi)(s+S_0)} &\leqslant C e^{-\beta(s+S_0)},\\
  \lvert (\sigma \partial_{x})^{i} \partial_{s}^{j}(g - g_{0}) \rvert &\leqslant C e^{-\beta(s+S_0)},\\
  \lvert P_{j}(\sigma \partial_{x})^{i}(g - g_{0}) \rvert
 &\leqslant C e^{-(\theta+\beta+2\xi)(s+S_0)} \leqslant C e^{-\beta S_{0}} w_{0} \qquad (j \geqslant j_{*}).
\end{align*}

\begin{proposition}\label{prop:conormal-recovery}
Let $M,m_*$ be as in Section~\ref{sec:main} and $\beta$ as in
Section~\ref{sec:tail}. Here one may take any even integer $j_*$ satisfying
$\theta+6<j_*\leqslant M/2-m_*$.
Suppose on $[0, S]$ a smooth solution satisfies
\begin{equation}\label{eq:conormal-stress}
 \mathcal K P_jF = \tfrac{c^2}{4\theta^2}e^{2(s+S_0)} z_{j + 2}, \qquad 0 \leqslant j \leqslant M/2 - 2.
\end{equation}
Assume $0 \leqslant \epsilon \leqslant E$,
$\lvert (\sigma \partial_{x})^{k} z_{j}(0) \rvert \leqslant E$ for $k \leqslant m_{*}$,
$j + k \leqslant M/2$, and
\begin{equation}\label{eq:conormal-input}
 \max \big\{\lvert (\sigma \partial_{x})^{i} (f-g) \rvert,
 \max_{1 \leqslant j < j_{*}} e^{\beta s} \lvert (\sigma \partial_{x})^{i} z_{j} \rvert,
 \max_{j_{*} \leqslant j \leqslant M/2 - i} w_{0}^{-1} \lvert (\sigma \partial_{x})^{i} z_{j} \rvert \big\}
  \leqslant E, \qquad i = 0, 1.
\end{equation}
Then, for $S_{0}$ sufficiently large depending on the orders, exponents and reference
solution and $E$ sufficiently small depending also on $S_{0}, c$, we have,
uniformly in $S, \kappa, \epsilon$, for $2 \leqslant k \leqslant m_{*}$,
\begin{align}
 \lvert (\sigma \partial_{x})^{k} (f-g) \rvert +
 \max_{1 \leqslant j < j_{*}} e^{\beta s} \lvert (\sigma \partial_{x})^{k} z_{j} \rvert +
 \max_{j_{*} \leqslant j \leqslant M/2 - k} w_{k}^{-1} \lvert (\sigma \partial_{x})^{k} z_{j} \rvert
 &\leqslant C E,\label{eq:conormal-output}\\
 \sum_{i = 0}^{m_{*}} \Big(\lVert (\sigma \partial_{x})^{i} (\partial_{x} \eta/b - \partial_{x} \eta^{(0)}/b^{(0)}) \rVert_{\infty} +
 e^{\beta s} \lVert (\sigma \partial_{x})^{i} (\partial_{x} U - \partial_{x} U^{(0)}) \rVert_{\infty} \Big) &\leqslant C E.
 \label{eq:conormal-phase}
\end{align}
The last bound includes $m_{*} = 1$. Higher norms of the approximations need only be locally bounded in time.
\end{proposition}
\begin{proof}
We prove \eqref{eq:conormal-output} by induction on $k$. Suppose that it
holds up to order $k-1$, where $2\leqslant k\leqslant m_{*}\leqslant\theta$, and let
\begin{equation*}
 D_{k} = E + \max_{j_{*} \leqslant j \leqslant M/2 - k}
 \sup_{[0, S] \times I} w_{k}^{-1} \lvert (\sigma \partial_{x})^{k} z_{j} \rvert.
\end{equation*}
By \eqref{eq:time-order-count}, $M/2-k\geqslant j_*$. As $P_j$ is monic
of degree $j$, the initial bounds on $(\sigma\partial_x)^i z_j$ for
$i\leqslant k$, $j\leqslant M/2-k$ give those on
$(\sigma\partial_x)^i\partial_s^j(f-g)$ at $s=0$. It follows from
the induction hypothesis, the definition of $D_k$ and $w_i\leqslant w_k$ for
$i\leqslant k$ that \eqref{eq:conormal-scalar} holds for these functions with
$B=C_i E$ if $i<k$ and $B=CD_k$ if $i=k$. In particular, adding the above
estimates for $g-g_0$ after the change of the time origin, we can take
$B=C(e^{-\beta S_0}+E)$ for $f-g_0$ at spatial order zero.
By homogeneity we may take $B=1$ in \eqref{eq:conormal-scalar} for each $u_i$, and each $u_i$ satisfies \eqref{eq:conormal-scalar} with $n=M/2-k$.
We claim that for $\phi$ smooth on $(0,\infty)^2$,
\begin{equation*}
 \left\lvert P_{j}(\partial_{s}) \left(\phi(f, g) \prod_{i} u_{i} \right) \right \rvert
  \leqslant Cw_k, \qquad j_{*} \leqslant j \leqslant M/2 - k.
\end{equation*}
As in the proof of \eqref{eq:slowprod}, we substitute
\eqref{eq:conormal-jet} and use Taylor expansion. The terms containing
a remainder are bounded by $Cw_k$. In any other term let $\Lambda$
be the sum of the $l$ positive exponents. If $\Lambda<\theta+\beta-k$,
then any sum $\lambda$ over a subset of these exponents is even and
$0\leqslant\lambda\leqslant\Lambda$, so that $P_j(-\lambda)=0$.
Thus we need only consider $\Lambda\geqslant\theta+\beta-k$. For $r\leqslant e^{-s}$ we use
$e^{-l\beta s}\leqslant w_k$, and for $e^{-s}<r\leqslant1$ we have by
\eqref{eq:conormal-coef},
\begin{equation*}
 \frac{e^{-l\beta s}(e^{-s}/r)^{\Lambda - l \beta}}{w_{k}}
  = (e^{-s}/r)^{\Lambda - (\theta+\beta - k)} r^{(l - 1) \beta} \leqslant 1.
\end{equation*}
Scaling back gives the product of the bounds. For the pressure,
applying $(\sigma \partial_{x})^{k - 1}$ to the first derivative gives
\begin{align*}
 &(\sigma \partial_{x})^{k} (f^{-\gamma} - g^{-\gamma}) + \gamma g_{0}^{-\gamma - 1}(\sigma \partial_{x})^{k}(f - g)\\
 &= -\gamma(f^{-\gamma - 1} - g_{0}^{-\gamma - 1})(\sigma \partial_{x})^{k}(f - g)
  - \gamma(f^{-\gamma - 1} - g^{-\gamma - 1})(\sigma \partial_{x})^{k} g\\
 &\quad - \gamma \sum_{i = 1}^{k - 1} \tbinom{k - 1}{i} \big[(\sigma \partial_{x})^{i}(f^{-\gamma - 1})\,(\sigma \partial_{x})^{k - i} f
  - (\sigma \partial_{x})^{i}(g^{-\gamma - 1})\,(\sigma \partial_{x})^{k - i} g \big].
\end{align*}
Using $f^{-\gamma - 1} - v^{-\gamma - 1} = -(\gamma + 1)(f - v) \int_{0}^{1}(v + y(f - v))^{-\gamma - 2} \dd y$
for $v = g_{0}, g$ gives, for $j_{*} \leqslant j \leqslant M/2 - k$,
\begin{equation}\label{eq:conormal-pressure}
 \lvert (\sigma \partial_{x})^{k} P_{j} (f^{-\gamma} - g^{-\gamma}) + \gamma g_{0}^{-\gamma - 1}(\sigma \partial_{x})^{k} z_{j} \rvert
  \leqslant [C(e^{-\beta S_{0}} + E)D_{k} + C_{k} E] w_{k}.
\end{equation}
Only $C_{k}$ may depend on the lower order bounds, $S_{0}$ and $c$.
By \eqref{eq:visc-tail}, $k - i + j + 1 \leqslant M/2$ for $i \geqslant 1$ and
at most one factor has spatial order $k$. Thus
\begin{align*}
 &(\sigma \partial_{x})^{k}\!\left[\chi_{\kappa}(f^{-\alpha - 1} z_{j + 1} + V_{j}) \right]
       - \chi_{\kappa} f^{-\alpha - 1} \partial_{s} (\sigma \partial_{x})^{k} z_{j}\\
 &= \lambda_{j} \chi_{\kappa} f^{-\alpha - 1}(\sigma \partial_{x})^{k} z_{j} + (\sigma \partial_{x})^{k}(\chi_{\kappa} V_{j})
    + \sum_{i = 1}^{k} \tbinom{k}{i} (\sigma \partial_{x})^{i}(\chi_{\kappa} f^{-\alpha - 1})
                                  (\sigma \partial_{x})^{k - i} z_{j + 1}
  = O \big(C_{k}(1 + D_{k}) \big).
\end{align*}
For $i < k$ these product estimates give
$\lvert (\sigma \partial_{x})^{i} P_jF \rvert \leqslant C_{k}(Ew_{k} + \tfrac{\epsilon c}{2\theta}e^{-2(\theta+\delta)(s+S_0)}) \leqslant C_{k} Ew_{k}$.
Applying $(\sigma\partial_x)^{k-2}$ to the identity for $(\sigma\partial_x)^2P_jF$
in \eqref{eq:conormal-ell} and using \eqref{eq:conormal-stress}, we obtain
\begin{align*}
 \lvert (\sigma \partial_{x})^{k} P_jF \rvert
 &\leqslant C_{k} \Big(\tfrac{c^2e^{2S_0}}{4\theta^2}(r e^s)^{2} \sum_{i = 0}^{k - 2} \lvert (\sigma \partial_{x})^{i} z_{j + 2} \rvert
  + \sum_{i < k} \lvert (\sigma \partial_{x})^{i} P_jF \rvert\Big)\\
 &\leqslant C_{k} E \big(\tfrac{c^2e^{2S_0}}{4\theta^2}(r e^s)^{2} w_{k - 2} + w_{k} \big) \leqslant C_{k} E w_{k}.
\end{align*}
Here we have used $\lvert(\sigma\partial_x)^i\sigma\rvert\leqslant C\sigma$
and $(r e^s)^2w_{k-2}\leqslant w_k$. It follows, on applying $(\sigma\partial_x)^k$
to \eqref{eq:tail-scalar} and making use of \eqref{eq:conormal-pressure} and
the above estimates for the viscous terms, that
\begin{align*}
 \lvert (\tfrac{\epsilon c}{2\theta}e^{-2(\theta+\delta)(s+S_0)} \chi_{\kappa} f^{-\alpha - 1} \partial_{s} + \gamma g_{0}^{-\gamma - 1})(\sigma \partial_{x})^{k} z_{j} \rvert
 &\leqslant [C_{k} E + (Ce^{-\beta S_{0}} + C_{k} E)D_{k}]w_{k},\\
 \gamma g_{0}^{-\gamma - 1} + \tfrac{\epsilon c}{2\theta}e^{-2(\theta+\delta)(s+S_0)} \chi_{\kappa} f^{-\alpha - 1} \partial_{s} \log w_{k}
 &\geqslant \gamma \min g_{0}^{-\gamma - 1} - CE(\theta+\beta - k)
  \geqslant \tfrac{\gamma}{2} \min g_{0}^{-\gamma - 1}.
\end{align*}
In fact, dividing the equation by $w_k$, we see that the coefficient
of $(\sigma\partial_x)^kz_j/w_k$ is just the left hand side of the
second inequality. Thus, using an integrating factor in $s$ for
$\epsilon>0$ and the first inequality for $\epsilon=0$, we have
\begin{equation*}
 D_{k} \leqslant C_{k} E + (Ce^{-\beta S_{0}} + C_{k} E)D_{k}
  \leqslant C_{k} E + \tfrac{1}{2} D_{k},
\end{equation*}
where we have first taken $S_0$ so large that $Ce^{-\beta S_0}\leqslant 1/4$
for all the orders under consideration and then $E$ so small that
$C_k E\leqslant 1/4$ for $k=2,\ldots,m_*$ in this order. For $j < j_{*}$ use \eqref{eq:conormal-jet} and $P_{j}(0) = 0$ when $j > 0$.

Finally, $b/(1+ct) = (f, 1)_{\sigma^{\theta + 1}}/(1, 1)_{\sigma^{\theta + 1}} \sim 1$ and
$\lvert ((b - b^{(0)})/(1+ct)) \rvert + e^{\beta s} \lvert \partial_{s} ((b - b^{(0)})/(1+ct)) \rvert \leqslant CE$. Thus
\begin{equation*}
 \partial_{x} \eta/b - \partial_{x} \eta^{(0)}/b^{(0)} = \frac{1+ct}{b}(f - g) - \frac{(1+ct)(b - b^{(0)})}{b\,b^{(0)}} g, \qquad
 \partial_{x} U = \frac{c}{2 \theta} \big(\partial_{s} f - f \partial_{s} \log (b/(1+ct)) \big)
\end{equation*}
give \eqref{eq:conormal-phase} by \eqref{eq:conormal-input}--\eqref{eq:conormal-output}.
For the reference alone the bound is $C$.
\end{proof}
\subsection{Improved decay of the relative velocity}\label{sec:faster}

Return to the original $s$. For $\gamma > 2$, $\beta/(2 \theta) < 1/2$
in \eqref{eq:tail-low}. To obtain $\lambda_{*} > 1$ in \eqref{eq:all-closeness} we prove
\begin{proposition}\label{prop:fast}
In Proposition~\ref{prop:tail} let $0 < \theta < 1$, $\theta < \beta' < \min (1, 2 \theta)$.
For $\beta$ sufficiently close to $\theta$ from below,
\begin{equation*}
 \lVert z_{1} \rVert_{C_{\sigma}^{1}} + \lVert \partial_{x} U - \partial_{x} U^{(0)} \rVert_{C_{\sigma}^{1}}
  \leqslant C D(S)\,e^{-\beta's}.
\end{equation*}
\end{proposition}
The next estimate also applies in Section~\ref{sec:leading-accel}.
\begin{lemma}[Improvement of the decay rate]\label{lem:decay-step}
In Proposition~\ref{prop:tail} assume that $\lvert z_{i} \rvert_{r} \leqslant CD(S) e^{-ds}$
for $1 \leqslant i \leqslant M/2$, $\beta \leqslant d < \min (2, 2 \theta)$.
If $\theta > 1$ take $d = \beta$, $\theta+\beta > 2$.
Let $p_0=2\theta+\min(2\delta,1)$. For $d'>d$ assume
\begin{align}
 d' &< \min \{2,\ \beta+d,\ p_0-(\theta-\beta)/2,\ \beta+p_0/2\} \qquad(0 < \theta < 1),\label{eq:margin}\\
 d' &< \min \bigg\{\beta+d,\ \beta+p_0/2,\ \beta+2,\ 4,
 \begin{cases}
  \min(1+p_0-\theta-(2-\theta-\beta)_+,p_0), &1\leqslant\theta<2,\\
  p_0-\theta,&\theta\geqslant2
 \end{cases} \bigg\}.\label{eq:leading-gap}
\end{align}
Then uniformly in $\kappa$,
\begin{equation}\label{eq:decay-improvement}
 \lvert z_{j} \rvert_{r} \leqslant C D(S) e^{-d's}
 \begin{cases} 1, &\theta < 2,\\ \min (1, (e^{-s}/r)^{\theta}), &\theta \geqslant 2, \end{cases}
  \qquad j_{*} \leqslant j \leqslant M/2.
\end{equation}
\end{lemma}
\begin{proof}
\underline{\textbf{Step 1.}} Decreasing $\xi$ in Proposition~\ref{prop:tail} if necessary, we may replace $d'$ by $d'+8\xi$ in \eqref{eq:margin} or \eqref{eq:leading-gap}.
Thus $d' + 8 \xi < \min (\beta + d, p_{0})$. Since $d < \min (2, 2 \theta)$, the integral for $\partial_{s} g$ preceding \eqref{eq:g-exp} gives
$\partial_{s}^{i} g = O((1 + s)e^{-\min(2,2\theta)s}) = O(e^{-ds})$ for $i \geqslant 1$. By \eqref{eq:g-exp},
\begin{equation*}
 P_{j} g = \tfrac{4\theta^2}{c^2}e^{-2s} \mathcal K P_{j - 2}(g^{-\gamma})
  = \begin{cases}
 O(e^{-(2+\theta+\beta)s}), &j \geqslant j_{*},\\
 O(e^{-(2+2\theta)s}), &\theta < 1,\ j \geqslant 3,
 \end{cases}
\end{equation*}
since $P_{j - 2}$ kills the even powers below $\theta+\beta$ in the first case
and contains $\partial_{s}$ in the second. If $\theta < 1$, $\lambda_{j} \geqslant 2 \theta > \theta+\beta$
for $j \geqslant 1$, so descent in \eqref{eq:tail-low} gives
\begin{equation}\label{eq:fastbase}
 \lvert z_{j} \rvert_{r} \leqslant C D(S) w_{0}, \qquad 1 \leqslant j \leqslant M/2.
\end{equation}
We claim for all $\theta$ and $j_{*} \leqslant j \leqslant M$ that
\begin{equation}\label{eq:leading-slow}
 \lvert L_{j}^{0} \rvert_{r} \leqslant C D(S) e^{-(d'+6\xi)s} \min (1, (e^{-s}/r)^{\theta}).
\end{equation}
For $\theta < 1$, \eqref{eq:fastbase} and the bound $e^{-ds}$ for a second positive
index give $\lvert L_{j}^{0} \rvert_{r} \leqslant CD(S)(e^{-ds} w_{0} + e^{-(2+2\theta)s})$, as required by
\eqref{eq:margin}. For $\theta \geqslant 1$ and $r < e^{-s}$ the bound is
$CD(S)(e^{-2ds} + e^{-(2+\theta+\beta)s})$, which suffices since $2d \geqslant \beta + d > d' + 8 \xi$.
For $r \geqslant e^{-s}$ the error in the proof of \eqref{eq:slowprod} is at most $CD(S)(e^{-(\theta+\beta+d)s} r^{-\theta} + e^{-(2+\theta+\beta)s}) \leqslant CD(S) e^{-(\theta+d'+6\xi)s} r^{-\theta}$.
If $\theta = 1$, every positive even integer is greater than $\theta+\beta$. If $\theta>1$,
$d = \beta$ and $P_{j}(-\Lambda) = 0$ for all even $0 \leqslant \Lambda < \theta+d' + 6 \xi < \theta + 4 < j_{*} - 2$. Thus
\begin{equation*}
 r^{l \beta}(e^{-s}/r)^{\Lambda} \leqslant e^{-(\theta+d'+6\xi)s} r^{-\theta} r^{l \beta - d' - 6 \xi}
  \leqslant e^{-(\theta+d'+6\xi)s} r^{-\theta},
\end{equation*}
since each remaining product has $\Lambda\geqslant \theta+d'+6\xi$ and $l \geqslant 2$,
and hence $l\beta\geqslant 2\beta>d'+8\xi$. This proves
\eqref{eq:leading-slow}.
In \eqref{eq:high-errors} the second positive index stays below or at $M/2$
after one differentiation. Thus
\begin{equation}\label{eq:high-decay-products}
 \lVert L_{M}^{1} \rVert_{L^{2}(\sigma^{\theta + 1} \dd x)} + \lVert \partial_{s} L_{M}^{1} \rVert_{L^{2}(\sigma^{\theta + 1} \dd x)} \leqslant C D(S) e^{-(2+\theta+\beta+d)s}, \qquad
 \lVert V_{M}^{1} \rVert_{L^{2}(\sigma^{\theta + 1} \dd x)} \leqslant C D(S) e^{-(2+\theta+\beta)s}.
\end{equation}

\underline{\textbf{Step 2.}} For $\theta < 2$ we shall estimate one more spatial derivative of the part of
$V_{M}^{0}$ containing no time derivative. For this purpose we use the stress and set
\begin{equation*}
 G_{\rm s} = -\epsilon c P_{M}(-2\theta-2\delta)e^{-2(\theta+\delta)s} \chi_{\kappa}(F + g^{-\gamma})^{\alpha/\gamma}
  \quad (\theta < 2), \qquad G_{\rm s} = 0 \quad (\theta \geqslant 2).
\end{equation*}
In $\lvert \cdot \rvert_{r}$, we have $F + g^{-\gamma} = f^{-\gamma} + O(\tfrac{\epsilon c}{2\theta} e^{-2(\theta+\delta)s}) \geqslant C^{-1} > 0$ and $(F + g^{-\gamma})^{\alpha/\gamma} = f^{-\alpha} + O(\tfrac{\epsilon c}{2\theta} e^{-2(\theta+\delta)s})$, so for $\theta < 2$,
\begin{equation}\label{eq:fast-stress-split}
 \lvert G_{\rm s} \rvert_{r} \leqslant C c\epsilon e^{-2(\theta+\delta)s}, \qquad
 \lvert G_{\rm s} + \epsilon c P_{M}(-2\theta-2\delta)e^{-2(\theta+\delta)s} \chi_{\kappa} f^{-\alpha} \rvert_{r}
  \leqslant C c^2\epsilon^2 e^{-4(\theta+\delta)s}.
\end{equation}
By the table after \eqref{eq:energy-final}, every other term of $V_{M}^{0}$ has a
positive index, hence a factor of order $e^{-ds}$. Thus
$\lvert G - G_{\rm s} \rvert_{r} \leqslant \lvert L_{M}^{0} \rvert_{r} + C c\epsilon(e^{-(2\theta+2\delta+d)s} + \tfrac{\epsilon c}{2\theta} e^{-4(\theta+\delta)s})$ for
$\theta < 2$, with $C c\epsilon e^{-2(\theta+\delta)s}$ in place of the last term otherwise. By
\eqref{eq:margin}--\eqref{eq:leading-gap} these errors are $O(D(S)e^{-(\theta+d'+8\xi)s})$.
Summing \eqref{eq:leading-slow} as in \eqref{eq:G} gives
\begin{equation*}
 \lVert \mathcal K(G - G_{\rm s}) \rVert_{L^{2}(\sigma^{\theta + 1} \dd x)}
  \leqslant C \Big(\sum_{r} r^{2 \theta} \lvert G - G_{\rm s} \rvert_{r}^{2} \Big)^{1/2}
  \leqslant CD(S)(1 + s)^{1/2} e^{-(\theta+d'+6\xi)s} \leqslant CD(S) e^{-(\theta+d'+5\xi)s}.
\end{equation*}
Let $(\partial_{s} + M+2\theta)S_{\rm s} = -\tfrac{4\theta^2}{c^2}e^{-2s} (\sigma\partial_x-\bar Bx)G_{\rm s}$, $S_{\rm s}(S) = 0$.
Then \eqref{eq:velocity-correction} gives
$\lVert \partial_{x}(S_{1} - S_{\rm s}) \rVert_{L^{2}(\sigma^{\theta + 1} \dd x)} \leqslant CD(S) e^{-(2+\theta+d'+5\xi)s}$.

To estimate $S_{\rm s}$, let first $\theta < 1$. Since
$\min_{j \geqslant 3} \lambda_{j} = 2 + 2 \theta > 2 + \theta+\beta$, \eqref{eq:descent} and \eqref{eq:fastbase} imply
\begin{align*}
 \lVert z_{3} \rVert_{L^{2}(\sigma^{\theta + 1} \dd x)} + e^{-(\theta+\beta)s} \lVert z_{2} \rVert_{L^{2}(\sigma^{\theta + 1} \dd x)} &\leqslant C D(S) e^{-(2+\theta+\beta)s},\\
 \sum_{i = 0}^{2} \lVert (\sigma \partial_{x})^{i} z_{2} \rVert_{L^{2}(\sigma^{\theta - 1} \dd x)}^{2}
 &\leqslant C D(S)^{2} \sum_{r} r^{2 \theta} w_{0}^{2} \leqslant C D(S)^{2}(1 + s)e^{-2(\theta+\beta)s}.
\end{align*}
Integrating by parts with $[\sigma^{\theta + 1} z_{2} \sigma \partial_{x} z_{2}]_{-L}^{L} = 0$, we have
\begin{align}
 \lVert \sigma \partial_{x} z_{2} \rVert_{L^{2}(\sigma^{\theta} \dd x)}^{2}
 &= -(z_{2}, (\sigma \partial_{x})^{2} z_{2} + (\theta + 1) \sigma' \sigma \partial_{x} z_{2})_{\sigma^{\theta}}, \nonumber\\
 \sum_{i=0}^1\lVert(\sigma\partial_x)^i z_2\rVert_{L^2(\sigma^\theta\dd x)}
 &\leqslant C \Big(\lVert z_{2} \rVert_{L^{2}(\sigma^{\theta + 1} \dd x)} \sum_{i = 0}^{2}
 \lVert (\sigma \partial_{x})^{i} z_{2} \rVert_{L^{2}(\sigma^{\theta - 1} \dd x)} \Big)^{1/2}
  \leqslant CD(S) e^{-(1+(\theta+\beta)/2-\xi)s}.\label{eq:strain-gradient}
\end{align}
For $1 \leqslant \theta < 2$ the only possible positive mode is $2$, present if $\theta > 1$.
Thus by \eqref{eq:conormal-coef}--\eqref{eq:conormal-jet},
\begin{equation*}
 \sum_{r} r^{2 \theta} \lvert z_{2} \rvert_{r}^{2} \leqslant C D(S)^{2}
 \Big(e^{-2(\theta+\beta)s} + \sum_{r \geqslant e^{-s}}
 \begin{cases}
 e^{-2(\theta+\beta)s}, &\theta = 1,\\ e^{-4s} r^{2(\theta+\beta - 2)}, &1 < \theta < 2
 \end{cases} \Big) \leqslant C D(S)^{2}(1 + s)e^{-2\min(2,\theta+\beta)s}.
\end{equation*}
For $\theta < 2$, differentiating \eqref{eq:conormal-ell} and applying the product rule, we obtain
\begin{align*}
 (\sigma \partial_{x})^{3} F &= -\tfrac{c^2}{4\theta^2} e^{2s} \sigma(\sigma'z_{2} + \sigma \partial_{x} z_{2})
  - (\theta + 1) \sigma \partial_{x}(\sigma' \sigma \partial_{x} F + \sigma \sigma''F),\\
 &(\sigma \partial_{x})^{3}(\chi_{\kappa} (F + g^{-\gamma})^{\alpha/\gamma})\\
 &= \frac{\alpha}{\gamma} \chi_{\kappa} \sum_{i = 0}^{2} \binom{2}{i}
   (\sigma \partial_{x})^{i}((F + g^{-\gamma})^{\alpha/\gamma - 1})(\sigma \partial_{x})^{3 - i}(F + g^{-\gamma})\\
 &\quad + \sum_{i = 1}^{3} \binom{3}{i}((\sigma \partial_{x})^{i} \chi_{\kappa})
   (\sigma \partial_{x})^{3 - i}((F + g^{-\gamma})^{\alpha/\gamma}).
\end{align*}
Since $\lvert F \rvert_{r} + \lVert g \rVert_{C_{\sigma}^{3}} + \lVert \chi_{\kappa} \rVert_{C_{\sigma}^{3}} \leqslant C$,
\begin{equation}\label{eq:h3fast}
 r^{\theta + 1} \sum_{i = 0}^{3} \lvert \sigma^{-1}(\sigma \partial_{x})^{i} G_{\rm s} \rvert_{r, 0}
  \leqslant C c\epsilon e^{-2(\theta+\delta)s}
 \big(r^{\theta - 1} + e^{2s}(\lVert z_{2} \rVert_{L^{2}(\sigma^{\theta} \dd x)} + \lVert \sigma \partial_{x} z_{2} \rVert_{L^{2}(\sigma^{\theta} \dd x)}) \big).
\end{equation}
We have $r^{2} \lvert \mathcal K G_{\rm s} \rvert_{r, 0} \leqslant C \lvert G_{\rm s} \rvert_{r} \leqslant C c\epsilon e^{-p_{0}s}$
by \eqref{eq:fast-stress-split}. For the $H^{1}$ norm, $r^{\theta + 1} \lvert \mathcal K G_{\rm s} \rvert_{r, 1}$
is bounded by a constant times the left side of \eqref{eq:h3fast}.
Using \eqref{eq:strain-gradient} for $\theta < 1$ and the preceding dyadic sum
for $1 \leqslant \theta < 2$ in
\begin{equation*}
 \partial_{x} S_{\rm s}(s) = \tfrac{4\theta^2}{c^2} \int_{S}^{s} e^{-(M+2\theta)(s - v) - 2v} \mathcal K G_{\rm s}(v) \dd v
\end{equation*}
gives, since $M+2\theta > 2 + p_{0}$,
\begin{equation}\label{eq:Ss}
 r^{2} \lvert \partial_{x} S_{\rm s} \rvert_{r, 0} \leqslant C c\epsilon e^{-(2+p_{0})s}, \quad
 r^{\theta + 1} \lvert \partial_{x} S_{\rm s} \rvert_{r, 1}
  \leqslant C c\epsilon e^{-(2+p_{0})s} \left(r^{\theta - 1} + e^{\xi s}
 \begin{cases}
 e^{(2-\theta-\beta)s/2}, &\theta < 1,\\
 e^{(2-\theta-\beta)_{+}s}, &1 \leqslant \theta < 2
 \end{cases} \right).
\end{equation}

\underline{\textbf{Step 3.}} We put
$\psi(s,x)=1-\chi(e^s\sqrt{\sigma(x)})$, where $0\leqslant\chi\leqslant1$ is smooth, equal to one on $[0,1]$ and zero on $[2,\infty)$.
For $\theta<2$, we use $\psi$ to cut off $\partial_x S_{\rm s}$ near the two end points, then \eqref{eq:Ss} gives
\begin{align*}
 S_{2}(s)&= \int_{S}^{s} e^{-M(s - y)} \psi(y,\cdot) \partial_{x} S_{\rm s}(y) \dd y,
  \qquad (\partial_{s} + M)S_{2} = \psi \partial_{x} S_{\rm s},\\
 r^{2} \lvert S_{2} \rvert_{r, 0}&\leqslant C c\epsilon e^{-(2+p_{0})s}
 \int_{S}^{s} e^{-(M - 2 - p_{0})(s - y)} \dd y
  \leqslant \frac{C c\epsilon e^{-(2+p_{0})s}}{M - 2 - p_{0}}.
\end{align*}
Here $M > 3 + 2 \theta \geqslant 2 + p_{0}$ and $S_{2} = 0$ for $\sqrt{\sigma} < e^{-s}$
since $e^{-y}\geqslant e^{-s}$. Thus, for some fixed $c_0>0$,
only the intervals with $r\geqslant c_0e^{-s}$ occur. Using
$|\sigma\partial_x\psi|\leqslant C$ and summing in $r$, we get
\begin{align}
 &\lvert S_{2} \rvert_{r, 0} \leqslant C c\epsilon e^{-(2+p_{0})s} r^{-2} \mathbf{1}_{\{r \geqslant c_{0} e^{-s}\}}, \qquad
 \sum_{r \geqslant c_{0} e^{-s}} r^{2 \theta - 2} \leqslant C(1 + s) \max (1, e^{-2(\theta-1)s}), \nonumber\\
 &\lVert (\sigma\partial_x-\bar Bx)(\gamma f^{-\gamma - 1} S_{2}) \rVert_{L^{2}(\sigma^{\theta} \dd x)}
 \leqslant C c\epsilon e^{-(2+p_{0}-2\xi)s}
 \begin{cases}
 e^{(2-\theta-\beta)s/2}, &\theta < 1,\\
 e^{(2-\theta-\beta)_+s}, &1\leqslant\theta<2
 \end{cases}\notag\\
  &\leqslant CD(S) e^{-(1+\theta+d'+5\xi)s},\label{eq:S2}\\
 &\lVert (1 - \psi) \partial_{x} S_{\rm s} \rVert_{L^{2}(\sigma^{\theta + 1} \dd x)}
 \leqslant C c\epsilon e^{-(2+p_{0})s} \Big(\sum_{r \leqslant C e^{-s}} r^{2 \theta} \Big)^{1/2}
  \leqslant C c\epsilon e^{-(2+p_{0}+\theta)s}.\nonumber
\end{align}
Here, for $\theta < 1$, we have used $(\theta+\beta)/2 < \theta$ in summing over $r$.
The last inequality in \eqref{eq:S2} follows from \eqref{eq:margin} for
$\theta < 1$ and \eqref{eq:leading-gap} for $1 \leqslant \theta < 2$, since the
powers $1 + p_{0} + (\theta+\beta)/2 - 2 \xi$ and $2 + p_{0} - (2-\theta-\beta)_{+} - 2 \xi$, respectively, exceed $1 + \theta+d' + 6 \xi$.

\underline{\textbf{Step 4.}} When $\theta\geqslant2$, we take $S_{\rm s}=S_2=0$. Recalling the equation for $S_2$, we have
\begin{align*}
 P_MF-G &=-\gamma f^{-\gamma-1}(z_M-S_2)-\gamma f^{-\gamma-1}S_2+L_M^1
        -\tfrac{\epsilon c}{2\theta} e^{-2(\theta+\delta)s}\chi_\kappa(f^{-\alpha-1}z_{M+1}+V_M^1),\\
 \partial_xY&=(\partial_s+M)(z_M-S_2)-(\partial_x S_1-\psi\partial_x S_{\rm s})
  = z_{M + 1} - \partial_{x} S_{1}.
\end{align*}
Thus, in integrating the pressure term by parts in $s$, we use
$z_M-S_2$ and $\partial_x S_1-\psi\partial_x S_{\rm s}$ in place
of $z_M$ and $\partial_x S_1$, respectively, while in the viscous
term we still use $\partial_xY=z_{M+1}-\partial_x S_1$. For the term
containing $S_2$ we integrate by parts in $x$ to get
\begin{equation*}
  - \tfrac{4\theta^2}{c^2}e^{-2s}(\gamma f^{-\gamma - 1} S_{2}, \partial_{x} Y)_{\sigma^{\theta + 1}}
  = \tfrac{4\theta^2}{c^2}e^{-2s}((\sigma\partial_x-\bar Bx)(\gamma f^{-\gamma - 1} S_{2}), Y)_{\sigma^{\theta}}.
\end{equation*}
By \eqref{eq:S2}, \eqref{eq:high-decay-products} and \eqref{eq:correctionS} we obtain
\begin{align*}
 &\tfrac{4\theta^2}{c^2}e^{-2s} \lVert Y \rVert_{L^{2}(\sigma^{\theta} \dd x)} \lVert (\sigma\partial_x-\bar Bx)(\gamma f^{-\gamma - 1} S_{2}) \rVert_{L^{2}(\sigma^{\theta} \dd x)}\\
 &\quad \leqslant \tfrac{1}{4}(M+\theta-d'-3) \lVert Y \rVert_{L^{2}(\sigma^{\theta} \dd x)}^{2} + CD(S)^{2} e^{-2(3+\theta+d'+3\xi)s},\\
 &\lVert L_{M}^{1} \rVert_{L^{2}(\sigma^{\theta + 1} \dd x)} + \lVert \partial_{s} L_{M}^{1} \rVert_{L^{2}(\sigma^{\theta + 1} \dd x)}
  + \lVert \partial_{x} S_{1} - \psi \partial_{x} S_{\rm s} \rVert_{L^{2}(\sigma^{\theta + 1} \dd x)}\\
 &\quad \leqslant CD(S) e^{-(2+\theta+d'+5\xi)s},\\
 &e^{-(\theta+\delta)s}(\lVert V_{M}^{1} \rVert_{L^{2}(\sigma^{\theta + 1} \dd x)} + \lVert \partial_{x} S_{1} \rVert_{L^{2}(\sigma^{\theta + 1} \dd x)})\\
 &\quad \leqslant CD(S) e^{-(2+\theta+\beta+p_{0}/2)s} \leqslant CD(S) e^{-(2+\theta+d'+8\xi)s}.
\end{align*}
In the energy \eqref{eq:expansion-energy}, we let $\mathcal E_M[z_M-S_2]$ denote the functional obtained by replacing $z_M$ with $z_M-S_2$ while keeping $Y$ unchanged. Following the same computation as after \eqref{eq:energy-final} and multiplying by the weight $e^{2(\theta+d'+3)s}$, we obtain the two coefficients $M+\theta-d'-3$ and $M-\theta-d'-2$, both of which are strictly positive because $d'<4$. Since $|\partial_s f|\leqslant C e^{-\beta s}$, we can choose $S$ large enough so that $2|\partial_s(f^{-\gamma-1})|\leqslant(M-\theta-d'-2)f^{-\gamma-1}$ holds for all $s\geqslant S$. Substituting the above estimates and absorbing
$\tfrac14(M+\theta-d'-3)e^{2(\theta+d'+3)s}\|Y\|_{L^2(\sigma^\theta\dd x)}^2$
on the left, we bound the right hand side by
$CD(S)^2(e^{-6\xi s}+e^{-10\xi s}+e^{-16\xi s})$. Hence
\begin{align*}
 \frac{d}{ds}(e^{2(3+\theta+d')s} \mathcal E_M[z_M-S_2]) &\leqslant CD(S)^{2} e^{-6\xi s},\\
 e^{2(3+\theta+d')s}\big(\|Y\|_{L^2(\sigma^\theta\dd x)}^2
 +e^{-2s}\|z_M-S_2\|_{L^2(\sigma^{\theta+1}\dd x)}^2\big)
 &\leqslant C_S D(S)^2+C D(S)^2\int_S^s e^{-6\xi v}\dd v\\
 &\leqslant C_S D(S)^2.
\end{align*}
Here for the second inequality we integrated from $S$ to $s$ and used
$|L_M^1(z_M-S_2)|\leqslant\tfrac18\gamma f^{-\gamma-1}(z_M-S_2)^2
+C|L_M^1|^2$ at both $S$ and $s$.

\underline{\textbf{Step 5.}} To estimate $P_jF$ for $j_*\leqslant j\leqslant M-2$, we write
$z_M=(z_M-S_2)+S_2$ and apply \eqref{eq:descent} to
these two parts at each step down to order $j+2$. Since each shift is larger
than $2+\theta+d'$ and, for $\theta<2$, also larger than $2+p_0$,
we obtain from \eqref{eq:tail-eq} and the bound for $|S_2|_{r,0}$ preceding \eqref{eq:S2}, including the
terms at $S$ in $u$,
\begin{align}
 \mathcal K P_jF &= u + w, \qquad \lVert u \rVert_{L^{2}(\sigma^{\theta + 1} \dd x)} \leqslant CD(S) e^{-(\theta+d')s}, \qquad
 \lvert w \rvert_{r, 0} \leqslant CD(S) e^{-p_{0}s} r^{-2} \mathbf{1}_{\{r \geqslant c_{0} e^{-s},\ \theta < 2\}}, \notag\\
 \lvert P_jF \rvert_{r} &\leqslant C D(S) \big(e^{-(\theta+d')s} r^{-\theta}
    + \mathbf{1}_{\{\theta < 2\}}(1 + s)e^{-p_{0}s} \big).\label{eq:leading-F}
\end{align}
For $\theta\geqslant2$ we apply \eqref{eq:Y}. For $\theta<2$,
$\|w\|_{L^2(\sigma^{\theta+1}\dd x)}\leqslant C D(S) e^{-p_0s}$, and \eqref{eq:Y} gives
\[
 \|P_jF\|_{L^2(\sigma^{\theta-1}\dd x)}+|P_jF|_1
 \leqslant C D(S)(e^{-(\theta+d')s}+e^{-p_0s}).
\]
At distance $\ell\sim r^2$ from either end, \eqref{eq:graph-kernel} for $\partial_\ell(P_jF)$ gives
\begin{align*}
 \lvert \sigma \partial_{x} P_jF \rvert
 &\leqslant C r^{-2 \theta - 2} \int_{0}^{\ell} \sigma^{\theta + 1}(\lvert u \rvert + \lvert w \rvert + \bar{B} \lvert P_jF \rvert) \dd y\\
 &\leqslant C \big(r^{-\theta} \lVert u \rVert_{L^{2}(\sigma^{\theta + 1} \dd x)}
   + D(S) e^{-p_{0}s}\!\!\sum_{c_{0} e^{-s} \leqslant r' \leqslant Cr} (r'/r)^{2 \theta + 2}
   + r^{2 - \theta} \lVert P_jF \rVert_{L^{2}(\sigma^{\theta - 1} \dd x)} \big).
\end{align*}
Summing from the middle interval to the one of size $r^{2}$ and
using $\sum_{r' \geqslant r} (r')^{-\theta} \leqslant Cr^{-\theta}$,
$\sum_{C r' \geqslant c_{0} e^{-s}} 1 \leqslant C(1 + s)$ and $\sum_{r'} (r')^{2 - \theta} \leqslant C$,
we get \eqref{eq:leading-F}, where \eqref{eq:conormal-ell} has been used for
the second derivative.

Applying \eqref{eq:boot-shell} to the factor of highest order and substituting
the first two estimates below into \eqref{eq:tail-scalar}, we have, by
\eqref{eq:leading-slow} and \eqref{eq:leading-F}, for $j_{*} \leqslant j \leqslant M - 3$,
\begin{align*}
 \lvert L_{j} - L_{j}^{0} \rvert_{r} &\leqslant CD(S) e^{-(\theta+\beta+d)s} r^{-\theta}, \qquad
 \lvert \epsilon\chi_\kappa V_{j} \rvert_{r} \leqslant C\epsilon(1 + D(S) e^{-(\theta+\beta)s} r^{-\theta}),\\
 \lvert P_jF \rvert_{r} + \lvert z_{j} \rvert_{r} &\leqslant C D(S) e^{-d's}
 \begin{cases}(e^{-s}/r)^{\theta}, &r < e^{-s}\ \text{or}\ \theta \geqslant 2,\\
 1, &r \geqslant e^{-s},\ \theta < 2
 \end{cases}
.
\end{align*}
On $r < e^{-s}$ repeat the induction following \eqref{eq:inner-start} with $e^{-d's}(e^{-s}/r)^{(\theta - l)_{+}}$
through order $M - 3 - 2l$. In fact \eqref{eq:gain} uses $z_{j + 2}$, the logarithmic
slope is bounded by $\theta+d'$ and all pressure indices are below $j$. In \eqref{eq:scalar}
take $C \tfrac{\epsilon c}{2\theta} \leqslant 1/2$ to absorb the viscous term of order $j$. Now $M - 3 - 2 \lceil \theta \rceil \geqslant M/2$
gives \eqref{eq:decay-improvement}.
\end{proof}
\begin{proof}[Proof of Proposition~\ref{prop:fast}]
Taking $d=\beta$ and $d'=\beta'$, we have
\begin{equation*}
 \lim_{\beta \uparrow \theta}\min\{2,\ \beta+d,\ p_0-(\theta-\beta)/2,\ \beta+p_0/2\}
 = 2\theta > \beta',
\end{equation*}
since $0 < \theta < 1$, $p_{0} > 2 \theta$ and $\beta' < 2 \theta$. Thus \eqref{eq:margin} holds.
By \eqref{eq:leading-F}, Lemma~\ref{lem:decay-step} and
$\lambda_j\geqslant2\theta>\beta'$ in \eqref{eq:descent} for $j\geqslant1$,
\begin{align}
 \lvert P_jF \rvert_{r} &\leqslant C D(S)(e^{-(\theta+\beta')s} r^{-\theta} + (1 + s)e^{-2\theta s}),
 &j_{*} \leqslant j \leqslant M - 2,\label{eq:last-fast}\\
 \lvert z_{j} \rvert_{r} &\leqslant C D(S) e^{-\beta's}, &1 \leqslant j \leqslant M/2.\label{eq:displacement-first}
\end{align}
By interval embedding and $\partial_{x} U = c(\partial_{s} f - f \partial_{s} \log (b/(1+ct)))/(2 \theta)$,
$\lVert \partial_{x} U - \partial_{x} U^{(0)} \rVert_{C_{\sigma}^{1}} \leqslant C(\sup_{r} \lvert z_{1} \rvert_{r} + D(S) \lVert \partial_{s} g \rVert_{C^{1}})
  \leqslant CD(S)(e^{-\beta's} + e^{-2\theta s})$. The reference alone is $O(e^{-2\theta s})$.
\end{proof}
\section{Global continuation and large initial contractions}\label{sec:end}

\subsection{Bootstrap improvement and global existence}\label{sec:improvement}

Take $c = 1$ in Section~\ref{sec:tail}. Unless otherwise stated, we choose $k = 2$ in
\eqref{eq:finite-data} with $S$ as in Proposition~\ref{prop:tail}.
\begin{proposition}[Bootstrap improvement]\label{prop:improvement}
Assume \eqref{eq:ref}, $\ell_\chi > 20M + \delta$ in \eqref{eq:reg}, and $0 \leqslant d_0 \ll 1$ with $C_{S}$ and threshold independent of $t_{1}, \kappa$, then
every smooth solution on $[0, t_{1}]$ obeying \eqref{eq:bootstrap-assumption-proof} satisfies
\begin{equation}\label{eq:bootstrap-improvement}
 \mathcal B(t_1)\leqslant C_S d_0
 \leqslant\tfrac14\min\left\{1,\inf_{t\geqslant0,\,x\in I}
                     \frac{\partial_x\eta^{(0)}(t,x)}{1+t}\right\}.
\end{equation}
Hence the smooth solution from centered smooth data with
$\min \eta_{0}' > 0$ and $d_0$ sufficiently small is global for $\kappa > 0$.
\end{proposition}
\begin{proof}
For $i=0,1,2$, we bound $|y_i|_r$ on $[0,e^{2\theta S}-1]$ with Lemma~\ref{lem:finite}, while for $t\geqslant e^{2\theta S}-1$ we first bound $|z_i|_r$ using \eqref{eq:transfer-size} and Proposition~\ref{prop:tail} and then return to $y_i$ through \eqref{eq:first-three}. Applying the Sobolev embedding on each interval, we obtain
\begin{equation*}
 (1+t)^{-1} \lVert y_{0} \rVert_{C_{\sigma}^{1}} + \lVert y_{1} \rVert_{C_{\sigma}^{1}}
  + (1+t) \lVert y_{2} \rVert_{\infty} \leqslant C_{S} d_0 .
\end{equation*}
Now we take the supremum over $t$ and this yields \eqref{eq:bootstrap-improvement} if $d_0$ is small enough. Since $\mathcal B(0)\leqslant Cd_0$, a standard continuity argument shows that the bootstrap bound holds throughout the existence interval. If the maximal existence time $T$ were finite, then \eqref{eq:bootstrap-geometry} would imply \eqref{eq:fixed-cutoff-criterion} with $C_T=C(1+T)$, which contradicts Proposition~\ref{prop:fixed-cutoff}.
\end{proof}

\begin{proof}[Proof of Theorem~\ref{thm:all}]
\underline{\textbf{Step 1.}} We take $S=S_0$ as in Propositions~\ref{prop:tail} and~\ref{prop:conormal-recovery},
where $\theta+\beta\notin\mathbb Z$ and
\[
 \begin{cases}
  \theta\lambda_*<\beta<\min(2,\theta),&\theta\geqslant1,\\
  \max(\theta,\theta\lambda_*)<\beta'<\min(1,2\theta),&0<\theta<1 .
 \end{cases}
\]
In the second case choose $\beta<\theta$ after $\beta'$ as in
Proposition~\ref{prop:fast}. If $\mathcal I_{2M+1}=0$, then $\epsilon=0$ and
$\eta=\eta^{(0)}$ by uniqueness. Suppose $\mathcal I_{2M+1}>0$.
Let $\ell_\chi>20M+\delta$. By Proposition~\ref{prop:graph}(ii)
we can approximate the data without changing either initial moment.
It follows from Remark~\ref{rem:graph-input}, Lemma~\ref{lem:finite}
with $(2M,2M)$, \eqref{eq:transfer-size} and Proposition~\ref{prop:improvement}
that for $\kappa$ sufficiently small,
\begin{align*}
d_0(2M, 2M) &\leqslant C\mathcal I_{2M + 1} + o_{\kappa \to 0}(1) \leqslant C'\mathcal I_{2M + 1},\\
 \sup_{t\leqslant e^{2\theta S}-1}\mathcal E(t)+\epsilon\sum_{j=0}^{2M}\int_0^{e^{2\theta S}-1}
 \|\sqrt{\chi_\kappa}(\partial_x\eta)^{-(\alpha+1)/2}y_{j+1}\|_{L^2(\sigma^{\theta+1}\dd x)}^2\dd t
 &\leqslant C_S \mathcal I_{2M+1}^2,\\
  \sup_{t \geqslant 0} \mathcal{B}(t) + D(S) &\leqslant C_{S} \mathcal I_{2M + 1},
\end{align*}
where the sum in \eqref{eq:time-energy} defining $\mathcal E$ runs up to $2M$.
At $s=S$, $P_j(\partial_s)$ is a combination of $\partial_t^i$, $0\leqslant i\leqslant j$,
with bounded coefficients. By \eqref{eq:finite-sup} applied to $y_i$,
\[
 \max_{\substack{i\leqslant m_*\\ i+j\leqslant M/2}}
 \|(\sigma\partial_x)^i z_j(S)\|_\infty\leqslant C_S \mathcal I_{2M+1}.
\]
Since $w_{0}(s, r) \leqslant w_{0}(s - S, r)$ for $s \geqslant S$, \eqref{eq:tail-low} gives
\eqref{eq:conormal-input} with $E=C_S\mathcal I_{2M+1}$. For $t \geqslant e^{2\theta S}-1$, using \eqref{eq:conormal-phase},
Proposition~\ref{prop:fast} for $\theta < 1$, and \eqref{eq:projected-differences} and \eqref{eq:g-exp},
we obtain
\begin{gather*}
\frac{\lvert b - b^{(0)} \rvert}{1+t} + \lvert \dot{b} - \dot{b}^{(0)} \rvert + \lVert \partial_{x} Z - \partial_{x} Z^{(0)} \rVert_{\infty} \leqslant C \mathcal{B}(t) \leqslant C\mathcal I_{2M + 1},\\
  \partial_{t} \partial_{x} \eta^{(0)} = g + \frac{\partial_{s} g}{2 \theta} \longrightarrow g_{0} > 0,\\
  \lVert \partial_{x} U - \partial_{x} U^{(0)} \rVert_{C_{\sigma}^{m_{*}}} \leqslant C\mathcal I_{2M + 1} \begin{cases} e^{-\beta s}, &\theta \geqslant 1,\\ e^{-\beta's}, &\theta < 1 \end{cases}
  \leqslant C\mathcal I_{2M+1}(1+t)^{-\lambda_*/2}.
\end{gather*}
On the whole time interval, by \eqref{eq:bootstrap-geometry},
$\partial_x\eta\sim b\sim 1+t$ and $|\partial_t\partial_x\eta|\leqslant C$.
Since $b$ is the average of $\partial_x\eta$ with weight $\sigma^{\theta+1}$
and $(1,1)_{\sigma^{\theta+1}}=\bar B(x,x)_{\sigma^\theta}$, we obtain
by Jensen's inequality, \eqref{eq:first-projection} and $0\leqslant\chi_\kappa\leqslant\sigma^\delta$,
\begin{align*}
 \frac{((\partial_x\eta)^{-\gamma},1)_{\sigma^{\theta+1}}}{(x,x)_{\sigma^\theta}}
 &\geqslant \bar B b^{-\gamma},\\
 \left|\ddot b-\frac{((\partial_x\eta)^{-\gamma},1)_{\sigma^{\theta+1}}}
                    {(x,x)_{\sigma^\theta}}\right|
 &=\epsilon\frac{|(\chi_\kappa(\partial_x\eta)^{-\alpha-1}
        \partial_t\partial_x\eta,1)_{\sigma^{\theta+1}}|}{(x,x)_{\sigma^\theta}}\\
 &\leqslant C\epsilon b^{-\alpha-1}
 \leqslant \tfrac12 \bar B b^{-\gamma},
\end{align*}
provided $C\epsilon\sup_{t\geqslant0}b^{\gamma-\alpha-1}\leqslant \bar B/2$.
Thus $\ddot b\sim b^{-\gamma}>0$. For all sufficiently large $t$,
\[
 \partial_t\partial_x\eta\geqslant\tfrac12\inf_I g_0-C\mathcal I_{2M+1}>0,\qquad
 \dot b=\frac{(\partial_t\partial_x\eta,1)_{\sigma^{\theta+1}}}
                  {(1,1)_{\sigma^{\theta+1}}}
 \geqslant\inf_I\partial_t\partial_x\eta .
\]
This proves \eqref{eq:all-geometry}--\eqref{eq:all-closeness} and the
assertion on the zero of $\dot b$ for the approximate solutions.

\underline{\textbf{Step 2.}} Fix $T<\infty$. By \eqref{eq:bootstrap-geometry} the bound
\eqref{eq:general-low} holds on $[0,T]$ independently of $\kappa$.
Apply Theorem~\ref{thm:general-continuation} at order $(2M+1,2M+2)$.
Since $2M-3-2\lceil\theta\rceil\geqslant6$, for $j\leqslant3$ and
$x<y$, recalling that $\omega_0=\min(1,\delta)$, we obtain from \eqref{eq:general-compact}
\[
 |(\partial_t^j\partial_x\eta)(t,y)-(\partial_t^j\partial_x\eta)(t,x)|
 \leqslant C_T\int_x^y\sigma^{\omega_0-1}\dd z
 \leqslant C_T' |y-x|^{\omega_0}.
\]
Thus
\begin{equation}\label{eq:holder}
 \max_{0 \leqslant j \leqslant 3} \lVert \partial_{t}^{j} \partial_{x} \eta \rVert_{C^{0, \omega_0}} \leqslant C_{T}, \qquad
 \lvert \sigma \partial_{x}^{2} \eta \rvert + \lvert \sigma \partial_{t} \partial_{x}^{2} \eta \rvert \leqslant C_{T} \sigma^{\omega_0}.
\end{equation}
By Theorem~\ref{thm:general-continuation}, as $\kappa\to0$
we obtain the unique classical solution of \eqref{eq:lagrangian-cns},
with $\partial_t^j\partial_x\eta$ converging, for $I'\Subset I$, in
\[
 C([0,T];C^{0,\omega}(\overline I))\quad(j\leqslant2,\ 0<\omega<\omega_0),
 \qquad C([0,T];C^1(\overline{I'}))\quad(j\leqslant1).
\]
Taking weak star limits on $I'$ and then letting $I'\uparrow I$
gives \eqref{eq:conormal-phase}. In (iii) the weight is $\sigma^\delta$
for both solutions, so $\omega=\omega_0$ is allowed in
Theorem~\ref{thm:general-continuation} for $i=0$, $j=0,1$.
If $\dot b(0)<0$, the zero of $\dot b$ varies continuously since
$\ddot b>0$ there.

\underline{\textbf{Step 3.}} By \eqref{eq:reconstruction}, $\partial_{y} = (\partial_{x} \eta)^{-1} \partial_{x}$ and
$(\partial_{t} u + u \partial_{y} u)(t, \eta) = \partial_{t}^{2} \eta$. Thus \eqref{eq:eulerian-cns}
holds, with $x_{+}-x_{-}= \int_{I} \partial_{x} \eta \dd x \sim 1+t$. By \eqref{eq:holder},
\begin{equation*}
 \partial_{y}(\rho^{\gamma - 1})(t, \eta) = \sigma'(\partial_{x} \eta)^{-\gamma}
  + (1 - \gamma)(\partial_{x} \eta)^{-\gamma - 1} \sigma \partial_{x}^{2} \eta
  \longrightarrow \sigma'(\pm L)(\partial_{x} \eta(t, \pm L))^{-\gamma}.
\end{equation*}
For $t\geqslant T$, by centering and the lower bound on $\partial_t\partial_x\eta$,
\begin{equation*}
  \pm \mathcal{M} \dot{x}_{\pm}
  = \pm \int_{I}(\partial_{t} \eta(t, \pm L) - \partial_{t} \eta(t, x)) \sigma^{\theta} \dd x
 \geqslant \inf_I\partial_t\partial_x\eta
      \int_I(L\mp x)\sigma^\theta\dd x
 =L\mathcal{M}\inf_I\partial_t\partial_x\eta>0.
\end{equation*}
For $0 < \delta < 1$ and $x\to\pm L$, we have
\begin{align*}
 O_{T}(\sigma)&= \mathcal{F}(t, x) - \mathcal{F}(t, \pm L)\\
 &= -\gamma(\partial_{x} \eta(t, \pm L))^{-\gamma - 1}
 (\partial_{x} \eta(t, x) - \partial_{x} \eta(t, \pm L))\\
 &\quad - \epsilon \sigma^{\delta}(\partial_{x} \eta(t, \pm L))^{-\alpha - 1}
 \partial_{t} \partial_{x} \eta(t, \pm L) + O_{T}(\sigma^{2 \delta})
\end{align*}
by \eqref{eq:graph-kernel}, Taylor's formula and \eqref{eq:holder}. Hence
\begin{equation}\label{eq:boundary-trace}
 (\partial_{x} \eta)(t, x) = (\partial_{x} \eta)(t, \pm L)
  - \tfrac{\epsilon}{\gamma} \sigma^{\delta}
 (\partial_{x} \eta(t, \pm L))^{\gamma - \alpha} (\partial_{t} \partial_{x} \eta)(t, \pm L)
  + O_{T} \big(\sigma^{\min (1, 2 \delta)} \big),
\end{equation}
so a nonzero coefficient of $\sigma^{\delta}$ excludes bounded $\partial_{x}^{2} \eta$.

\underline{\textbf{Step 4.}} For the reference flow the formula for $\partial_x U^{(0)}$ at the end of
Section~\ref{sec:conormal-recovery} and \eqref{eq:g-exp} give
\[
 \|\partial_x U^{(0)}\|_{C_\sigma^{m_*}}\leqslant C(1+t)^{-\lambda_*/2}
\]
using $\partial_s g=O(e^{-2\theta s})$ when $\theta<1$.
Hence for $1\leqslant i\leqslant m_*+1$ and $v=Z,U$, by \eqref{eq:conormal-phase},
\begin{align*}
 \lVert \sigma^{i-1} \partial_{x}^{i} Z \rVert_{\infty} +
 (1+t)^{\lambda_{*}/2} \lVert \sigma^{i-1} \partial_{x}^{i} U \rVert_{\infty}&\leqslant C,\\
 \lVert \partial_{x}^{i} v \rVert_{L^{2}(\sigma^{\theta + i} \dd x)}^{2}
 &\leqslant \lVert \sigma^{i-1} \partial_{x}^{i} v \rVert_{\infty}^{2} \int_{I} \sigma^{\theta + 2 - i} \dd x,\\
 \lVert \partial_{x}^{i}(Z_{\infty} - Z(t)) \rVert_{L^{2}(\sigma^{\theta + i} \dd x)}
 &\leqslant \int_{t}^{\infty} \frac{\lVert \partial_{x}^{i} U(s) \rVert_{L^{2}(\sigma^{\theta + i} \dd x)}}{b(s)} \dd s\\
 &\leqslant C \int_{t}^{\infty}(1 + s)^{-1 - \lambda_{*}/2} \dd s
  = \frac{2C}{\lambda_{*}}(1 + t)^{-\lambda_{*}/2}.
\end{align*}
In the above calculation we have used the identity $\sigma^i\partial_x^i=(\sigma\partial_x-(i-1)\sigma')\sigma^{i-1}\partial_x^{i-1}$, the facts that $\theta + 2 - i > -1$ and $b\sim1+t$, as well as the representation $Z_{\infty} - Z(t) = \int_{t}^{\infty} U(s)/b(s) \dd s$ obtained from centering. It follows that both \eqref{eq:weak-phase-in} and \eqref{eq:full-Z} hold, where the derivatives are taken in the sense of distributions and an extra factor $\mathcal I_{2M + 1}$ appears in the first and last estimates when the reference flow is affine. Moreover, Theorem~\ref{thm:weak-phase} together with Corollary~\ref{cor:weak-phase-inviscid} yields the asymptotic phase and boundary limits, where the viscosity is kept when passing to a positive limit. Uniformly in the data,
\begin{align*}
\lvert \dot{b}(t) - c_{\infty} \rvert &\leqslant C \int_{t}^{\infty} (1 + s)^{-\gamma} \dd s \leqslant C(1 + t)^{1 - \gamma},\\
  \frac{b(t)}{1+t} &\longrightarrow c_{\infty}, \qquad
  \Big(\frac{\eta(t)}{1+t}, (\partial_{t} \eta)(t) \Big) \longrightarrow (v_{\infty}, v_{\infty}) \quad \text{in }W^{1, \infty}(I),
\end{align*}
where $v_{\infty} = c_{\infty}(x + Z_{\infty})$. By the continuity of $v_{\infty}$, letting the data converge first on $[0, T]$
and then letting $T \to \infty$ gives the uniform convergence for $t \geqslant 0$.
\end{proof}
\begin{proof}[Proof of Corollary~\ref{cor:bounded}]
Take $k = \max (2, m_{*})$. By uniqueness we may assume $d_{\rm in} > 0$. We choose the approximations of
Proposition~\ref{prop:graph} with $\ell_\chi > 20M + \delta$, replacing $B_{0}$ and
$d_{\rm in}$ by $B_{0} + 1$ and $2d_{\rm in}$, respectively. It follows from
Theorem~\ref{thm:general-continuation} and the estimates in and after \eqref{eq:pressure-energy-general}
at order $(M + 2, k)$ that on some common interval $[0, t_{0}]$,
\begin{equation*}
 \sup_{t \leqslant t_{0}} \big(\lVert \partial_{x} \eta \rVert_{C_{\sigma}^{1}} + \lVert (\partial_{x} \eta)^{-1} \rVert_{\infty} + \lVert \partial_{t} \partial_{x} \eta \rVert_{C_{\sigma}^{1}} + \lVert \partial_{t}^{M + 2} \eta \rVert_{L^{2}(\sigma^{\theta} \dd x)} \big)
  + \lVert \partial_{t}^{M + 1} \partial_{x} \eta \rVert_{L^{2}(0, t_{0}; L^{2}(\sigma^{\theta + 1} \dd x))} \leqslant C.
\end{equation*}
Thus the bounds in \eqref{eq:basic-relative} hold on $[0,t_0]$
without the smallness assumption \eqref{eq:bootstrap-assumption-proof}.
Applying Gronwall's inequality and using \eqref{eq:weakdata}, we obtain
\[
 \sup_{0\leqslant t\leqslant t_0}\big(
 \|y_0(t)\|_{L^2(\sigma^{\theta+1}\dd x)}
 +\|\partial_t(\eta-\eta^{(0)})(t)\|_{L^2(\sigma^\theta\dd x)}\big)
 \leqslant C d_{\rm in}.
\]
We apply the Taylor estimate following \eqref{eq:general-first} to these two functions at $t=0$.
With the above $L^2(0,t_0)$ bounds for their $(M+1)$st time derivatives and interval length
$d_{\rm in}^{1/(M+1/2)}\leqslant t_0$, we get
\begin{equation}\label{eq:initial-time-gain}
 \max_{j \leqslant M} \big(\lVert y_{j}(0) \rVert_{L^{2}(\sigma^{\theta + 1} \dd x)}
  + \lVert (\partial_t^{j+1}(\eta-\eta^{(0)}))(0) \rVert_{L^{2}(\sigma^{\theta} \dd x)} \big)
  \leqslant Cd_{\rm in}^{1/(2M + 1)}.
\end{equation}
For $u = (\partial_t^j(\mathcal F-\mathcal F^{(0)}))(0)$, $j \leqslant M$, we have
$ \mathcal K u = y_{j + 2}(0)$. Thus \eqref{eq:graph-stress}, \eqref{eq:jets-powers},
\eqref{eq:graph-kernel} and \eqref{eq:conormal-ell} give
\begin{align*}
 \lVert u \rVert_{L^{2}(\sigma^{\theta + 1} \dd x)}
 &\leqslant C \Big(\epsilon + \sum_{i \leqslant j} \lVert y_{i}(0) \rVert_{L^{2}(\sigma^{\theta + 1} \dd x)} \Big)
  \leqslant Cd_{\rm in}^{1/(2M + 1)},\\
 \lVert u \rVert_{C^{1}} + \lVert u \rVert_{C_{\sigma}^{k + 2}}
 &\leqslant C(1 + \lVert y_{j + 2}(0) \rVert_{C_{\sigma}^{k}}) \leqslant C .
\end{align*}
If $u \ne 0$, the Lipschitz bound gives an interval of length
$c \lVert u \rVert_{\infty}$ near a maximum of $\lvert u \rvert$ on which
$\lvert u \rvert \geqslant \lVert u \rVert_{\infty}/2$ and $\sigma \geqslant c \lVert u \rVert_{\infty}$.
Consequently
\begin{equation*}
 c \lVert u \rVert_{\infty}^{\theta + 4} \leqslant
 \lVert u \rVert_{L^{2}(\sigma^{\theta + 1} \dd x)}^{2} \leqslant Cd_{\rm in}^{2/(2M + 1)} .
\end{equation*}
Since $\sigma\partial_x$ is differentiation with respect to $\int_0^x\dd s/\sigma(s)$,
the same Taylor estimate of order $k+2$ with the $L^\infty$ bound and interval length $\|u\|_\infty^{1/(k+2)}$ gives
$\lVert (\sigma\partial_x)^i u \rVert_{\infty} \leqslant C \lVert u \rVert_{\infty}^{1 - i/(k + 2)}
 \leqslant Cd_{\rm in}^{\omega_{M + 2}}$ for $i \leqslant k$.
Since $\lVert \epsilon \chi_{\kappa} [\partial_{t}^{j + 1}((\partial_{x} \eta)^{-\alpha})](0) \rVert_{C_{\sigma}^{k}} \leqslant C \epsilon$,
we can recover $y_{j}(0)$ in increasing order of $j$ by \eqref{eq:jets-powers}.
Combining this with \eqref{eq:initial-time-gain}, Proposition~\ref{prop:improvement}
and \eqref{eq:transfer-size} gives
\begin{align*}
d_0+ \max_{0 \leqslant j \leqslant M} \lVert y_{j}(0) \rVert_{C_{\sigma}^{k}} &\leqslant C d_{\rm in}^{\omega_{M + 2}},\\
  \sup_{t \geqslant 0} \mathcal{B}(t) + D(S) &\leqslant C_S d_{\rm in}^{\omega_{M + 2}}.
\end{align*}
Now \eqref{eq:finite-sup} with $(M,k)$ bounds
$(\sigma\partial_x)^i z_j(S)$ for $i\leqslant m_*$, $i+j\leqslant M/2$.
Thus \eqref{eq:conormal-phase} and Proposition~\ref{prop:fast} (for $\theta<1$)
give the bounds for $Z$ and $U$ used in the proof of Theorem~\ref{thm:all},
with $C_{B_0}d_{\rm in}^{\omega_{M+2}}$ in place of $C\mathcal I_{2M+1}$.
For the passage to the limit we apply Theorem~\ref{thm:general-continuation}
at order $(M+2,k)$, since $k\geqslant2$ and $M-2-2\lceil\theta\rceil\geqslant6$. The estimates of the pressure
moment and of the phase then follow from Theorem~\ref{thm:weak-phase}.
Integrating by parts with $\lVert \sigma \partial_{x} y_{0}(0) \rVert_{\infty} \leqslant C$ yields
\begin{align*}
 \lVert y_{0}(0) \rVert_{L^{2}(\sigma^{\theta + 1} \dd x)}^{2}
 &= \int_{I} \sigma^{\theta + 1} y_{0}(0)\,\partial_{x} (\eta_0-\eta^{(0)}(0)) \dd x\\
 &= -\big(\eta_0-\eta^{(0)}(0), (\sigma\partial_x-\bar Bx) y_{0}(0) \big)_{\sigma^{\theta}}\\
 &\leqslant C \lVert \eta_0-\eta^{(0)}(0) \rVert_{L^{2}(\sigma^{\theta} \dd x)}.
\end{align*}
\end{proof}
\subsection{Euler flows with large initial contraction}\label{sec:incoming}
We first construct Euler solutions which contract nearly to a point
before expanding. We solve the equation from $r=R$ back to $r=1$,
where the corresponding affine motion is at rest. The data at $r=1$,
with the velocity reversed, will then give the expanding part of the motion.
For $\partial_x Y>0$, $r\geqslant1$ and smooth centered $V$ with $V'>0$,
set, with primes on $A$ denoting differentiation in $r$,
\begin{align*}
F(Y) &= (\bar Bx-\sigma\partial_x)((\partial_{x} Y)^{-\gamma}), \qquad A'' = \bar{B} A^{-\gamma}, \qquad (A, A')(1) = (1, 0),\\
  A'^{2} &= 2\theta\bar B(1 - A^{1-\gamma}), \qquad A\sim r.
\end{align*}
On $[1,R]$, $R\geqslant2$, define the iterates $P_{[j]}$ (primes on $P_{[j]}$ denote $r$-derivatives) by
\begin{align}
 \mathcal{T}_{R} f(r) &= -\int_{1}^{r} \int_{s}^{R} f(\tau) \dd \tau \dd s
        + \frac{r - 1}{R - 1} \int_{1}^{R} (\tau - 1)f(\tau) \dd \tau, \notag\\
 P_{[0]}(r) &= A(r)V, \qquad
 P_{[j + 1]} = P_{[0]} + \mathcal{T}_{R} \big[F(P_{[j]}) - A'' V \big].
 \label{eq:incoming-iteration}
\end{align}
Then $(\mathcal{T}_{R} f)'' = f$, $(\mathcal{T}_{R} f)(1) = (\mathcal{T}_{R} f)(R) = 0$.

\begin{proposition}\label{prop:incoming}
Let $n > \theta + 20$ be an integer and $V,\eta_0,v_0$ smooth and centered.
If
\begin{equation}\label{eq:incoming-small}
 d_R=\lVert V-x\rVert_{C^{n+2N_\theta+4}}+
 A(R)\lVert\eta_0-V\rVert_{C^{n+2}}
 +R\lVert A(R)^{(1-\gamma)/2}v_0+P_{[N_\theta]}'(R)\rVert_{C^{n+2}}
\end{equation}
is sufficiently small independently of $R$, the Euler flow from $(\eta_0,v_0)$ satisfies \eqref{eq:ref}. In particular we may take
\begin{equation}\label{eq:incoming-data}
 \eta_0=V,\qquad v_0=-A(R)^{(\gamma-1)/2}P_{[N_\theta]}'(R).
\end{equation}
For all the data in \eqref{eq:incoming-small}, as $R\to\infty$,
$c_{R} = A(R)^{(\gamma-1)/2} A'(R) \uparrow \infty$ and
\begin{equation*}
 c_{R}^{-1} v_{0} + V \to 0\ \text{in }C^{n + 1}, \qquad
 c_{R} t_{*} \to 1, \qquad (\partial_{x} \eta)(t_{*}, x) \sim c_{R}^{-2 \theta}
\end{equation*}
uniformly in $x$ at the unique turn $t_{*}$ of $b$.
For \eqref{eq:incoming-data} with $\gamma>2$, $v_0=-c_R V$.
\end{proposition}
\begin{proof}
\underline{\textbf{Step 1.}} Taking $\lambda$ slightly below $1/(N_\theta + 1) < \gamma-1$, we have $\gamma-1 + N_\theta \lambda > 1$ and
$1-(\gamma-1)/2<(N_\theta+1)\lambda<1$. For $1\leqslant j\leqslant N_\theta+1$,
by homogeneity take $\|f(r)\|\leqslant r^{-\gamma-(j-1)\lambda}$. Since
$j\lambda<\min\{1,\gamma-1+(j-1)\lambda\}$, it follows from \eqref{eq:incoming-iteration} that
\begin{align*}
 \|(\mathcal T_R f)'(r)\|
 &\leqslant \left(\int_r^R \tau^{-\gamma-(j-1)\lambda}\dd\tau
 +\frac1{R-1}\int_1^R \tau^{1-\gamma-(j-1)\lambda}\dd\tau\right)
 \leqslant C r^{-j\lambda},\\
 \|\mathcal T_R f(r)\|&\leqslant C\int_1^r s^{-j\lambda}\dd s
 \leqslant C r^{1-j\lambda}.
\end{align*}
For $j=N_\theta+1$ the first integral vanishes at $r=R$ and
$\gamma-1+N_\theta\lambda>1$, so $\|(\mathcal T_R f)'(R)\|\leqslant C/R$.
Since $F(x)=\bar Bx$ and $A''=\bar B A^{-\gamma}$, we have
\[
 \|F(P_{[0]})-A''V\|_{C^{n+2N_\theta+2}}
 =A^{-\gamma}\|F(V)-\bar B V\|_{C^{n+2N_\theta+2}}\leqslant C d_R r^{-\gamma}.
\]
This proves the case $j=1$ of the following estimate
for $1\leqslant j\leqslant N_\theta+1$ and $i+2j\leqslant n+2N_\theta+4$,
\begin{equation}\label{eq:incoming-iter-bound}
 \|P_{[j]}-P_{[j-1]}\|_{C^i}
 +r\|P_{[j]}'-P_{[j-1]}'\|_{C^i}\leqslant C d_R r^{1-j\lambda}.
\end{equation}
If it holds through $j\leqslant N_\theta$, then $\partial_xP_{[j]}\sim r$ for
small $d_R$. For $i+2(j+1)\leqslant n+2N_\theta+4$, the mean value formula gives
\[
 \|F(P_{[j]})-F(P_{[j-1]})\|_{C^i}
 \leqslant C r^{-\gamma-1}\|P_{[j]}-P_{[j-1]}\|_{C^{i+2}}
 \leqslant C d_R r^{-\gamma-j\lambda}.
\]
Applying the above bounds for $\mathcal T_R$ with $j$ replaced by $j+1$ proves \eqref{eq:incoming-iter-bound} at the next order.
Using $P_{[N_\theta + 1]}'' = F(P_{[N_\theta]})$ and $\gamma-1 + N_\theta \lambda > 1$ we get
\begin{align}
 \lVert P_{[N_\theta + 1]}'' - F(P_{[N_\theta + 1]}) \rVert_{C^{n}} &\leqslant C d_{R} r^{-\gamma - (N_\theta + 1) \lambda}, &
 \lVert P_{[N_\theta + 1]}'(R) - P_{[N_\theta]}'(R) \rVert_{C^{n + 2}} &\leqslant C d_{R}/R.
 \label{eq:incoming-residual}
\end{align}
Set
\[
 P=P_{[N_\theta+1]}+A(R)(\eta_0-V)
 +(R-r)\big(A(R)^{(1-\gamma)/2}v_0+P_{[N_\theta+1]}'(R)\big),\qquad p=\partial_xP/r.
\]
By \eqref{eq:incoming-small}, \eqref{eq:incoming-residual} and $(rA' - A)' = rA''$,
\begin{gather*}
(P,P')(R)=(A(R)\eta_0,-A(R)^{(1-\gamma)/2}v_0),\\
\lVert P - P_{[N_\theta + 1]} \rVert_{C^{n + 2}} + R \lVert P' - P_{[N_\theta + 1]}' \rVert_{C^{n + 2}} \leqslant C d_{R},\\
p \sim 1, \qquad \lVert p \rVert_{C^{n + 1}} + r^{1 + \lambda} \lVert \partial_{r} p \rVert_{C^{n}} \leqslant C, \qquad
\lVert F(P) - P'' \rVert_{C^{n}} \leqslant C d_{R} r^{-\gamma - (N_\theta + 1) \lambda}.
\end{gather*}

\underline{\textbf{Step 2.}} Solve $\partial_{r}^{2} Y = F(Y)$ locally backwards from $(P, P')(R)$ by
Proposition~\ref{prop:fixed-cutoff} with $\epsilon = 0$. Write $w = Y - P$,
$g=\partial_xY/r$, so that $g-p=\partial_x w/r$. Let
$a_{0} = \gamma \int_{0}^{1}(p+s(g-p))^{-\gamma - 1} \dd s$ and $a_{j} = \gamma g^{-\gamma - 1}$ for $j \geqslant 1$.
For the Euler flow define the energy by
\begin{equation}\label{eq:incoming-energy}
 \mathscr E_n^{2} = \tfrac{1}{2} \sum_{j = 0}^{n} \left(\lVert \partial_{x}^{j} \partial_{r} w \rVert_{L^{2}(\sigma^{\theta + j} \dd x)}^{2} +
 r^{-\gamma-1} \int_{I} \sigma^{\theta + j + 1} a_{j} \lvert \partial_{x}^{j + 1} w \rvert^{2} \dd x \right).
\end{equation}
As $\mathscr E_n(R) = 0$, assume on $[r, R]$ that
\begin{equation}\label{eq:incoming-bootstrap}
 \sup_{r \leqslant s \leqslant R} s^{(\gamma+1)/2} \mathscr E_n(s) \leqslant b_{*}, \qquad
 \tfrac{1}{2} p \leqslant g \leqslant \tfrac{3}{2} p.
\end{equation}
By the embedding in Appendix~\ref{sec:fixed-cutoff} and $\partial_{r} (g-p) = \partial_{r} \partial_{x} w/r - \partial_{x} w/r^{2}$,
\begin{equation*}
 \lVert \partial_{x} w \rVert_{C^{2}} + r^{(\gamma+1)/2} \lVert \partial_{r} w \rVert_{C^{2}} \leqslant C b_{*}, \qquad
 \max_{j} \lVert \partial_{r} a_{j}/a_{j} \rVert_{\infty} \leqslant C r^{-1 - \lambda}.
\end{equation*}

Since $\sigma'''=0$ and $(\theta+1)\sigma'=-\bar Bx$, for $j\geqslant1$,
\begin{equation}\label{eq:weighted-D}
\begin{aligned}
 &\partial_x^j\big(\sigma\partial_x f-\bar Bxf\big)\\
 &\quad=\big(\sigma\partial_x+(\theta+1+j)\sigma'\big)\partial_x^j f
       +j\left(\theta+1+\tfrac{j-1}2\right)\sigma''\partial_x^{j-1}f\\
 &\quad=\sigma^{-\theta-j}\partial_x(\sigma^{\theta+j+1}\partial_x^j f)
       +j\left(\theta+1+\tfrac{j-1}2\right)\sigma''\partial_x^{j-1}f .
\end{aligned}
\end{equation}
For $j \geqslant 1$ write, with $\mathcal{C}_{0} = G_{0} = 0$,
\begin{align}
 \mathcal{C}_{j} &= \partial_{x}^{j} (g^{-\gamma} - p^{-\gamma}) + a_{j} \partial_{x}^{j} (g-p)
  = -\gamma(g^{-\gamma - 1} - p^{-\gamma - 1}) \partial_{x}^{j} p \notag\\
 &\quad - \gamma \sum_{i = 1}^{j - 1} \tbinom{j - 1}{i}
 \big[\partial_{x}^{i}(g^{-\gamma - 1})\,\partial_{x}^{j - i} g - \partial_{x}^{i}(p^{-\gamma - 1})\,\partial_{x}^{j - i} p \big], \notag\\
 G_{j} &= \partial_{x}^{j} (\sigma\partial_x-\bar Bx) (g^{-\gamma} - p^{-\gamma}) + (\sigma\partial_x+(\theta+1+j)\sigma')(a_{j} \partial_{x}^{j} (g-p)) \notag\\
 &= (\sigma\partial_x+(\theta+1+j)\sigma') \mathcal{C}_{j} + j(\theta + 1 + \tfrac{j - 1}{2}) \sigma'' \partial_{x}^{j - 1} (g^{-\gamma} - p^{-\gamma}), \notag\\\label{eq:incoming-product}
 \sum_{j = 0}^{n} \lVert G_{j} \rVert_{L^{2}(\sigma^{\theta + j} \dd x)}
 &\leqslant C \sum_{i = 0}^{n} \lVert \partial_{x}^{i} (g-p) \rVert_{L^{2}(\sigma^{\theta + 1 + i} \dd x)}.
\end{align}
Since $\sigma'$ is bounded,
\begin{align*}
 \lVert (\sigma\partial_x+(\theta+1+j)\sigma') \mathcal{C}_{j} \rVert_{L^{2}(\sigma^{\theta + j} \dd x)}
 &\leqslant C \sum_{a = 0}^{1}
 \lVert \partial_{x}^{a} \mathcal{C}_{j} \rVert_{L^{2}(\sigma^{\theta + j + 2a} \dd x)},\\
 g^{-\gamma - 1} - p^{-\gamma - 1}
 &= -(\gamma + 1)(g-p) \int_{0}^{1}(p + s(g-p))^{-\gamma - 2} \dd s,\\
 \partial_{x}^{i}(g^{-\gamma - 1})
 &= -(\gamma + 1) \partial_{x}^{i - 1}(g^{-\gamma - 2} \partial_{x} g), \qquad i \geqslant 1.
\end{align*}
In $\partial_{x}^{a} \mathcal{C}_{j}$ a single differentiated factor $g-p$ has
order $i \leqslant j - 1 + a$, so $\theta + 1 + i \leqslant \theta + j + 2a$.
For two or more, $d = \sum_{i} n_{i} \leqslant j + a - 2$ and
\begin{align*}
 \Big\lVert \prod_{i} \partial_{x}^{n_{i} + 1} (g-p) \Big \rVert_{L^{2}(\sigma^{\theta + j + 2a} \dd x)}
 &\leqslant C \Big\lVert \prod_{i} \partial_{x}^{n_{i} + 1} (g-p) \Big \rVert_{L^{2}(\sigma^{\theta + d + 2} \dd x)}\\
 &\leqslant C \big(\lVert \partial_{x} (g-p) \rVert_{L^{2}(\sigma^{\theta + 2} \dd x)}
  + \lVert \partial_{x}^{d + 1} (g-p) \rVert_{L^{2}(\sigma^{\theta + d + 2} \dd x)} \big).
\end{align*}
Here we used the product estimate following \eqref{eq:local-level-sets},
$\lVert \partial_{x} (g-p) \rVert_{\infty} \leqslant Cb_{*}$ and the bounds for the coefficients
and $p$ through order $n + 1$. Applying the estimate to $g-p$ itself in
$\partial_{x}^{j - 1}(g^{-\gamma} - p^{-\gamma})$, with $\theta + d + 1 \leqslant \theta + j$,
proves \eqref{eq:incoming-product}.

\underline{\textbf{Step 3.}} Differentiating $\partial_{r}^{2} w = -r^{-\gamma} (\sigma\partial_x-\bar Bx) (g^{-\gamma} - p^{-\gamma}) + F(P) - P''$ with respect to $x$
$j$ times and using $\partial_x w=r(g-p)$, we have
\begin{equation*}
 \partial_{x}^{j} \partial_{r}^{2} w = r^{-\gamma-1}(\sigma\partial_x+(\theta+1+j)\sigma')(a_{j} \partial_{x}^{j + 1} w)
  - r^{-\gamma} G_{j} + \partial_{x}^{j}(F(P) - P'').
\end{equation*}
Multiplying by $\sigma^{\theta + j} \partial_{x}^{j} \partial_{r} w$, integrating by parts over $I$
and summing over $0 \leqslant j \leqslant n$, we obtain, since $\sigma^{\theta + j + 1}|_{\partial I} = 0$,
\begin{align*}
 \frac{d}{dr} \mathscr E_n^{2} &= r^{-\gamma-1} \sum_{j = 0}^{n}
  \big((\tfrac{1}{2} \partial_{r} a_{j} - \tfrac{\gamma+1}{2r} a_{j}) \partial_{x}^{j + 1} w, \partial_{x}^{j + 1} w \big)_{\sigma^{\theta + j + 1}}\\
  &\quad + \sum_{j = 0}^{n} \big(\partial_{x}^{j}(F(P) - P'') - r^{-\gamma} G_{j}, \partial_{x}^{j} \partial_{r} w \big)_{\sigma^{\theta + j}},\\
 r^{-\gamma} \sum_{j = 0}^{n} \lVert G_{j} \rVert_{L^{2}(\sigma^{\theta + j} \dd x)}
 &\leqslant C r^{-\gamma - 1} \sum_{i = 0}^{n} \lVert \partial_{x}^{i + 1} w \rVert_{L^{2}(\sigma^{\theta + 1 + i} \dd x)}
  \leqslant C r^{-(\gamma+1)/2}\mathscr E_n .
\end{align*}
Here we used \eqref{eq:incoming-product} and \eqref{eq:incoming-energy}.
Dividing by $2(\mathscr E_n^{2} + \tau)^{1/2}$ and letting $\tau \to 0$, we get a.e.
\begin{align}
 \frac{d}{dr} \mathscr E_n &\geqslant - \big(\tfrac{\gamma+1}{2r} + Cr^{-1 - \lambda} + Cr^{-(\gamma+1)/2} \big)\mathscr E_n
  - Cd_{R} r^{-\gamma - (N_\theta + 1) \lambda},\label{eq:incoming-growth}\\
 \frac{d}{dr}(r^{(\gamma+1)/2} \mathscr E_n)&\geqslant - C(r^{-1 - \lambda} + r^{-(\gamma+1)/2})r^{(\gamma+1)/2} \mathscr E_n
  - Cd_{R} r^{-(\gamma-1)/2 - (N_\theta + 1) \lambda}, \notag\\
 r^{(\gamma+1)/2} \mathscr E_n(r)&\leqslant Cd_{R} \exp \left(C \int_{r}^{R}(s^{-1 - \lambda} + s^{-(\gamma+1)/2}) \dd s \right)
 \int_{r}^{R} s^{-(\gamma-1)/2 - (N_\theta + 1) \lambda} \dd s \notag\\
 &\leqslant C'd_{R} r^{1 - (\gamma-1)/2 - (N_\theta + 1) \lambda} \leqslant b_{*}/2.\notag
\end{align}
Here $\mathscr E_n(R)=0$, $(\gamma+1)/2>1$, $(\gamma+1)/2-\gamma=-(\gamma-1)/2$ and $(N_\theta+1)\lambda>1-(\gamma-1)/2$.
Thus $\lvert g - p \rvert = \lvert \partial_{x} w \rvert/r \leqslant Cd_{R}/r \leqslant p/4$.
Since $\partial_{x} Y = rg$ and $\partial_{r}^{2} \partial_{x} Y = \partial_{x} F(Y)$,
\eqref{eq:fixed-cutoff-criterion} gives continuation down to $r = 1$, where
$\lVert P - x \rVert_{C^{n + 2}} + \lVert P' \rVert_{C^{n + 2}} \leqslant Cd_{R}$.

\underline{\textbf{Step 4.}} Having reached $r=1$, we reverse the sign of the velocity and
solve for $Y(1-s)$, $s\geqslant0$, with initial data $(Y(1),-(\partial_rY)(1))$.
With $w=Y(1-s)-A(1+s)x$ we have $\mathscr E_n(0)\leqslant Cd_R$,
where in \eqref{eq:incoming-energy} we use $\partial_s$ and replace
$r,Y,P$ by $1+s,Y(1-s),A(1+s)x$, respectively. For
$\lVert \partial_{x} w/(1+s) \rVert_{C^{1}} + \lVert \partial_{s} w \rVert_{C^{2}} \leqslant b_{*}$,
\begin{equation*}
 \tfrac{1}{2} \partial_{s} a_{i} - \tfrac{\gamma+1}{2(1+s)} a_{i}
  \leqslant \left(C(1+s)^{-1 - \lambda} + \frac{Cb_{*} - (\gamma+1)}{2(1+s)} \right)a_{i}
  \leqslant C(1+s)^{-1 - \lambda} a_{i}, \qquad Cb_{*} < (\gamma+1)/2.
\end{equation*}
Multiplying the $i$th differentiated equation by $\sigma^{\theta + i} \partial_{x}^{i} \partial_{s} w$,
integrating over $I$ and summing from $i=0$ to $i=j$, we obtain as in
\eqref{eq:incoming-growth}, with $\mathscr E_j$ given by \eqref{eq:incoming-energy}
at order $j$,
\begin{align*}
\frac{d}{ds} \mathscr E_j &\leqslant C_{j}((1+s)^{-1 - \lambda} + (1+s)^{-(\gamma+1)/2})\mathscr E_j,\\
  \mathscr E_j(s) &\leqslant C_{j} \mathscr E_j(0) \qquad (j \geqslant n),\\
  \lVert (\partial_{s} w)(s) \rVert_{C^{3}} + \lVert w(s)/(1+s) \rVert_{C^{3}}
 &\leqslant C \left(\mathscr E_n(s) + (1+s)^{-1} \mathscr E_n(0) + (1+s)^{-1} \int_{0}^{s} \mathscr E_n(v) \dd v \right)
  \leqslant C d_{R}.
\end{align*}
Take $C d_{R} \leqslant b_{*}/2$. Then $\partial_x Y(1-s)\sim 1+s$. It follows from the estimates of $\partial_{s} w, w/(1+s)$ that on every finite
interval $\partial_s[Y(1-s)]$ is bounded in $C^{2}$ and $\partial_s^2[\partial_x Y(1-s)] = \mathcal K((\partial_x Y(1-s))^{-\gamma})$ in $C^{0}$. By \eqref{eq:fixed-cutoff-criterion} the solution exists globally.
Integration of $\partial_{s} w$ gives the estimates of all orders $j \geqslant n$.
Since $A(R)^{-1}(A(R)^{(\gamma+1)/2})^2=A(R)^\gamma$,
\begin{equation*}
 \eta(t, x) = A(R)^{-1} Y\big(R- A(R)^{(\gamma+1)/2} t, x \big)
\end{equation*}
solves the Euler equations with data $(\eta_0,v_0)$ and satisfies
\eqref{eq:ref}. By \eqref{eq:first-projection},
$(\partial_r^2 Y, x)_{\sigma^{\theta}} = ((\partial_x Y)^{-\gamma}, 1)_{\sigma^{\theta + 1}}$
is positive everywhere and comparable to one on $|r-1| \leqslant 1/2$.
Since $((\partial_r Y)(1), x)_{\sigma^{\theta}} = O(d_{R})$, the projected
velocity has precisely one zero at $r=1+O(d_{R})$. Thus
\begin{align*}
 t_{*} &= \frac{R - 1 + O(d_{R})}{A(R)^{(\gamma+1)/2}}, &
 c_{R} t_{*} &= \frac{A'(R)}{A(R)}(R - 1 + O(d_{R})) \longrightarrow 1,\\
 c_{R}^{2} &= 2\theta\bar B \big(A(R)^{\gamma-1} - 1 \big), &
 (\partial_{x} \eta)(t_{*}, x) &\sim A(R)^{-1} \sim c_{R}^{-2 \theta}.
\end{align*}
Here we have used $A(R)/R, A'(R) \to \sqrt{2\theta\bar B}$. Finally, by
\eqref{eq:incoming-iter-bound}, $\lVert v_{0}/c_{R} + V \rVert_{C^{n + 1}} \leqslant C d_{R} R^{-\lambda}$.
\end{proof}

For $3/2 < \gamma \leqslant 2$, $N_\theta = 1$. Integrating $(r - 1)A''$ gives
\begin{equation*}
 P_{[1]}'(R) = A'(R)V + \frac{A'(R) - (A(R) - 1)/(R - 1)}{\bar{B}}(F(V) - \bar{B} V).
\end{equation*}
At $\gamma = 2$, $A'' \sim r^{-2}$, so a nonzero correction has order $(\log R)/R$.
For smaller $\gamma$ the iteration includes the integer resonances.
\par
\leavevmode\phantomsection\label{sec:shift}\label{sec:tip-perturb}\label{sec:simultaneous}%
For contractions with velocity gradients of both signs, rescale to $I = (-1, 1)$,
$\sigma=(1-x^2)/(4\gamma\theta^2)$, $\bar B=1/(2\theta)$. Write
\begin{align*}
 &A''=\tfrac1{2\theta} A^{-\gamma}, \quad A(0)=1,\quad A'(0)=0,\quad z=A^{(1-\gamma)/2},\quad (A')^2+z^2=1,\\
 &r=\sqrt{1-x^2},\quad y=Ax,\quad u=A'x,\quad c=\sqrt{p'(\rho)}=zr/(2\theta),\qquad |u|+2\theta c\leqslant1.
\end{align*}
Denote by $\langle\cdot\rangle$ the average on $(-1,1)$ with respect
to $(1-s^2)^{\theta-1/2}\dd s$. Given $f\in C^\infty([-1,1])$, we
keep $u,c$ unchanged and introduce $T,Y$ by
\begin{equation}\label{eq:shift}
 \phi=\langle f(u+2\theta cs)\rangle,\quad T=t+\phi,\quad Y=y+\psi,\quad
 \binom{\partial_u\psi}{\partial_c\psi}=
 \begin{pmatrix}u&-c/(2\theta)\\-2\theta c&u\end{pmatrix}
 \binom{\partial_u\phi}{\partial_c\phi},\quad \psi(0,0)=0.
\end{equation}

\begin{proposition}\label{prop:shift}
Both characteristic derivatives of $T$ are positive throughout the affine motion,
including the endpoints, exactly when
\begin{equation}\label{eq:shift-condition}
 \Lambda = \max_{\lvert w \rvert \leqslant 1} \tfrac1{2\theta}(1 - w^{2})^{1 + \theta} \lvert f'(w) \rvert < 1.
\end{equation}
Under this condition, $(u, (c/\sqrt{\gamma})^{2\theta})$, as a function of
$(T, Y)$, gives a global Euler flow with physical vacuum, smooth in the mass
coordinate and satisfying \eqref{eq:ref} from any initial time after centering
and matching the mass.
\end{proposition}

\begin{proof}
To verify that the function $\psi$ in \eqref{eq:shift} is well defined, we differentiate the integral defining $\phi$ and perform an integration by parts in $s$ using the kernel from \cite[Lemma~1]{lionsperthametadmor}, which gives
\begin{align*}
 c\big(2\theta\partial_u^2\phi-\tfrac1{2\theta}\partial_c^2\phi\big)
 &=\langle(1-s^2)\partial_s f'(u+2\theta cs)\rangle\\
 &=(2\theta+1)\langle s f'(u+2\theta cs)\rangle
 =\tfrac{2\theta+1}{2\theta}\partial_c\phi,\\
 \partial_c\big(u\partial_u\phi-\tfrac{c}{2\theta}\partial_c\phi\big)
 -\partial_u(u\partial_c\phi-2\theta c\partial_u\phi)
 &=c\big(2\theta\partial_u^2\phi-\tfrac1{2\theta}\partial_c^2\phi\big)
 -\tfrac{2\theta+1}{2\theta}\partial_c\phi=0.
\end{align*}
Here we have used the fact that $(1-s^2)^{\theta+1/2}$ vanishes at the endpoints $s=\pm1$, so it follows that $\psi$ is well defined. By symmetry in $s$ and \eqref{eq:shift},
both functions are even in $c$, hence smooth in $(u,c^2)$ by
Taylor expansion to order $2j+2$ at zero for each $j$.
Differentiating \eqref{eq:shift} along $y=\eta(t,x)$ and using
$\partial_t y=u$, $\partial_t u=-2\theta c\partial_y c$ and
$2\theta\partial_t c=-c\partial_y u$ at fixed $x$, we get
\begin{equation}\label{eq:shift-derivatives}
 \begin{gathered}
 \partial_{x} Y - u \partial_{x} T = (\partial_{x} y) \partial_{t} T, \qquad
 \partial_{t} Y - u \partial_{t} T = \frac{c^2}{\partial_{x} y} \partial_{x} T,\\
 F_{\pm} = \partial_{t} T \pm \frac{c}{\partial_{x} y} \partial_{x} T
  = 1 + (\partial_{t} u \pm c \partial_{y} u)(\partial_{u} \phi \mp \tfrac1{2\theta}\partial_c\phi).
 \end{gathered}
\end{equation}
For $y=Ax$ we have
$\partial_t u\pm c\partial_y u=\tfrac1{2\theta}z^{1+2\theta}(zx\pm A'r)$ and
$\partial_u\phi\mp\tfrac1{2\theta}\partial_c\phi=\langle(1\mp s)f'(u+2\theta cs)\rangle$.
We estimate $F_\pm$ first for $x>|A'|$. Writing $w=A'x+zrs$ and
$d=\sqrt{1-w^2}$, we change the variable $s$ in the integral to
$\lambda=(zxs-A'r)/d$. Since $zx>|A'r|$, we have
$\lambda(\pm1)=\pm1$ and
\begin{align*}
 1 - \lambda^{2} &= z^{2}(1 - s^{2})/d^{2}, \quad
 \lambda' = z^{2}(zx - A'rs)/d^{3}, \\
 \frac{zxs - A'r}{zx - A'rs} &=
\frac{\lambda}{\sqrt{\lambda^{2} + (z^{2} x^{2} - (A')^{2} r^{2})(1 - \lambda^{2})/z^{2}}},\\
 (1 - \lambda^{2})^{\theta - 1/2} \lambda'
 &= z^{2 \theta + 1}(1 - s^{2})^{\theta - 1/2}(zx - A'rs)d^{-2 \theta - 2},\\
 (zx \pm A'r) \left\langle \frac{1 \mp s}{d^{2 \theta + 2}} \right\rangle
 &= \left\langle \frac{zx - A'rs \mp (zxs - A'r)}{d^{2 \theta + 2}} \right\rangle
  = z^{-2 \theta - 1},\\
 \lvert F_{\pm} - 1 \rvert &\leqslant \Lambda z^{1 + 2 \theta}(zx \pm A'r)
                  \langle(1 \mp s)d^{-2 \theta - 2} \rangle = \Lambda.
\end{align*}
Here the integral of $(zxs-A'r)/(zx-A'rs)$ vanishes by oddness in
$\lambda$. Changing $(x,A')$ to $(-x,-A')$ covers $x<-|A'|$ and
for $|x|<|A'|$, interchange $(x,r)$ and $(A',z)$. Since $A'x,zr,|zx\pm A'r|$ remain the same, $|F_\pm-1|\leqslant\Lambda(z/r)^{1+2\theta}\leqslant\Lambda$,
which also holds at $|x|=|A'|$ by continuity. Conversely, at $x=\pm1$, $A'=xw$,
we have $F_+=F_-=1+\tfrac{x}{2\theta}(1-w^2)^{1+\theta}f'(w)$ and positivity at both
ends gives \eqref{eq:shift-condition} since the weighted derivative
is continuous and equal to zero at $w=\pm1$.

Next, since $\partial_tT=(F_++F_-)/2\geqslant1-\Lambda$ and $|T-t|\leqslant\|f\|_\infty$,
we may solve for $t$ for all $T$. At fixed $T$, \eqref{eq:shift-derivatives} gives
\begin{align}
 (\partial_{x} Y)|_{T}&= \partial_{x} Y - \partial_{t} Y\,\frac{\partial_{x} T}{\partial_{t} T}
  = (\partial_{x} y)\mathcal H, \qquad \mathcal H = \frac{F_{+}F_{-}}{\partial_{t} T} \in [1 - \Lambda, 1 + \Lambda], \notag\\
 \rho \dd Y&= \sigma^{\theta} \mathcal H \dd x,\label{eq:shift-mass}\\
 (\partial_{t} \pm c \partial_{y})(T, Y)&= F_{\pm}(1, u \pm c), \notag\\
 (\partial_{T} + (u \pm c) \partial_{Y})(u\pm2\theta c)
 &= F_{\pm}^{-1}(\partial_{t} \pm c \partial_{y})(u\pm2\theta c) = 0.\notag
\end{align}
Thus $(\partial_xY)|_T>0$ since $\mathcal H$ is the harmonic mean of $F_+$ and $F_-$, and,
at $x=\pm1$, $\partial_tY=u\partial_tT$, and $4\theta^2c^2=z^2(1-x^2)$
has a simple zero as a function of $Y$ if we note that $(\partial_xY)|_T=A\mathcal H>0$.

As $\lvert t \rvert \to \infty$, $A \sim 1 + \lvert t \rvert$, $A' \to \pm 1$, $\partial_{t}^{i}(A', z^{2}) \to 0$ for
$i \geqslant 1$. Successive differentiation at fixed $T$ gives
\begin{align*}
 \partial_{t} T \partial_{x}^{j} t &= -\partial_{x}^{j - 1}((\partial_x T)(t(T,x),x))
  - \sum_{i = 1}^{j - 1} \tbinom{j - 1}{i} \partial_{x}^{i}(\partial_{t} T) \partial_{x}^{j - i} t, \qquad
 \sup_{T} \lVert t - T \rVert_{C^{j}} < \infty,\\
 \partial_{t} T &\to 1, \qquad \mathcal H = \partial_{t} T - (c \partial_{x} T/A)^{2}/(\partial_{t} T) \to 1 \quad \text{in }C^{j},\\
 \int \rho(1, u) \dd Y &= \lim_{T \to \infty} \int_{-1}^{1} \sigma^{\theta} \mathcal H(1, A'x) \dd x
  = \left(\int_{-1}^{1} \sigma^{\theta} \dd x, 0 \right)
\end{align*}
by conservation of mass and momentum. For fixed $T$ we define the
material label $\xi$ and the position $\eta(T,\xi)=Y(t(T,x),x)$ by
\begin{equation*}
 \int_{-1}^{\xi} \sigma^{\theta} \dd y = \int_{-1}^{x} \sigma^{\theta} \mathcal H \dd y
  = (1 + x)^{\theta + 1}(4\gamma\theta^2)^{-\theta}
 \int_{0}^{1} s^{\theta}(2 - s(1 + x))^{\theta} \mathcal H(T, - 1 + s(1 + x)) \dd s.
\end{equation*}
We divide by $(1+x)^{\theta+1}$ near $-1$ and take the
$(\theta+1)$st root. Near $1$ we integrate instead from $x$ to $1$.
In this way we obtain
\begin{align*}
 \left(\frac{1 + \xi}{1 + x} \right)^{\theta + 1}
 &= \frac{\int_{0}^{1} s^{\theta}(2 - s(1 + x))^{\theta} \mathcal H(T, -1 + s(1 + x)) \dd s}
 {\int_{0}^{1} s^{\theta}(2 - s(1 + \xi))^{\theta} \dd s} \sim 1 \quad (x \to - 1),\\
 \frac{1 - \xi}{1 - x}&\sim 1 \quad (x \to 1), \qquad
 \partial_{x} \xi = \left(\frac{\sigma(x)}{\sigma(\xi)} \right)^{\theta} \mathcal H \sim 1,\\
 \partial_{\xi} \eta&= A\mathcal H \partial_{\xi} x, \qquad
 \sup_{T} \big(\lVert \xi \rVert_{C^{j}} + \lVert x(T, \cdot) \rVert_{C^{j}} \big) < \infty.
\end{align*}
Near the two endpoints, the integrals above are smooth and stay uniformly bounded away from zero; therefore, after subtracting the constant mean from $Y$, we see that \eqref{eq:ref} holds on any forward half-line.
\end{proof}
\begin{corollary}\label{cor:shift-compression}
For any given total mass and initial length, one can find a sequence of smooth centered initial data satisfying
\begin{equation*}
 \dot{b}(0) \leqslant - c_{0} < 0, \qquad
 \frac{(\partial_{x} \eta)(0,-L)}{b(0)} \to 0, \qquad
 \lVert (-\partial_Y u(0))_+ \rVert_{L^{2}(\dd Y)} \to \infty.
\end{equation*}
The masses of the two sets where $\partial_{Y} u(0)$ is positive and negative,
respectively, are bounded away from zero along the sequence. For each member these conclusions
hold also for a family of compatible data as in Theorem~\ref{thm:all},
for $\epsilon > 0$ sufficiently small depending on that member.
\end{corollary}

\begin{proof}
For $0<\tau<1/2$ we apply Proposition~\ref{prop:shift} with
$f$ and the initial time $T$ given by
\begin{equation*}
 f(w)/(2\theta) = (1 - \tau)w + \tfrac{1}{80} w^{4}, \qquad T = -\tau^{3/2}.
\end{equation*}
To verify \eqref{eq:shift-condition} and compute $T$ in
\eqref{eq:shift}, we use $\langle s^2\rangle=1/(2\theta+2)$ and
$\langle s^4\rangle=3/((2\theta+2)(2\theta+4))$ to get
\begin{align*}
\tfrac1{2\theta}(1 - w^{2})^{1 + \theta} \lvert f'(w) \rvert &\leqslant (1 - w^{2}) \big(1 - \tau + \lvert w \rvert^{3}/20 \big) \leqslant 1 - \tau,\\
 \frac{T-t}{2\theta} &=(1-\tau)u+\tfrac1{80}\left(u^4+
 \frac{3u^2z^2r^2}{\theta+1}+\frac{3z^4r^4}{4(\theta+1)(\theta+2)}\right),\\
T(0, x) &\geqslant 0, \qquad t < 0, \qquad xu \leqslant 0,\\
  (-zx\mp A'r)_+ &\leqslant \lvert A' \rvert, \qquad z^{1 + 2 \theta} \lvert A' \rvert \leqslant \tfrac{1}{2}, \qquad
  F_{\pm} \geqslant 1 - \tfrac{1}{2} - \tfrac{1}{20} \qquad (x \geqslant 0).
\end{align*}
On $[0, 1]$ the limit at $\tau = T = 0$ is smooth and satisfies
\begin{equation*}
 \partial_{x} u \big|_{T}(0) = A'(t(0, 0)) < 0, \qquad u < 0 \quad \text{on }(0, 1), \qquad u(1) = 0,
\end{equation*}
so $\partial_{Y} u$ changes sign between two fixed interior intervals.
At this initial time write $\xi(x)$ for the material label and put $\dd m = \sigma^{\theta} \mathcal H \dd x$. Since $\int u \dd m = 0$, $(\xi - \xi(0))u \leqslant 0$
and $ - u \geqslant C^{-1}$ on $[1/4, 1/2]$, we have, using $\partial_{x} \xi, \partial_{x} Y|_{T} \geqslant C^{-1}$
on separated interior intervals on the right,
\begin{align*}
(x, x)_{\sigma^{\theta}} \dot{b}(0) &= \int (\xi - \xi(0))u \dd m
  \leqslant \int_{1/4}^{1/2} (\xi - \xi(0))u \dd m \leqslant - C^{-1},\\
  2 \mathcal{M} (x, x)_{\sigma^{\theta}} b(0) &= \iint \big(\xi(x) - \xi(y) \big) \big(Y(x) - Y(y) \big) \dd m(x) \dd m(y)
  \geqslant C^{-1}.
\end{align*}

Near the left boundary put $x = -1 + \tau \ell$, $0 \leqslant \ell \leqslant 1$ and
$t = -\sqrt{\tau}\,s$. Substituting $A'(t) = t/(2\theta)-\gamma t^3/(24\theta^2) + O(t^{5})$
into the equation for $T$ gives for bounded $s$ that
\begin{align*}
u &= A'(t)x = \tfrac1{2\theta}\sqrt{\tau}\,s(1 - \tau \ell) - \tfrac{\gamma}{24\theta^2} \tau^{3/2} s^{3} + O(\tau^{5/2}) = O(\sqrt{\tau}),\\
  4\theta^2c^2 &= z^{2}(1 - x^{2}) = O(\tau), \qquad
  (1 + \ell)s + \tfrac{\gamma}{12\theta}s^{3} = 1 + O(\sqrt{\tau}).
\end{align*}
The polynomial in $s$ is less than $1/2$ at a small fixed $s > 0$ and
greater than $2$ at $s = 2$ uniformly in $\ell$, thus $s \sim 1$ by $\partial_{t} T > 0$.
Differentiating before substitution, we obtain
\begin{align*}
 \partial_{t} T &= \tau \big(1 + \ell + \tfrac{\gamma}{4\theta}s^{2} + O(\sqrt{\tau}) \big), \qquad
 \partial_{x} T = -\sqrt{\tau}\,s + O(\tau),\\
 \tau &\leqslant F_{\pm} \leqslant 2 \partial_{t} T \leqslant C \tau, \qquad
 \mathcal H = \frac{F_{+} F_{-}}{\partial_{t} T} \sim \tau,\\
 \partial_{Y} u &= \frac{A' \partial_{t} T - A''x \partial_{x} T}{AF_{+} F_{-}}
  = \frac{-\tfrac1{2\theta}\sqrt{\tau}\,s + O(\tau)}{AF_{+} F_{-}} \leqslant - C^{-1} \tau^{-3/2}.
\end{align*}
Integrating on $ - 1 < x < -1 + \tau$ and using \eqref{eq:shift-mass} at $ - 1$, we get
\begin{align*}
 \int_{-1}^{-1 + \tau} A \mathcal H \dd x &\sim \tau^{2}, &
 \lVert (-\partial_Y u)_+ \rVert_{L^{2}(\dd Y)}
 &\geqslant C^{-1}(\tau^{2} \tau^{-3})^{1/2},\\
 (\partial_{x} \xi)(-1) &= \mathcal H^{1/(\theta + 1)}, &
 (\partial_{\xi} \eta)(0, - 1) &= A \mathcal H^{\theta/(\theta + 1)} \longrightarrow 0.
\end{align*}
The length tends to two since $t, u, c \to 0$ at both ends. Under
\begin{equation*}
 (Y, \rho, T, u, \epsilon, \mathcal{M}) \longmapsto
 (L_{1} Y, P \rho, L_{1} P^{(1-\gamma)/2} T, P^{(\gamma-1)/2} u, L_{1} P^{(\gamma+1)/2-\alpha} \epsilon, L_{1} P \mathcal{M}),
\end{equation*}
both sides of the momentum equation are multiplied by $P^\gamma/L_1$.
We take for $L_1$ the ratio of the given length to the present
length and put $P=\mathcal{M}/(L_1\int_{-1}^1\sigma^\theta\dd x)$,
where $\mathcal{M}$ is the given mass and $\sigma$ is the original
weight on $(-1,1)$. Both $L_1$ and $P$ have positive finite limits.
Changing $\xi$ to $x=L\xi$, we multiply the strain and its mean by
$L_1/L$, $\dot b$ by $P^{(\gamma-1)/2}/L$ and $\partial_Yu$ by $P^{(\gamma-1)/2}/L_1$.
At fixed $\tau$ Corollary~\ref{cor:length} and Theorem~\ref{thm:all} preserve
length and strict inequalities for small viscosity.
\end{proof}
\begin{lemma}\label{lem:tip-perturb}
Let $\eta$ be a smooth Euler flow satisfying \eqref{eq:ref} and
$v_0(-L)\ne v_0(L)$. By changing the initial data one can give
any two values to
\[
 \frac{v_0'(-L)}{\eta_0'(-L)},\qquad \frac{v_0'(L)}{\eta_0'(L)}.
\]
The new flow still satisfies \eqref{eq:ref} and has the same mass,
initial length and limiting velocity in the mass coordinate as the
given flow. Moreover, the difference between the two sets of initial data can be made arbitrarily small in $C^1(\overline I)\times C^0(\overline I)$,
and for any fixed $I'\Subset I$, the difference between the two initial velocity fields can also be made arbitrarily small in $C^1(\overline{I'})$.
\end{lemma}

\begin{proof}
Applying Proposition~\ref{prop:fixed-cutoff} to $(\eta_0,-v_0)$
with $\epsilon=0$, and then changing $t$ to $-t$, we can extend the
given solution to $[-\tau,\infty)$ for some $\tau>0$. In
\eqref{eq:shift} we take $f\in C_c^\infty(\mathbb R)$ and put
\[
 y=\eta,\qquad u=\partial_t\eta,\qquad
 c^2=\gamma\sigma(\partial_x\eta)^{1-\gamma},\qquad
 \psi(u,0)=uf(u)-\int_{-\infty}^u f(w)\dd w,
\]
where the last equality fixes the constant in $\psi$.
By \eqref{eq:ref}, $\lVert \partial_{t} u \rVert_{C^{j}} = \lVert (\sigma\partial_x-\bar Bx)((\partial_{x} \eta)^{-\gamma}) \rVert_{C^{j}}
 \leqslant C_{j}(1 + t)^{-\gamma}$. Integrating in time and then differentiating
by \eqref{eq:jets-powers} yields, for $t \geqslant 0$ and $i \geqslant 1$,
\begin{equation*}
 \lVert u \rVert_{C^{j}} + (1 + t) \lVert \partial_{y} u \rVert_{C^{j}}
  + (1 + t)^{\gamma}(\lVert \partial_{t}^{i} u \rVert_{C^{j}} + \lVert \partial_{t}^{i} c^2 \rVert_{C^{j}})
  \leqslant C_{ij}.
\end{equation*}
Take $\lVert f \rVert_{\infty} < \tau$ and $\lVert f' \rVert_{\infty}$ sufficiently small. By
\eqref{eq:shift-derivatives} and \eqref{eq:shift-mass},
\begin{align*}
 \lvert F_{\pm} - 1 \rvert&\leqslant 2 \lVert f' \rVert_{\infty}(\lvert \partial_{t}^{2} \eta \rvert + c \lvert \partial_{y} u \rvert) \leqslant 1/2,
  \qquad \lvert T - t \rvert \leqslant \lVert f \rVert_{\infty} < \tau,\\
 \partial_{t} T&= (F_{+}+F_{-})/2 \geqslant 1/2, \qquad
 (\partial_{x} t)|_{T} = -\partial_{x} T/\partial_{t} T,\\
 \mathcal H&= \frac{F_{+}F_{-}}{\partial_{t} T} = \partial_{t} T - \frac{(c \partial_{x} T/\partial_{x} \eta)^{2}}{\partial_{t} T}
  \longrightarrow 1,\\
 \int_{-L}^{\xi} \sigma^{\theta} \dd y&= \int_{-L}^{x} \sigma^{\theta} \mathcal H \dd y, \qquad
 \xi \longrightarrow {\rm id}, \qquad \partial_{\xi} Y = (\partial_{x} \eta)\mathcal H \partial_{\xi} x .
\end{align*}
The characteristic equations give a solution for $T \geqslant 0$. Here
$\partial_{t} T \to 1$, $\partial_{x} T = O(1)$ and the limits hold in $C^{j}$ as
$T \to \infty$ by the preceding estimates and Proposition~\ref{prop:shift}.
Thus the mass, limiting velocity in mass coordinates and momentum are unchanged.
Centering gives \eqref{eq:ref}.

For $x_* = \pm L$ assume $f(v_{0}(x_*)) = f'(v_{0}(x_*)) = 0$. Then $T = 0$ gives
$t = 0$ at $x_*$. For $u = v_{0}(x_*)$,
\begin{equation*}
 \partial_{u} \phi(u, 0) = 0, \qquad
 \frac{\partial_c\phi}{2\theta c}
 =2\theta\left\langle s^2\int_0^1 f''(u+2\theta vcs)\dd v\right\rangle
 \longrightarrow \frac{1}{\gamma} f''(u).
\end{equation*}
Using $\partial_{x} T/(\partial_{x} \eta) = (\partial_{y} u) \partial_{u} \phi
 - (\partial_{t}^{2} \eta) \partial_c\phi/(2\theta c)$, we get at $(0, x_*)$,
\begin{align}
  \partial_{t} T &= F_{\pm} = 1, \qquad \frac{\partial_{x} T}{\partial_{x} \eta} = -\frac{(\partial_{t}^{2} \eta)(0, x_*)}{\gamma} f''(v_{0}(x_*)), \notag\\
  \partial_{Y} u &= \frac{(\partial_{y} u) \partial_{t} T - (\partial_{t}^{2} \eta) \partial_{x} T/(\partial_{x} \eta)}{F_{+} F_{-}}
  = (\partial_{y} u)(0, x_*) + \frac{((\partial_{t}^{2} \eta)(0, x_*))^{2}}{\gamma} f''(v_{0}(x_*)).\label{eq:tip-change}
\end{align}
Since $(\partial_t^2\eta)(0,x_*)\ne0$, \eqref{eq:tip-change} determines
the required value $M_{x_*}$ of $f''(v_0(x_*))$ for $x_*=\pm L$. Let
$\chi\in C_c^\infty(\mathbb R)$ be equal to one near zero. Put
\[
 f(w)=\frac16\frac{d}{dw}\sum_{x_*=\pm L} M_{x_*}(w-v_0(x_*))^3
       \chi\left(\frac{w-v_0(x_*)}d\right).
\]
Since $v_0(-L)\ne v_0(L)$, the two supports are disjoint for small $d>0$.
The primitive in this formula vanishes at both $v_0(-L)$ and $v_0(L)$. Hence
\begin{align*}
 \int_{-\infty}^{v_0(x_*)} f(w)\dd w&=\int_{v_0(x_*)}^\infty f(w)\dd w=0,\\
 f(v_0(x_*))&=f'(v_0(x_*))=0,\qquad f''(v_0(x_*))=M_{x_*},\\
 \|f\|_\infty+d\|f'\|_\infty&\leqslant C d^2\max_{x_*=\pm L}|M_{x_*}|.
\end{align*}
It follows that
\begin{align*}
 \psi(v_{0}(x_*), 0)&= v_{0}(x_*)f(v_{0}(x_*)) - \int_{-\infty}^{v_{0}(x_*)} f(w) \dd w = 0,\\
 \lvert t - T \rvert + \lvert F_{\pm} - 1 \rvert + \lvert \mathcal H - 1 \rvert&\leqslant C_{T} \lVert f \rVert_{C^{1}} \longrightarrow 0,\\
 \partial_{x} \xi&= \big(\sigma(x)/\sigma(\xi) \big)^{\theta} \mathcal H \longrightarrow 1, \qquad
 \partial_{\xi} Y = (\partial_{x} \eta)\mathcal H \partial_{\xi} x \longrightarrow \partial_{x} \eta .
\end{align*}
Thus the ends are fixed before centering and we have convergence in
$C^{1}(\overline{I}) \times C^{0}(\overline{I})$ uniformly for bounded $T$ as $d \to 0$.
Here $\sigma(x)/\sigma(\xi) \to 1$ by the end mass formulas in Proposition~\ref{prop:shift}.
On $I' \Subset I$,
\begin{equation*}
 \left\lvert \frac{\partial_{x} T}{\partial_{x} \eta} \right \rvert
  \leqslant \lVert f' \rVert_{\infty}(\lvert \partial_{y} u \rvert + 2\theta\lvert \partial_y c \rvert) \to 0, \qquad
 \partial_\xi u=(\partial_\xi x)\left(\partial_x u
 -\partial_t u\,\frac{\partial_x T}{\partial_t T}\right)\to\partial_x u
\end{equation*}
by the chain rule at fixed $T$, since $\partial_t T\to1$ and
$\partial_y c$ is bounded there.
\end{proof}

\begin{proof}[Proof of Theorem~\ref{thm:main-incoming}]
Given $V$ as in the theorem, we take the data \eqref{eq:incoming-data}.
It follows from Proposition~\ref{prop:incoming} that $v_{0}/c_{R} \to - V$ in
$C^{1}(\overline{I})$. Since $V(\pm L) = \pm L$, we have $v_{0}(-L) \ne v_{0}(L)$
for all sufficiently large $R$. Thus by Lemma~\ref{lem:tip-perturb} we can
perturb the Euler data so that, denoting the unperturbed quantities by $(0)$,
\begin{align*}
\left.\frac{v_{0}'}{\eta_{0}'} \right|_{-L} &= c_{R}, \qquad
  \left.\frac{v_{0}'}{\eta_{0}'} \right|_{L} = -c_{R},\\
  \lVert \eta_0-\eta^{(0)}(0) \rVert_{C^{1}} + \lVert v_{0} - (\partial_t\eta^{(0)})(0) \rVert_{\infty}
   + \lVert v_{0} - (\partial_t\eta^{(0)})(0) \rVert_{C^{1}([-L + 1/R, L - 1/R])} &< c_{R}^{-3}.
\end{align*}
Take $t_{-}< t_{*}^{(0)} < t_{+}$ with $t_{+}-t_{-}< c_{R}^{-2}$ and $\partial_{x} \eta^{(0)}$
within a factor two of its value at the turn. Shrinking the supports in
Lemma~\ref{lem:tip-perturb} at fixed $R$, we have
\begin{align*}
 \sup_{[0, t_{+}]} \lvert \dot{b} - \dot{b}^{(0)} \rvert
 &\leqslant \frac{\int_{I} \sigma^{\theta} \lvert x \rvert\dd x}{(x, x)_{\sigma^{\theta}}}
 \sup_{[0, t_{+}]} \lVert \partial_{t} \eta - \partial_{t} \eta^{(0)} \rVert_{\infty}
  < \min_{\pm} \lvert \dot{b}^{(0)}(t_{\pm}) \rvert,\\
 \dot{b}(t_{-})&< 0 < \dot{b}(t_{+}), \qquad
 \sup_{[t_{-}, t_{+}] \times \overline{I}} \left\lvert \frac{\partial_{x} \eta}{\partial_{x} \eta^{(0)}} - 1 \right \rvert < \tfrac{1}{2} .
\end{align*}
Here we used only the uniform convergence of $\partial_{t} \eta$ and
$\partial_{x} \eta$, since $\dot{b} = (\partial_{t} \eta, x)_{\sigma^{\theta}}/(x, x)_{\sigma^{\theta}}$.
By Proposition~\ref{prop:graph}, Corollary~\ref{cor:length} and Theorem~\ref{thm:all},
with length $2L$ and $0 < \epsilon < 1/R$ sufficiently small, the same bounds hold
relative to the perturbed Euler flow and the initial pair changes by less than
$c_{R}^{-3}$ in $C^{1}$. Thus $t_{*} \in (t_{-}, t_{+})$ and
\begin{equation*}
 \frac{\dot{b}(0)}{c_{R}} \to - \frac{(V, x)_{\sigma^{\theta}}}{(x, x)_{\sigma^{\theta}}}, \quad
 \frac{(1 - \mathbb{P})v_{0}}{c_{R}} \to - (1 - \mathbb{P})V, \quad
 c_{R} t_{*} \to 1, \qquad (\partial_{x} \eta)(t_{*}, x) \sim c_{R}^{-2 \theta}.
\end{equation*}
Indeed $v_0'/c_R\to-V'$ locally in $I$ since the two changes in
$v_0'$ there are each bounded by $c_R^{-3}$. Divide by $\eta_0'\to V'>0$,
using the prescribed ratio $c_R$ at $-L$ before adding viscosity.
\end{proof}
\subsection{Rapid expansion and the size of the initial data}
\label{sec:fast-euler}
\begin{proposition}\label{prop:fast-euler}
Let $\eta_{0}, V \in C^{\infty}(\overline{I})$ be centered and
$m_{0} = \min_{\overline{I}}\{\eta_{0}', V'\} > 0$. Then, for $c$ sufficiently large,
the Euler equations with initial data $(\eta_{0}, cV)$ have a unique global
smooth solution $\eta^{(0)}$ satisfying, for every $k \geqslant 0$, with
the notation of Section~\ref{sec:tail},
\begin{equation}\label{eq:free-euler-close}
 \left\lVert g - V' - (\eta_{0}' - V')e^{-2\theta s} \right \rVert_{C^{k}}
  + \left\lVert \partial_{t} \partial_{x} \eta^{(0)}/c - V'\right \rVert_{C^{k}} \leqslant C c^{-2},
  \qquad g,\ \partial_{t} \partial_{x} \eta^{(0)}/c \geqslant m_{0}/2.
\end{equation}
For $\beta,\xi$ as in Section~\ref{sec:tail} there exist
$g_\lambda\in C^\infty(\overline I)$ such that
\begin{equation}\label{eq:free-euler-exp}
 \left\lVert \partial_{s}^{j} \left(g - \sum_{\substack{0 \leqslant \lambda < \theta+\beta\\ \lambda\ {\rm even}}}
                  g_{\lambda} e^{-\lambda s} \right) \right \rVert_{C^{k}}
  \leqslant C e^{-(\theta+\beta+2\xi)s}, \qquad j, k \geqslant 0,
\end{equation}
and
\begin{align*}
g_{0} &\geqslant m_{0}/2, \qquad
 \lVert g_{0} - V' \rVert_{C^{k}} + \sum_{\lambda > 0} \lVert g_{\lambda} \rVert_{C^{k}} \leqslant C c^{-2},\\
 \lVert \partial_{s}^{j} g \rVert_{C^{k}} &\leqslant C e^{-\beta s} \quad (j \geqslant 1), \qquad
 \lVert \partial_{s}^{j} g \rVert_{C^{k}} \leqslant C e^{-2\theta s} \quad (j \geqslant 1,\ \theta < 1),\\
 \lVert P_j g \rVert_{C^{k}} &\leqslant C \tfrac{4\theta^2}{c^2} e^{-2s} \quad (j \geqslant 2).
\end{align*}
The threshold depends on $\theta,\sigma,m_0$ and finitely many profile norms.
The constants are uniform in $c$ and may depend on the orders, higher norms and the exponents.
\end{proposition}

\begin{proof}
Let $w = (\eta^{(0)} - \eta_{0} - ctV)/(1+ct)$.
Since $\partial_{t} = c \partial_{s}/(2\theta(1+ct))$, we obtain
$\partial_{t} \eta^{(0)}/c = V + w + \partial_{s} w/(2 \theta)$ and
\begin{equation}\label{eq:euler-fast-system}
 \partial_{s}(\partial_{s} + 2 \theta)w = -\tfrac{4\theta^2}{c^2}e^{-2s} (\sigma\partial_x-\bar Bx)(g^{-\gamma}), \qquad
 g = (\eta_{0}^{\prime} + ctV^{\prime})/(1+ct) + \partial_{x} w, \qquad
 w(0) = (\partial_{s} w)(0) = 0.
\end{equation}
On the local interval of Proposition~\ref{prop:fixed-cutoff}, assume
\begin{equation}\label{eq:fast-euler-bootstrap}
 \lVert w \rVert_{C^{3}} \leqslant \min (1, m_{0}/2), \qquad
 \lVert \partial_{s} \partial_{x} w \rVert_{\infty} \leqslant \theta m_0.
\end{equation}
Then $g - \partial_{x} w = (1 - e^{-2\theta s})V' + e^{-2\theta s} \eta_{0}' \geqslant m_{0}$ and $g \geqslant m_{0}/2$.
Fix an integer $n>\theta+7$. In the energy calculation of
Proposition~\ref{prop:incoming} we take $r=1+ct$ and $\eta_0+ctV$ in place of $P$. Then
\[
 \partial_t^2((1+ct)w)=F(\eta_0+ctV+(1+ct)w),\qquad
 w(0)=(\partial_t w)(0)=0.
\]
In \eqref{eq:incoming-energy} we thus take $(1+ct)w$ in place of $w$,
$c^{-1}\partial_t$ in place of $\partial_r$ and $c^{-2}(1+ct)^{-\gamma-1}$ in place of
$r^{-\gamma-1}$. Since $(\eta_0'+ctV')/(1+ct)$ is bounded in every $C^j$
and $\|\partial_x w\|_{C^1}\leqslant1$, \eqref{eq:incoming-product} gives
\begin{equation}\label{eq:euler-fast-product}
 c^{-2}(1+ct)^{-\gamma}\sum_{j=0}^n\|G_j\|_{L^2(\sigma^{\theta+j}\dd x)}
 \leqslant C c^{-2}(1+ct)^{-\gamma-1}c(1+ct)^{(\gamma+1)/2}\mathscr E_n
 =C c^{-1}(1+ct)^{-(\gamma+1)/2}\mathscr E_n .
\end{equation}
For $0 \leqslant v \leqslant 1$, $(\eta_0'+ctV')/(1+ct)+v\partial_x w \geqslant m_{0}/2$. Hence
\begin{align*}
 \frac{|\partial_t a_j|}{2ca_j}
 &\leqslant\frac{\gamma+1}{cm_0}\big(\big|\partial_t((\eta_0'+ctV')/(1+ct))\big|+|\partial_t\partial_x w|\big)
 \leqslant\frac{\gamma+1}{m_0}\left(\frac{|V'-\eta_0'|}{(1+ct)^2}+\frac{m_0}{2(1+ct)}\right),\\
 \frac{\partial_t a_j}{2c}-\frac{\gamma+1}{2(1+ct)}a_j
 &\leqslant\left(\frac C{(1+ct)^2}+\frac{\gamma+1}{m_0}\frac{m_0}{2(1+ct)}-\frac{\gamma+1}{2(1+ct)}\right)a_j
 \leqslant\frac{C a_j}{(1+ct)^2}
\end{align*}
by \eqref{eq:fast-euler-bootstrap} and $c^{-1}\partial_t=[2\theta(1+ct)]^{-1}\partial_s$. For $j=0$ we integrate in $v$.
Using \eqref{eq:euler-fast-product} and $\lVert c^{-2} F(\eta_0+ctV) \rVert_{C^{n}} \leqslant C c^{-2} (1+ct)^{-\gamma}$
in the identity preceding \eqref{eq:incoming-growth}, we obtain
\begin{align*}
 \frac{1}{c}\frac{\dd\mathscr E_n}{\dd t}
 &\leqslant C\big((1+ct)^{-2}+c^{-1}(1+ct)^{-(\gamma+1)/2}\big)\mathscr E_n+C c^{-2}(1+ct)^{-\gamma},\\
 \lVert c^{-1}\partial_t((1+ct)w)\rVert_{H^n_{\sigma^\theta}}+\lVert w\rVert_{H^n_{\sigma^\theta}}
 &\leqslant C\left(\mathscr E_n(t)+\frac{c}{1+ct}\int_0^t\mathscr E_n(v)\dd v\right)\leqslant C c^{-2}
\end{align*}
by Gronwall's inequality, since $\gamma>1$ and $c \geqslant 1$. From $\partial_{s} w = 2 \theta(c^{-1}\partial_t((1+ct)w) - w)$
and the embedding in Appendix~\ref{sec:fixed-cutoff} we get $\lVert w \rVert_{C^{3}} + \lVert \partial_{s} w \rVert_{C^{3}} \leqslant C c^{-2}$.
Take $c$ so large that $C c^{-2}(1 + 1/(2 \theta)) \leqslant \tfrac{1}{2} \min (1, m_{0}/2, \theta m_0)$.
Both bounds in \eqref{eq:fast-euler-bootstrap} improve by half and $\partial_{t} \partial_{x} \eta^{(0)}/c = V' + \partial_{x} w + \partial_{s} \partial_{x} w/(2 \theta) \geqslant m_{0}/2$.
By $\partial_{t}^{2} \partial_{x} \eta^{(0)} = (1+ct)^{-\gamma} \mathcal K(g^{-\gamma})$ and
\eqref{eq:fixed-cutoff-criterion} the solution is global. Taking $n$ arbitrarily
large gives \eqref{eq:free-euler-close}. Differentiating \eqref{eq:euler-fast-system}
in $x$ and using $\partial_{s}(\partial_{s} + 2 \theta)(g - \partial_{x} w) = 0$ gives
\begin{equation}\label{eq:euler-fast-g}
 \partial_{s}(\partial_{s} + 2 \theta)g = \tfrac{4\theta^2}{c^2} e^{-2s} \mathcal K(g^{-\gamma}).
\end{equation}
The proof of \eqref{eq:g-exp} now applies uniformly since $c\geqslant2\theta$,
$g, g^{-1}$ and $(\partial_{s} g)(0)$ are bounded in each $C^{k}$ norm.
It gives \eqref{eq:free-euler-exp}, $g_{\lambda} = O(c^{-2})$ for $\lambda > 0$ and the asserted
derivative bounds, using $P_{j} g = \tfrac{4\theta^2}{c^2}e^{-2s} \mathcal K P_{j - 2}(g^{-\gamma})$ for
$j \geqslant 2$. Letting $s \to \infty$ in \eqref{eq:free-euler-close} gives
$\lVert g_{0} - V'\rVert_{C^{k}} \leqslant C c^{-2}$.
\end{proof}
Since $v_0$ and $\eta_0$ are centered, the minimizing constant in either
affine velocity is zero. Thus the kinetic energies left after subtracting
the best affine velocities in the mass and physical coordinates are, respectively,
\begin{equation*}
 \tfrac{1}{2} \lVert (1 - \mathbb{P})v_{0} \rVert_{L^{2}(\sigma^{\theta} \dd x)}^{2}, \qquad
 \tfrac{1}{2} \inf_{a\in\mathbb R} \lVert v_{0} - a \eta_{0} \rVert_{L^{2}(\sigma^{\theta} \dd x)}^{2}
  = \tfrac{1}{2} \left(\lVert v_{0} \rVert_{L^{2}(\sigma^{\theta} \dd x)}^{2} -
           \frac{(v_{0}, \eta_{0})_{\sigma^{\theta}}^{2}}{\lVert \eta_{0} \rVert_{L^{2}(\sigma^{\theta} \dd x)}^{2}} \right).
\end{equation*}
\begin{corollary}\label{cor:physical}
For the family in the proof of Theorem~\ref{thm:main-incoming},
$\lVert v_{0} + c_{R} \eta_{0} \rVert_{\infty} \to 0$ and, uniformly on $\overline{I}$,
\begin{equation*}
 \begin{cases}
 c_{R}(v_{0} + c_{R} \eta_{0})\ \longrightarrow
             - (F(V) - \bar{B} V)/(2-\gamma), &1 < \gamma < 2,\\[2pt]
 \dfrac{c_{R}}{\log R}(v_{0} + c_{R} \eta_{0})\ \longrightarrow
             - (F(V) - \bar{B} V), & \gamma=2.
 \end{cases}
\end{equation*}
If $\gamma > 3$, one can also choose the data in Theorem~\ref{thm:main-incoming}
so that $\inf_{a} \lVert v_{0} - a \eta_{0} \rVert_{L^{2}(\sigma^{\theta} \dd x)} \to \infty$. For every $\gamma > 1$,
the same divergence is possible with $\dot{b}(0) > 0$, both signs of the velocity
gradient and fixed mass and initial length. The viscosity may depend on the reference flow.
\end{corollary}

\begin{proof}
Take the data \eqref{eq:incoming-data}. For $\gamma>2$, $N_\theta = 0$ and hence $v_{0} = -c_{R} \eta_{0}$ before perturbation.
For $\gamma\leqslant2$, using $A^{\prime}(r), A(r)/r \to \sqrt{2\theta\bar B}$ in
\eqref{eq:incoming-iteration}, we have
\begin{align*}
  - A(R)^{\gamma-1} A'(R)(P_{[1]}' - P_{[0]}')(R)
 &= -\frac{A(R)^{\gamma-1} A'(R)}{R - 1}(F(V) - \bar{B} V) \int_{1}^{R} (r - 1)A^{-\gamma} \dd r,\\
 \int_{1}^{R} (r - 1)A^{-\gamma} \dd r
 &= ((2\theta\bar B)^{-\gamma/2} + o(1))
 \begin{cases} R^{2-\gamma}/(2-\gamma), &\gamma<2,\\ \log R, &\gamma=2.\end{cases}
\end{align*}
Note that $N_\theta = 1$ if $\gamma=2$. For $2 \leqslant j \leqslant N_\theta$, substituting
\eqref{eq:incoming-iter-bound} into the formula
$(\mathcal{T}_{R} f)'(R) = (R - 1)^{-1} \int_{1}^{R} (r - 1)f \dd r$, we have
\begin{equation*}
 A(R)^{\gamma-1} A'(R) \lVert (P_{[j]}' - P_{[j - 1]}')(R) \rVert_{\infty}
  \leqslant CR^{\gamma-2} \int_{1}^{R} r^{1-\gamma - (j - 1) \lambda} \dd r = o(1).
\end{equation*}
Since the two changes of the data in the proof of Theorem~\ref{thm:main-incoming}
are bounded by $c_{R}^{-3}$ in the uniform norm, the resulting change of
$c_{R}(v_{0} + c_{R} \eta_{0})$ is $O(c_{R}(1 + c_{R})c_{R}^{-3}) = o(1)$.

For $\gamma>3$ take $\eta_0=V$ and choose
$R A(R)^{(1-\gamma)/2}(v_0+c_R V)\notin\mathbb R V$ independent of $R$, smooth, centered and small in $C^{n+2}$.
Then $v_0/c_R\to -V$ in $C^1$. As before, use $(0)$ for the unperturbed data.
The minimizing slope $(v_{0}, \eta_{0})_{\sigma^{\theta}}/(\eta_{0}, \eta_{0})_{\sigma^{\theta}}$
is $O(c_{R})$ both before and after the perturbations. Using each slope
as a trial value for the other pair gives
\begin{align*}
\inf_{a} \lVert v_{0} - a \eta_{0} \rVert_{L^{2}(\sigma^{\theta} \dd x)}
 &= \frac{A(R)^{(\gamma-1)/2}}{R} \inf_{a} \lVert R A(R)^{(1-\gamma)/2}((\partial_t\eta^{(0)})(0)+c_R V) - a V \rVert_{L^{2}(\sigma^{\theta} \dd x)}\\
 &\qquad +O(c_R^{-2}) \longrightarrow \infty.
\end{align*}
For expansion use $(x, cV)$ in Proposition~\ref{prop:fast-euler}, with $V$
smooth, centered, $V' > 0$ and $V \notin \mathbb{R} x$. Then
$(V, x)_{\sigma^{\theta}} = \bar{B}^{-1}(V', 1)_{\sigma^{\theta + 1}} > 0$.
Prescribe endpoint gradients $ - c, c$ by Lemma~\ref{lem:tip-perturb} and use
Corollary~\ref{cor:length} and Theorem~\ref{thm:all} with $\epsilon$ small
enough to preserve both signs and $\dot{b}(0) > 0$. With the total change
less than $c^{-3}$ in $C^{1} \times C^{0}$, the same comparison of slopes yields
\begin{align*}
 \inf_{a} \lVert v_{0} - a \eta_{0} \rVert_{L^{2}(\sigma^{\theta} \dd x)}
 &= c \inf_{a} \lVert V - a x \rVert_{L^{2}(\sigma^{\theta} \dd x)} + O(c^{-2}) \longrightarrow \infty.
\end{align*}
\end{proof}

To prescribe $\epsilon>0$ we rescale a solution with viscosity coefficient
$\widehat\epsilon>0$. For $P,L_1>0$ take
\[
 (x,y,t)\longmapsto (L_1x,L_1y,L_1P^{(1-\gamma)/2}t).
\]
Then at corresponding points,
\begin{align*}
 (\eta,u,\rho,\mathcal M)&\longmapsto (L_1\eta,P^{(\gamma-1)/2}u,P\rho,PL_1\mathcal M),\\
 (\sigma,\bar B)&\longmapsto (P^{\gamma-1}\sigma,P^{\gamma-1}\bar B/L_1^2),\\
 \sigma\partial_x&\longmapsto \frac{P^{\gamma-1}}{L_1}\sigma\partial_x,\qquad
 \mathcal K=\partial_x(\bar Bx-\sigma\partial_x)
 \longmapsto \frac{P^{\gamma-1}}{L_1^2}\mathcal K,\\
 (\partial_t^j\partial_x\eta)(0)&\longmapsto (P^{(\gamma-1)/2}/L_1)^j(\partial_t^j\partial_x\eta)(0),\qquad
 \nu_j\longmapsto(P^{(\gamma-1)/2}/L_1)^2\nu_j,\\
 \partial_y u&\longmapsto (P^{(\gamma-1)/2}/L_1)\partial_y u,\\
 \widehat\epsilon\rho^\alpha\partial_y u&\longmapsto
 \epsilon P^\alpha\rho^\alpha(P^{(\gamma-1)/2}/L_1)\partial_y u
 =P^\gamma\widehat\epsilon\rho^\alpha\partial_y u,\qquad
 \widehat\epsilon=\epsilon P^{\alpha-(\gamma+1)/2}/L_1.
\end{align*}
The same change of time in $b$ and $a_\gamma$ gives the corresponding
limits. The formula for $(\partial_t^j\partial_x\eta)(0)$ gives
compatibility and the inverse change of variables gives uniqueness and continuous dependence.

To keep the total mass fixed, we choose $L_{1} = P^{-1}$, so that in the original mass labels with weight $\sigma$ the new map is $L_1\eta(tP^{(\gamma-1)/2}/L_1,x)$; for each pair and speed from Proposition~\ref{prop:fast-euler}, we then get $\widehat{\epsilon} = \epsilon P^{\alpha-(\gamma-1)/2} \to 0$ as $P \to 0$. When the total mass is not fixed, we add to the rest affine state a small smooth centered velocity whose derivative changes sign; then \eqref{eq:graph-direct} and Proposition~\ref{prop:graph} keep both signs on fixed interior intervals for small $\widehat\epsilon>0$, and hence
\begin{equation*}
 P \to \infty, \quad L_{1} = (\epsilon/\widehat{\epsilon})P^{\alpha - (\gamma + 1)/2}
  \quad \Longrightarrow \quad
 P\|\rho\|_\infty,\ P^{(\gamma-1)/2}\|u\|_\infty\to\infty,\quad
 P^{(\gamma-1)/2}/L_{1} = (\widehat{\epsilon}/\epsilon)P^{\gamma - \alpha} \to 0.
\end{equation*}
Hence the rescaled velocity gradient tends to zero. This rescaling does not give unbounded compression at fixed mass and viscosity.
\subsection{Large initial contractions by joining two Euler flows}
\label{sec:splice}
For $\rho>0$, with $c=\sqrt{p'(\rho)}$, we write
\[
 R_\pm=u\pm 2\theta c,\qquad
 u\pm c=\tfrac{\gamma+1}{4}R_\pm+\tfrac{3-\gamma}{4}R_\mp .
\]
It follows from the Euler equations that
\begin{align*}
 (\partial_t+u\partial_y)u&=-\gamma\rho^{\gamma-2}\partial_y\rho=-2\theta c\partial_y c,\qquad
 2\theta(\partial_t+u\partial_y)c=-c\partial_y u,\\
 (\partial_t+(u\pm c)\partial_y)R_\pm
 &=-c(2\theta\partial_y c\pm\partial_y u)\pm c\partial_y(u\pm2\theta c)=0.
\end{align*}
Translations and changes of inertial frame preserve \eqref{eq:ref}.

\begin{proposition}\label{prop:splice}
Let $u_{0}, \rho_{0}^{\gamma-1} \in C^{\infty}([x_{-}(0), x_{+}(0)])$ with $\rho_{0}^{\gamma-1}$ positive in the interior and vanishing to first order
at both ends. Assume that for some $x_{-}(0) < y_{l} < y_{r} < x_{+}(0)$,
\begin{enumerate}
\item on $[x_{-}(0), y_{l}]$ and $[y_{r}, x_{+}(0)]$, $(u_{0}, \rho_{0})$ agrees respectively with the initial data near
the ends of two smooth Euler flows satisfying \eqref{eq:ref}, possibly
of different masses,
\item at $t = 0$,
\begin{equation*}
 \partial_{y} R_{+} > 0 \quad \text{on }(x_{-}(0), y_{r}], \qquad
 \partial_{y} R_{-} > 0 \quad \text{on }[y_{l}, x_{+}(0)).
\end{equation*}
\end{enumerate}
Then the Euler flow exists for all $t\geqslant0$ and satisfies
\eqref{eq:ref} after centering and matching the mass where the constants
may depend on the data and, apart from the constraints imposed by the initial interval, we do not need additional upper bound on $y_r - y_l$.
\end{proposition}

\begin{proof}
\underline{\textbf{Step 1.}} Let $d$ be the inward distance from either end. For $\rho_0$ as well
as for the reference density $\sigma^\theta$, the ratio
$\rho_0^{\gamma-1}/d$ extends to a smooth positive function at $d=0$.
Since $(\gamma-1)\theta=1$,
\[
 \left(\int_0^d\rho_0(z)\dd z\right)^{1/(\theta+1)}
 =d\left\{\int_0^1 s^\theta
       \left(\frac{\rho_0^{\gamma-1}(sd)}{sd}\right)^\theta\dd s
   \right\}^{1/(\theta+1)} .
\]
The derivative at $0$ is positive for either density. Equating the
two masses thus gives a smooth initial map with positive derivative
also at the ends. We apply Proposition~\ref{prop:fixed-cutoff} with
$\epsilon=0$.

Denote by $m$ the mass from the left, and by $m_{l}(t), m_{r}(t)$ the labels
of the $ - $ and $ + $ characteristics from $y_{l}, y_{r}$ in the respective end motions,
identifying particles on the right by the mass to their right. An Eulerian
quantity evaluated at $m_l$ or $m_r$ is taken at the particle of that mass
label, with $\partial_y$ denoting differentiation before evaluation.
Since $\partial_t m=-\rho u$ and $\partial_y m=\rho$, we have
\begin{gather}
 \dot{m}_{l} = -\sqrt{\gamma}\,\rho^{(\gamma+1)/2}(t, m_{l}), \qquad
 \dot{m}_{r} = \sqrt{\gamma}\,\rho^{(\gamma+1)/2}(t, m_{r}), \notag\\
 (\partial_{t} + (u\pm c) \partial_{y}) \partial_{y} R_{\pm}
  = -(\partial_{y} (u\pm c)) \partial_{y} R_{\pm},\label{eq:splice-derivatives}\\
 (\partial_{y} R_{-})(t, m_{l}(t)) = (\partial_{y} R_{-})(0, m_{l}(0))
 \exp \left(-\int_{0}^{t}(\partial_{y} (u-c))(s, m_{l}(s)) \dd s \right) > 0 , \notag\\
 (\partial_{y} R_{+})(t, m_{r}(t)) = (\partial_{y} R_{+})(0, m_{r}(0))
 \exp \left(-\int_{0}^{t}(\partial_{y} (u+c))(s, m_{r}(s)) \dd s \right) > 0 .\notag
\end{gather}
Neither curve
can reach its end in finite time, since
$\partial_{y} R_{\pm} = \partial_{y} u \pm \theta\partial_y(c^2)/c \to - \infty$ at $x_{\pm}(t)$.

In each given motion, for fixed $j$ and $0 < \beta < \min (1,(\gamma-1)/2)$,
\begin{align*}
 \lVert \partial_{t} \eta - v_{\infty} \rVert_{C^{j}}
 &\leqslant \int_{t}^{\infty} \lVert (\sigma\partial_x-\bar Bx)((\partial_{x} \eta)^{-\gamma}) \rVert_{C^{j}} \dd r
  \leqslant C \int_{t}^{\infty}(1 + r)^{-\gamma} \dd r \leqslant C'(1 + t)^{1-\gamma},\\
 \lVert \partial_{x} \eta/(1 + t) - v_{\infty}' \rVert_{C^{j}}
 &\leqslant \frac{C}{1 + t} \Big(1 + \int_{0}^{t}(1 + r)^{1-\gamma} \dd r \Big)
  \leqslant C'(1 + t)^{-\beta},
\end{align*}
where $v_{\infty}' > 0$ by \eqref{eq:ref}.
By the physical vacuum condition and the above estimates,
\begin{equation*}
  \pm \frac d{dt} u(t, x_{\pm}(t)) = \mp \theta\partial_y(c^2)(t, x_{\pm}(t)) > 0, \qquad
 R_{\pm}(t, \eta(t, x)) = v_{\infty}(x) + O((1 + t)^{(1-\gamma)/2}).
\end{equation*}
Next, we trace the minus characteristic starting from $y<y_l$ and the plus characteristic starting from $y'>y_r$ near the cuts, either until they reach the endpoints where $c=0$ or all the way to infinity if no contact occurs. We then obtain
\begin{align*}
 v_{\infty}(-L)&\leqslant R_{-}(0, y) < R_{-}(0, y_{l}) = R_{-}(t, m_{l}(t)),\\
 R_{+}(t, m_{r}(t))&= R_{+}(0, y_{r}) < R_{+}(0, y') \leqslant v_{\infty}(L),\\
 \inf_{t \geqslant 0} m_{l}(t)&> 0, \qquad \inf_{t \geqslant 0}(\mathcal{M} - m_{r}(t)) > 0 .
\end{align*}
Here, using (ii) and \eqref{eq:splice-derivatives}, the first two lines show that $R_-(t,m_l(t))$ and $R_+(t,m_r(t))$ remain strictly separated from $v_\infty(-L)$ and $v_\infty(L)$, respectively; by the uniform convergence of $R_\pm$, it follows that neither cut can approach its endpoint as $t\to\infty$, which gives the third line.

\par\underline{\textbf{Step 2.}} In the mass coordinate $m$ with $\tau=1/\rho$, the Euler system is written as $\partial_t\tau=\partial_m u$ and $\partial_t u=-\partial_m(\tau^{-\gamma})$. On each side, we denote the given motion by a tilde and introduce
\[
 z=\tau-\widetilde\tau,\quad w=u-\widetilde u,\quad
 a=\gamma\int_0^1(\widetilde\tau+sz)^{-\gamma-1}\dd s,\quad
 \mathcal E(t,m)=\tfrac12(w^2+az^2).
\]
Then $\partial_t z=\partial_m w$ and $\partial_t w=\partial_m(\widetilde\tau^{-\gamma}-\tau^{-\gamma})=\partial_m(az)$, so if we multiply the first equation by $az$, multiply the second equation by $w$, and add the two results together, we get
\[
 \partial_t \mathcal E=az\partial_m w+w\partial_m(az)+\tfrac12(\partial_t a)z^2
 =\partial_m(azw)+\tfrac12(\partial_t a)z^2 .
\]
Starting from the cuts, draw curves of speeds $-\sqrt a,\sqrt a$.
While they remain interior, integration over the two exterior intervals
$\Omega(t)$ gives at the left and right cuts, respectively,
\[
 \pm azw-\sqrt{a}\,\mathcal E
 =-\tfrac12\sqrt{a}(w\mp\sqrt{a}z)^2\leqslant0 .
\]
On the other hand, near $m=0$ we have $\tau,\widetilde\tau\sim m^{-1/\gamma}$,
$\lvert\partial_t\tau\rvert/\tau=\lvert\partial_y u\rvert\leqslant C$
and the same estimate for $\widetilde\tau$. Consequently,
\begin{align*}
 \lvert \partial_{t} a \rvert&\leqslant C \int_{0}^{1}(\widetilde{\tau} + sz)^{-\gamma - 1} \dd s
  \leqslant C'a,\\
 a z^{2}&\leqslant Cm^{1 + 1/\gamma} m^{-2/\gamma} = Cm^{1 - 1/\gamma}, \qquad
 a zw = (\widetilde\tau^{-\gamma}-\tau^{-\gamma})w = O(m),\\
 \frac d{dt} \int_{\Omega(t)} \mathcal E \dd m
 &\leqslant \tfrac{1}{2} \int_{\Omega(t)}(\partial_{t} a)z^{2} \dd m
  \leqslant C \int_{\Omega(t)} \mathcal E \dd m,\\
 0 \leqslant \int_{\Omega(t)} \mathcal E \dd m&\leqslant \exp(Ct) \int_{\Omega(0)} \mathcal E \dd m = 0,
\end{align*}
where in estimating the terms near the right end point we have replaced
$m$ by $\mathcal{M}-m$. In particular, the flux $azw$ vanishes at both
vacuum boundaries.
Thus $(\tau, u) = (\widetilde{\tau}, \widetilde{u})$ and $a = \gamma\widetilde\tau^{-\gamma-1}$ at the
cuts. By uniqueness for the two equations preceding \eqref{eq:splice-derivatives} these curves coincide with
$m_{l}, m_{r}$ and remain interior. Integrating at fixed mass gives equal positions since
$\Omega(t) \subset \Omega(s)$ for $s \leqslant t$.

Tracing the plus and minus characteristics back to $t = 0$ or to
neighborhoods of the left and right endpoints, respectively, we have by
nonintersection, the initial signs and \eqref{eq:splice-derivatives},
\begin{align*}
\partial_{y} R_{+} &\longrightarrow + \infty \quad (y \to x_{-}(t)), \qquad
 \partial_{y} R_{-} \longrightarrow + \infty \quad (y \uparrow x_{+}(t)),\\
 \partial_{y} R_{\pm} &> 0 \qquad \text{at the cuts and on }m_{l} \leqslant m \leqslant m_{r}.
\end{align*}
\par\underline{\textbf{Step 3.}} To estimate the solution between the two cuts, put
\[
 s=\log(1+t),\qquad Y=\frac{y}{1+t},\qquad \partial_Y=(1+t)\partial_y .
\]
At either cut $m=m_l,m_r$ the estimates for the given exterior motions
yield, in every interior $C^j$ norm,
\begin{align*}
\partial_Y &= \bigl(\partial_{x} \eta/(1 + t) \bigr)^{-1} \partial_{x}, \qquad
 \partial_Y u = \frac{\partial_{t} \partial_{x} \eta}{\partial_{x} \eta/(1 + t)} = 1 + O(e^{-\beta s}), \qquad
 c=O(e^{-(\gamma-1)s/2}),\\
 \partial_Y R_{\pm} - 1 &= O(e^{-\beta s}), \qquad
 \partial_Y^{j} R_{\pm} = O_{j}(e^{-\beta s}) \qquad (j \geqslant 2).
\end{align*}
Along the two families of characteristics, respectively,
\[
 \frac{d}{ds}=\partial_s+(u\pm c-Y)\partial_Y,\qquad
 \frac{d}{ds}R_\pm=0.
\]
Differentiating with respect to $Y$, we get
\begin{equation}\label{eq:splice-logistic}
 \frac{d}{ds} \partial_Y R_{\pm} = (1 - \partial_Y (u\pm c)) \partial_Y R_{\pm},
  \qquad
 \partial_Y (u\pm c) = \tfrac{\gamma+1}{4} \partial_Y R_{\pm} + \tfrac{3-\gamma}{4} \partial_Y R_{\mp}.
\end{equation}
Take $B > 2$ above all initial and incoming values. At first contact
$\partial_Y R_{\pm} = B$ we would have by \eqref{eq:splice-logistic},
\begin{equation*}
 0 \leqslant \frac d{ds} \partial_Y R_{\pm}
  = B \left(1 - \tfrac{\gamma+1}{4} B - \tfrac{3-\gamma}{4} \partial_Y R_{\mp} \right)
  \leqslant B \big(1 - B \min (1, (\gamma+1)/4) \big) < 0,
\end{equation*}
since $0 < \partial_Y R_{\mp} \leqslant B$. Hence $0 < \partial_Y R_{\pm} < B$ and
$\lvert \dd \log (\partial_Y R_{\pm})/\dd s \rvert \leqslant C_{B}$.
For $j\geqslant2$, differentiating $j$ times gives
\begin{equation}\label{eq:splice-high}
\begin{aligned}
 \frac{d}{ds}\partial_Y^j R_\pm
   &=j(1-\partial_Y(u\pm c))\partial_Y^j R_\pm
          -(\partial_Y R_\pm)\partial_Y^j(u\pm c)\\
   &\quad-\sum_{i=2}^{j-1}\binom{j}{i}(\partial_Y^i(u\pm c))
                                      \partial_Y^{j+1-i}R_\pm .
\end{aligned}
\end{equation}
Integrating \eqref{eq:splice-high} and using the linearity of $u\pm c$
in $R_{+}, R_{-}$, we get by induction on $j$, for $s \leqslant S < \infty$,
\begin{equation*}
 \max_{\pm} \lVert \partial_Y^{j} R_{\pm}(s) \rVert_{\infty}
  \leqslant C_{j, S} \Big(1 + \int_{0}^{s} \max_{\pm} \lVert \partial_Y^{j} R_{\pm}(v) \rVert_{\infty} \dd v \Big)
  \leqslant C'_{j, S}.
\end{equation*}
For each particle let $t_{0} = 0$ or its time of entry. For $t_{0} \leqslant t \leqslant T < \infty$,
evaluating $u,c$ at the particle, we have
\begin{align*}
 \partial_{x} \eta(t, x)
 &= \partial_{x} \eta(t_{0}, x) \exp \left(\int_{t_{0}}^{t} \partial_{y} u \dd r \right) \sim_{T} 1,\\
 \frac{\partial_{x}^{2} \eta}{\partial_{x} \eta}(t, x)
 &= \frac{\partial_{x}^{2} \eta}{\partial_{x} \eta}(t_{0}, x)
  + \int_{t_{0}}^{t}(\partial_{y}^{2} u) \partial_{x} \eta \dd r = O_{T}(1),\\
 \partial_{t} \partial_{x} \eta&= (\partial_{y} u) \partial_{x} \eta, \qquad
 \partial_{t} \partial_{x}^{2} \eta = (\partial_{y} u) \partial_{x}^{2} \eta + (\partial_{y}^{2} u)(\partial_{x} \eta)^{2} = O_{T}(1),\\
 \partial_t^2\partial_x\eta&=-2\theta(\partial_x\eta)((\partial_y c)^2+c\partial_y^2 c)=O_T(1).
\end{align*}
This proves \eqref{eq:fixed-cutoff-criterion}, since $R_{\pm}$ are bounded by
their initial and incoming values and the exterior estimates hold at entry.

\underline{\textbf{Step 4.}} For $1<\gamma<3$ take the initial time so late that all subsequent incoming values are
below $2$. Integrating \eqref{eq:splice-logistic} along either characteristic gives
\begin{align*}
 \left(\frac{d}{ds} + 1 \right)(\partial_Y R_{\pm})^{-1}
 &= \frac{\gamma+1}{4} + \frac{3-\gamma}{4} \frac{\partial_Y R_{\mp}}{\partial_Y R_{\pm}}
  \geqslant \frac{\gamma+1}{4},\\
 \partial_Y R_{\pm}&\leqslant
 \big[B^{-1} e^{-v} + \tfrac{\gamma+1}{4}(1 - e^{-v}) \big]^{-1}
  \longrightarrow \frac4{\gamma+1} < 2
\end{align*}
as the elapsed time $v \to \infty$. For later entries take $B = 2$ in this bound to
obtain at most $2$. For all $\gamma>1$ increase $B$ so that $B^{-1}< \min (1, 2(\gamma-1)/(\gamma+1))$ and $B^{-1}$ is below the earlier
and incoming minima. By \eqref{eq:splice-logistic}, at first contact $\partial_Y R_{\pm} = B^{-1}$,
\begin{equation*}
 \partial_Y (u\pm c) \leqslant
 \begin{cases} B^{-1}, &\gamma\geqslant3,\\
 (\gamma+1)/(4B)+(3-\gamma)/2, &1<\gamma<3 \end{cases}
  < 1, \qquad
 \frac{d}{ds} \partial_Y R_{\pm} = (1 - \partial_Y (u\pm c))B^{-1} > 0,
\end{equation*}
a contradiction.

Decrease $\beta$ so that $0<\beta<\min(B^{-1},1/3)\min(1,(\gamma-1)/2)$.
We compare $|\partial_Y R_\pm-1|$ with $Ce^{-\beta s}$ and then
$|\partial_Y^jR_\pm|$ with $C_j e^{-\beta s}$ for $j\geqslant2$.
At first contact for either sign, \eqref{eq:splice-logistic} and \eqref{eq:splice-high} give, by induction for the two factors in each intermediate term,
\begin{align*}
\frac{d}{ds}(\partial_Y R_{\pm} - 1)
 &= -\partial_Y R_{\pm} \Bigl(\tfrac{\gamma+1}{4}(\partial_Y R_{\pm} - 1) + \tfrac{3-\gamma}{4}(\partial_Y R_{\mp} - 1) \Bigr),\\
 \frac{d}{ds} \lvert \partial_Y R_{\pm} - 1 \rvert
 &\leqslant - B^{-1} \bigl(\tfrac{\gamma+1}{4} - \tfrac{|3-\gamma|}{4} \bigr)C e^{-\beta s}
  = -B^{-1} \min (1,(\gamma-1)/2)C e^{-\beta s} < -\beta C e^{-\beta s},\\
 (\partial_Y^{i} (u\pm c)) \partial_Y^{j + 1 - i} R_{\pm} &= O_{j}(e^{-2 \beta s}) \qquad (2 \leqslant i \leqslant j - 1),\\
 \frac{d}{ds} \lvert \partial_Y^{j} R_{\pm} \rvert
 &\leqslant \bigl[j(1 - \partial_Y (u\pm c)) - \min (1,(\gamma-1)/2) \partial_Y R_{\pm} \bigr]C_{j} e^{-\beta s}
  + O_{j}(e^{-2 \beta s}).
\end{align*}
For large $s$ the bracket is at most $ - \min (1,(\gamma-1)/2)/2$ by the first comparison.
Taking $C_{j}$ large to cover the earlier and incoming values and to make the last member less than $ - \beta C_{j} e^{-\beta s}$, we get
\begin{equation*}
 \lvert \partial_Y R_{\pm} - 1 \rvert + \sum_{i = 2}^{j} \lvert \partial_Y^{i} R_{\pm} \rvert \leqslant C_{j} e^{-\beta s}.
\end{equation*}

Along a particle we have $\partial_{x} = (\partial_{x} \eta/(1 + t)) \partial_Y $. Hence
\begin{align*}
\partial_{s} \log \frac{\partial_{x} \eta}{1 + t} &= \partial_Y u - 1 = \tfrac{1}{2}(\partial_Y R_{+}+\partial_Y R_{-}) - 1 = O(e^{-\beta s}), \qquad
 \frac{\partial_{x} \eta}{1 + t} \sim 1,\\
 \partial_{x}^{i}(\partial_Y^{j} R_{\pm})
 &= \sum_{r = 0}^{i - 1} \tbinom{i - 1}{r} \frac{\partial_{x}^{r + 1} \eta}{1 + t}
 \partial_{x}^{i - 1 - r}(\partial_Y^{j + 1} R_{\pm}) = O_{i, j}(e^{-\beta s}) \qquad (i, j \geqslant 1),\\
 \partial_{s}(\partial_{x}^{i} \log (\partial_{x} \eta))
 &= \tfrac{1}{2} \partial_{x}^{i}(\partial_Y R_{+} + \partial_Y R_{-}) = O_{i}(e^{-\beta s}) \qquad (i \geqslant 1),\\
 \frac{\partial_{x}^{i + 1} \eta}{1 + t}
 &= \sum_{r = 0}^{i - 1} \tbinom{i - 1}{r} \frac{\partial_{x}^{r + 1} \eta}{1 + t} \partial_{x}^{i - r} \log (\partial_{x} \eta) = O_{i}(1) \qquad (i \geqslant 1).
\end{align*}
The second line involves at most $i - 1$ derivatives of $\partial_{x} \eta/(1 + t)$. Integrate
the third at fixed $x$ from zero or entry. Since $\int_0^\infty e^{-\beta s}\dd s=1/\beta$, the exterior estimates
at the time of entry give the last bound, without having to differentiate
the time of entry. This proves \eqref{eq:ref} by induction.
\end{proof}
\begin{theorem}\label{thm:splice-large}
Let $\alpha>\gamma>1$. Fix the total mass $\mathcal{M}>0$,
the corresponding profile $\sigma$ and the initial length $\lvert I(0)\rvert>0$.
Then, for each sufficiently small $b_0>0$ and all sufficiently large
integers $n$, there exist smooth Euler flows satisfying \eqref{eq:ref}
and corresponding families of compatible data for all sufficiently small
positive viscosities, where the upper bound for the viscosity may depend on $n$. They have the
prescribed mass, length, $b(0) = b_{0}$ and, uniformly in $n$ and these viscosities,
\begin{align}
  - \dot{b}(0) &\sim n^{(\gamma-1)/2}, \qquad (\partial_{x} \eta)(0, - L) \sim n^{-1}, \qquad c/n \leqslant (\partial_{x} \eta)(0, x) \leqslant C,
 \label{eq:splice-size}\\
 \lVert (1 - \mathbb{P})v_{0} \rVert_{L^{2}(\sigma^{\theta} \dd x)} &\sim \inf_{a\in\mathbb R} \lVert v_{0} - a \eta_{0} \rVert_{L^{2}(\sigma^{\theta} \dd x)}
  \sim n^{(\gamma-1)/2},\label{eq:splice-affine}\\
 t_{*} &\sim n^{-(\gamma+1)/2}, \qquad b(0) - b(t_{*}) \sim n^{-1}.\label{eq:splice-turn}
\end{align}
Here $t_{*}$ is the unique zero of $\dot{b}$, and
\begin{align*}
 \frac{d}{dt} \lvert I(t) \rvert\Big|_{t = 0} &> 0, \qquad
 \dot{b}(0) < 0, \qquad
 \max \rho_{0}
  \sim n,\\
 \partial_{y} u_{0} &\leqslant - c n^{(\gamma+1)/2} \quad \text{and} \quad
 \partial_{y} u_{0} \geqslant c n^{(\gamma-1)/2} \qquad \text{on respective intervals of mass } \geqslant c.
\end{align*}
For each fixed reference solution the conclusions of
Theorem~\ref{thm:all} on the phase and the inviscid limit also hold.
\end{theorem}

\begin{proof}
\underline{\textbf{Step 1.}} To construct the left motion, we choose $f(w)=-2(\theta+1)c_1w^2$ in \eqref{eq:shift}, which gives $\Lambda\leqslant2\gamma c_1<1$ once $c_1>0$ is small enough, and we write $\xi$ for the affine label. Evaluating at the initial time $T=c_1(\omega-1)$ with $\omega>0$ small and using the facts that $\langle s\rangle=0$, $\langle s^2\rangle=1/(2\theta+2)$, and $z^2=1-(A')^2$, we obtain
\[
 t=c_1\left\{\omega-\xi^2+(A')^2\left((2\theta+3)\xi^2-1\right)\right\}.
\]
Since $\partial_tT=1+O(c_1)$, differentiating the above relation twice with respect to $\xi$ gives $\|t\|_{C^2}\leqslant Cc_1$, and it then follows from $A'=t/(2\theta)+O(t^2)$ that in $C^2$,
\begin{align}
 t &= c_{1}(\omega - \xi^{2}) + O(c_{1}^{2}), &
 u = A' \xi &= \tfrac{c_1}{2\theta}(\omega \xi - \xi^{3}) + O(c_{1}^{2}).
 \label{eq:splice-cubic}
\end{align}
Denote position relative to the particle at $\xi = 0$ by $y_{c}$, the fields by
$u_c,\rho_c$ and the mass left of $y_{c}(\xi)$ by $m_{c}(\xi)$. At fixed
new time, \eqref{eq:shift-mass} and the transport equation for $R_{+}$ give
\begin{align*}
 \dd m_{c} &= (1 + O(c_{1})) \big((1-\xi^2)/(4\gamma\theta^2) \big)^{\theta} \dd \xi, \quad
 y_{c} = \xi + O(c_{1}) \quad \text{in }C^{1},\\
 \partial_{t} R_{+} &= -(\sqrt{p^{\prime}(\rho_c)}/A) \partial_{\xi} R_{+}, \qquad
 \frac{\dd R_{+}}{\dd \xi} \Big|_{T} = (A' - z \xi/\sqrt{1-\xi^2})F_{+}/(\partial_{t} T).
\end{align*}
If $t < 0$, subtracting the prescribed time from $T(0, \xi) = -c_{1} (1-\xi^2)$ yields
\begin{align*}
0 < T(0, \xi) - T(t, \xi) &= c_{1}(\xi^{2} - \omega) \leqslant c_{1} \xi^{2}, \qquad
 \lvert t \rvert \leqslant C c_{1} \xi^{2},\\
 A'\sqrt{1-\xi^2} - z \xi &\geqslant z \lvert \xi \rvert - C c_{1} \xi^{2} > 0 \qquad (-1 < \xi < 0).
\end{align*}
For $t \geqslant 0$ and $\xi < 0$ we again have $A'\sqrt{1-\xi^2} - z \xi > 0$. At $\xi = 0$, $t > 0$ and $\partial_{\xi} t = 0$.
Thus, with the new time fixed, the two derivatives of $R_{\pm}$ in $\xi$ equal $A' > 0$ and stay positive a little to the right.
By \eqref{eq:splice-cubic}, on $[-3/4, -1/2]$ we have
\begin{align*}
 \partial_{y} u_{c}&= \tfrac{c_1}{2\theta}(\omega - 3\xi^{2}) + O(c_{1}^{2}) \leqslant - cc_{1},\\
 \inf_{\ell\ \mathrm{affine}} \frac1{c_{1}^{2}} \int \lvert u_{c} - \ell(y_{c}) \rvert^{2} \dd m_{c}
 &\longrightarrow \inf_{\ell\ \mathrm{affine}} \int\! \lvert (\omega\xi-\xi^3)/(2\theta) - \ell(\xi) \rvert^{2}
 \left(\frac{1-\xi^2}{4\gamma\theta^2} \right)^{\theta} \dd \xi > 0 .
\end{align*}
Here both integrals are over $[-3/4,-1/2]$. Indeed, $u_c/c_1$
converges uniformly to the above cubic polynomial and the Gram
matrix of $(1,y_c)$ converges to that of $(1,\xi)$. Since the latter
matrix is nonsingular and the cubic polynomial is not affine, the
last infimum is positive.

\underline{\textbf{Step 2.}} On the left we multiply the density by $n$, the
velocity by $n^{(\gamma-1)/2}$, the length by $n^{-1}$ and the time by $n^{-(\gamma+1)/2}$.
On the right we take a translated affine motion. The respective initial
values on the two sides of the joining interval in $[y_c(-1)/n,1]$ are
\begin{align*}
 (\rho^l,u^l)&=\big(n\rho_c(ny),n^{(\gamma-1)/2}u_c(ny)\big),\qquad y\leqslant n^{-2},\\
 (\rho^r,u^r)&=\big((\lambda^2(1-y^2)/(4\gamma\theta^2))^\theta,n^{(\gamma-1)/2}(2+y)\big),\qquad
 y\geqslant0,\quad 0 < \lambda \leqslant 1,\\
 A(0) &= 1, \qquad A'(0) = n^{(\gamma-1)/2}, \qquad A'' = \tfrac{\lambda^2}{2\theta} A^{-\gamma}.
\end{align*}
We have $\partial_{y} R_{+}^{l} > 0$ on the left and $\partial_{y} R_{-}^{r} > 0$ on the right.
On $[0, n^{-2}]$ both invariants have positive derivatives in each flow
for large $n$, since $ny \leqslant n^{-1}$ and $\partial_y\sqrt{p'(\rho^r)} = O(n^{-2})$.
Moreover $\lvert u_{c} \rvert +2\theta\sqrt{p'(\rho_c)} \leqslant 1$ gives $R_{\pm}^{l} \leqslant n^{(\gamma-1)/2} < 2n^{(\gamma-1)/2} - \lambda \leqslant R_{\pm}^{r}$.
For a smooth nondecreasing cutoff $\chi$ from zero to one on $[0, 1]$,
evaluated at $n^{2} y$, we therefore have
\begin{align*}
R_{\pm} &= (1 - \chi)R_{\pm}^{l} + \chi R_{\pm}^{r}, \qquad
 \sqrt{p'(\rho)}=(1-\chi)\sqrt{p'(\rho^l)}+\chi\sqrt{p'(\rho^r)}>0,\\
 \partial_{y} R_{\pm} &= (1 - \chi) \partial_{y} R_{\pm}^{l} + \chi \partial_{y} R_{\pm}^{r} + n^{2} \chi'(R_{\pm}^{r} - R_{\pm}^{l}) > 0,\\
 \int_{0}^{n^{-2}} \rho \dd y &\leqslant C/n.
\end{align*}
Apply Proposition~\ref{prop:splice} with $y_{l} = 0$, $y_{r} = n^{-2}$.
Let $m_{n}(y)$ be the mass to the left of $y$ in the joined motion.
Since $m_c(0)\sim1$ and $m_n(1)=m_c(0)+O(n^{-1}+\lambda^{2\theta})$,
the length and density factors of Section~\ref{sec:fast-euler} are now
\[
 L_1=\frac{|I(0)|}{1-y_c(-1)/n}\sim1,\qquad
 P=\frac{\mathcal M}{L_1 m_n(1)}\sim1.
\]
\par\underline{\textbf{Step 3.}} With these choices of $L_1$ and $P$, depending on $n$ and $\lambda$, we make the change
\[
 (t,y,\rho,u)\longmapsto(L_1P^{(1-\gamma)/2}t,\,L_1 y,\,P\rho,\,P^{(\gamma-1)/2}u)
\]
before centering. Define $x(s)$ by $\int_{-L}^{x(s)} \sigma^{\theta} \dd y = \mathcal{M} s$, $0 \leqslant s \leqslant 1$.
Since $\int_{0}^{1} x(s) \dd s = 0$, centering does not affect the moments,
\begin{equation}\label{eq:splice-moment}
 \frac{(x, x)_{\sigma^{\theta}}}{\mathcal{M}} \left(\frac{b(0)}{L_1}, \frac{\dot{b}(0)}{(Pn)^{(\gamma-1)/2}} \right)
  = \frac{1}{m_{n}(1)} \int x(m_{n}(y)/m_{n}(1)) \left(y, \frac{u(y)}{n^{(\gamma-1)/2}} \right) \dd m_{n}(y).
\end{equation}
Let $\dd m = ((1-\xi^2)/(4\gamma\theta^2))^{\theta} \dd \xi$ on $[-1, 0]$, $m(-1) = 0$.
As $n \to \infty$, $\lambda \to 0$, the mass off the left interval is
$O(n^{-1} + \lambda^{2\theta})$ and $u/n^{(\gamma-1)/2}$ is bounded. Thus
\begin{align*}
 \lim_{c_{1} \to 0} \lim_{n \to \infty,\,\lambda \to 0}
 \frac{2\theta(x, x)_{\sigma^{\theta}} \dot{b}(0)}{c_{1} \mathcal{M} (Pn)^{(\gamma-1)/2}}
 &= \frac1{m(0)} \int_{-1}^{0} x(m(\xi)/m(0))(\omega \xi - \xi^{3}) \dd m(\xi)\\
 &= \int_{0}^{1} x(s) \big(\omega \xi(s) - \xi(s)^{3} \big) \dd s ,
\end{align*}
where $m(\xi(s)) = s m(0)$. Here we used uniform continuity of $x$,
$\dd m_{c} = (1 + O(c_{1})) \dd m$ and \eqref{eq:splice-cubic}. At $\omega = 0$,
\begin{equation*}
  - \int_{0}^{1} x(s) \xi(s)^{3} \dd s
  = -\int_{0}^{1} x(s)(\xi(s)^{3} - \xi(1/2)^{3}) \dd s < 0
\end{equation*}
since $x(1/2) = 0$, $\int_{0}^{1} x = 0$ and both functions are strictly increasing.
Fix $\omega>0$ sufficiently small. For each small $c_1$ choose
$\overline\lambda>0$ sufficiently small so that
\begin{equation}\label{eq:splice-c1}
 c c_{1} n^{(\gamma-1)/2} \leqslant - \dot{b}(0) \leqslant C c_{1} n^{(\gamma-1)/2}
\end{equation}
for $0 < \lambda \leqslant \overline\lambda$ and all sufficiently large $n$, with $c, C$ independent of $c_{1}$.

For fixed $\lambda > 0$, the mass of the transition interval being $O(1/n)$, we have
\begin{equation*}
 \dd m_{n} \rightharpoonup m_{c}(0) \delta_{0} +
 (\lambda/(2\theta\sqrt{\gamma}))^{2\theta}(1 - y^{2})^{\theta} \mathbf{1}_{(0, 1)} \dd y, \qquad
 m_{n}^{-1}(s\,m_{n}(1)) \to y(s) \quad \text{a.e.}
\end{equation*}
Thus $y(s)$ is zero up to the mass fraction concentrated at the origin
and strictly increasing thereafter. Note that
\begin{align*}
 0 < \tfrac{1}{2} \int_{0}^{1}\!\int_{0}^{1}(x(s) - x(v))(y(s) - y(v)) \dd v \dd s
 &= \int_{0}^{1} x(s)y(s) \dd s\\
 &= \lim_{n \to \infty} \frac{(x, x)_{\sigma^{\theta}} b(0)}{\mathcal{M} \lvert I(0) \rvert}
  \leqslant L \lvert \{s:y(s) > 0\} \rvert \leqslant C \lambda^{2\theta},
\end{align*}
where we used \eqref{eq:splice-moment}, $\int_{0}^{1} x(s) \dd s = 0$ and $0 \leqslant y(s) \leqslant 1$.
For $b_{0}$ below the positive limit of $b(0)$ at $\overline\lambda$, fix $\underline\lambda > 0$
so small that $b(0; \underline\lambda) < b_{0} < b(0; \overline\lambda)$ for large $n$.
Continuity gives $b(0) = b_{0}$ for some $\lambda \in [\underline\lambda, \overline\lambda]$.

\underline{\textbf{Step 4.}} The strips $[-3/4, - 1/2]$ in $\xi$ and $[1/2, 3/4]$ in $y$ have mass $ \geqslant c$, with
\begin{gather*}
\frac{P^{(\gamma-1)/2} n^{(\gamma+1)/2}}{L_1} \partial_{y} u_{c} \leqslant - c n^{(\gamma+1)/2} \quad (\xi \in [-3/4, - 1/2]), \quad
 \frac{(Pn)^{(\gamma-1)/2}}{L_1} \geqslant c n^{(\gamma-1)/2} \quad (y \in [1/2, 3/4]),\\
 \inf_{a\in\mathbb R} \lVert v_{0} - a \eta_{0} \rVert_{L^{2}(\sigma^{\theta} \dd x)}
 \geqslant c n^{(\gamma-1)/2} \inf_{\ell\ \mathrm{affine}} \lVert u_{c} - \ell(y_{c}) \rVert_{L^2([-3/4,-1/2],\dd m_c)} \geqslant c' n^{(\gamma-1)/2}.
\end{gather*}
On the right, for $y < y'$ with labels $x < x'$,
\begin{align*}
\bigl[(1 - \mathbb{P})v_{0} \bigr](x') - \bigl[(1 - \mathbb{P})v_{0} \bigr](x)
 &= (Pn)^{(\gamma-1)/2}(y' - y) - \dot{b}(0)(x' - x) \geqslant c n^{(\gamma-1)/2}(y' - y),\\
 \lVert (1 - \mathbb{P})v_{0} \rVert_{L^{2}(\sigma^{\theta} \dd x)} &\geqslant c n^{(\gamma-1)/2}, \qquad
 \lVert v_{0} \rVert_{\infty} \leqslant C n^{(\gamma-1)/2}, \\
 \frac{d}{dt} \lvert I(t) \rvert\Big|_{t = 0} &= (Pn)^{(\gamma-1)/2} \bigl(3 - u_{c}(y_{c}(-1)) \bigr) > 0,
\end{align*}
where integration of the square in the first line over two separated right intervals
gives the lower bound in \eqref{eq:splice-affine}. The masses on both sides are
bounded below, keeping the joining labels away from $ \pm L$. Comparing the end masses
gives $x + L \sim 1 + \xi$ on the left and $L - x \sim 1 - y$ on the right. Thus
up to both ends,
\begin{equation*}
 (\partial_{x} \eta)(0, x) = \frac{\sigma(x)^{\theta}}{P \rho(y)}
 \begin{cases}
  \sim n^{-1}, & y \leqslant 0,\\
  \in [c/n, C], & 0 < y < n^{-2} \quad (c \leqslant \rho \leqslant Cn),\\
  \sim 1, & y \geqslant n^{-2}.
 \end{cases}
\end{equation*}

\underline{\textbf{Step 5.}} Fix a closed subinterval of $(-3/4, - 1/2)$ at mass distance $c > 0$ or more from
both ends and the cut, uniformly for small $c_{1}, \lambda$. For the original motion, it follows from $F_{\pm}=1+O(c_1)$ that
$\partial_x\eta\sim 1$ and the characteristic speeds in the mass coordinate
are bounded on bounded time intervals. By the change of the time variable, we can therefore choose $T_0>0$ sufficiently small so that the left cut does not reach this subinterval during $0\leqslant t\leqslant T_0 n^{-(\gamma+1)/2}$, and if we restrict the pressure integral to this subinterval, we obtain
\begin{align*}
P^{(\gamma-1)/2} n^{(\gamma+1)/2} t/L_1 &\leqslant C T_{0}, \qquad
 \lvert m_{l}(t) - m_{l}(0) \rvert \leqslant C T_{0} < c/2, \qquad
 \partial_{x} \eta \sim n^{-1} \quad \text{on the subinterval},\\
 (x, x)_{\sigma^{\theta}} \ddot{b} &= ((\partial_{x} \eta)^{-\gamma}, 1)_{\sigma^{\theta + 1}}
  \geqslant c n^{\gamma} \int_{\text{subinterval}} \sigma^{\theta + 1} \dd x
  \geqslant c_{0} (x, x)_{\sigma^{\theta}} n^{\gamma}.
\end{align*}
Since $c_{0}, T_{0}$ are independent of $c_{1}, \lambda$, take $Cc_{1} < c_{0} T_{0}/2$ before fixing
$[\underline\lambda, \overline\lambda]$ and $b_{0}$. By \eqref{eq:splice-c1} and $\gamma-(\gamma+1)/2=(\gamma-1)/2$, $\dot{b}(T_{0} n^{-(\gamma+1)/2}) \geqslant (c_{0} T_{0} - Cc_{1})n^{(\gamma-1)/2} > 0$.
Thus $\ddot{b} > 0$ gives a unique turn. Until then $\partial_{x} \eta \geqslant c/n$ with
$c$ depending on $b_{0}$, by the short time estimates on the left, growth of the right
affine scale before entry and $\partial_{t} \partial_{x} \eta = \tfrac{1}{2}(\partial_{y} R_{+}+\partial_{y} R_{-}) \partial_{x} \eta > 0$
afterwards. By \eqref{eq:first-projection}, $\ddot{b} \leqslant Cn^{\gamma}$. Thus $ - \dot{b} \geqslant \lvert \dot{b}(0) \rvert/2$
up to $\lvert \dot{b}(0) \rvert/(2Cn^{\gamma})$, giving
\begin{equation*}
 \frac{\lvert \dot{b}(0) \rvert}{Cn^{\gamma}} \leqslant t_{*} \leqslant
 \frac{\lvert \dot{b}(0) \rvert}{c_{0} n^{\gamma}} \sim n^{-(\gamma+1)/2}, \qquad
 \frac{\lvert \dot{b}(0) \rvert^{2}}{4Cn^{\gamma}} \leqslant b(0) - b(t_{*}) \leqslant t_{*} \lvert \dot{b}(0) \rvert \sim n^{-1}.
\end{equation*}

For fixed $n$ use Corollary~\ref{cor:length} to preserve length and both moments.
The formula preceding Corollary~\ref{cor:physical} and $C^{1}$ convergence preserve
the residual and gradient bounds. By Theorem~\ref{thm:all} and strict crossing,
turning time and displacement converge. Thus for each $n$ all bounds persist within
a factor of two for small viscosity.
\end{proof}
\section{Large-time asymptotics}
\label{sec:weak-phase}

\subsection{The pressure moment and the asymptotic phase}
Since $\dot b$ is bounded below by a positive constant for large $t$, we may use $r=b(t)$ in place of $t$ and write
$Z(r,x)$ for $Z(b^{-1}(r),x)$ and likewise for the other functions. In order to expand the pressure moment in
\eqref{eq:first-projection} in powers of $r^{1-\gamma}$, we put, for $r\geqslant1$,
\[
 \Lambda(r) = \tfrac{1}{r} \left(1 + \int_{1}^{r} s^{-m_{*}/\theta} \dd s \right)
 \sim \begin{cases} r^{-\min (1, m_{*}/\theta)}, &m_*\ne\theta,\\ (1 + \log r)/r, &m_*=\theta.\end{cases}
\]
Since $(\gamma-1)\theta=1$ and $m_*+1>\theta$, we have
\[
 \int_1^\infty r^{1-\gamma}\Lambda(r)\dd r
 =\theta+\int_1^\infty s^{-m_*/\theta}\int_s^\infty r^{-\gamma}\dd r\dd s<\infty.
\]

\begin{theorem}[Asymptotic phase under weighted strain bounds]\label{thm:weak-phase}
Let $\alpha>\gamma>1$ and let a centered interior solution of
\eqref{eq:main-map} satisfy \eqref{eq:first-projection} on $[T,\infty)$.
Suppose that
\[
 \eta,\partial_t\eta\in C([T,\infty);C^1(\overline I)),\quad
 b\sim 1+t,\quad 0<C^{-1}\leqslant\dot b\leqslant C,\quad
 \|\partial_t\partial_x\eta\|_\infty\leqslant C.
\]
With $m_*$ as in Theorem~\ref{thm:all}, assume that for some bounded
$E\geqslant\epsilon\geqslant0$, with derivatives taken in $\mathcal D'(I)$,
\begin{equation}\label{eq:weak-phase-in}
 C^{-1}\leqslant1+\partial_xZ\leqslant C,\qquad
 \sup_{r\geqslant b(T)}
 \left(\|\partial_xZ(r)\|_\infty+
 \|\partial_x^{m_*+1}Z(r)\|_{L^2(\sigma^{\theta+1+m_*}\dd x)}\right)
 \leqslant E.
\end{equation}
Then $\dot b(t)\to c_\infty>0$ and $\partial_xZ(r)\to\partial_x Z_\infty$
locally uniformly in $I$, where $Z_\infty$ is the centered primitive
of the limit. For large $r$, with $\nu_0>0$,
\begin{equation}\label{eq:weak-phase-expansion}
 \nu(r)=\frac{((1+\partial_xZ(r))^{-\gamma},1)_{\sigma^{\theta+1}}}{(x,x)_{\sigma^\theta}}
  = \sum_{n = 0}^{m_{*} - 1} \nu_{n} r^{-n/\theta}
    + O \big(E^{2} \Lambda(r) \big), \qquad
 \lvert \nu_{0} - \bar{B} \rvert + \sum_{n = 1}^{m_{*} - 1} \lvert \nu_{n} \rvert \leqslant C E^{2}.
\end{equation}
For these coefficients set
\begin{equation*}
 P_{\gamma}(r) = \sum_{0 \leqslant n < m_{*}} \nu_{n} r^{-\gamma - n/\theta}.
\end{equation*}
On $[T_1,\infty)$ for a common $T_1\geqslant T$ there is a unique positive
increasing solution of $\ddot a_\gamma=P_\gamma(a_\gamma)$ such that
$b-a_\gamma,\dot b-\dot a_\gamma\to0$. It satisfies
\begin{equation*}
\begin{aligned}
\lvert b - a_{\gamma} \rvert + (1 + t) \lvert \dot{b} - \dot{a}_{\gamma} \rvert
 &\leqslant C \big(E^{2} r^{2 - \gamma} \Lambda(r) + \epsilon r^{1 - \alpha} \big).
\end{aligned}
\end{equation*}
If $\|\partial_xU\|_\infty\leqslant CEr^{-\lambda_*/2}$ with
$0<\lambda_*\leqslant2$, then $Z_\infty\in C^1(\overline I)$,
$1+\partial_x Z_\infty\geqslant C^{-1}$ and
\begin{equation}\label{eq:weak-phase-flow}
 \left\lVert \eta/a_{\gamma} - (x + Z_{\infty}) \right \rVert_{W^{1, \infty}}
  + \left\lVert \partial_{t} \eta - \dot{a}_{\gamma}(x + Z_{\infty}) \right \rVert_{W^{1, \infty}}
  \leqslant C E r^{-\lambda_{*}/2},
\end{equation}
with the same bound for the values at both endpoints.
The constants and $T_1$ depend only on the fixed parameters, uniform bounds, and an upper bound for $E$.
\end{theorem}

\begin{proof}
\underline{\textbf{Step 1.}} Substituting $\partial_x\eta=r(1+\partial_x Z)$ in \eqref{eq:first-projection} and
using \eqref{eq:jets-stress} in the equation for $\partial_x\eta$, we have
\begin{align}
 \ddot{b} &= r^{-\gamma} \nu(r) - \frac{\epsilon r^{-\alpha - 1}}{(x, x)_{\sigma^{\theta}}}
 ((1+\partial_x Z)^{-\alpha - 1} \partial_{t} \partial_{x} \eta, 1)_{\sigma^{\theta + 1 + \delta}},\label{eq:weak-phase-moment}\\
 \partial_{t} \left(\partial_{t} \partial_{x} \eta - \frac{\epsilon r^{-\alpha}}{\alpha}
 \mathcal K(\sigma^{\delta} (1+\partial_x Z)^{-\alpha}) \right)
 &= r^{-\gamma} \mathcal K((1+\partial_x Z)^{-\gamma}) \quad \text{in }\mathcal{D}'(I).\notag
\end{align}
Since $C^{-1} \leqslant\dot b\leqslant C$ and $\alpha > \gamma$, the first equality
gives $\lvert \ddot{b} \rvert \leqslant Cr^{-\gamma}$ and $\lvert \dot b(t) - c_{\infty} \rvert \leqslant Cr^{1-\gamma}$
for some $c_{\infty} \geqslant C^{-1}$. In the second, for $\phi \in C_{c}^{\infty}(I)$,
\begin{equation*}
 \lvert \langle \mathcal K u, \phi \rangle \rvert =
 \left\lvert \int_{I} u \sigma^{\theta + 1} \partial_{x}(\sigma^{-\theta} \partial_{x} \phi) \dd x \right \rvert
  \leqslant C_{\phi} \lVert u \rVert_{\infty} .
\end{equation*}
Since $r^{-\gamma}$ is integrable and $\epsilon r^{-\alpha}\to0$, it follows that $\partial_t\partial_x\eta$ converges in $\mathcal D'(I)$. Next, if we average the identity $\partial_r[r(1+\partial_xZ)]=(\partial_t\partial_x\eta)/\dot b$ over $[r_0,r]$ with $r_0=\max(1,b(T))$, we get $\lim(1+\partial_xZ)=c_\infty^{-1}\lim\partial_t\partial_x\eta$ in $\mathcal D'(I)$, and then \eqref{eq:weak-phase-in} together with the compact embedding $H^{m_*}(I')\Subset C(\overline{I'})$ for every $I'\Subset I$ (since $m_*\geqslant1$) shows that $\partial_xZ$ converges locally uniformly on $I$. Its limit has a centered primitive $Z_\infty$ which satisfies \eqref{eq:weak-phase-in} by weak lower semicontinuity on each $I'$ followed by letting $I'\uparrow I$. Integrating to infinity with $\dd t=\dd s/\dot b(b^{-1}(s))$, we obtain
\begin{align}
 \dot b(t) - c_{\infty}
 &= -\int_{r}^{\infty} s^{-\gamma} \frac{\nu(s)}{\dot b(b^{-1}(s))} \dd s
  + \frac{\epsilon r^{-\alpha}}{\alpha (x, x)_{\sigma^{\theta}}}
     ((1+\partial_xZ(r))^{-\alpha},1)_{\sigma^{\theta+1+\delta}},
 \label{eq:weak-phase-c}\\
 (\partial_t\partial_x\eta)(q)&-\dot b(b^{-1}(q))(1+\partial_x Z_\infty)\notag\\
 &=\int_q^\infty\frac{s^{-\gamma}}{\dot b(b^{-1}(s))}
 \big[-\mathcal K((1+\partial_xZ(s))^{-\gamma})
                 +\nu(s)(1+\partial_xZ_\infty)\big]\dd s\notag\\
 &\quad-\frac{\epsilon q^{-\alpha}}\alpha
  \bigg[-\mathcal K\big(\sigma^\delta(1+\partial_xZ(q))^{-\alpha}\big)\notag\\
 &\qquad\qquad+
 \frac{((1+\partial_xZ(q))^{-\alpha},1)_{\sigma^{\theta+1+\delta}}}
      {(x,x)_{\sigma^\theta}}(1+\partial_xZ_\infty)\bigg],
 \label{eq:weak-phase-g}\\
 \partial_x Z(r)-\partial_x Z_\infty
 &=\frac{r_0}r(\partial_x Z(r_0)-\partial_x Z_\infty)\notag\\
 &\quad+\frac1r\int_{r_0}^r
  \frac{(\partial_t\partial_x\eta)(q)-\dot b(b^{-1}(q))(1+\partial_xZ_\infty)}{\dot b(b^{-1}(q))}\dd q .
 \label{eq:weak-phase-f}
\end{align}
\par\underline{\textbf{Step 2.}} The linear term in the pressure integral vanishes since
$(\partial_x Z,1)_{\sigma^{\theta+1}}=0$. To retain the factor $E^2$ in the remaining terms we first
show that for $u=\partial_x Z(r)$ or
$u=\partial_x Z_\infty$,
\begin{equation}\label{eq:weak-phase-int}
 \lVert (\sigma \partial_{x})^{i} u \rVert_{L^{2m_{*}/i}(\sigma^{\theta + 1 - m_{*}} \dd x)}
  \leqslant C E, \qquad 1 \leqslant i \leqslant m_{*}.
\end{equation}
In fact, since $\sqrt2L\leqslant|\{\sigma>v\}|\leqslant 2L$
for $0<v<\sigma(0)/2$, we can take the same constant in
\cite[(1.4)]{lizhangGN} on all these intervals
by a linear change of variable. With the interpolation exponent $j/m_*$ we obtain for $1\leqslant j<m_*$,
\[
 \int_{\{\sigma>v\}}|\partial_x^j u|^{2m_*/j}\dd x
 \leqslant CE^{2m_*/j-2}\left(E^2+\int_{\{\sigma>v\}}|\partial_x^{m_*}u|^2\dd x\right).
\]
The same estimate holds for $j=m_*$ with $C=1$. Multiplying by
$v^{\theta+m_*}$ and integrating from $0$ to $\sigma(0)/2$
as in \eqref{eq:local-level-sets}, we get
\begin{align*}
 \int_{I} \sigma^{\theta + 1 - m_{*}} \lvert \sigma^{j} \partial_{x}^{j} u \rvert^{2m_{*}/j} \dd x
 &= \int_{I} \sigma^{\theta + 1 + m_{*}} \lvert \partial_{x}^{j} u \rvert^{2m_{*}/j} \dd x\\
 &\leqslant CE^{2m_{*}/j - 2} \big(E^{2} + \lVert \partial_{x}^{m_{*}} u \rVert_{L^{2}(\sigma^{\theta + 1 + m_{*}} \dd x)}^{2} \big).
\end{align*}
Since $\sigma^{\theta + 1 - m_{*}}$ is integrable and $(\sigma \partial_{x})^{i} u$
is a sum of bounded multiples of $\sigma^{j} \partial_{x}^{j} u$ for $1 \leqslant j \leqslant i$,
H\"older's inequality gives \eqref{eq:weak-phase-int}.

\underline{\textbf{Step 3.}} To expand $\nu(r)$, let $r_i\in[b(T),\infty]$ for $1\leqslant i\leqslant p$.
Let $a$ have bounded conormal
derivatives and let $\varphi$ be smooth on a neighborhood of the range
of the $p$ arguments below, including the value $1$ in each argument.
Consider finite products $F(r_1,\ldots,r_p)$ of smooth bounded functions
of $\dot b(b^{-1}(r_i))$ and integrals of the form
\begin{equation}\label{eq:weak-phase-form}
 \int_{I} \sigma^{\theta + 1 - k} a(x)
 \varphi(1+\partial_xZ(r_1),\ldots,1+\partial_xZ(r_p))
 \prod_{\ell} (\sigma \partial_{x})^{i_{\ell}}\partial_x Z(r_{j_\ell}) \dd x,
  \qquad \sum_{\ell} i_{\ell} \leqslant 2k, \quad 0 \leqslant i_{\ell} \leqslant m_{*}.
\end{equation}
Suppose the sum of the orders $k$ over all the integrals is at most
$m_*$ and the product has a total of $N$ factors of the form
$(\sigma\partial_x)^{i_\ell}\partial_x Z$.
By \eqref{eq:weak-phase-int} we have
\begin{equation*}
  \sum_{\ell} \frac{i_{\ell}}{2m_{*}} \leqslant \frac{k}{m_{*}} \leqslant 1, \qquad
  \sigma^{\theta + 1 - k} \leqslant C \sigma^{\theta + 1 - m_{*}}, \qquad \lvert F \rvert \leqslant CE^{N}
\end{equation*}
by H\"older's inequality in each integral, using $L^{\infty}$ at order zero.

Replacing $\partial_xZ(r_i)$ by $\partial_xZ_\infty$ for all $i$, we apply
$\varphi(v)-\varphi(w)=(v-w)\int_0^1\varphi'(w+z(v-w))\dd z$
with all the other arguments fixed.
In substituting \eqref{eq:weak-phase-g} into \eqref{eq:weak-phase-f}, we have
\begin{align*}
 \mathcal K g &=-\sigma^{-1}
     \big[(\sigma\partial_x)^2g+(\theta+1)\sigma'\sigma\partial_xg
                   +(\theta+1)\sigma\sigma''g\big],\\
 (\sigma\partial_x)^j\varphi(1+\partial_x Z)
   &=(\sigma\partial_x)^{j-1}
       \big(\varphi'(1+\partial_x Z)\sigma\partial_x^2 Z\big),\\
 \sigma\partial_x(\sigma^\delta)&=\delta\sigma'\sigma^\delta,\qquad
 (\sigma\partial_x)^j\sigma^{-1}=O(\sigma^{-1}).
\end{align*}
Each substitution costs at most one power of $\sigma^{-1}$ and
two conormal derivatives. In the integral of order $k$ in
\eqref{eq:weak-phase-form} suppose $k+1\leqslant m_*$. Note that the
weight is $\sigma^{\theta-k}$ and the total derivative order is at most $2k+2\leqslant2m_*$,
so at most one factor has derivative order larger than $m_*$. For $(\sigma\partial_x)^i\mathcal K g$, both factors in the pairing are locally in $L^2$ if $i+2\leqslant m_*$. Otherwise we use a smooth cutoff $\psi(\sigma/\tau)$ with $\psi=0$ on $[0,1]$ and $\psi=1$ on $[2,\infty)$.
Note that $(2k-i)+(i+2-m_*)=2k+2-m_*\leqslant m_*$, so that after $i+2-m_*$ differentiations at most one of the other factors has order $m_*$ and the rest are locally bounded by $H^1_{\rm loc}\subset L^\infty_{\rm loc}$. Thus the undifferentiated product belongs to
$H^{i+2-m_*}_{\rm loc}$ and pairs with $H^{m_*-i-2}_{\rm loc}$. Hence by approximation we may integrate by parts $i+2-m_*$ times using
\[
 \int_I\sigma^{\theta-k}(\sigma\partial_x v)w\dd x
 =-\int_I\sigma^{\theta-k}v\{\sigma\partial_x w+(\theta+1-k)\sigma'w\}\dd x.
\]
Since $|(\sigma\partial_x)^j\psi(\sigma/\tau)|\leqslant
C_j\mathbf1_{\{\tau<\sigma<2\tau\}}$ for $j\geqslant1$,
\eqref{eq:weak-phase-int} bounds the cutoff errors by
\begin{equation*}
 C \int_{\{\tau < \sigma < 2 \tau\}} \sigma^{\theta-k}
 \prod_{\ell} \lvert (\sigma \partial_{x})^{i_{\ell}}\partial_x Z(r_{j_\ell}) \rvert\dd x
  \longrightarrow 0, \qquad \sum_{\ell} \frac{i_{\ell}}{2m_{*}} \leqslant 1.
\end{equation*}
We may therefore pass to the limit under the time integral by dominated
convergence. We shall prove by induction on $n\geqslant0$ that if
$n$ plus the sum of the orders $k$ is at most $m_*-1$, then for
$r=\min_i r_i\geqslant r_0$,
\begin{equation}\label{eq:weak-phase-multi}
 F(r_1,\ldots,r_p) = \sum_{\lvert \beta \rvert \leqslant n} F_{\beta} \prod_{i = 1}^{p} r_{i}^{-\beta_i/\theta}
  + O \left(\frac{E^{N}}{r} \left(1 + \int_{1}^{r} s^{-(n + 1)/\theta} \dd s \right) \right),
  \quad \beta \in \{0,1,\ldots\}^p, \quad \lvert F_{\beta} \rvert \leqslant CE^{N}.
\end{equation}
\par\underline{\textbf{Step 4.}} Subtract $F(\infty, \ldots, \infty)$ one argument at a time.
In \eqref{eq:weak-phase-c}--\eqref{eq:weak-phase-f} the initial term is
$O(E^{N}/r_{i})$. If the difference costs one factor $\partial_x Z$, the viscous
contribution, including the moment with $k = 0$, $a = \sigma^{\delta}$, is bounded by
\begin{equation*}
 CE^{N - 1} \epsilon \Big(r_{i}^{-\alpha} + \frac1{r_{i}} \int_{r_{0}}^{r_{i}} q^{-\alpha} \dd q \Big)
  \leqslant CE^{N}/r_{i}
\end{equation*}
since $\epsilon \leqslant E$ and $\alpha > 1$. For a coefficient difference we
retain $E^{N}$ in place of $E^{N - 1}$. As $\mathcal K 1 = \bar{B}$,
\begin{align*}
 -\mathcal K((1+\partial_xZ)^{-\gamma})+\nu(1+\partial_x Z_\infty)
 &=-\mathcal K\big((1+\partial_xZ)^{-\gamma}-1\big)
    +(\nu-\bar B)+\nu\partial_x Z_\infty,\\
 \nu-\bar B&=\frac{((1+\partial_xZ)^{-\gamma}-1,1)_{\sigma^{\theta+1}}}
                   {(x,x)_{\sigma^\theta}},\\
 (1+\partial_xZ)^{-\gamma}-1
 &=-\gamma\partial_x Z\int_0^1(1+z\partial_x Z)^{-\gamma-1}\dd z .
\end{align*}
Consequently there are still at least $N$ factors of $\partial_x Z$ or
its derivatives. The sum of the orders $k$ increases by at most one.
Including the factors $1/\dot b(b^{-1}(q))$ and $1/\dot b(b^{-1}(s))$ in the coefficients, we
obtain, with $F$ denoting such products,
\begin{equation}\label{eq:weak-phase-kernels}
 \int_{r_{i}}^{\infty} s^{-\gamma} F(r_1,\ldots,r_p, s) \dd s, \qquad
 \frac{1}{r_{i}} \int_{r_{0}}^{r_{i}} \int_{q}^{\infty}
 s^{-\gamma} F(r_1,\ldots,r_p, q, s) \dd s \dd q.
\end{equation}
In the case $n=0$, the bound $|F|\leqslant CE^N$ is already sufficient. When $n\geqslant1$, every substitution raises the sum of the orders $k$ by at most one, so we can apply \eqref{eq:weak-phase-multi} at order $n-1$ to both integrands; moreover, for any term $q^{-j/\theta}s^{-k/\theta}$ in the second integral, we have $j+k+1\leqslant n<\theta$, and direct integration gives
\begin{align*}
 \int_{r_i}^\infty s^{-1-(k+1)/\theta}\dd s&=\frac{\theta}{k+1}r_i^{-(k+1)/\theta},\\
 \frac1{r_i}\int_{r_0}^{r_i}q^{-j/\theta}
       \int_q^\infty s^{-1-(k+1)/\theta}\dd s\dd q
 &=\theta^2\frac{r_i^{-(j+k+1)/\theta}-r_0^{1-(j+k+1)/\theta}/r_i}
              {(k+1)(\theta-j-k-1)} ,
\end{align*}
where the term containing $1/r_i$ can be put into the remainder. Note that $n<\theta$ for $n\geqslant1$, so for $r\geqslant1$,
\[
 \frac1r\left(1+\int_1^r s^{-n/\theta}\dd s\right)
 \leqslant\left(1+\frac1{1-n/\theta}\right)r^{-n/\theta},
\]
and the remainders in the first and second integrands
(except $s^{-\gamma}$) are bounded by $CE^N\allowbreak\min(r,s)^{-n/\theta}$ and
$CE^N\allowbreak\min(r,q)^{-n/\theta}$; for $n=0$ these bound the products themselves. After factoring out $CE^N$, we find that the two integrals
are bounded by a constant times
\begin{align*}
 &r^{-n/\theta} r_{i}^{1-\gamma} + \frac1{r_{i}} \int_{r_{0}}^{r_{i}} q^{1-\gamma}(r^{-n/\theta} + q^{-n/\theta}) \dd q\\
 &\qquad \leqslant C r^{-(n + 1)/\theta} + \frac{C}{r_{i}} \int_{1}^{r_{i}} q^{-(n + 1)/\theta} \dd q
  \leqslant \frac{C}{r} \Big(1 + \int_{1}^{r} q^{-(n + 1)/\theta} \dd q \Big).
\end{align*}
Here $r_{i} \geqslant r$ and the last expression decreases with $r$.
This proves \eqref{eq:weak-phase-multi}, also at $n+1=\theta$.

\underline{\textbf{Step 5.}} By $(\partial_x Z, 1)_{\sigma^{\theta + 1}} = 0$ and Taylor expansion,
\begin{equation*}
 \nu - \bar{B} = \frac{1}{(x, x)_{\sigma^{\theta}}} \int_{I} \sigma^{\theta + 1}
 (\partial_x Z)^2\int_0^1(1-z)\gamma(\gamma+1)
                 (1+z\partial_x Z)^{-\gamma-2}\dd z\dd x .
\end{equation*}
Taking $k=0$, $N=2$ and $n = m_{*} - 1$ in \eqref{eq:weak-phase-multi} proves
\eqref{eq:weak-phase-expansion} with $\nu_{0} = ((1+\partial_x Z_\infty)^{-\gamma}, 1)_{\sigma^{\theta + 1}}/(x, x)_{\sigma^{\theta}}$
by dominated convergence.
We choose $B \geqslant 1$ uniformly so that $2 \sup_{r \geqslant B} \lvert \int_{r}^{\infty}
P_{\gamma}(s) \dd s \rvert \leqslant c_\infty^{2}/2$ and set
\begin{equation*}
 V_{\gamma}(r) = \left(c_{\infty}^{2} - 2 \int_{r}^{\infty} P_{\gamma}(s) \dd s \right)^{1/2}
  \geqslant c_\infty/2, \qquad \Psi_{\gamma}(r) = B + c_{\infty} \int_{B}^{r} \frac{\dd s}{V_{\gamma}(s)}.
\end{equation*}
To estimate $\dot b-V_\gamma(b)$ we differentiate
$\dot b^2-V_\gamma(b)^2$ and integrate from $t$ to infinity.
Since $V_\gamma V_\gamma'=P_\gamma$ and both velocities tend to
$c_\infty$, we obtain by \eqref{eq:weak-phase-moment} and
\eqref{eq:weak-phase-expansion}
\begin{align*}
 \lvert \ddot{b} - P_{\gamma}(b) \rvert&\leqslant C(E^{2} r^{-\gamma} \Lambda(r) + \epsilon r^{-\alpha - 1}),\\
 \lvert \dot{b} - V_{\gamma}(b) \rvert
 &= \frac{2 \left\lvert \int_{t}^{\infty} \dot{b}(s)(\ddot{b}(s) - P_{\gamma}(b(s))) \dd s \right \rvert}
 {\dot{b} + V_{\gamma}(b)}
  \leqslant C(E^{2} r^{1 - \gamma} \Lambda(r) + \epsilon r^{-\alpha}),\\
 \int_{t}^{\infty} \left\lvert \frac{d}{ds}(\Psi_{\gamma}(b(s)) - c_{\infty} s) \right \rvert\dd s
 &= c_{\infty} \int_{t}^{\infty} \frac{\lvert \dot{b} - V_{\gamma}(b) \rvert}{V_{\gamma}(b)} \dd s
  \leqslant C(E^{2} r^{2 - \gamma} \Lambda(r) + \epsilon r^{1 - \alpha}).
\end{align*}
Since $m_*+1>\theta$ and $\alpha > 1$, the last integral tends to zero. We can thus set
\begin{equation*}
 \vartheta_{\gamma} = \lim_{t \to \infty} \big(\Psi_{\gamma}(b(t)) - c_{\infty} t \big),
  \quad a_{\gamma} = \Psi_{\gamma}^{-1}(c_{\infty} t + \vartheta_{\gamma}), \quad
 \dot{a}_{\gamma} = V_{\gamma}(a_{\gamma}), \quad
 \ddot{a}_{\gamma} = P_{\gamma}(a_{\gamma})
\end{equation*}
for all sufficiently large $t$. By $\Psi_{\gamma}' \sim 1$, the preceding integral
controls $\lvert b - a_{\gamma} \rvert$, while $\lvert \dot{b} - \dot{a}_{\gamma} \rvert \leqslant \lvert \dot{b} - V_{\gamma}(b) \rvert + Cr^{-\gamma} \lvert b - a_{\gamma} \rvert$.
For any other such solution we have $a_\gamma(t)\to\infty$ and
$\dot a_\gamma(t)\to c_\infty$. Multiplying the equation by
$\dot a_\gamma$ and integrating to infinity gives $\dot a_\gamma=V_\gamma(a_\gamma)$
for large $t$. Thus $\Psi_\gamma(a_\gamma)-c_\infty t$ is constant and
equals $\vartheta_\gamma$ by $a_\gamma-b\to0$. Uniqueness on $[T_1,\infty)$
follows by uniqueness for the ordinary differential equation on $a_\gamma>0$.
Finally,
by $\partial_{t} Z = U/b$ and $(U, 1)_{\sigma^{\theta}} = 0$,
\begin{equation*}
 \lVert Z - Z_{\infty} \rVert_{W^{1, \infty}} \leqslant
 (1 + 2L) \int_{t}^{\infty} \frac{\lVert \partial_{x} U \rVert_{\infty}}{b} \dd s
  \leqslant C E r^{-\lambda_{*}/2}.
\end{equation*}
Substituting in $\eta = b(x + Z)$ and $\partial_{t} \eta = \dot{b}(x + Z) + U$ and using
$r^{1-\gamma} \Lambda(r) + r^{-\alpha} = o(r^{-1})$ gives \eqref{eq:weak-phase-flow}.
\end{proof}
\subsection{Limiting velocity and leading acceleration}
\label{sec:quantile}\label{sec:leading-accel}
For the Euler equations we can determine $v_\infty=c_\infty(x+Z_\infty)$
directly from the initial data. For a smooth Euler flow put
$\dd m=\sigma^\theta\dd x$, $v=\partial_t\eta$ and recall that $c^2=\gamma\sigma(\partial_x\eta)^{1-\gamma}$.
Here and below $\langle\cdot\rangle$ is the average with respect to
$(1-s^2)^{\theta-1/2}\dd s$ on $(-1,1)$ as in \eqref{eq:shift}.

\begin{proposition}\label{prop:reflection}
For every smooth Euler reference in \eqref{eq:ref},
$v_{\infty}$ is the unique increasing continuous function satisfying
\begin{equation}\label{eq:kernel-law}
 \int_{I} \psi(v_{\infty}) \dd m
  = \int_I\langle\psi(v_0+2\theta c(0,x)s)\rangle\,\dd m
\end{equation}
for all smooth scalar functions $\psi$.
If we fix $V$ in \eqref{eq:incoming-data}, then as $R\to\infty$ we obtain
\begin{equation}\label{eq:reflection}
 c_{R} \big(v_{\infty}(x) - v_{0}(-x) \big)
  \to \theta \big[(\sigma\partial_x-\bar Bx)((V')^{-\gamma}) \big](-x)
        \quad \text{uniformly on }\overline{I},
\end{equation}
whose values at the two endpoints $\pm L$ are given by $\pm\theta\bar B L\,V'(\mp L)^{-\gamma}$. Furthermore, the convergence \eqref{eq:reflection} still holds in the setting of Theorem~\ref{thm:main-incoming} provided that the perturbation of the initial data is chosen sufficiently small for each fixed $R$.
\end{proposition}

\begin{proof}
\underline{\textbf{Step 1.}} Notice that $(3-\gamma)/(2(\gamma-1))=\theta-1/2$, which means that the weight appearing in \cite[Lemma~1]{lionsperthametadmor} is precisely the same as the one in \eqref{eq:kernel-law}. Recalling that in the mass coordinate
\[
 c=\sqrt\gamma\,\rho^{(\gamma-1)/2},\qquad \partial_m=\rho^{-1}\partial_y,\qquad
 \partial_t\rho=-\rho^2\partial_m v,\qquad
 2\theta\partial_t c=-\rho c\,\partial_m v,
\]
we obtain, by integration by parts in $s$ and $(\gamma-1)\theta=1$,
\[
 \tfrac{\gamma+1}{2}\langle s\psi(v+2\theta cs)\rangle
   =c\langle(1-s^2)\psi'(v+2\theta cs)\rangle .
\]
Consequently, since $2\theta\rho\partial_m c=c\,\partial_m\rho$,
\begin{align*}
 \partial_t\langle\psi(v+2\theta cs)\rangle
 &=\partial_t v\langle\psi'(v+2\theta cs)\rangle
     -\rho c\,\partial_m v\langle s\psi'(v+2\theta cs)\rangle,\\
 \partial_m(\rho c\langle s\psi(v+2\theta cs)\rangle)
 &=\rho c\,\partial_m v\langle s\psi'(v+2\theta cs)\rangle\\
 &\quad+c\,\partial_m\rho\big\{\tfrac{\gamma+1}{2}\langle s\psi(v+2\theta cs)\rangle
                +c\langle s^2\psi'(v+2\theta cs)\rangle\big\}\\
 &=\rho c\,\partial_m v\langle s\psi'(v+2\theta cs)\rangle
                +\partial_m(\rho^\gamma)\langle\psi'(v+2\theta cs)\rangle,\\
 \partial_t\langle\psi(v+2\theta cs)\rangle+\partial_m(\rho c\langle s\psi(v+2\theta cs)\rangle)
 &=(\partial_t v+\partial_m(\rho^\gamma))\langle\psi'(v+2\theta cs)\rangle .
\end{align*}
Since $\partial_t v+\partial_m(\rho^\gamma)=0$, integrating the
last equality with respect to $m$ and using \eqref{eq:ref}, we have
\begin{gather*}
 \frac d{dt} \int_{I} \langle \psi(v+2\theta cs) \rangle \dd m
 = -[\rho c \langle s \psi(v+2\theta cs) \rangle]_{x=-L}^{x=L} = 0,\\
 \int_{t}^{\infty} \lVert \partial_{\tau} v \rVert_{C^{1}} \dd \tau
 = \int_{t}^{\infty} \lVert (\sigma\partial_x-\bar Bx)((\partial_{x} \eta)^{-\gamma}) \rVert_{C^{1}} \dd \tau
  \leqslant C \int_{t}^{\infty}(1 + \tau)^{-\gamma} \dd \tau \leqslant C'(1 + t)^{1-\gamma},\\
 v_{\infty}'= \lim_{t \to \infty} \frac{\partial_{x} \eta}{t} \geqslant C^{-1}>0, \qquad
 \lVert v+2\theta cs-v_{\infty} \rVert_{\infty} \leqslant \lVert v - v_{\infty} \rVert_{\infty} + 2\theta\lVert c \rVert_{\infty} = O(t^{(1-\gamma)/2}).
\end{gather*}
Here the boundary term vanishes since $\rho c=O(\sigma^{\theta+1/2})$
at both ends. Letting $t\to\infty$ in the integral gives
\eqref{eq:kernel-law}. Since $v_\infty$ is strictly increasing,
its value at each $x$ is determined by the mass to the left of $x$,
\begin{equation*}
 \int_{-L}^{x} \dd m
  = \int_{I} \mathbf{1}_{\{v_{\infty} \leqslant v_{\infty}(x)\}} \dd m
  = \int_{I} \langle \mathbf{1}_{\{v_0+2\theta c(0,\cdot)s \leqslant v_{\infty}(x)\}} \rangle \dd m
  \qquad (x \in I)
\end{equation*}
and the values at $\pm L$ are then determined by continuity.

\underline{\textbf{Step 2.}} To see how $v_\infty(x)$ differs from $v_0(-x)$, let
$G_0(x)=v_0(-x)/c_R$. By \eqref{eq:incoming-iter-bound},
$G_0\to-V(-\,\cdot\,)$ in $C^{n+1}$, hence $G_0'\geqslant C^{-1}>0$
for $R$ large. We define the increasing function $G_\tau$ by the first
equality below. Changing $s$ to $-s$ and $x$ to $-x$, respectively,
and using \eqref{eq:kernel-law}, we have
\begin{align*}
\int_{I} \psi(G_{\tau}) \dd m &= \int_{I} \langle \psi(G_0(x) + 2\theta\tau c(0,-x)s) \rangle \dd m,\\
 G_{-\tau} &= G_{\tau}, \qquad G_{1/c_{R}} = v_{\infty}/c_{R}.
\end{align*}
Thus it suffices to expand $G_\tau$ at $\tau=0$ uniformly up to the two
end points. Changing the variable $x$ to $y=G_0(x)$, we put
\[
 B(G_0(x))=4\theta^2 c(0,-x)^2=4\gamma\theta^2\sigma(x)V'(-x)^{1-\gamma},\qquad
 \omega(G_0(x))=(4\gamma\theta^2)^{-\theta}\frac{V'(-x)}{G_0'(x)}.
\]
Then $\sigma^\theta\dd x=\omega(y)B(y)^\theta\dd y$ since $(\gamma-1)\theta=1$.
Thus $B$ has two simple zeros and $\omega$ is positive up to the
two ends. Since $n>\theta+20$, we can extend $B$ and $\omega$ by
their Taylor polynomials of degree sixteen at the two ends to fixed
neighborhoods, with uniform $C^{16}$ bounds. In these neighborhoods
$\omega>0$ and $B<0$ outside the interval.

Setting $y = z + \tau w$ gives the density of $G_{\tau}$,
\begin{equation*}
 p_\tau(z)=\frac{\displaystyle\int_{w^2<B(z+\tau w)}
       \omega(z+\tau w)\big(B(z+\tau w)-w^2\big)^{\theta-1/2}\dd w}
       {\displaystyle\int_{-1}^1(1-s^2)^{\theta-1/2}\dd s}.
\end{equation*}
On a fixed interval of $w$ containing the support, with $w^{2} > B(z + \tau w)$
at both ends, $\partial_{w}^{2}(B(z + \tau w) - w^{2}) = \tau^{2} B''(z + \tau w) - 2 \leqslant - 1$ for
$\lvert \tau \rvert$ sufficiently small. Expanding about the unique maximum point $w_{*}$
given by $2w_{*} = \tau B'(z + \tau w_{*})$ and changing $w$ into $\xi$, we have
\begin{align*}
B(z + \tau w) - w^{2} &= B_{\tau}(z) - \xi^{2}, \qquad B_{\tau}(z) = B(z + \tau w_{*}) - w_{*}^{2},\\
 \xi &= (w - w_{*}) \left(1 - \tau^{2} \int_{0}^{1} (1 - u)B'' \big(z + \tau(w_{*} + u(w - w_{*})) \big) \dd u \right)^{1/2},\\
 p_{\tau}(z) &= B_{\tau}(z)^{\theta}
 \left\langle \left.\omega(z + \tau w) \partial_{\xi} w \right|_{\xi = \sqrt{B_{\tau}(z)}\,s} \right\rangle
  \quad (B_{\tau} > 0), \qquad p_{\tau} = 0 \quad (B_{\tau} \leqslant 0).
\end{align*}
Since $w_*\in C^{15}$ and $\partial_w\xi=1+O(\tau^2)$,
$w(z,\tau,\xi)\in C^{14}$ and $\omega(z+\tau w)\partial_\xi w\in C^{13}$.
The average is even in $\sqrt{B_\tau}$. Applying
$\partial_u H(\sqrt u)=\tfrac12\int_0^1 H''(s\sqrt u)\dd s$
for even $H$ four times uses at most eight derivatives.
Thus $p_\tau/B_\tau^\theta$ is $C^4$ in $(z,\tau)$ up to the two simple zeros
$z_\pm(\tau)$ of $B_\tau$ and $p_\tau/B_\tau^\theta\sim1$ since $\omega\partial_\xi w\sim1$.

\underline{\textbf{Step 3.}} For $x$ close to the endpoints $\pm L$, we set $d=|G_\tau(x)-z_\pm(\tau)|$; integrating $p_\tau$ from $z_\pm(\tau)$ and making the change of variable $z=z_\pm(\tau)\mp sd$ gives
\begin{equation*}
 \left\lvert \int_{\pm L}^{x} \dd m \right \rvert^{1/(1 + \theta)}
  = d \left(\int_{0}^{1} s^{\theta}
 \left(\frac{B_{\tau}(z_{\pm} \mp sd)}{sd} \right)^{\theta}
 \frac{p_{\tau}}{B_{\tau}^{\theta}}(z_{\pm} \mp sd) \dd s \right)^{1/(1 + \theta)} .
\end{equation*}
Because $B_\tau(z_\pm\mp sd)/(sd)=\mp\int_0^1 B_\tau'(z_\pm\mp usd)\dd u\sim1$, we see that the right-hand side is $d$ multiplied by a uniformly positive $C^4$ function of $(d,\tau)$, so applying the implicit function theorem at $d=0$ together with $p_\tau>0$ in the interior yields the uniform bound $\sup_{x\in\overline I}\|G_\cdot(x)\|_{C^4}\leqslant C$.

Next, since $G_{-\tau}=G_\tau$, we differentiate the identity twice with respect to $\tau$ at $\tau=0$, and integrate by parts in $x$ using $\psi''(G_0)=(\psi'(G_0))'/G_0'$ and $\sigma^\theta B(G_0(x))/G_0'=O(\sigma^{\theta+1})$, this gives
\begin{align*}
\int_{I} \psi'(G_0) (\partial_\tau^2G_\tau)|_{\tau=0} \dd m
 &= \langle s^{2} \rangle \int_{I} B(G_0(x)) \psi''(G_0) \dd m
  = -\langle s^{2} \rangle \int_{I} \left(\frac{\sigma^{\theta} B(G_0(x))}{G_0'} \right)' \psi'(G_0) \dd x,\\
 G_{\tau} &= G_0 - \frac{\tau^{2} \langle s^{2} \rangle}{2 \sigma^{\theta}}
 \left(\frac{\sigma^{\theta} B(G_0(x))}{G_0'} \right)' + O(\tau^{4}).
\end{align*}
Since $G_0' > 0$, using $\psi'(G_0)$ as a test function uniquely determines the expression for $(\partial_\tau^2G_\tau)|_{\tau=0}$ within the interval $I$ (and, by extension, up to its two endpoints). Furthermore, by using the fact that $G_\tau$ is even in $\tau$ together with uniform $C^4$ bounds, we can derive an expression with a remainder of order $O(\tau^4)$ on $\overline{I}$. Next, we set $\tau=1/c_R$ and use the facts that $\langle s^2\rangle=1/(2\gamma\theta)$, $B(G_0(x))=4\gamma\theta^2\sigma V'(-x)^{1-\gamma}$, and $G_0'\to V'(-x)$ in $C^1$ to obtain
\begin{equation*}
 c_{R}^{2}(G_{1/c_{R}} - G_0)
  = -\theta (\sigma\partial_x-\bar Bx) \left(\frac{V'(-x)^{1-\gamma}}{G_0'} \right) + O(c_{R}^{-2})
  \to \theta \big[(\sigma\partial_x-\bar Bx)((V')^{-\gamma}) \big](-x).
\end{equation*}
Also, by Lemma~\ref{lem:tip-perturb}, we are able to perturb $v_0$ by at most $c_R^{-3}$ without altering the limiting velocity $v_\infty$. Denote the original Euler flow by the superscript $(0)$. For each
fixed $R$, by Theorem~\ref{thm:all} we can take the remaining
perturbation so small that
$c_R(\|v_0-(\partial_t\eta^{(0)})(0)\|_\infty+\|v_\infty-v_\infty^{(0)}\|_\infty)
\leqslant2c_R^{-2}$. Thus the change in the left hand side of
\eqref{eq:reflection} tends to zero as $R\to\infty$.
\end{proof}
In the rest of this section we use the variables of
Section~\ref{sec:tail} with $c=1$. In particular
\begin{gather*}
 s=\frac{\log(1+t)}{2\theta},\qquad
 f=\frac{\partial_x\eta}{1+t},\qquad g=\frac{\partial_x\eta^{(0)}}{1+t},
 \qquad z_j=P_j(f-g),\qquad F=(1+t)^\gamma(\mathcal F-\mathcal F^{(0)}).
\end{gather*}
On the dyadic intervals of Section~\ref{sec:finite} we again have
$\sqrt\sigma\sim r$. We use $D(S)$ from \eqref{eq:expansion-data} and recall
that $v_\infty=c_\infty(x+Z_\infty)$.

\begin{proposition}[Limiting displacement]\label{prop:tail-displacement}
For $\gamma > 2$, Theorem~\ref{thm:all} and Corollary~\ref{cor:bounded}
hold also for $\lambda_{*} = 2$. For some $\tau = \tau(\gamma, \alpha) > 0$
and centered $w_{\infty} \in C^{1}(\overline{I})$,
\begin{equation}\label{eq:tail-displacement}
 \lVert \eta - t v_{\infty} - w_{\infty} \rVert_{C^{1}}
  + (1 + t) \lVert \partial_{t} \eta - v_{\infty} \rVert_{C^{1}} \leqslant C(1 + t)^{-\tau}.
\end{equation}
Under the convergence of Theorem~\ref{thm:all}, $v_{\infty}, w_{\infty}$ vary
continuously in $C^{1}$, as do $\eta - tv_{\infty}$ and $(1 + t)(\partial_{t} \eta - v_{\infty})$
uniformly for $t \geqslant 0$ with each solution's own $v_{\infty}$.
\end{proposition}

\begin{proof}
Fix $\theta<d=\beta'<\min(1,2\theta)$ in \eqref{eq:displacement-first}.
As $\beta\uparrow\theta$, the right hand side of \eqref{eq:margin} tends to
$\min\{2,\theta+d,p_0,\theta+p_0/2\}>2\theta$. Thus we may take
\begin{equation}\label{eq:displacement-gap}
 d'=2\theta(1+\tau)<2,\qquad \tau>0.
\end{equation}
By Lemma~\ref{lem:decay-step} and \eqref{eq:displacement-first},
\begin{align}
 \lvert z_{2} \rvert_{r}&\leqslant CD(S)e^{-2\theta(1+\tau)s}, \qquad
 \partial_{s}(e^{2\theta s} z_{1}) = e^{2\theta s} z_{2}, \notag\\
 \lvert z_{1} \rvert_{r}&\leqslant CD(S)e^{-2\theta s} \left(1 + \int_{0}^{s} e^{-2\theta\tau v} \dd v \right)
  \leqslant C'D(S)e^{-2\theta s},\label{eq:displacement-final}
\end{align}
where $d' < \min_{j \geqslant 2} \lambda_{j} = 2$. Since $m_{*} = 1$ and
$\partial_{s} g = O(e^{-2\theta s})$ in $C^{1}$, the formula in the proof of
\eqref{eq:conormal-phase} gives $\lVert \partial_{x} U - \partial_{x} U^{(0)} \rVert_{C_{\sigma}^{1}}
 \leqslant CD(S)/(1+t)$. Integrating $\partial_{t} Z = U/b$ gives \eqref{eq:full-Z} with $\lambda_{*} = 2$.
By $P_2g=O(e^{-2s})$ and centering,
\begin{align*}
 2\theta\partial_s\partial_t\partial_x\eta
    &=P_2f=z_2+P_2g=O(e^{-2\theta(1+\tau)s}),\\
 \|\partial_t\eta(t')-\partial_t\eta(t)\|_{C^1}
    &\leqslant C\int_{s(t)}^{s(t')} e^{-2\theta(1+\tau)y}\dd y
      \leqslant C'(1+t)^{-1-\tau}\qquad(t'>t).
\end{align*}
For fixed $t,t'$ we let
$\kappa\to0$ as in Section~\ref{sec:improvement} and then
let $t'\to\infty$. Since the bound on
$\|\partial_t\eta-v_\infty\|_{C^1}$ is integrable in time, we have
\begin{align*}
 w_\infty&=\eta_0+\int_0^\infty(\partial_t\eta-v_\infty)\dd t,\\
 \|\eta-tv_\infty-w_\infty\|_{C^1}
 &\leqslant\int_t^\infty\|\partial_t\eta(t')-v_\infty\|_{C^1}\dd t'
   \leqslant C(1+t)^{-\tau}.
\end{align*}
This proves \eqref{eq:tail-displacement}. The last assertion follows
by first fixing $t$ large in these bounds and then using convergence
on $[0,t]$.
\end{proof}
\begin{proposition}[Leading acceleration]\label{prop:leading-accel}
Let $1 < \gamma \leqslant 2$ in Theorem~\ref{thm:all} or Corollary~\ref{cor:bounded}. Then $P_{\infty} = (\bar Bx-\sigma\partial_x)((v_{\infty}')^{-\gamma}) \in \mathcal{D}'(I)$ has a $C^{1}(\overline{I})$ representative, and for some $\tau > 0$, in $C^{1}(\overline{I})$ ($t \geqslant 1$),
\begin{align}
 t^{\gamma} \partial_{t}^{2} \eta &= P_{\infty} + O(t^{-\tau}), \qquad
 \partial_{t} \eta = v_{\infty} - \theta t^{1-\gamma} P_{\infty} + O(t^{1-\gamma-\tau}),\label{eq:leading-velocity}\\
 \eta &= t v_{\infty} - \frac{\theta t^{2-\gamma}}{2-\gamma} P_{\infty} + O(t^{2-\gamma-\tau}) \qquad (\gamma<2),
 \label{eq:leading-position}\\
 \eta &= t v_{\infty} - P_{\infty} \log (1 + t) + w_{\infty} + O(t^{-\tau}) \qquad (\gamma=2),
 \label{eq:leading-log}
\end{align}
with centered $w_{\infty} \in C^{1}(\overline{I})$ ($\gamma=2$). In \eqref{eq:all-closeness} and \eqref{eq:full-Z}, $(1 + t)^{-\lambda_{*}/2}$ may be replaced by
\begin{equation*}
 \begin{cases}
  (1 + t)^{1-\gamma}, & \gamma<2,\\
  (1 + \log (1 + t))/(1 + t), & \gamma=2,
 \end{cases}
\end{equation*}
with reciprocal weight on the left of \eqref{eq:all-closeness}. Under Theorem~\ref{thm:all}, the limiting functions vary continuously in $C^{1}(\overline{I})$, as do
\begin{equation*}
 (1 + t)^{\gamma-1}(\partial_{t} \eta - v_{\infty}), \qquad
 \begin{cases}
 (1 + t)^{\gamma-2}(\eta - t v_{\infty}), &\gamma<2,\\
 \eta - t v_{\infty} + P_{\infty} \log (1 + t), &\gamma=2,
 \end{cases}
\end{equation*}
uniformly on $[0, \infty)$, each solution using its own coefficients.
\end{proposition}

\begin{proof}
In Lemma~\ref{lem:decay-step} take $\beta$ just below $\min (2, \theta)$,
$\beta_{2}$ just above $2$, $\theta+\beta, \theta + \beta_{2} \notin \mathbb{Z}$ and $\xi$ small.
Use \eqref{eq:leading-gap} with $(d, d') = (\beta, \beta_{2})$ if $\theta > 1$,
and first $(\beta, 3/2)$ and then $(3/2, \beta_{2})$ if $\theta = 1$.
Indeed for $\theta > 1$, $\theta+\beta, 2 \beta, \beta + p_{0}/2 > 2$ and
$\theta + 2 < \min (1 + p_{0}, p_{0} + \theta)$ if $\theta < 2$, $\theta + 2 < p_{0}$ otherwise.
For $\theta = 1$, $p_{0} > 2$ suffices as $\beta \uparrow 1$, $\beta_{2} \to 2$.
In the latter case, $\lambda_{j} \geqslant 2 > 3/2$ for $j \geqslant 1$, so
\eqref{eq:descent} gives the estimates required at $d = 3/2$.
By \eqref{eq:decay-improvement} and \eqref{eq:descent}, as $\lambda_{i} \geqslant 4 > \beta_{2}$ for $i \geqslant 3$,
\begin{align}
 \lvert z_{j} \rvert_{r} &\leqslant C D(S) e^{-\beta_{2}s} \qquad (3 \leqslant j \leqslant M/2),
 \label{eq:leading-z3}\\
 \lvert z_{j} \rvert_{r} &\leqslant C D(S) e^{-\beta_{2}s} \min (1, (e^{-s}/r)^{\theta})
  \qquad (\theta \geqslant 2,\ j_{*} \leqslant j \leqslant M/2).\label{eq:leading-high}
\end{align}
Since $\partial_{s}(e^{2s} z_{2}) = e^{2s} z_{3}$ and $\beta_{2} > 2$, we have
$\lvert z_{2} \rvert_{r} \leqslant CD(S)e^{-2s}$. Integration of $\partial_{s}(e^{2\theta s} z_{1}) = e^{2\theta s} z_{2}$
then yields $\lvert z_{1} \rvert_{r} \leqslant CD(S)e^{-2\theta s}(1 + \int_{0}^{s} e^{(2 \theta - 2)y} \dd y)
  \leqslant CD(S)e^{-2s}(1 + s \mathbf{1}_{\{\theta = 1\}})$.

For $1 \leqslant \theta < 2$, $m_{*} = 1$ and interval embedding suffices.
For $\theta \geqslant 2$ repeat the proof of Proposition~\ref{prop:conormal-recovery}
using \eqref{eq:leading-high} with $\beta_{2}$ in $w_{k}, Q_{k}$. For $2 \leqslant k \leqslant m_{*}$
and $j \geqslant j_{*}$,
\begin{equation*}
 2 < \theta + \beta_{2} - k < 2 \theta, \qquad \beta_2<\min(\beta+2,\theta+2\delta), \qquad
 P_{j} g = 4\theta^2e^{-2s} \mathcal K P_{j - 2}(g^{-\gamma}) = O(e^{-(\theta+\beta+2)s})
\end{equation*}
by \eqref{eq:g-exp}, also after spatial differentiation. Thus the translated
$P_{j} g$ is $O(e^{-\beta S_{0}} w_{k})$. In \eqref{eq:conormal-coef} only $\lambda = 2$ changes,
\begin{align*}
\lvert u_{2} \rvert &\leqslant C B e^{-2s} \left(1 + \int_{0}^{s} e^{(2 - \beta_{2})v} \dd v \right)
  \leqslant C B e^{-2s},\\
 \lvert u_{\lambda} \rvert &\leqslant C B e^{-\beta_{2}s}
             \min \big(1, (e^{-s}/r)^{\lambda - \beta_{2}} \big) \qquad (\lambda \geqslant 4).
\end{align*}
Since $P_j(-\lambda)=0$ for every even integer $0\leqslant\lambda<\theta+\beta_2-k$,
the terms with only one positive exponent vanish. In each remaining
product of modes, we have at least two positive exponents with sum
at least $\theta+\beta_2-k$. For $r\geqslant e^{-s}$, we write
$e^{-2s}=r^2(e^{-s}/r)^2$ and
$e^{-\beta_2s}(e^{-s}/r)^{\lambda-\beta_2}=r^{\beta_2}(e^{-s}/r)^\lambda$.
Since $2<\beta_2<4$, we then have
\begin{equation*}
 e^{-4s} \leqslant e^{-\beta_{2}s} \quad (r < e^{-s}), \qquad
 r^{4}(e^{-s}/r)^{\theta + \beta_{2} - k} \leqslant r^{\beta_{2}}(e^{-s}/r)^{\theta + \beta_{2} - k} \quad (r \geqslant e^{-s}),
\end{equation*}
and this yields \eqref{eq:conormal-pressure}. 
We then obtain as in the proof of \eqref{eq:conormal-output} that
\begin{align*}
 &\max_{j_*\leqslant j\leqslant M/2-k}
      \sup w_k^{-1}|(\sigma\partial_x)^kz_j|\\
 &\quad\leqslant C_kD(S)+\big(Ce^{-\beta S_0}+C_kD(S)\big)
     \max_{j_*\leqslant j\leqslant M/2-k}
     \sup w_k^{-1}|(\sigma\partial_x)^kz_j| 
\end{align*}
by $\max (1, r e^s)^{2} w_{k - 2} = w_{k}$ and $e^{-2(\theta+\delta)s} \leqslant Cw_{k}$,
where the sup are taken over $I$ and any bounded interval of the
translated time starting at zero. Choosing $S_0$ large and then $D(S)$
small so that $Ce^{-\beta S_0}+C_kD(S)\leqslant1/2$, we get the
bound $2C_kD(S)$. Descending in $j$ as above gives
\[
 |(\sigma\partial_x)^k (f-g)|+e^{2s}|(\sigma\partial_x)^k z_1|\leqslant C_kD(S).
\]
Substituting these estimates into the formula for $\partial_{x} U$ in the proof of
\eqref{eq:conormal-phase} and integrating $\partial_{t} Z = U/b$, we get the asserted rates
in view of $\int_{s}^{\infty} e^{-2v}(1 + v \mathbf{1}_{\{\theta = 1\}}) \dd v
  \leqslant C e^{-2s}(1 + s \mathbf{1}_{\{\theta = 1\}})$.

Since $\beta_{2} < 2 + \beta$, by centering and \eqref{eq:leading-z3},
\begin{align*}
 &(1+t)^\gamma\partial_t^2\partial_x\eta
      =\frac{e^{2s}}{4\theta^2}P_2 f,\qquad
 \partial_s(e^{2s}P_2 f)=e^{2s}P_3 f,\\
 &P_3g=4\theta^2e^{-2s}\mathcal K\partial_s(g^{-\gamma})=O(e^{-(2+\beta)s}),\\
 &\big\|[(1+t)^\gamma\partial_t^2\eta]_{s}^{s'}\big\|_{C^1}
  \leqslant C\int_{s}^{s'}e^{-(\beta_2-2)y}\dd y \qquad(s'>s).
\end{align*}
Since $\partial_{x} \eta/t \to v_{\infty}' > 0$ and
$\epsilon t^{\gamma} \sigma^{\delta}(\partial_{x} \eta)^{-\alpha - 1} \partial_{t} \partial_{x} \eta
 = O(t^{\gamma - \alpha - 1})$, \eqref{eq:main-map} identifies the limit in $\mathcal{D}'(I)$
as $P_{\infty} = (\bar Bx-\sigma\partial_x)((v_{\infty}')^{-\gamma})$. Thus $P_{\infty} \in C^{1}(\overline{I})$
and $t^{\gamma} \partial_{t}^{2} \eta = P_{\infty} + O(t^{-\tau})$ there for
$0 < \tau < \min (1, (\beta_{2} - 2)/(2 \theta))$. Take also $\tau < 2-\gamma$ when $\gamma<2$.
Integrating in time, we have
\begin{align*}
 v_{\infty} - \partial_{t} \eta
 &= \int_{t}^{\infty} r^{-\gamma}(P_{\infty} + O(r^{-\tau})) \dd r
  = \theta t^{1-\gamma} P_{\infty} + O(t^{1-\gamma-\tau}),\\
 \left\lVert \eta - tv_{\infty} + \frac{\theta t^{2-\gamma}}{2-\gamma} P_{\infty} \right \rVert_{C^{1}}
 &\leqslant C + C \int_{1}^{t} r^{1-\gamma-\tau} \dd r \leqslant C't^{2-\gamma-\tau} \quad (\gamma<2),\\
 \partial_{t}(\eta - tv_{\infty} + P_{\infty} \log (1 + t))&= O(t^{-1 - \tau} + t^{-2}) \qquad (\gamma=2),\\
 \lVert \eta - tv_{\infty} + P_{\infty} \log (1 + t) - w_{\infty} \rVert_{C^{1}}
 &\leqslant C \int_{t}^{\infty} r^{-1 - \tau} \dd r \leqslant C't^{-\tau} \qquad (\gamma=2),
\end{align*}
where $w_{\infty} = \eta_{0} + \int_{0}^{\infty}((\partial_{t} \eta)(r) - v_{\infty} + P_{\infty}/(1 + r)) \dd r$
is centered. This proves \eqref{eq:leading-position} and \eqref{eq:leading-log}.
The convergence of $(\gamma-1)t^{\gamma-1}(v_{\infty} - \partial_{t} \eta)$ to $P_{\infty}$, and then of
$\eta - tv_{\infty} + P_{\infty} \log (1 + t)$ to $w_{\infty}$ if $\gamma=2$, is uniform in the data.
Continuity on bounded time intervals now gives the assertions on $[0, \infty)$.
\end{proof}
\subsection{Asymptotic expansion of the particle positions}
\label{sec:all-displacement}\label{sec:position-corrections}
For the data in Theorem~\ref{thm:all} and Corollary~\ref{cor:bounded},
the orders $(N,k)$ in Theorem~\ref{thm:general-continuation} satisfy
$k\geqslant2$ and $N-4-2\lceil\theta\rceil\geqslant6$.
Thus \eqref{eq:general-compact} applies with $i\leqslant1$, $j\leqslant2$.
By uniqueness we have convergence of $\partial_t^j\partial_x\eta$
in $C([0,T];C_\sigma^1)$ for the approximations and, by the same
theorem, for the solutions.

\begin{proposition}[Particle positions through the constant term]\label{prop:all-displacement}
Suppose $\theta>1$ and the hypotheses of Theorem~\ref{thm:all} or
Corollary~\ref{cor:bounded} hold. Recall that $N_\theta=\lfloor\theta\rfloor$.
There exist profiles $B_{n}$ $(1 \leqslant n < \theta)$ and $B_{\log}, w_{\infty}$ satisfying
\begin{align*}
&B_{n}, B_{\log}, w_{\infty} \in C^{1}(\overline{I}), \qquad
 \sigma \partial_{x}^{2}(B_{n}, B_{\log}, w_{\infty}) \in C^{0}(\overline{I}),\\
 &(B_{n}, 1)_{\sigma^{\theta}} = (B_{\log}, 1)_{\sigma^{\theta}} = (w_{\infty}, 1)_{\sigma^{\theta}} = 0, \qquad
 B_{\log} = 0 \quad (\theta \notin \mathbb{N}),
\end{align*}
such that, for every $0 < \tau < \min \big\{\alpha - \gamma,\,1/2,\,(N_\theta + 1)/\theta - 1 \big\}$,
\begin{equation}\label{eq:all-displacement}
 \eta = t v_{\infty} + \sum_{1 \leqslant n < \theta} t^{1 - n/\theta} B_{n}
           + B_{\log} \log t + w_{\infty} + O(t^{-\tau}),
\end{equation}
where the remainder and its first two time derivatives are bounded by
$Ct^{-\tau - i}$, $i = 0, 1, 2$, in the norm
$\lVert u \rVert_{C^{1}(\overline{I})} + \lVert \sigma \partial_{x}^{2} u \rVert_{C^{0}(\overline{I})}$ for $t \geqslant 1$.
Under the convergence of Theorem~\ref{thm:all}, $v_{\infty}, B_{n}, B_{\log}, w_{\infty}$
vary continuously in this norm. After subtraction of the growing terms
in \eqref{eq:all-displacement}, convergence in the same norm is uniform for $t \geqslant 1$.
\end{proposition}

\begin{proof}
\underline{\textbf{Step 1.}} We carry out the proof for $\theta\geqslant1$, including the
case $\theta=1$ for later use. Take $\beta$ as in
Proposition~\ref{prop:leading-accel}, sufficiently close to
$\min(2,\theta)$ from below, and choose
\begin{align*}
 k&= 1 + \lfloor \theta/2 \rfloor, \qquad \theta < 2k \leqslant 2 \theta, \qquad \theta + d_{f} \ne \lambda_{j},\\
 2 \theta(1 + \tau)&< d_{f} < \min \{3 \theta, 2(N_\theta + 1), 2\theta+2\delta + \min (2, 2 \delta, 2k - \theta)\}.
\end{align*}
Here $2k = 2 \theta$ only for $\theta = 1, 2$, and in the present proposition we can take $d_{f} < 2\theta+2\delta$.

We first integrate the factors of $P_{M/2}$. Suppose that
$P_{M/2}u=O(B e^{-\omega s})$ for $s\geqslant S$, $\omega\ne\lambda_i$ for
$i<M/2$, and $|\partial_s^i u(S)|\leqslant B$ for $i<M/2$.
For each distinct value $\lambda$ among the $\lambda_i$, $0\leqslant i<M/2$,
put $m_\lambda=\#\{0\leqslant i<M/2:\lambda_i=\lambda\}$. In each of the
norms below we obtain, through $M/2$ derivatives in $s$,
\[
 u=\sum_{\lambda<\omega}e^{-\lambda s}\sum_{\ell=0}^{m_\lambda-1}
       s^\ell u_{\lambda,\ell}+O(B e^{-\omega s}),\qquad |u_{\lambda,\ell}|\leqslant C_S B .
\]
Indeed, for $(\partial_s+\lambda_j)v=G=O(B e^{-\omega s})$ we use
\eqref{eq:descent} if $\lambda_j>\omega$. If $\lambda_j<\omega$, we use
\begin{align*}
 v(s) &= e^{-\lambda_j s} \left(e^{\lambda_j S} v(S) + \int_{S}^{\infty} e^{\lambda_j y} G(y) \dd y \right)
  - e^{-\lambda_j s} \int_{s}^{\infty} e^{\lambda_j y} G(y) \dd y,\\
   e^{-\lambda_j s} \int_{s}^{\infty} e^{\lambda_j y} \lvert G(y) \rvert\dd y &\leqslant \frac{CB e^{-\omega s}}{\omega - \lambda_j}.
\end{align*}
Since $(\partial_s+\lambda_j)(e^{-\lambda s}s^i)=e^{-\lambda s}(\partial_s+\lambda_j-\lambda)s^i$,
a forcing $e^{-\lambda s}s^i$ gives $e^{-\lambda s}$ times a polynomial
of degree $i$ for $\lambda_j\ne\lambda$ and $e^{-\lambda s}s^{i+1}/(i+1)$
otherwise. From these first order equations we obtain the estimates for the derivatives
with respect to $s$ one order at a time.

We have $P_{M/2}g=O(e^{-(2+\theta+\beta)s})$ by \eqref{eq:g-exp} and the
equation for $g$. Choose $2k<\omega<2k+2$, with $\omega<2\theta$ in case $k<\theta$.
It follows that
\begin{equation*}
 \lvert P_{M/2} f \rvert_{r} \leqslant \lvert P_{M/2}(f - g) \rvert_{r} + \lvert P_{M/2} g \rvert_{r} \leqslant C e^{-\omega s} r^{-\theta},
  \qquad
 \begin{cases}
 \omega < \beta_{2}, &\theta = 1,\\
 \omega = \theta+\beta, &1 < \theta < 2,\\
 \omega < \min (\theta + \beta_{2}, 2+\theta+\beta), &\theta \geqslant 2,
 \end{cases}
\end{equation*}
where we have used \eqref{eq:leading-z3}, \eqref{eq:tail-low} and
\eqref{eq:leading-high} in the three cases, respectively. We invert the factors one at a time and obtain
\begin{equation}\label{eq:corrector-even}
 \left\lvert P_{i} \left(f - \sum_{j = 0}^{k} f_{2j} e^{-2js}
              - \mathbf{1}_{\{k = \theta\}} s f_{\log} e^{-2ks} \right) \right \rvert_{r}
  \leqslant C e^{-\omega s} r^{-\theta} \qquad (0 \leqslant i \leqslant M/2).
\end{equation}
The coefficients agree on overlaps by uniqueness. In the translated time $y$,
\begin{equation*}
 \left\lvert \det \left(\left.\partial_{y}^{i}(y^{\ell} e^{-\lambda y}) \right \rvert_{y = 0} \right)_{i, (\lambda, \ell)} \right \rvert
  = \prod_{\lambda < \lambda' < \omega}(\lambda' - \lambda)^{m_{\lambda} m_{\lambda'}} > 0,
  \qquad 0 \leqslant \ell < m_{\lambda}, \quad 0 \leqslant i < \sum_{\lambda < \omega} m_{\lambda} .
\end{equation*}
Indeed, for $m_{\lambda} = 2$ take the difference quotient of two columns in the
Vandermonde determinant and let the two shifts coincide. Thus at $s = \max (S, -\log r)$,
\begin{align*}
 \sum_{j < k} r^{2j} \lvert f_{2j} \rvert_{r} + r^{2k}
 \big(\lvert f_{2k} + \mathbf{1}_{\{k = \theta\}} s f_{\log} \rvert_{r} +
 \mathbf{1}_{\{k = \theta\}} \lvert f_{\log} \rvert_{r} \big)
 &\leqslant C_{S} \Big(\sum_{i = 0}^{M/2} \lvert \partial_{s}^{i} f \rvert_{r} + r^{\omega - \theta} \Big)
  \leqslant C_{S}',
\end{align*}
by \eqref{eq:corrector-even}, \eqref{eq:tail-low} and $\omega > \theta$. Also $\inf f_{0} > 0$. We claim
\begin{equation}\label{eq:corrector-space}
 \lvert f_{2j} \rvert_{r, i} \leqslant Cr^{-2j} \qquad (0 \leqslant j < k,\ i + 2j \leqslant 2k + 2).
\end{equation}
\par\underline{\textbf{Step 2.}} Write $[z^{j}]$ for the coefficient of $z^{j}$ at zero. Comparing powers of $e^{-s}$ in $P_{2} f = 4\theta^2e^{-2s} \mathcal K(F + g^{-\gamma})$ in the sense of distributions gives, since $2\theta+2\delta > 2k$ and $P_{2}(s e^{-2\theta s}) = -2 \theta e^{-2\theta s}$,
\begin{equation}\label{eq:corrector-elliptic}
 G_{j} = [z^{j}] \left(\sum_{i = 0}^{j} f_{2i} z^{i} \right)^{-\gamma}, \qquad
 4\theta^2 \mathcal K G_{j} = \begin{cases}
  P_{2}(-2j - 2) f_{2j + 2}, &j + 1 < \theta,\\
 -2 \theta f_{\log}, &j + 1 = \theta
 \end{cases} \quad (0 \leqslant j < k).
\end{equation}
For $i \geqslant 3$, $i + 2j \leqslant 2k + 2$, use \eqref{eq:conormal-ell} and induction on $i$. With $f_{\log}$ in place of $f_{2j + 2}$ when $j + 1 = \theta$, we have
\begin{align*}
 \lvert G_{j} \rvert_{r, i} &\leqslant C \big(\lvert G_{j} \rvert_{r, i - 1} + r^{2} \lvert f_{2j + 2} \rvert_{r, i - 2} \big)
  \leqslant C(r^{-2j} + r^{2} r^{-2j - 2}),\\
 f_{2j} &= [z^{j}] \left(\sum_{\ell = 0}^{j} G_{\ell} z^{\ell} \right)^{-1/\gamma}
  = \sum_{n = 0}^{j} \binom{-1/\gamma}{n} G_{0}^{-1/\gamma - n}
 [z^{j}] \left(\sum_{\ell = 1}^{j} G_{\ell} z^{\ell} \right)^{n}.
\end{align*}
As $(i - 2) + 2(j + 1) = i + 2j$ and $\prod r^{-2j_{\ell}} = r^{-2j}$ for
$\sum j_{\ell} = j$, the $H^{i}$ product bound gives \eqref{eq:corrector-space}.
For $0 \leqslant n < k$ put
\begin{align}
 A_{n} &= -[z^{n}] \left\{\gamma \Big(\sum_{i = 0}^{n} f_{2i} z^{i} \Big)^{-\gamma - 1}
 \sum_{l = 1}^{n} z^{l} \partial_{x} U_{l} +
 \tfrac{\epsilon}{2\theta} \chi_{\kappa} \Big(\sum_{i = 0}^{n} f_{2i} z^{i} \Big)^{-\alpha - 1}
 \sum_{i = 0}^{n} (2 \theta - 2i)f_{2i} z^{i} \right\}, \notag\\
 U_{n + 1} &= -\theta^2(\sigma\partial_x-\bar Bx) A_{n}/\big[(\theta+\delta+n+1)(\delta+n+1) \big].\label{eq:corrector-coeff}
\end{align}
On each interval with $\sigma\sim r^2$, we have
\[
 |\chi_\kappa|_r\sim\chi_\kappa(x)
 \sim r^{2\ell_\chi}(r^2+\kappa)^{\delta-\ell_\chi}\leqslant C r^{2\delta}.
\]
Indeed, \eqref{eq:reg} gives the pointwise comparison and bounds
the first two conormal derivatives by $C\chi_\kappa$.
Using $\lvert (\sigma \partial_{x})^{i} \chi_{\kappa} \rvert \leqslant C \chi_{\kappa}$,
$\lvert (\sigma \partial_{x})^{i} \sigma^{-1} \rvert \leqslant C \sigma^{-1}$ and
$\lvert \partial_{x} U_{l} \rvert_{r, i} \leqslant Cr^{-2} \lvert U_{l} \rvert_{r, i + 1}$ gives inductively
\begin{align*}
 \lvert A_{n} \rvert_{r, i} &\leqslant C \epsilon |\chi_\kappa|_r r^{-2n}
  + C \sum_{l = 1}^{n} r^{-2(n - l)} \lvert \partial_{x} U_{l} \rvert_{r, i}
  \leqslant C \epsilon |\chi_\kappa|_r r^{-2n} &&(i + 2n \leqslant 2k + 2),\\
 \lvert U_{l} \rvert_{r, i} &\leqslant C \lvert A_{l - 1} \rvert_{r, i + 1}
  \leqslant C \epsilon |\chi_\kappa|_r r^{2 - 2l} &&(i + 2l \leqslant 2k + 3).
\end{align*}
\par\underline{\textbf{Step 3.}} With $\psi$ as in Section~\ref{sec:faster}, set
\begin{equation*}
 \mathcal{U} = \psi \sum_{l = 1}^{k} e^{-2(\theta+\delta+l)s} U_{l}, \qquad
 \mathcal{A} = \psi \sum_{n = 0}^{k - 1} e^{-2(\theta+\delta+n)s} A_{n}.
\end{equation*}
Since $3 + 2l \leqslant 2k + 3$ for $1 \leqslant l \leqslant k$, \eqref{eq:corrector-coeff} and $(\sigma\partial_x-\bar Bx)(\psi A_{l - 1}) = \psi (\sigma\partial_x-\bar Bx) A_{l - 1} + (\sigma \partial_{x} \psi)A_{l - 1}$ give
\begin{align*}
 \lvert \partial_{s}^{j} \partial_{x} \mathcal{U} \rvert_{r} &\leqslant C \epsilon |\chi_\kappa|_r e^{-2(\theta+\delta)s} \mathbf{1}_{\{r \gtrsim e^{-s}\}} \sum_{l = 1}^{k} (e^{-s}/r)^{2l}\\
  &\leqslant C \epsilon |\chi_\kappa|_r e^{-2(\theta+\delta)s} \min (1, (e^{-s}/r)^{2})
  \leqslant C \epsilon e^{-2(\theta+\delta+\min(1,\delta))s},\\
 \mathcal{R}_{\psi}
 &\coloneqq -\partial_{s}(\partial_{s} + 2 \theta) \mathcal{U} - 4\theta^2 e^{-2s} (\sigma\partial_x-\bar Bx) \mathcal{A}\\
 &= -\sum_{l = 1}^{k} e^{-2(\theta+\delta+l)s}
 \Big[\big(\partial_{s}^{2} \psi + (-2\theta-4\delta-4l) \partial_{s} \psi \big)U_{l}
                           + 4\theta^2(\sigma \partial_{x} \psi)A_{l - 1} \Big],\\
 \lvert \partial_{s}^{j} \mathcal{R}_{\psi} \rvert_{r} + e^{-2s} \lvert \partial_{s}^{j} \partial_{x} \mathcal{R}_{\psi} \rvert_{r}
 &\leqslant C \epsilon e^{-2(\theta+2\delta+1)s} \mathbf{1}_{\{r \sim e^{-s}\}}.
\end{align*}
Put $u=f-g-\partial_x\mathcal U$. Increasing $S$ if necessary, we have $g+u>0$ uniformly. On finite intervals
$\mathcal{U}, \mathcal{A}$ vanish near both ends and belong locally to $H^{3}, H^{4}$
also after time differentiation. Since
$P_j u=\partial_xP_j(W-\mathcal U)$,
it follows from \eqref{eq:tail-eq} that
\begin{gather}
 (\partial_{s} + \lambda_{j + 1}) P_{j+1}(W-\mathcal U)
  = -4\theta^2e^{-2s} (\sigma\partial_x-\bar Bx) P_j(F-\mathcal A) + P_j(\partial_s+2)\mathcal R_\psi,\label{eq:corrector-equation}\\
 F - \mathcal{A} = (g+u)^{-\gamma} - g^{-\gamma} + \mathcal{R}, \qquad
 \mathcal{R} = f^{-\gamma} - (g+u)^{-\gamma} - \tfrac{\epsilon}{2\theta} e^{-2(\theta+\delta)s}\chi_\kappa f^{-\alpha - 1}(\partial_{s} f + 2 \theta f) - \mathcal{A}.\notag
\end{gather}
In $P_{j} \mathcal{R}$ set $P_i u = 0$ for $i > M/2$ after
\eqref{eq:power-tail}--\eqref{eq:visc-tail}, giving $\mathcal{R}_{j}^{0}$. We claim
\begin{equation}\label{eq:corrector-residual}
 \lvert \mathcal{R}_{j}^{0} \rvert_{r} \leqslant C \epsilon(1 + s)e^{-2(\theta+\delta)s} r^{2 \delta}
 \min \{1, (e^{-s}/r)^{2k}\}, \qquad 0 \leqslant j \leqslant M.
\end{equation}
For $r \leqslant C e^{-s}$ use $|\chi_\kappa|_r \leqslant Cr^{2 \delta}$ and the bounds for
$\partial_{x} \mathcal{U}, \mathcal{A}$ and their time derivatives. For $r \geqslant C e^{-s}$ take
$C$ large enough that $\psi = 1$ and the sum through $j = k - 1$ in \eqref{eq:corrector-even}
is at least $\inf f_{0}/2$. Putting $z = (e^{-s}/r)^{2}$, we have
\begin{align*}
 &f^{-\gamma} - (g+u)^{-\gamma} + \gamma f^{-\gamma - 1} \partial_{x} \mathcal{U}
  = -\gamma(\gamma + 1)(\partial_{x} \mathcal{U})^{2}
 \int_{0}^{1}(1 - v)(f - v \partial_{x} \mathcal{U})^{-\gamma - 2} \dd v,\\
 &\epsilon^{2} e^{-4(\theta+\delta)s} r^{4 \delta}
  = \epsilon^{2} e^{-2(\theta+\delta)s} r^{2 \delta} z^{k} e^{-2(\theta+\delta-k)s} r^{2k + 2 \delta}
  \leqslant C \epsilon e^{-2(\theta+\delta)s} r^{2 \delta} z^{k},\\
 &e^{-\omega s} r^{-\theta} = z^{k} e^{-(\omega-2k)s} r^{2k - \theta} \leqslant z^{k},
\end{align*}
since $2\theta+2\delta, \omega > 2k > \theta$ and $e^{-s} \leqslant r \leqslant 1$.
The first inequality bounds the quadratic term. In the linear and viscous
terms the error in $P_{i} f$ is multiplied by $O(\epsilon e^{-2(\theta+\delta)s} r^{2 \delta})$.
For $i \leqslant M/2$ retaining $j < k$ in \eqref{eq:corrector-even}
gives error $O((1 + s)z^{k})$ by the second inequality and $s \geqslant - \log r$.
For $i > M/2$ we have $P_{i}(g + \partial_{x} \mathcal{U}) = O(z^{k})$ and $P_{i}(-2j) = 0$ for $j < k$.
By \eqref{eq:corrector-space} and the bounds following \eqref{eq:corrector-coeff},
\begin{align*}
 \lvert r^{2i} f_{2i} \rvert_{r}&\leqslant C \quad (i < k), \qquad
 \lvert r^{2l} \partial_{x} U_{l} \rvert_{r} \leqslant C \epsilon r^{2 \delta} \quad (1 \leqslant l \leqslant k),\\
 e^{2(\theta+\delta)s} \mathcal{A}&= \sum_{n = 0}^{k - 1} z^{n} r^{2n} A_{n}, \qquad
 e^{2(\theta+\delta)s} \partial_{s}(e^{-2(\theta+\delta)s} z^{n}) = -2(\theta+\delta+n)z^{n} .
\end{align*}
The coefficient of $z^{n}$ in the linearized pressure and the viscous term divided by $e^{-2(\theta+\delta)s}$
is $r^{2n} A_{n}$ by \eqref{eq:corrector-coeff}. Thus all powers below $k$
cancel, also after applying $P_{j}$, proving \eqref{eq:corrector-residual}.

\underline{\textbf{Step 4.}} For $j < M/2$, $P_{j} \mathcal{R} = \mathcal{R}_{j}^{0}$. For $M/2 \leqslant j \leqslant M$,
\begin{equation}\label{eq:corrector-high}
 \left\lvert \frac{2\theta(P_{j} \mathcal{R} - \mathcal{R}_{j}^{0})}{\epsilon e^{-2(\theta+\delta)s}\chi_\kappa}
                 + f^{-\alpha - 1} P_{j+1} u \right \rvert_{r}
  \leqslant C \sum_{M/2 < i \leqslant j} \lvert P_i u \rvert_{r}
  \qquad (\epsilon > 0).
\end{equation}
Here $2(M/2 + 1) > M + 1$, only $ - \tfrac{\epsilon}{2\theta} e^{-2(\theta+\delta)s}\chi_\kappa f^{-\alpha - 1} \partial_{s} f$ produces $P_{j+1} u$, and $\chi_{\kappa} \sim |\chi_\kappa|_r$ gives
\begin{align*}
 \frac{f^{-\gamma}-(g+u)^{-\gamma}}{\epsilon e^{-2(\theta+\delta)s}\chi_\kappa}
 &=-\gamma\frac{\partial_x\mathcal U}{\epsilon e^{-2(\theta+\delta)s}\chi_\kappa}
                  \int_0^1(f-v\partial_x\mathcal U)^{-\gamma-1}\dd v,\\
 \left|\partial_s^i\left(\frac{\partial_x\mathcal U}{\epsilon e^{-2(\theta+\delta)s}\chi_\kappa}\right)\right|_r
 &\leqslant C\qquad(\epsilon>0),\qquad \mathcal R=0\qquad(\epsilon=0).
\end{align*}
We now increase $d$ from $\beta$ to $d_f$ in finitely many steps.
We choose the successive values $d,d'$ so that $0<d'-d<1/2$
and none of $d,d',\theta+d,\theta+d'$ is a shift $\lambda_j$.
We then take $\xi>0$ so small that
\begin{align*}
 \theta + d_{f} + 4 \xi&< \min (4 \theta, 2\theta+2\delta + 2k, 3\theta+4\delta, M/2 - 2),\\
 d_{f} + 4 \xi&< 2\theta+2\delta + \min (2, 2 \delta), \qquad d' - d + 4 \xi < \min (1, \beta, \theta+\delta).
\end{align*}
We shall prove the following three estimates first for $d=\beta$
and then for $d'$ assuming that they hold for $d$, where $M/2\leqslant j\leqslant M-2$,
\begin{equation}\label{eq:corrector-induction}
 \lVert P_M u \rVert_{L^{2}(\sigma^{\theta + 1} \dd x)} \leqslant CD(S)e^{-(2+\theta+d)s}, \quad
 \lvert P_j u \rvert_{r} \leqslant CD(S)e^{-(d+\theta)s}r^{-\theta},
  \quad \lvert P_{M/2} u \rvert_{r} \leqslant CD(S)e^{-ds}.
\end{equation}
At $d = \beta$ use Proposition~\ref{prop:tail}, $2\theta+2\delta > \theta+\beta$ and
\begin{equation*}
 \lVert \partial_{s}^{i} \partial_{x} \mathcal{U} \rVert_{L^{2}(\sigma^{\theta + 1} \dd x)}^{2} \leqslant C \epsilon^{2} e^{-4(\theta+\delta+1)s} \sum_{r} r^{2 \theta}.
\end{equation*}
Since $\lambda_{i} > 2 + \theta + d_{f}$ for $i \geqslant M/2$, \eqref{eq:descent} gives
\begin{align*}
 \max_{M/2\leqslant i\leqslant M}\|P_i u\|_{L^2(\sigma^{\theta+1}\dd x)}
 &\leqslant C D(S) e^{-(2+\theta+d)s},\\
 |P_{M/2} u|_r &\leqslant C D(S) e^{-ds} \min\{1,(e^{-s}/r)^\theta\},\qquad
 \max_{1\leqslant i\leqslant M/2}|P_i u|_r\leqslant C D(S) e^{-\beta s} .
\end{align*}
For $\omega = d, \theta+d$, integration as in
\eqref{eq:corrector-even} gives by \eqref{eq:corrector-induction}
\begin{gather*}
 u^{*}(s, \tau) = \sum_{\lambda < \omega} e^{-\lambda s} e^{-\lambda \tau} \sum_{\ell = 0}^{m_{\lambda} - 1}(s + \tau)^{\ell} u_{\lambda,\ell}
  = \sum_{\lambda < \omega} \sum_{\ell = 0}^{m_{\lambda} - 1} u_{\lambda,\ell}^*(s) \tau^{\ell} e^{-\lambda \tau},\\
 \sum_{i = 0}^{M/2} \lvert \partial_{s}^{i} u(s) - \partial_{\tau}^{i} u^{*}(s, 0) \rvert_{r}
  \leqslant CD(S) \begin{cases} e^{-ds}, & \omega = d,\\e^{-ds}(e^{-s}/r)^\theta, &\omega = \theta+d, \end{cases}
  \qquad P_{i}(\partial_{\tau})u^{*} = 0 \quad (i > M/2).
\end{gather*}
For $\lambda < d$ the coefficients agree by uniqueness and $\lvert u_{\lambda,\ell} \rvert_{r} \leqslant CD(S)$.
Here $u_{\lambda,\ell}^*(s)$ is the coefficient of
$\tau^\ell e^{-\lambda\tau}$ after translation by $s$.
Subtracting the two expansions at $s_r=\max(S,-\log r)$ and inverting
the preceding Vandermonde matrix, we get
\begin{align}
 \sum_{d \leqslant \lambda < \theta+d} \sum_{\ell = 0}^{m_{\lambda} - 1} \lvert u_{\lambda,\ell}^*(s_{r}) \rvert_{r}
 &\leqslant CD(S)(r^{d} + r^{\theta+d}r^{-\theta}) \leqslant C'D(S)r^{d}, \notag\\
 u_{\lambda,\ell}^*(s)
 &= e^{-\lambda(s - s_{r})} \sum_{i = \ell}^{m_{\lambda} - 1} \binom{i}{\ell}(s - s_{r})^{i - \ell} u_{\lambda,i}^*(s_{r})
  \qquad (s \geqslant s_{r}), \notag\\\label{eq:corrector-modes}
 \lvert u_{\lambda,\ell}^*(s) \rvert_{r}&\leqslant CD(S)(1 + s)^{2} r^{\min (\lambda, d)}(e^{-s}/r)^{\lambda} .
\end{align}
The last bound is for $\omega = \theta+d$ and follows from $m_{\lambda} \leqslant 2$.

Decreasing $\xi>0$ if necessary, we may suppose
$\theta+d_f+4\xi\ne\lambda_i$ for all $i$.
By the expansion preceding \eqref{eq:g-exp}, $P_{j} g = O(e^{-(\theta+d_f+4\xi)s})$ for $j \geqslant M/2$,
since $\theta+d_f+4\xi < \min (4 \theta, M/2 - 2)$. Hence $g$ has the same approximations
$g^{*}$ at $\omega = d, \theta+d$ and satisfies \eqref{eq:corrector-modes} with $D(S)$ replaced by one.

\underline{\textbf{Step 5.}} We now estimate the pressure terms in the induction from $d$ to $d'$.
Define $\widetilde L_j$ by \eqref{eq:power-tail} with $f$ replaced
by $g+u$ and $z_i$ by $P_i u$, and set $P_i u=0$ for $i>M/2$ in its
expansion to obtain $\widetilde L_j^0$. We first show that for
$M/2\leqslant j\leqslant M$,
\begin{equation}\label{eq:corrector-pressure}
 \lvert \widetilde{L}_{j}^{0} \rvert_{r} \leqslant C D(S)
 \begin{cases}
 e^{-(d'+2\xi)s}, &r < e^{-s},\\
 e^{-(\theta+d'+2\xi)s} r^{-\theta}, &r \geqslant e^{-s}.
 \end{cases}
\end{equation}
Indeed, by the above estimate for $P_jg$,
$\gamma(g^{-\gamma-1}-(g+u)^{-\gamma-1})P_jg=O(D(S)e^{-(\theta+d_f+4\xi)s})$.
In each of the remaining products at least two factors are differentiated.
Replacing the derivatives of $u$ and $g$ one by one by the corresponding
derivatives of $u^*$ and $g^*$ at $\tau=0$, we can thus estimate one of the
other differentiated factors by $C e^{-\beta s}$. Moreover,
\[
 (g+u)^{-\gamma-i}-g^{-\gamma-i}
 =-(\gamma+i)u\int_0^1(g+tu)^{-\gamma-i-1}\dd t ,
\]
so that even when we do not differentiate $u$ we still have a factor $D(S)$.
It follows that the error so introduced, together with the first term, is
bounded by $CD(S)(e^{-(\theta+d_f+4\xi)s}+e^{-(d+\beta)s}\min(1,(e^{-s}/r)^\theta))$.
Since $P_{M/2}$ divides $P_j$, each term in either expansion is annihilated
by $P_j(\partial_\tau)$, including $\tau e^{-\lambda\tau}$ when the root is double. As in the expansion preceding \eqref{eq:g-exp}, for any sum $\Lambda$ of
shifts with $\Lambda < \theta+d_f+4\xi$,
\begin{equation*}
 \Lambda \in \{\lambda_i:i=0,1,\ldots\}, \qquad
 P_{j}(\partial_{\tau})(\tau^{\ell} e^{-\Lambda \tau}) = 0
  \quad (0 \leqslant \ell \leqslant \mathbf{1}_{\{\theta \in \mathbb{N},\ \Lambda \geqslant 2 \theta\}}).
\end{equation*}
Hence each surviving term has $\Lambda \geqslant \theta+d_f+4\xi > \theta+d' + 3 \xi$.
For $r<e^{-s}$ take the expansion with $\omega=d$. A surviving product
is bounded by $CD(S)(1+s)^{2M}e^{-\Lambda s}\leqslant CD(S) e^{-(d'+2\xi)s}$.
For $r \geqslant e^{-s}$, each remaining product has at least two positive shifts $\lambda_{j_i}$,
so \eqref{eq:corrector-modes} and $d' - d + 4 \xi < \min (1, \beta) \leqslant \min (1, d)$ give
\begin{align*}
 \sum_{i} \min (\lambda_{j_i}, d) &\geqslant \min \{\Lambda, d + \min (2, d)\} \geqslant d' + 3 \xi,\\
 CD(S)(1 + s)^{2M} r^{d' + 3 \xi}(e^{-s}/r)^{\theta+d' + 3 \xi} &\leqslant CD(S)e^{-(\theta+d'+2\xi)s} r^{-\theta}.
\end{align*}
For the rest of this proof take $G=\widetilde L_M^0+\mathcal R_M^0$ and sum
\eqref{eq:corrector-pressure} over $r$ as in \eqref{eq:G}.
For the second term, by \eqref{eq:corrector-residual} we have
\begin{align*}
 &\sum_{r} r^{2 \theta} \lvert \mathcal{R}_{j}^{0} \rvert_{r}^{2}
 \\
 &\quad\leqslant C \epsilon^{2}(1 + s)^{2} e^{-4(\theta+\delta)s} \left(\sum_{r < e^{-s}} r^{2 \theta + 4 \delta}
  + e^{-4ks} \sum_{r \geqslant e^{-s}} r^{2 \theta + 4 \delta - 4k} \right)\\
 &\quad\leqslant C \epsilon^{2}(1 + s)^{3} e^{-2(2\theta+2\delta+\min(2k,\theta+2\delta))s},\\
 &\lVert \mathcal K G \rVert_{L^{2}(\sigma^{\theta + 1} \dd x)} + \lVert (\sigma\partial_x-\bar Bx)G \rVert_{L^{2}(\sigma^{\theta} \dd x)}\\
 &\quad\leqslant CD(S)(1 + s)^{1/2} e^{-(\theta+d'+2\xi)s}
  + C \epsilon(1 + s)^{3/2} e^{-(2\theta+2\delta+\min(2k,\theta+2\delta))s}
  \leqslant CD(S)e^{-(\theta+d'+\xi)s}.
\end{align*}
\par\underline{\textbf{Step 6.}} To remove $G$ and $P_M(\partial_s+2)\mathcal R_\psi$ from the
equation of order $M$, we now solve
$(\partial_s+M+2\theta)S_1=-4\theta^2e^{-2s}(\sigma\partial_x-\bar Bx)G
+P_M(\partial_s+2)\mathcal R_\psi$ with $S_1(S)=0$.
Since $\mathcal R_\psi$ is supported where $r\sim e^{-s}$, by
\eqref{eq:correctionS} and the above estimate of $G$ we get
\begin{align*}
 \lVert P_{M}(\partial_{s} + 2) \mathcal{R}_{\psi} \rVert_{L^{2}(\sigma^{\theta} \dd x)}
  + e^{-s} \lVert \partial_{x} P_{M}(\partial_{s} + 2) \mathcal{R}_{\psi} \rVert_{L^{2}(\sigma^{\theta + 1} \dd x)}
 &\leqslant C \epsilon e^{-(3\theta+4\delta+3)s},\\
 \lVert S_{1} \rVert_{L^{2}(\sigma^{\theta} \dd x)} + \lVert \partial_{x} S_{1} \rVert_{L^{2}(\sigma^{\theta + 1} \dd x)} &\leqslant CD(S)e^{-(2+\theta+d'+\xi)s}.
\end{align*}
Next, put $\widetilde L_M^1=\widetilde L_M-\widetilde L_M^0$ and write
$P_M\mathcal R-\mathcal R_M^0=-\tfrac{\epsilon}{2\theta}e^{-2(\theta+\delta)s}\chi_\kappa
(f^{-\alpha-1}P_{M+1} u+\widetilde V_M^1)$,
where we take $\widetilde V_M^1=0$ if $\epsilon=0$.
In estimating $\widetilde L_M^1$ and $\partial_s\widetilde L_M^1$
as in \eqref{eq:high-errors}, we use \eqref{eq:corrector-induction}
and \eqref{eq:descent} for the factor of order higher than $M/2$.
The sum of the other orders is at most $M/2$, and at least one of
them is positive, thus giving a factor $e^{-\beta s}$. For $\widetilde V_M^1$
we use \eqref{eq:corrector-high} with $j=M$. Thus, since
$d'-d+4\xi<\min(\beta,\theta+\delta)$, we obtain
\begin{align*}
 &\lVert \widetilde{L}_{M}^{1} \rVert_{L^{2}(\sigma^{\theta + 1} \dd x)} + \lVert \partial_{s} \widetilde{L}_{M}^{1} \rVert_{L^{2}(\sigma^{\theta + 1} \dd x)}
   + \lVert \partial_{x} S_{1} \rVert_{L^{2}(\sigma^{\theta + 1} \dd x)} + e^{-(\theta+\delta)s} \lVert \widetilde{V}_{M}^{1} \rVert_{L^{2}(\sigma^{\theta + 1} \dd x)}\\
 &\qquad \leqslant CD(S)(e^{-(2+\theta+d+\beta)s} + e^{-(2+\theta+d'+\xi)s} + e^{-(2+2\theta+d+\delta)s})
  \leqslant C'D(S)e^{-(2+\theta+d'+\xi)s}.
\end{align*}
Here $Y=P_{M+1}(W-\mathcal U)-S_1$. Subtracting the equation for $S_1$ from \eqref{eq:corrector-equation} with $j=M$, we get
\begin{align*}
 (\partial_s+M+2\theta)Y
  &=-4\theta^2 e^{-2s}(\sigma\partial_x-\bar Bx)\{P_M(F-\mathcal A)-G\},\qquad
  \partial_xY=P_{M+1} u-\partial_xS_1,\\
 P_M(F-\mathcal A)-G
  &=-\gamma(g+u)^{-\gamma-1}P_M u+\widetilde L_M^1
        -\tfrac{\epsilon}{2\theta} e^{-2(\theta+\delta)s}\chi_\kappa(f^{-\alpha-1}P_{M+1} u+\widetilde V_M^1).
\end{align*}
Note that $\mathcal U$ and $\mathcal A$ vanish near $\partial I$, so that if we multiply the first equation by $\sigma^\theta Y$ and integrate by parts over $I$, then, thanks to $P_{M+1}u=(\partial_s+M)P_Mu$, we obtain \eqref{eq:energy-final} with $P_j u,\widetilde L_M^1,\widetilde V_M^1$ in place of $z_j,L_M^1,V_M^1$, respectively, where $f$ is replaced by $g+u$ only in the pressure term. We multiply both sides by $e^{2(\theta+d'+3)s}$ and note that, since $\theta+d'\leqslant\theta+d_f<4\theta$, for $S$ sufficiently large and $s\geqslant S$,
\[
 M+\theta-d'-3>0,\qquad
 2|\partial_s((g+u)^{-\gamma-1})|
 \leqslant C e^{-\beta s}(g+u)^{-\gamma-1}
 \leqslant (M-\theta-d'-2)(g+u)^{-\gamma-1}.
\]
By the second inequality the term with $\partial_s((g+u)^{-\gamma-1})$ stays at most $1/4$ of the pressure term. Combining the first two weighted inequalities after \eqref{eq:energy-final} with our earlier estimates for $\widetilde L_M^1$, $\partial_s\widetilde L_M^1$, $\partial_x S_1$, and $e^{-(\theta+\delta)s}\widetilde V_M^1$, we arrive at
\begin{align*}
 &\frac{d}{ds}\big(e^{2(\theta+d'+3)s}\mathcal E_M\big)
   +(M+\theta-d'-3)e^{2(\theta+d'+3)s}\|Y\|_{L^2(\sigma^\theta\dd x)}^2\\
 &\quad+2\theta^2e^{2(\theta+d'+2)s}\int_I\sigma^{\theta+1}
 \left[(M-\theta-d'-2)\gamma\frac{(P_M u)^2}{(g+u)^{\gamma+1}}+
          \tfrac{\epsilon}{2\theta} e^{-2(\theta+\delta)s}\chi_\kappa \frac{(P_{M+1} u)^2}{f^{\alpha+1}}\right]\dd x\\
 &\leqslant C e^{2(\theta+d'+2)s}(D(S)e^{-(2+\theta+d'+\xi)s})^2=CD(S)^2 e^{-2\xi s}.
\end{align*}
Here $\mathcal E_M$ is given by \eqref{eq:expansion-energy} with
the same replacements. Integrating from $S$ to $s$ and applying the inequality
$|\widetilde L_M^1P_M u|\leqslant
\tfrac18\gamma(g+u)^{-\gamma-1}(P_M u)^2+
C|\widetilde L_M^1|^2$
at both times, we obtain
\begin{equation*}
e^{2(3+\theta+d')s} \lVert Y \rVert_{L^{2}(\sigma^{\theta} \dd x)}^{2} + e^{2(2+\theta+d')s} \lVert P_M u \rVert_{L^{2}(\sigma^{\theta + 1} \dd x)}^{2}
\leqslant C_{S} D(S)^2 + CD(S)^2 \int_{S}^{s} e^{-2 \xi v} \dd v \leqslant C'_{S} D(S)^2.
\end{equation*}

\underline{\textbf{Step 7.}} We have proved the first inequality in \eqref{eq:corrector-induction}
with $d'$ in place of $d$. To prove the other two, we differentiate
\eqref{eq:corrector-equation} in $x$. For $M/2\leqslant j\leqslant M-2$,
we use \eqref{eq:descent}, \eqref{eq:Y} and
\eqref{eq:corrector-residual} in this order and obtain
\begin{align*}
 4\theta^2e^{-2s}\mathcal K P_j(F-\mathcal A)
   &=P_{j+2} u-\partial_x P_j(\partial_s+2)\mathcal R_\psi,\\
 |P_j(F-\mathcal A)|_r&\leqslant CD(S) e^{-d's}(e^{-s}/r)^\theta,\qquad
 |\widetilde L_j-\widetilde L_j^0|_r\leqslant CD(S) e^{-(\theta+d+\beta)s}r^{-\theta},\\
 |\mathcal R_j^0|_r
   &\leqslant C\epsilon(1+s)e^{-(2\theta+2\delta+\min(2k,\theta+2\delta))s}r^{-\theta}
    \leqslant CD(S) e^{-(\theta+d'+\xi)s}r^{-\theta}.
\end{align*}
Using \eqref{eq:corrector-pressure}, \eqref{eq:corrector-high}, and $P_{j+1} u = (\partial_{s} + \lambda_{j}) P_j u$, we obtain
\begin{equation*}
 \left\lvert \tfrac{\epsilon}{2\theta} e^{-2(\theta+\delta)s}\chi_\kappa f^{-\alpha - 1}P_{j+1}u +
    \gamma (g+u)^{-\gamma - 1} P_j u \right \rvert_{r}
  \leqslant CD(S)\big(e^{-d's}+e^{-(d+\beta)s}+e^{-(2\theta+2\delta+d)s}\big)(e^{-s}/r)^\theta.
\end{equation*}
Applying \eqref{eq:scalar} with the weight $e^{-d's}(e^{-s}/r)^\theta$
gives the second inequality. On $r<e^{-s}$ we still need to remove the
factor $(e^{-s}/r)^\theta$ at $j=M/2$. Proceeding as in the induction
following \eqref{eq:inner-start}, we have
\begin{align*}
 \lvert \partial_{x} P_{j}(\partial_{s} + 2) \mathcal{R}_{\psi} \rvert_{r}
 &\leqslant C \epsilon e^{-2(\theta+2\delta)s} \mathbf{1}_{\{r \sim e^{-s}\}}
  \leqslant C'D(S)e^{-d's},\\
 \lvert P_j u \rvert_{r}
 &\leqslant CD(S)e^{-d's}
 \begin{cases}
 (e^{-s}/r)^{(\theta - l)_{+}}, &r < e^{-s},\\
 (e^{-s}/r)^{\theta}, &r \geqslant e^{-s}
 \end{cases}
  \qquad (M/2 \leqslant j \leqslant M - 2 - 2l)
\end{align*}
by \eqref{eq:gain} and \eqref{eq:scalar} in succession. Here the logarithmic slope
is at most $\theta+d'$, all pressure indices are below $j$ and $C \epsilon e^{-2(\theta+\delta)s} \leqslant 1/2$ absorbs
the term of index $j$ in \eqref{eq:corrector-high}. Taking $l = \lceil \theta \rceil$
gives \eqref{eq:corrector-induction} at $d'$ and after finitely many steps at $d_{f}$.
Hence
\begin{align*}
 \lvert P_{M/2} f \rvert_{r}
 &\leqslant \lvert P_{M/2} u \rvert_{r} + \lvert P_{M/2} g \rvert_{r} + \lvert P_{M/2} \partial_{x} \mathcal{U} \rvert_{r}\\
 &\leqslant C(D(S)e^{-d_{f}s} + e^{-(\theta+d_f+4\xi)s} + \epsilon e^{-2(\theta+\delta+\min(1,\delta))s}) \leqslant C'e^{-d_{f}s}.
\end{align*}
\par\underline{\textbf{Step 8.}} Because $2 \theta < d_{f} < 2(N_\theta + 1)$, the only possible repeated exponent among the values $\lambda_{j}$ below $d_{f}$ is $2 \theta$, and integrating as in \eqref{eq:corrector-even} gives, up to $M/2$ time derivatives,
\begin{equation}\label{eq:last-mode}
 f = \sum_{0 \leqslant j < \theta} f_{2j} e^{-2js}
  + e^{-2\theta s}(f_{2\theta}+s f_{\log})+O(e^{-d_fs}),\qquad
 f_{\log} = 0 \quad (\theta \notin \mathbb{N}),
\end{equation}
where we still denote the coefficient of $e^{-2\theta s}$ by $f_{2\theta}$ even when $\theta$ is not an integer. The comparison in \eqref{eq:corrector-elliptic} now holds for every $0 \leqslant j < N_\theta$. By interval Sobolev embedding, the expansion above holds in $C_{\sigma}^{1}$, so by dividing by each power of $e^{-s}$ one by one (starting with $s e^{-2\theta s}$ in the resonant case) and passing to the limit as $s\to\infty$, we see that the conormal derivative of each coefficient vanishes at both endpoints. Since $\partial_{x} \eta = (1+t)f$ and $s = \log(1+t)/(2 \theta)$, we have
\begin{equation*}
 v_\infty'=f_0,\qquad B_n'=f_{2n}\quad(1\leqslant n<\theta),\qquad
 B_{\log}'=\frac{f_{\log}}{2\theta},\qquad w_\infty'=f_0+f_{2\theta}.
\end{equation*}
In \eqref{eq:last-mode} the error and its first two $s$ derivatives
are all $O(e^{-d_fs})$. Thus, by
$\partial_t=[2\theta(1+t)]^{-1}\partial_s$ and
$\tau<d_f/(2\theta)-1<\min(\gamma-1,1)$, for $i=0,1,2$,
\begin{align*}
 \left\|\partial_t^i\left(\partial_x\eta-(1+t)\sum_{0\leqslant n<\theta}
        f_{2n}e^{-2ns}-f_{2\theta}-s f_{\log}\right)\right\|_{C_\sigma^1}
 &\leqslant C (1+t)^{1-i} e^{-d_fs}\leqslant Ct^{-\tau-i},\\
 \partial_t^i((1+t)^{1-n/\theta}-t^{1-n/\theta})
 &=O(t^{-n/\theta-i})\quad(1\leqslant n<\theta),\\
 \partial_t^i\log(1+1/t)&=O(t^{-1-i}).
\end{align*}
Integrating in $x$ and using the zero weighted means, we obtain
\eqref{eq:all-displacement}. To prove the continuity of the coefficients,
we determine them one by one from the following limits in $C_\sigma^1$,
\begin{gather*}
 v_{\infty}' = \lim_{t \to \infty} t^{-1} \partial_{x} \eta, \qquad
 B_{n}' = \lim_{t \to \infty} t^{n/\theta - 1}
 \Big(\partial_{x} \eta - tv_{\infty}' - \sum_{1 \leqslant i < n} t^{1 - i/\theta} B_{i}'\Big) \quad (1 \leqslant n < \theta),\\
 \partial_{x} \eta - tv_{\infty}' - \sum_{1 \leqslant n < \theta} t^{1 - n/\theta} B_{n}'
  = B_{\log}'\log t + w_{\infty}' + O(t^{-\tau}).
\end{gather*}
If $\theta$ is an integer, we first divide the last equality by
$\log t$ to obtain $B_{\log}'$ and then subtract $B_{\log}'\log t$
to obtain $w_\infty'$. Since the remainders tend to zero uniformly,
the continuity at each fixed $t$ proved above gives the continuity
of each of these limits in succession.
\end{proof}

\begin{corollary}\label{cor:sharper-position}
For $1 < \gamma \leqslant 2$, the expansion and convergence in Proposition~\ref{prop:all-displacement} hold for
\begin{equation}\label{eq:sharp-rate}
 0 < \tau < \min \big\{2(\alpha - \gamma),\,1/2,\,(N_\theta + 1)/\theta - 1 \big\},
\end{equation}
with $B_{\log} = -P_{\infty}$ at $\gamma = 2$.
\end{corollary}
\begin{proof}
In Proposition~\ref{prop:all-displacement} take $k = 1 + \lfloor \theta/2 \rfloor$
and $\theta + d_{f} \ne \lambda_{j}$. By \eqref{eq:sharp-rate},
\begin{align}
 2 \theta(1 + \tau)&< d_{f} < \min \{2 \theta + 4 \delta, 3 \theta, 2(N_\theta + 1)\}, \notag\\
 d_{f} - 2 \theta&< \min \{4 \delta, 2(N_\theta + 1 - \theta)\}
  \leqslant 2 \delta + N_\theta + 1 - \theta \leqslant 2 \delta + 2k - \theta, \notag\\
 \theta + d_{f}&< \min \{4 \theta, 2\theta+2\delta + 2k, 3\theta+4\delta\}, \qquad
 d_{f} < 2\theta+2\delta + \min \{2, 2 \delta\},\label{eq:second-gap}
\end{align}
where $N_\theta + 1 - \theta \leqslant 1$.
These inequalities allow us to sum \eqref{eq:corrector-residual} and
bound $|P_{M/2}\partial_x\mathcal U|_r$ by $C e^{-d_fs}$ at the end of Step~7.
At $\theta = 1$, uniqueness of the coefficients and \eqref{eq:leading-log} give $B_{\log} = -P_{\infty}$.
\end{proof}

For all $\gamma>1$ put $z=t^{1-\gamma}$ and
\begin{equation}\label{eq:particle-coeff}
 \eta_{\rm app} = tv_{\infty} + \sum_{1 \leqslant i < \theta} t^{1 - i/\theta} B_{i} + B_{\log} \log t + w_{\infty},
  \qquad V(z) = v_{\infty}' + \sum_{1 \leqslant i < \theta} B_{i}'z^{i},
\end{equation}
where the sums are empty for $\theta\leqslant1$, and $B_{\log}=0$
for $\theta\notin\mathbb N$. At $\theta=1$ we use
$\log(1+t)=\log t+O(t^{-1})$.

\begin{proposition}[The first decaying pressure term]\label{prop:position-corrections}
Under Theorem~\ref{thm:all} or Corollary~\ref{cor:bounded}, for $\alpha > \gamma > 1$,
\begin{align*}
 B_n&=\frac{\theta^2(\bar Bx-\sigma\partial_x)([z^{n-1}]V^{-\gamma})}{n(n-\theta)}
    &&(1\leqslant n\leqslant N_\theta+1,\ n\ne\theta),\\
 B_{\log}&=(\sigma\partial_x-\bar Bx)([z^{\theta-1}]V^{-\gamma})
    &&(\theta\in\mathbb N).
\end{align*}
For some $\tau > 0$, in $C^{0}(\overline{I})$,
\begin{align}
 \eta = {}&\eta_{\rm app} + t^{1 - (N_\theta + 1)/\theta} B_{N_\theta + 1} \notag\\
 &+\theta t^{1-\gamma}
 (\sigma\partial_x-\bar Bx)\!\left((v_{\infty}')^{-\gamma - 1}
 \left[w_{\infty}' + \left(\log t + \frac{2\gamma-1}{\gamma(\gamma-1)} \right)B_{\log}'\right] \right)
  + O(t^{1-\gamma-\tau}).\label{eq:pos-all}
\end{align}
The power multiplying $B_{N_\theta + 1}$ is $t^{1-\gamma}$ for integral $\theta$ and
decays more slowly otherwise. The estimate holds after one or two time
derivatives, gaining one inverse power per derivative. All coefficients
are continuous in this norm under the convergence of Theorem~\ref{thm:all}.
At $x_* = \pm L$ replace $(\sigma\partial_x-\bar Bx)$ by multiplication by $ - \bar{B} x_*$.
\end{proposition}

\begin{proof}
We first show that $\partial_{x} \eta - \partial_{x} \eta_{\rm app} = O(t^{-\tau_{0}})$ and $\partial_{t} \partial_{x} \eta = O(1)$
in $C_{\sigma}^{1}$ for some $\tau_{0} > 0$. For $\gamma<2$ this was proved in
Proposition~\ref{prop:all-displacement}. For $\gamma>2$ and $\gamma=2$, using the bounds
for $z_2$ just before \eqref{eq:displacement-final} and for $z_3$ in
\eqref{eq:leading-z3}, respectively, and the interval embedding, we get
\begin{align*}
\partial_{s} \partial_{t} \partial_{x} \eta &= \frac{1}{2 \theta} P_{2} f = O_{C_{\sigma}^{1}}(e^{-2\theta(1+\tau_0)s})&&(\gamma>2),\\
 \partial_{s}(e^{2s} P_{2} f) &= e^{2s} P_{3} f = O_{C_{\sigma}^{1}}(e^{-(\beta_2-2)s})&&(\gamma=2),\\
 t^{2} \partial_{t}^{2} \partial_{x} \eta &= P_{\infty}' + O_{C_{\sigma}^{1}}(t^{-\tau_{0}})&&(\gamma=2).
\end{align*}
Subtracting $\frac{d^{2}}{dt^{2}}(B_{\log}'\log t) = P_{\infty}'t^{-2}$ for $\gamma=2$ and integrating twice,
we obtain in $C_{\sigma}^{1}$, for $\gamma\geqslant2$,
\begin{align*}
 \partial_{x}(\eta - \eta_{\rm app})
 &= \int_{t}^{\infty}(r - t) \partial_{r}^{2} \partial_{x}(\eta - \eta_{\rm app}) \dd r,\\
 \lVert \partial_{x}(\eta - \eta_{\rm app}) \rVert_{C_{\sigma}^{1}}
 &\leqslant C \int_{t}^{\infty}(r - t)
 r^{-2-\tau_0}
 \dd r \leqslant C't^{-\tau_{0}},
\end{align*}
with $\tau$ replaced by $\tau_0$ in \eqref{eq:displacement-gap} for $\gamma>2$. Convergence on bounded
intervals and these uniform bounds give continuity of the coefficients.

Take
\begin{equation*}
 0 < \tau < \min \big\{\tau_{0},\,1,\,\gamma-1,\,\alpha - \gamma,\,(N_\theta + 1)/\theta - 1 \big\}.
\end{equation*}
Since $\partial_{x} \eta/t \geqslant c$ and $\lVert \sigma^{\delta}(\partial_{x} \eta/t)^{-\alpha - 1} \partial_{t} \partial_{x} \eta \rVert_{C_{\sigma}^{1}} \leqslant C$, we get by Taylor expansion in $C_{\sigma}^{1}$ that
\begin{align*}
 &t^\gamma\partial_t^2\eta
 =(\bar Bx-\sigma\partial_x)((\partial_x\eta/t)^{-\gamma})+O_{C^0}(t^{-1-(\alpha-\gamma)}),\\
 &\partial_x\eta/t-V(z)
 =t^{-1}(w_\infty'+B_{\log}'\log t)+O_{C_\sigma^1}(t^{-1-\tau_0}),\\
 &(\partial_x\eta/t)^{-\gamma}-V^{-\gamma}
       +\gamma(v_\infty')^{-\gamma-1}(\partial_x\eta/t-V)\\
 &\quad=-\gamma(\partial_x\eta/t-V)
 \int_0^1\!\big[(V+u(\partial_x\eta/t-V))^{-\gamma-1}-(v_\infty')^{-\gamma-1}\big]\dd u\\
 &\quad=O\big(t^{-1}(1+\log t)(t^{1-\gamma}+t^{-1}(1+\log t))\big),\\
 &V(z)^{-\gamma}-\sum_{j=0}^{N_\theta}z^j [z^j] V(z)^{-\gamma}\\
 &\quad=\frac{z^{N_\theta+1}}{N_\theta!}\int_0^1(1-u)^{N_\theta}
      \big(\partial_z^{N_\theta+1}(V^{-\gamma})\big)(uz)\dd u
 = O(t^{-(N_\theta+1)/\theta}).
\end{align*}
Applying $\sigma\partial_x-\bar Bx$ yields
\begin{equation*}
t^{\gamma} \partial_{t}^{2} \eta = -\sum_{j = 0}^{N_\theta} t^{-j/\theta} (\sigma\partial_x-\bar Bx)([z^{j}]V^{-\gamma})
+ \frac{\gamma}{t} (\sigma\partial_x-\bar Bx)\!\left((v_{\infty}')^{-\gamma - 1}
(w_{\infty}' + B_{\log}' \log t) \right) + O(t^{-1 - \tau}).
\end{equation*}
At $x_*=\pm L$, since $\sigma\partial_x$ gives zero when applied to each
of the coefficients, the operator $\sigma\partial_x-\bar Bx$ reduces
to multiplication by $-\bar B x_*$. Note that
\begin{align*}
\frac{d^{2}}{dt^{2}} t^{1 - n/\theta}&= \frac{n(n-\theta)}{\theta^2}t^{-1 - n/\theta}, \qquad
\frac{d^{2}}{dt^{2}} \log t = -t^{-2},\\
\frac{d^{2}}{dt^{2}} \left[t^{1-\gamma} \left(\log t + \frac{2\gamma-1}{\gamma(\gamma-1)} \right) \right]
&= t^{-\gamma-1} \big[\gamma(\gamma-1) \log t - (2\gamma-1) + (2\gamma-1) \big]\\
&= \gamma(\gamma-1)t^{-\gamma-1} \log t .
\end{align*}
Comparing powers after integration gives $B_{n}$ for $n\ne\theta$ and $B_{\log}$ for
$n=\theta$. Subtracting the displayed terms of \eqref{eq:pos-all}, the remainder
and its derivative tend to zero at infinity. Hence the remainder is bounded by
\begin{equation*}
 C \int_{t}^{\infty}(r - t)r^{-\gamma-1-\tau} \dd r
  = \frac{Ct^{1-\gamma-\tau}}{(\gamma-1 + \tau)(\gamma+\tau)}.
\end{equation*}
\end{proof}

\begin{corollary}\label{cor:viscous-displacement}
Under the assumptions of Proposition~\ref{prop:position-corrections}, let
$1<\gamma\leqslant2$ and $0<\alpha-\gamma<\min(1/2,\gamma-1)$.
If $(N_\theta+1)/\theta-1\leqslant\alpha-\gamma$, then $\theta\notin\mathbb N$ and we put
\[
 B_{N_\theta+2}=\frac{\theta^2(\bar Bx-\sigma\partial_x)
  \big([z^{N_\theta+1}](V(z)+z^{N_\theta+1}B_{N_\theta+1}')^{-\gamma}\big)}
  {(N_\theta+2)(N_\theta+2-\theta)} .
\]
For some $\tau>\alpha-\gamma$ the remainder in \eqref{eq:pos-all} is
\begin{equation}\label{eq:explicit-viscous}
 \frac{\epsilon\,t^{1 - \alpha}}{\alpha(\alpha - 1)}
       (\sigma\partial_x-\bar Bx) \big(\sigma^{\delta}(v_{\infty}')^{-\alpha} \big)
  + t^{1 - (N_\theta + 2)/\theta} B_{N_\theta + 2} + O(t^{1-\gamma-\tau}),
\end{equation}
where the term containing $B_{N_\theta+2}$ is omitted if $(N_\theta+1)/\theta-1>\alpha-\gamma$.
At equality the two powers coincide. The expansion holds after one or two
time derivatives with one inverse power gained each time. The viscous
coefficient vanishes at both ends and is nonzero somewhere inside if $\epsilon > 0$.
\end{corollary}

\begin{proof}
With $k = 1 + \lfloor \theta/2 \rfloor$ as before, $2k > \theta$. Choose $\tau, \tau_{0}$ such that
\begin{equation*}
 \alpha - \gamma < \tau < \tau_{0} <
 \min \left\{2(\alpha - \gamma), 1/2, \gamma-1, \alpha - \gamma +
                              \frac{2k - \theta}{2 \theta} \right\}.
\end{equation*}
In case $(N_\theta + 1)/\theta - 1 > \alpha - \gamma$, taking in addition $\tau_{0} < (N_\theta + 1)/\theta - 1$,
we have $\partial_{x} \eta - \partial_{x} \eta_{\rm app} = O_{C_{\sigma}^{1}}(t^{-\tau_{0}})$ by
Corollary~\ref{cor:sharper-position}. In case $(N_\theta + 1)/\theta - 1 \leqslant \alpha - \gamma$,
we retain one more term in the integration giving \eqref{eq:last-mode}, taking
$\theta + d_{f} \ne \lambda_{j}$ for all $j$ and
\begin{align*}
 2 \theta(1 + \tau_{0}) < d_{f} &< \min (2 \theta + 4 \delta, 3 \theta, 2 \theta + 2, \theta+2\delta+2k),\\
 \theta + d_{f} &< \min (4 \theta, M/2 - 2, 2\theta+2\delta + 2k, 3\theta+4\delta), \quad d_{f} < 2\theta+2\delta + \min (2, 2 \delta).
\end{align*}
In particular the gaps in \eqref{eq:second-gap} to bound
$P_{M/2}f$ are still positive. Since
\[
 2(N_\theta+1)\leqslant2\theta(1+\alpha-\gamma)
   <d_f<2\theta+2<2(N_\theta+2),
\]
we must retain just one more power in \eqref{eq:last-mode}.
For the simple zero $-2(N_\theta+1)$ of $P_{M/2}$, set
\[
 u=\left(\prod_{\substack{0\leqslant i<M/2\\\lambda_i\ne 2(N_\theta+1)}}
 \frac{\partial_s+\lambda_i}{\lambda_i-2(N_\theta+1)}\right) f.
\]
Since $d_f>2(N_\theta+1)$, we have
\[
 \partial_s(e^{2(N_\theta+1)s}u)
 =e^{2(N_\theta+1)s}\frac{P_{M/2}f}{P_{M/2}'(-2(N_\theta+1))}
 =O(e^{-(d_f-2(N_\theta+1))s}).
\]
Hence $f_{2(N_\theta+1)}=\lim_{s\to\infty}e^{2(N_\theta+1)s}u$ exists and
\[
 |e^{2(N_\theta+1)s}u-f_{2(N_\theta+1)}|_r
 \leqslant C\int_s^\infty e^{-(d_f-2(N_\theta+1))y}\dd y
 =\frac{C e^{-(d_f-2(N_\theta+1))s}}{d_f-2(N_\theta+1)} .
\]
The polynomial defining $u$ equals one at $-2(N_\theta+1)$ and has all
the other zeros of $P_{M/2}$ with their multiplicities. Thus the
successive integrations preceding \eqref{eq:corrector-even} give
\eqref{eq:last-mode} with $e^{-2(N_\theta+1)s}f_{2(N_\theta+1)}$ added and the
same $O(e^{-d_fs})$ error through $M/2$ derivatives in $s$.
Since $(1+t)^{1-j/\theta} - t^{1 - j/\theta} = O(t^{-j/\theta})$ for $j \geqslant 1$ and
$N_\theta<\theta$, centered integration and \eqref{eq:pos-all} give
\begin{equation*}
  B_{N_\theta+1}' = f_{2(N_\theta + 1)}, \qquad
  \partial_{x} \eta - \partial_{x} \eta_{\rm app} = t^{1 - (N_\theta + 1)/\theta} B_{N_\theta + 1}' + O_{C_{\sigma}^{1}}(t^{-\tau_{0}}).
\end{equation*}
Indeed $B_{N_\theta + 1}$ and the centered primitive of $f_{2(N_\theta+1)}$ are both the uniform limit of
$t^{(N_\theta + 1)/\theta - 1}(\eta - \eta_{\rm app})$. For $(N_\theta + 1)/\theta - 1 > \alpha - \gamma$ we thus expand
$V^{-\gamma}$ through degree $N_\theta$, and otherwise $(V + z^{N_\theta + 1} B_{N_\theta + 1}')^{-\gamma}$
through degree $N_\theta + 1$, obtaining $B_{N_\theta + 2}$ only in the latter case.
The respective errors $O(t^{-(N_\theta + 1)/\theta})$, $O(t^{-(N_\theta + 2)/\theta})$ and the terms
of order $t^{-\gamma}(1 + \log t)^{2}$ are all $O(t^{-1 - \tau})$. Moreover,
\begin{align*}
 \lVert \partial_{x} \eta/t - v_{\infty}' \rVert_{C_{\sigma}^{1}} + \lVert \partial_{t} \partial_{x} \eta - v_{\infty}' \rVert_{C_{\sigma}^{1}}
 &\leqslant Ct^{1-\gamma}(1 + \log t),\\
 \epsilon t^{-1 - \alpha} (\sigma\partial_x-\bar Bx) \big(\sigma^{\delta}(\partial_{x} \eta/t)^{-\alpha - 1} \partial_{t} \partial_{x} \eta \big)
 &= \epsilon t^{-1 - \alpha} (\sigma\partial_x-\bar Bx) \big(\sigma^{\delta}(v_{\infty}')^{-\alpha} \big)
  + O(t^{-\gamma-1-\tau})
\end{align*}
in $C^{0}$ for $t \geqslant 2$ since $\tau < \gamma-1$. Integrate from infinity using
$\frac{d^2}{dt^2}t^{1-\alpha} = \alpha(\alpha - 1)t^{-1 - \alpha}$. At vacuum
$\sigma^{\delta} = \sigma \partial_{x}(\sigma^{\delta}) = 0$, but
\begin{equation*}
 (\sigma\partial_x-\bar Bx) \big(\sigma^{\delta}(v_{\infty}')^{-\alpha} \big) \equiv 0
  \quad \Longrightarrow \quad
 \sigma^{\theta + 1 + \delta}(v_{\infty}')^{-\alpha}
  \equiv \left.\sigma^{\theta + 1 + \delta}(v_{\infty}')^{-\alpha} \right|_{x = L} = 0,
\end{equation*}
contrary to $v_{\infty}' > 0$.
\end{proof}

\section{Vanishing viscosity limit and dependence on the initial data}\label{sec:limits}

\subsection{Convergence of the phase and stability with two conormal derivatives}
\label{sec:two-x}
We fix the same lower limit $B$ in the definition of $\Psi_\gamma$ for the entire family; when comparing pressure moments across the family, we fix the scale $r=b(t)$, noting that the corresponding times $t$ may differ.

\begin{corollary}\label{cor:weak-phase-inviscid}
Let $\epsilon_*\geqslant0$. Suppose that the hypotheses of Theorem~\ref{thm:weak-phase} hold uniformly for a family of solutions including the one at $\epsilon_*$ and that, as $\epsilon\to\epsilon_*$,
\[
 (\eta,\partial_t\eta)\to
 (\eta^{\epsilon_*},\partial_t\eta^{\epsilon_*})
 \quad\text{in }C([T,T'];W^{1,\infty}),\qquad T'>T .
\]
Then $c_\infty$, $\nu_n$ $(0\leqslant n<m_*)$ and $\vartheta_\gamma$ converge to their respective values at $\epsilon_*$ and so does $a_\gamma$ in $C^2$ on each compact subinterval of $[T_1,\infty)$. For both $\Psi_\gamma(b(t))-c_\infty t$ and $\dot b(t)$ one can interchange the limits $\epsilon\to\epsilon_*$ and $t\to\infty$.
Under the additional uniform estimate on $\partial_x U$ in that theorem
we also have convergence of $Z_\infty$ in $W^{1,\infty}$ and can
interchange the two limits for $\eta/a_\gamma,\partial_t\eta$ up to
both ends of $I$.
\end{corollary}

\begin{proof}
Write $t^\epsilon(r)$ for the inverse of $b^\epsilon$ on the interval
where $\dot b^\epsilon\geqslant C^{-1}$. For each fixed large $r$ we have
\begin{align*}
 C^{-1} \lvert t^{\epsilon}(r) - t^{\epsilon_{*}}(r) \rvert
 &\leqslant \left\lvert \int_{t^{\epsilon_{*}}(r)}^{t^{\epsilon}(r)} \dot{b}^{\epsilon}(t) \dd t \right \rvert
  = \lvert (b^{\epsilon_{*}} - b^{\epsilon})(t^{\epsilon_{*}}(r)) \rvert \longrightarrow 0 .
\end{align*}
Thus $\dot b^\epsilon(t^\epsilon(r)), \nu^\epsilon(r)$ are continuous in $\epsilon$ at $\epsilon_{*}$. By
\eqref{eq:weak-phase-expansion}, we obtain in turn for $0 \leqslant n < m_{*}$,
\begin{align*}
 \limsup_{\epsilon \to \epsilon_{*}} \lvert c_{\infty}^{\epsilon} - c_{\infty}^{\epsilon_{*}} \rvert
 &\leqslant Cr^{1-\gamma},\\
 \limsup_{\epsilon \to \epsilon_{*}} \lvert \nu_{n}^{\epsilon} - \nu_{n}^{\epsilon_{*}} \rvert
 &\leqslant r^{n/\theta} \sum_{j < n} r^{-j/\theta}
 \limsup_{\epsilon \to \epsilon_{*}} \lvert \nu_{j}^{\epsilon} - \nu_{j}^{\epsilon_{*}} \rvert
  + CE^{2}(r^{1-\gamma} + r^{n/\theta} \Lambda(r))\\
 &\leqslant CE^{2} \big(r^{1-\gamma} + (1 + \log r)r^{n/\theta - \min (1, m_{*}/\theta)} \big) \longrightarrow 0
  \qquad (r \to \infty).
\end{align*}
This gives locally uniform convergence of $P_{\gamma}, V_{\gamma}, \Psi_{\gamma}$. Also,
\begin{align*}
 \vartheta_{\gamma}&= \Psi_{\gamma}(b(t)) - c_{\infty} t +
 O \big(E^{2} t^{2 - \gamma} \Lambda(t) + \epsilon t^{1 - \alpha} \big),\\
 (a_{\gamma}, \dot{a}_{\gamma}, \ddot{a}_{\gamma})&=
 (\Psi_{\gamma}^{-1}(c_{\infty} t + \vartheta_{\gamma}), V_{\gamma}(a_{\gamma}), P_{\gamma}(a_{\gamma})).
\end{align*}
The error tends uniformly to zero, giving convergence of the phase
and scale as $\Psi_{\gamma}' \sim 1$. Under the additional assumption,
\begin{equation*}
 \lVert Z_{\infty} - Z(t) \rVert_{W^{1, \infty}}
  \leqslant \int_{t}^{\infty} \frac{\lVert U(s) \rVert_{W^{1, \infty}}}{b(s)} \dd s
  \leqslant CE \int_{t}^{\infty} s^{-1 - \lambda_{*}/2} \dd s
  \leqslant CE t^{-\lambda_{*}/2},
\end{equation*}
which, together with \eqref{eq:weak-phase-flow} and $\lvert \dot{a}_{\gamma} - c_{\infty} \rvert \leqslant Ct^{1-\gamma}$, proves the
remaining assertions.
\end{proof}

It is natural to ask if one can dispense with the higher spatial
derivatives in Corollary~\ref{cor:bounded}. In fact, when $m_*>2$
we can determine the phase directly from the expansion of $\eta$,
without using \eqref{eq:weak-phase-in}.

\begin{theorem}\label{thm:two-x}
Let $\alpha > \gamma > 1$ and take $M, \lambda_{*}$ as in Theorem~\ref{thm:all}. Suppose the reference
flow satisfies \eqref{eq:ref} and the centered data are compatible
of order $(M, 2)$ in Definition~\ref{def:intrinsic} with
\begin{equation*}
 \lVert 1/\eta_{0}' \rVert_{\infty} + \sum_{j = 0}^{M} \lVert (\partial_t^j\partial_x\eta)(0) \rVert_{C_{\sigma}^{2}} \leqslant B_{0}.
\end{equation*}
For $d_{\rm in}$ in \eqref{eq:weakdata} sufficiently small, depending
also on $B_0$, problem \eqref{eq:lagrangian-cns} has a unique global
classical solution with physical vacuum. We have
\eqref{eq:all-geometry} and the assertions on the turning time
in Theorem~\ref{thm:all}~(i). Moreover, putting
$\omega_M=(2M-3)^{-1}\min\{1/8,1/(\theta+4)\}$, we have
\begin{align*}
 &\frac{\|y_0\|_\infty}{1+t}
    +\|y_1\|_\infty
    +(1+t)^{\lambda_*/2}\|\partial_x(U-U^{(0)})\|_\infty
    \leqslant C d_{\rm in}^{\omega_M}.
\end{align*}
One may also use the initial position as in Corollary~\ref{cor:bounded}.

In the respective ranges of $\gamma,\alpha$ the expansions
\eqref{eq:tail-displacement}, \eqref{eq:leading-log},
\eqref{eq:all-displacement} with \eqref{eq:sharp-rate},
\eqref{eq:pos-all} and \eqref{eq:explicit-viscous} hold.
When the viscosities converge and the initial pairs converge in $C^1$
in this class, the coefficients in these expansions converge, and we
have the finite time convergence and the uniform convergence on
$[0,\infty)$ of the normalized pair in Theorem~\ref{thm:all}~(iii).

The scale $a_\gamma$ in Theorem~\ref{thm:all}~(ii) is uniquely
determined and the corresponding phase is continuous in the data.
For nonintegral $\theta>1$ let $\nu_{m_*}$ be the coefficient of
$b^{-m_*/\theta}$ in the expansion of $\nu(b)$ in Step~4 below and put
\[
 L_b(t)=\frac{\theta^2\nu_{m_*}\,t^2(c_\infty t)^{-\gamma-m_*/\theta}}
             {(m_*+1)(m_*+1-\theta)}.
\]
In all other cases take $L_b=0$. For sufficiently large $t$,
\begin{equation}\label{eq:two-x-phase}
 \lvert b - a_{\gamma} - L_{b} \rvert + t \lvert \dot{b} - \dot{a}_{\gamma} - \dot{L}_{b} \rvert
  \leqslant C \big(t^{1-\gamma}(1 + \log t) + \epsilon t^{1 - \alpha} \big).
\end{equation}
For the higher spatial sum in \eqref{eq:full-Z} we still assume the hypotheses of Theorem~\ref{thm:all}
or Corollary~\ref{cor:bounded}.
\end{theorem}
\begin{proof}
\underline{\textbf{Step 1.}} When $d_{\rm in}=0$, by uniqueness the solution is just the given
Euler flow, since $\epsilon=0$. In this case we have the expansions
in Section~\ref{sec:weak-phase} and the following calculation of the
phase also applies. Suppose now that $d_{\rm in}>0$. Taking
$\ell_\chi>20M+\delta$ in Proposition~\ref{prop:graph} we can choose
smooth initial data with the bounds $B_0+1$ and $2d_{\rm in}$ in
place of $B_0$ and $d_{\rm in}$, respectively. Since
$M\geqslant10+2\lceil\theta\rceil$, we have
\eqref{eq:pressure-energy-general} at order $(M,2)$ by
Theorem~\ref{thm:general-continuation}. As in \eqref{eq:initial-time-gain}, applying the
Taylor estimate with the $L^2$ bound on the $(M-1)$st derivatives
and $\ell^{M-3/2}=d_{\rm in}$, we get by
\eqref{eq:graph-stress}--\eqref{eq:jets-powers},
for $j\leqslant M-2$,
\begin{align*}
 \lVert (\partial_t^{j+1}(\eta-\eta^{(0)}))(0) \rVert_{L^{2}(\sigma^{\theta} \dd x)}
  + \lVert y_{j}(0) \rVert_{L^{2}(\sigma^{\theta + 1} \dd x)}
 &\leqslant Cd_{\rm in}^{1/(2M - 3)} = C \ell^{1/2},\\
 \lVert (\partial_t^j(\mathcal F-\mathcal F^{(0)}))(0) \rVert_{L^{2}(\sigma^{\theta + 1} \dd x)}
 &\leqslant C(\ell^{1/2} + \epsilon \lVert (\partial_t^{j+1}\partial_x\eta)(0)\rVert_{\infty} + \epsilon)
  \leqslant C \ell^{1/2}.
\end{align*}
Since $ \mathcal K((\partial_t^j(\mathcal F-\mathcal F^{(0)}))(0)) = y_{j + 2}(0)$, the interpolation
following \eqref{eq:initial-time-gain} at order $2$ gives
$\lVert (\partial_t^j(\mathcal F-\mathcal F^{(0)}))(0) \rVert_{C_{\sigma}^{2}} \leqslant C \ell^{1/(2 \theta + 8)}$.
The viscous term in \eqref{eq:graph-stress} is $O(\epsilon)$ in $C_{\sigma}^{2}$
since $j + 1 \leqslant M - 1$. We subtract it and use \eqref{eq:jets-powers} in increasing order of $j$ to get
\begin{equation}\label{eq:two-x-initial}
 \max_{0 \leqslant j \leqslant M - 2} \lVert y_{j}(0) \rVert_{C_{\sigma}^{2}} \leqslant C \ell^{1/(2 \theta + 8)}.
\end{equation}
For $u = (\partial_t^j(\mathcal F-\mathcal F^{(0)}))(0)$, $j = M - 2, M - 1$, the bound
$\lVert u \rVert_{C_{\sigma}^{2}} \leqslant C$ uses only $(\partial_t^i\partial_x\eta)(0)$ for $0\leqslant i\leqslant M$.
Since $\lVert \sigma \mathcal K u \rVert_{\infty} \leqslant C$ and $\theta - 1 > -1$,
integration by parts gives
\begin{align*}
 \lVert (\partial_t^{j+2}(\eta-\eta^{(0)}))(0) \rVert_{L^{2}(\sigma^{\theta} \dd x)}^{2}
 &= \lVert (\sigma\partial_x-\bar Bx)u \rVert_{L^{2}(\sigma^{\theta} \dd x)}^{2}
  = (u, \mathcal K u)_{\sigma^{\theta + 1}}
  \leqslant C \lVert u \rVert_{L^{2}(\sigma^{\theta + 1} \dd x)},\\
 \lVert y_{i}(0) \rVert_{L^{2}(\sigma^{\theta + 1} \dd x)}^{2}
 &= -((\partial_t^i(\eta-\eta^{(0)}))(0), (\sigma\partial_x-\bar Bx) y_{i}(0))_{\sigma^{\theta}}\\
  &\leqslant C \lVert (\partial_t^i(\eta-\eta^{(0)}))(0) \rVert_{L^{2}(\sigma^{\theta} \dd x)}, \quad i = 0, M - 1, M .
\end{align*}
Both boundary terms vanish with $\sigma^{\theta + 1}$. Taking $j = M - 2$ first
gives $\lVert (\partial_t^M(\eta-\eta^{(0)}))(0) \rVert_{L^{2}(\sigma^{\theta} \dd x)} \leqslant C \ell^{1/4}$,
and hence the bounds for $y_{M - 1}(0), y_{M}(0)$ are $C \ell^{1/4}, C \ell^{1/8}$,
respectively. For $j = M - 1$, \eqref{eq:graph-stress} thus gives
\begin{equation*}
 \lVert (\partial_t^{M+1}(\eta-\eta^{(0)}))(0) \rVert_{L^{2}(\sigma^{\theta} \dd x)}^{2}
  \leqslant C \Big(\epsilon + \sum_{i < M} \lVert y_{i}(0) \rVert_{L^{2}(\sigma^{\theta + 1} \dd x)} \Big)
  \leqslant C \ell^{1/4}.
\end{equation*}
Together with \eqref{eq:two-x-initial} and $M/2 \leqslant M - 2$ this yields
$d_0 \leqslant C \max (\ell^{1/8}, \ell^{1/(2 \theta + 8)}) \leqslant Cd_{\rm in}^{\omega_{M}}$.
The case $i = 0$ gives the alternative position test.

\underline{\textbf{Step 2.}} By Lemma~\ref{lem:finite} at order $(M,2)$ and \eqref{eq:transfer-size},
$D(S) \leqslant C_S d_{\rm in}^{\omega_{M}}$. The energy estimates in Proposition~\ref{prop:tail}
and \eqref{eq:gain} through order $M-2-2i$ for $0\leqslant i\leqslant\lceil\theta\rceil$
use only the two spatial derivatives in $|\cdot|_r$. Thus Proposition~\ref{prop:improvement} gives
\begin{equation*}
\sup_{t \geqslant 0} \left[\mathcal{B}(t) +
 \sup_{r} \big(\lvert f-g \rvert_{r} + e^{\beta s} \max_{1 \leqslant j \leqslant M/2} \lvert z_{j} \rvert_{r} \big) \right]
  \leqslant Cd_{\rm in}^{\omega_{M}}.
\end{equation*}
As in Section~\ref{sec:improvement}, the bound on $\mathcal B$
gives continuation and \eqref{eq:holder}. For $\theta\geqslant1$ take
$\beta>\theta\lambda_*$ and use \eqref{eq:first-three} in
\[
 2\theta\,\partial_x U=\partial_s f-
       f\,\frac{(\partial_s f,1)_{\sigma^{\theta+1}}}
                    {(f,1)_{\sigma^{\theta+1}}},\qquad
 \frac b{1+t}=\frac{(f,1)_{\sigma^{\theta+1}}}{(1,1)_{\sigma^{\theta+1}}}\sim1 .
\]
For $\theta<1$ we use Proposition~\ref{prop:fast}.
Recalling that $(U,1)_{\sigma^\theta}=0$, $\partial_t Z=U/b$ and
$\partial_t\eta=\dot b(x+Z)+U$, we have, since $\ddot b\sim b^{-\gamma}$,
\begin{align*}
 \lVert \partial_{x} U - \partial_{x} U^{(0)} \rVert_{\infty}
 &\leqslant C d_{\rm in}^{\omega_{M}} (1 + t)^{-\lambda_{*}/2}, \qquad
 c_{\infty} - \dot{b} = \int_{t}^{\infty} \ddot{b}(s) \dd s = O(t^{1-\gamma}),\\
 Z_{\infty} - Z &= \int_{t}^{\infty} U/b\,\dd s = O(t^{-\lambda_{*}/2})
           \quad \text{in }C^{1}, \qquad
 \partial_{t} \eta \longrightarrow c_{\infty}(x + Z_{\infty}) \quad \text{in }C^{1}.
\end{align*}
For $\theta<1$ use \eqref{eq:displacement-final} and for $\theta\geqslant1$
use Lemma~\ref{lem:decay-step} as in the proof of \eqref{eq:leading-z3}.
Up to \eqref{eq:second-gap}, we only need the two derivatives contained in $|z_j|_r$ for $j\leqslant M/2$, because \eqref{eq:corrector-elliptic} already yields the higher spatial derivatives of $f_{2i}$ just as in \eqref{eq:corrector-space}.

\underline{\textbf{Step 3.}} Applying Theorem~\ref{thm:general-continuation} at order $(M,2)$, we see that on any bounded time interval, $\partial_x\eta$ and $\partial_t\partial_x\eta$ converge in $C^{0,\omega_0}$ while $\sigma\partial_x^2\partial_t^j\eta$ converges uniformly for every $j\leqslant2$. If we divide the difference of the asymptotic expansions by $t$, let the initial data and viscosities converge first, and then send $t\to\infty$, we obtain the convergence of $v_\infty$. Next, by subtracting each term once its convergence is established and dividing one by one by $t^{1-j/\theta}$ for $1\leqslant j<\theta$ (and by $\log t$ when $\theta$ is an integer), we obtain convergence all the way through the constant term due to the uniformity of the remainders. The same argument applies
to the decaying terms in \eqref{eq:pos-all} and \eqref{eq:explicit-viscous}.
The estimates for $Z_\infty-Z$ and $\partial_t\eta-v_\infty$ give
uniform convergence of the normalized pair on $[0,\infty)$.

\underline{\textbf{Step 4.}} To determine the phase, we substitute \eqref{eq:particle-coeff} in $(\partial_{x} \eta, 1)_{\sigma^{\theta + 1}} = \bar{B} (x, x)_{\sigma^{\theta}} b$
and compare the coefficients of $z^{j}$, $z = t^{1-\gamma}$, $0 \leqslant j < \theta$. This gives
\begin{align*}
 \overline V(z) &= \frac{(V(z), 1)_{\sigma^{\theta + 1}}}{(1, 1)_{\sigma^{\theta + 1}}}, \quad
 \lVert \partial_{x} \eta/t - V(z) \rVert_{\infty} + \lvert b/t - \overline V(z) \rvert \leqslant Ct^{-1}(1 + \log t),\\
 \nu_{j} &= c_{\infty}^{j/\theta}[z^{j}] \left\{
 \frac{((V/\overline V)^{-\gamma}, 1)_{\sigma^{\theta + 1}}}{(x, x)_{\sigma^{\theta}}}
  - \sum_{0 \leqslant i < j} \nu_{i} z^{i} \overline V^{-i/\theta} \right\},\\
 \nu(b) &= \sum_{0 \leqslant j < \theta} \nu_{j} b^{-j/\theta} + O(t^{-1}(1 + \log t)).
\end{align*}
Here we used $z^{j}(b/t)^{-j/\theta} = b^{-j/\theta}$ and the positivity of $V(0) = v_{\infty}'$ and $\overline V(0) = c_{\infty}$,
so that the Taylor remainder is $O(z^{\lceil \theta \rceil}) = O(t^{-1})$.
The term with $j = m_{*}$ occurs only for nonintegral $\theta > 1$, in which case
$b/t = c_{\infty} + O(t^{1-\gamma})$ and $m_*+1>\theta$ imply
\begin{equation*}
 \nu_{m_{*}} b^{-\gamma - m_{*}/\theta} - \ddot{L}_{b}
  = \nu_{m_{*}} t^{-\gamma - m_{*}/\theta}
  \big[(b/t)^{-\gamma - m_{*}/\theta} - c_{\infty}^{-\gamma - m_{*}/\theta} \big]
  = O(t^{-1 - \gamma}).
\end{equation*}
Substituting in \eqref{eq:weak-phase-moment} and integrating as in Section~\ref{sec:weak-phase}, we deduce that
\begin{align*}
 \lvert \ddot{b} - P_{\gamma}(b) - \ddot{L}_{b} \rvert &\leqslant C(t^{-1 - \gamma}(1 + \log t) + \epsilon t^{-1 - \alpha}),
  \quad \int_{t}^{\infty} s \lvert \ddot{L}_{b}(s) \rvert \dd s \leqslant C \lvert L_{b}(t) \rvert \to 0,\\
 \lvert \dot{b} - V_{\gamma}(b) \rvert &\leqslant C(\lvert \dot{L}_{b} \rvert + t^{-\gamma}(1 + \log t) + \epsilon t^{-\alpha}),\\
\lvert b - a_{\gamma} \rvert + t \lvert \dot{b} - \dot{a}_{\gamma} \rvert &\leqslant C(\lvert L_{b} \rvert + t^{1-\gamma}(1 + \log t) + \epsilon t^{1 - \alpha}) = o(1),
\end{align*}
where in the last inequality we used the first integral and the
inverse of $\Psi_\gamma$. In particular, $b-a_\gamma-L_b$ and
its first derivative tend to zero. Since $\ddot a_\gamma=P_\gamma(a_\gamma)$,
integrating the equation for $b-a_\gamma-L_b$ twice from infinity,
we obtain
\begin{align*}
 \lvert P_{\gamma}(b) - P_{\gamma}(a_{\gamma}) \rvert&\leqslant Ct^{-1 - \gamma} \lvert b - a_{\gamma} \rvert,\\
 \lvert b - a_{\gamma} - L_{b} \rvert + t \lvert \dot{b} - \dot{a}_{\gamma} - \dot{L}_{b} \rvert
 &\leqslant \int_{t}^{\infty} s\, \lvert \ddot{b} - P_{\gamma}(a_{\gamma}) - \ddot{L}_{b} \rvert\dd s\\
 &\leqslant C \int_{t}^{\infty}\!\big(s^{-\gamma}(1 + \log s) + \epsilon s^{-\alpha} \big) \dd s\\
 &\leqslant C'\big(t^{1-\gamma}(1 + \log t) + \epsilon t^{1 - \alpha} \big).
\end{align*}
By the formula for $\nu_j$ and the convergence of the coefficients
of the particle positions proved above, we obtain the continuity of
$\nu_j$ without using \eqref{eq:weak-phase-in}. Moreover, as in
Corollary~\ref{cor:weak-phase-inviscid}, we have
\begin{equation*}
 \lvert \Psi_{\gamma}(b(t)) - c_{\infty} t - \vartheta_{\gamma} \rvert
  = \lvert \Psi_{\gamma}(b(t)) - \Psi_{\gamma}(a_{\gamma}(t)) \rvert
  \leqslant C \lvert b(t) - a_{\gamma}(t) \rvert \longrightarrow 0
\end{equation*}
uniformly, since $\Psi_\gamma'\sim1$ and both $L_b(t)$ and the
right hand side of \eqref{eq:two-x-phase} tend to zero uniformly.
For each fixed large $t$, $\Psi_\gamma(b(t))-c_\infty t$ depends
continuously on the data. Hence so does its limit $\vartheta_\gamma$.
Once the coefficients $\nu_j$ are given, we can thus determine
$a_\gamma$ uniquely from $\Psi_\gamma(a_\gamma)=c_\infty t+\vartheta_\gamma$
for all sufficiently large $t$.
\end{proof}
\subsection{Initial data at the vacuum boundary}
\label{sec:quant-visc}\label{sec:common-data}\label{sec:collar-prep}
For given smooth initial data, we now ask whether we need to change
the data when we change the viscosity. Recall that for the Euler
equations the first two time derivatives of $\partial_x\eta$ at
$t=0$ are $v_0'$ and $G=\mathcal K((\eta_0')^{-\gamma})$, respectively.
It turns out that we need only know to what orders these two
functions vanish at the two end points.

Fix $x_*\in\{-L,L\}$ and write $r,s$ for these vanishing orders at $x_*$,
with the convention that the order is $+\infty$ if all derivatives
(including order zero) vanish at $x_*$. Near $x_*$, set
$d=L-|x|$ so $x=x_*-(x_*/L)d$; since $\sigma$ is even, we have
\[
 \sigma(x)=\sigma(L-d)=\frac{\bar B}{2(\theta+1)}d(2L-d),\qquad
 \frac{\sigma(L-d)}d\to|\sigma'(x_*)|=\frac{\bar B L}{\theta+1}
 \quad(d\to0).
\]

\begin{proposition}\label{prop:common-data}
Suppose $(\eta_0,v_0)$ is smooth and centered with $\min_{\overline I}\eta_0'>0$,
and let $N\geqslant2$ be an integer. When $\delta\in\mathbb N$, the data
are compatible at every finite order in Definition~\ref{def:intrinsic}
for any $\epsilon\geqslant0$; when $\delta\notin\mathbb N$, the three
statements below are equivalent:
\begin{enumerate}
\item $\max_{0\leqslant j\leqslant N}\|(\partial_t^j\partial_x\eta)(0)\|_\infty<\infty$ holds for some $\epsilon>0$.
\item For any integer $k\geqslant2$ and any $\epsilon\geqslant0$, the data
are compatible of order $(N,k)$.
\item At both ends, componentwise,
\begin{equation}\label{eq:common-test}
 (r, s) \geqslant
 \begin{cases}
 \big(\lceil(N - 1)(1 - \delta) \rceil,\,
      \lceil(N - 2)(1 - \delta) \rceil \big), &0 < \delta \leqslant 1/2,\\[2mm]
 \big((\lfloor N/2 \rfloor - \lfloor \delta \rfloor)_{+},\,
      (\lfloor(N - 1)/2 \rfloor - \lfloor \delta \rfloor)_{+} \big),
         &\delta > 1/2.
 \end{cases}
\end{equation}
\end{enumerate}
Whenever the above compatibility conditions hold, $\big((\partial_t^i\partial_x\eta)(0)\big)_{i=0}^N$ is a
polynomial in $\epsilon$ with coefficients in $(C_{\sigma}^{k})^{N + 1}$ and hence
is bounded for $\epsilon$ in any bounded interval. If $\delta$ is nonintegral,
the data are compatible at every order if and only if $v_{0}'$ and $G$ vanish
to infinite order at both ends.
\end{proposition}

\begin{proof}
Since $\partial_d\sigma=-(x_*/L)\sigma'(x)$ and
$\mathcal K=-\sigma\partial_d^2-(\theta+2)(\partial_d\sigma)\partial_d+\bar B$,
we have for any smooth $u$
\begin{equation}\label{eq:common-power}
 \begin{aligned}
 d^{-\lambda} \mathcal K(d^{\lambda} u)
 &= \mathcal K u - 2 \lambda \tfrac{\sigma}{d} \partial_{d} u - \tfrac{\lambda}{d} \big[(\lambda - 1) \tfrac{\sigma}{d} + (\theta + 2)(\partial_{d} \sigma) \big]u,\\
 \mathcal K(d^{\lambda} u) &= -\lvert \sigma'(x_*) \rvert\lambda(\lambda + \theta + 1)u(0)d^{\lambda - 1}
  + d^{\lambda} O(1)
 \end{aligned}
\end{equation}
where the remainder has a smooth coefficient. At $t = 0$ we get from \eqref{eq:graph-direct}
\begin{align*}
 (\partial_t^2\partial_x\eta)(0) &= G - \epsilon \mathcal K(\sigma^{\delta} (\eta_{0}')^{-\alpha - 1} v_{0}'),\\
 (\partial_t^n\partial_x\eta)(0)
 &=-\gamma\mathcal K\left[\sum_{i=0}^{n-3}\tbinom{n-3}{i}
  (\partial_t^i(\partial_x\eta)^{-\gamma-1})\,\partial_t^{n-2-i}\partial_x\eta\right]_{t=0}\\
 &\quad-\epsilon\mathcal K\left[\sigma^\delta\sum_{i=0}^{n-2}\tbinom{n-2}{i}
  (\partial_t^i(\partial_x\eta)^{-\alpha-1})\,\partial_t^{n-1-i}\partial_x\eta\right]_{t=0}
 \quad(n\geqslant3).
\end{align*}
It follows from \eqref{eq:jets-powers} that $(\partial_t^n\partial_x\eta)(0)$ is a sum
of terms of the form $\epsilon^l d^\lambda u(d)$ with $u$ smooth.
Since $\sigma\partial_x=-(x_*/L)\sigma\partial_d$, any such term
with $\lambda\geqslant0$ belongs to $C_\sigma^k$ near $x_*$ for
every finite $k$. A factor vanishing to infinite order still does
so after any finite number of the above operations.

To find the least possible $\lambda$, we start with $v_0'$ and
$G$. In taking products we add the powers of $d$ and also the
orders of the time derivatives. In either sum above, when $i>0$
there are at least two factors with positive orders of time
differentiation. By \eqref{eq:common-power}, the first two columns
of the following table give the initial values and the last two
give the least increments due to the pressure and the viscosity,
respectively,
\begin{equation*}
 \begin{array}{c|cc|cc}
 &v_{0}'&G&\text{pressure}&\text{viscosity}\\ \hline
 (\lambda, n)&(r, 1)&(s, 2)&(-1, 2)&(\delta - 1, 1)\\
 \lambda + (1 - \delta)n&r + 1 - \delta&s + 2(1 - \delta)&1 - 2 \delta&0\\
 \lambda + n/2&r + 1/2&s + 1&0&\delta - 1/2
 \end{array}
\end{equation*}

For $0 < \delta \leqslant 1/2$, the second row gives
\begin{align*}
 \lambda&\geqslant u_{*} - (1 - \delta)n, \qquad
 u_{*} = \min \{r + 1 - \delta, s + 2(1 - \delta)\},\\
 N(1 - \delta) \leqslant u_{*}&\ \Longrightarrow\ \lambda \geqslant 0 \quad (n \leqslant N).
\end{align*}
Otherwise, let $n_*=\lfloor u_* /(1-\delta)\rfloor+1\leqslant N$. Since the equality $r-s=1-\delta$ cannot hold, the value $u_*$ (as a minimum) can be attained by at most one of the factors $v_0'$ or $G$; the product of two such factors would yield at least $2u_*>u_*$. Starting from the factor that attains this minimum, it follows from \eqref{eq:common-power} that the transformation at each step contributed from the viscous term is given by
\[
d^\lambda\longmapsto
\epsilon|\sigma'(x_*)|^{1+\delta}\eta_0'(x_*)^{-\alpha-1}
(\lambda+\delta)(\lambda+\delta+\theta+1)d^{\lambda+\delta-1}.
\]
Given that $\lambda\geqslant0$ at every step prior to reaching $n_*$, all these multipliers are strictly positive when $\epsilon>0$. On the other hand, the pressure term increases $\lambda+(1-\delta)n$ by at least $1-2\delta$. Furthermore, when $\delta=1/2$, the corresponding multiplier $\gamma|\sigma'(x_*)|\eta_0'(x_*)^{-\gamma-1}\lambda(\lambda+\theta+1)$ is non-negative. Consequently, the leading singular term $d^{u_*-(1-\delta)n_*}$ within $(\partial_t^{n_*}\partial_x\eta)(0)$ cannot be canceled out.

For nonintegral $\delta>1/2$, all terms containing $\epsilon$ vanish
to infinite order if $r=s=+\infty$. Otherwise put
$u_*=\min(r+1/2,s+1)$ and $n_*=2u_*+2\lfloor\delta\rfloor+1$.
The terms independent of $\epsilon$ are smooth. For each term in
$\epsilon^l$, $l\geqslant1$, the last row gives at least $u_*$
for each factor from $v_0'$ or $G$ and $\delta-1/2$ for each
application of the viscous term. Thus
\begin{align*}
 \lambda&\geqslant u_{*} + l(\delta - 1/2) - n/2\\
 &\geqslant u_{*} + \delta - 1/2 - (n_{*} - 2)/2 = \delta - \lfloor\delta\rfloor > 0 \qquad (n \leqslant n_{*} - 2),\\
 \lambda&\geqslant
 \begin{cases}
 u_{*} + \delta - \lfloor\delta\rfloor - 1/2 \geqslant \delta - \lfloor\delta\rfloor, &\text{at least two factors},\\
 2 \delta - \lfloor\delta\rfloor - 1 > 0, &l \geqslant 2,\\
 (u_{*} + 1/2) + \delta - 1/2 - (n_{*} - 1)/2 = \delta - \lfloor\delta\rfloor, &\text{one factor},\ l=1.
 \end{cases} \quad (n = n_{*} - 1).
\end{align*}
To see the last inequality for one factor and $l=1$, note that $n_*-1$ and
$2u_*$ have the same parity. Applying the pressure term increases
the time index by two, while applying the viscous term once
increases it by one. Hence at $n=n_*-1$ we cannot start with the
factor giving $u_*$. The other factor contributes at least
$u_*+1/2$, since $r+1/2$ is a half integer and $s+1$ is an integer
when finite.

For $n=n_*$, the least possible power is
$\delta-\lfloor\delta\rfloor-1<0$. By the same table, to get this
power we have to take $l=1$ and just the one factor giving
$u_*$. Let $i$ be its order of vanishing. Applying the viscous
term first and then the pressure term, we get
\begin{equation*}
 i \xrightarrow{\ \mathrm{viscosity}\ } i + \delta - 1
 \xrightarrow{\ i + \lfloor\delta\rfloor\ \mathrm{pressure\ steps}\ } \delta - \lfloor\delta\rfloor - 1
\end{equation*}
Here the power of $d$ before each application of $\mathcal K$ is
positive, hence the coefficient so obtained is nonzero.

We verify that the other terms cannot cancel this one. If we apply
the pressure term $j$ times before applying the viscous term,
$0\leqslant j\leqslant i$, the power just before applying
$\mathcal K$ in the viscous term is $i-j+\delta>0$. After this application of $\mathcal K$ the power is $i-j+\delta-1$.
Each of the remaining $i+\lfloor\delta\rfloor-j$ pressure terms
lowers it by one. Hence the power is negative only after the last
step and all the multipliers are positive. For $j>i$ the
pressure multiplier at power zero is zero by \eqref{eq:common-power},
so such a term cannot give the least power. This proves the claim
for every $\epsilon>0$.

Consequently we need
$N<n_*=\min\{2(r+\lfloor\delta\rfloor+1),2(s+\lfloor\delta\rfloor+1)+1\}$,
which gives the second case in \eqref{eq:common-test}.
The above formulas also show that $(\partial_t^n\partial_x\eta)(0)$ is a polynomial in
$\epsilon$ and is smooth in $x$ for integral $\delta$. For
nonintegral $\delta$ the two lower bounds in \eqref{eq:common-test}
tend to infinity with $N$.
\end{proof}
For instance, let $N = 2n$, $n \geqslant 3$. The second case of \eqref{eq:common-test} for nonintegral $\delta$ gives
\begin{equation*}
 \begin{array}{c|ccc}
 &\delta > n&n - 1 < \delta < n&n - 2 < \delta < n - 1\\ \hline
 (r, s) \geqslant &(0, 0)&(1, 0)&(2, 1)
 \end{array}
\end{equation*}
In the last column, i.e., when $n-2<\delta<n-1$, the condition $s\geqslant1$
means that $G(x_*)=0$ at both ends, i.e.,
$\bar B\eta_0'(x_*)-\gamma(\bar B x_*-\sigma'(x_*))\eta_0''(x_*)=0$.
If $\eta_0$ is affine, then $G=\bar B(\eta_0')^{-\gamma}>0$,
so we cannot meet this condition by any choice of $v_0$. Conversely, to prescribe
$r,s$ we take near $x_*=\pm L$
\begin{equation}\label{eq:common-collar}
 (\eta_{0}')^{-\gamma}
  = \bar{B} L \eta_{0}'(x_*)^{-\gamma} \sigma(L-d)^{-\theta - 1}
                      \int_{0}^{d} \sigma(L-y)^{\theta} \dd y
           + d^{s+1}, \qquad v_0'=d^r,
\end{equation}
where a term with infinite order is omitted.
Putting $y = du$ and using \eqref{eq:common-power}, we obtain
\begin{align*}
 \frac{\bar{B} L \int_{0}^{d} \sigma(L-y)^{\theta} \dd y}{\sigma(L-d)^{\theta + 1}}
 &= \frac{\bar{B} L}{(\sigma(L-d)/d)^{\theta + 1}}
 \int_{0}^{1} u^{\theta} \left(\frac{\sigma(L-du)}{du} \right)^{\theta} \dd u
  \longrightarrow \frac{\bar{B} L}{(\theta + 1) \lvert \sigma'(x_*) \rvert} = 1,\\
 G&= \mathcal K d^{s + 1}
  = -\lvert \sigma'(x_*) \rvert(s + 1)(s + \theta + 2)d^{s} + O(d^{s + 1}) \qquad (s < \infty),
\end{align*}
where $\sigma(L-d)/d$ is smooth and positive, and acting with $(\sigma\partial_x-\bar Bx)$ on the first term
of \eqref{eq:common-collar} yields $-\bar{B} x_* \eta_{0}'(x_*)^{-\gamma}$.
Because a nonzero constant multiple of $d^{s+1}$ or $d^r$ in \eqref{eq:common-collar} does not alter $r$ and $s$, we get any pair $(r,s)$ once we extend $\eta_0'$ smoothly into $I$ with $\eta_0'>0$ and pick primitives of $\eta_0',v_0'$ of zero weighted mean. On the other hand, whenever \eqref{eq:common-test} is nontrivial, it forces $v_0'(x_*)=0$, and it's clear that such compatible pairs have empty interior in the set of smooth centered pairs with $\min_{\overline I}\eta_0'>0$, because for any $\tau\ne0$ we can perturb $v_0$ to $v_0+\tau x$ and let $\tau\to0$, where
\[
 (v_0+\tau x,1)_{\sigma^\theta}=0,\qquad
 (v_0+\tau x)'(x_*)=\tau\ne0.
\]

\begin{proposition}\label{prop:common-reference}
Let a smooth Euler flow satisfy \eqref{eq:ref} with
$v_0(-L)\ne v_0(L)$. In the same mass coordinate one can prescribe
arbitrarily, at $x_*=\pm L$,
\[
 \partial_x^j\eta_0'(x_*)\quad(j\geqslant1),\qquad
 \partial_x^j v_0'(x_*)\quad(j\geqslant0),
\]
keeping $\eta_0'(x_*),v_0(x_*)$, the mass, the initial length and the
limiting velocity unchanged. The new smooth flow satisfies \eqref{eq:ref}
and the approximation assertion of Lemma~\ref{lem:tip-perturb} holds.
\end{proposition}

\begin{proof}
By Lemma~\ref{lem:tip-perturb} we may extend the given flow to
small negative times. Let $u_{x_*}(t)=(\partial_t\eta)(t,x_*)$.
With $\epsilon=0$, the prescribed derivatives determine by \eqref{eq:graph-direct} the formal power series of $\partial_x\widetilde\eta$ in $(T,d)$, so that by Borel's theorem we can take a smooth $U_{x_*}$ such that
\begin{align*}
 U_{x_*}(0)&=v_0(x_*),\qquad U_{x_*}^{(n+1)}(0)=\bar B x_*(\partial_T^n(\partial_x\widetilde\eta)^{-\gamma})(0,x_*)\quad(n\geqslant0),\\
U_{x_*}'(0) &= u_{x_*}'(0) = \bar{B} x_* \eta_{0}'(x_*)^{-\gamma} \ne 0, \qquad
U_{x_*}^{-1}(w) - u_{x_*}^{-1}(w) = O(\lvert w - v_0(x_*) \rvert^{2}).
\end{align*}
Take $\chi\in C_c^\infty((-1,1))$ equal to one near zero and let $2\ell<|v_0(L)-v_0(-L)|$. When $\ell$ is sufficiently small, we define
\[
 f(w)=\frac d{dw}\sum_{x_*=\pm L}
 \chi\left(\frac{w-v_0(x_*)}\ell\right)
 \int_{v_0(x_*)}^w(U_{x_*}^{-1}-u_{x_*}^{-1})(v)\dd v ,
\]
where the two supports are disjoint. On the interval $|w-v_0(x_*)|\leqslant\ell$, the integral and its first two derivatives are of orders $O(\ell^3)$, $O(\ell^2)$, and $O(\ell)$, so we obtain
\begin{align*}
 \|f\|_\infty+\ell\|f'\|_\infty
 &\leqslant C\{\ell^3/\ell+\ell^2+
  \ell(\ell^3/\ell^2+\ell^2/\ell+\ell)\}\leqslant C'\ell^2,\\
 f(v_0(x_*))&=\int_{-\infty}^{v_0(x_*)} f\dd w
           =\int_{v_0(x_*)}^\infty f\dd w=0.
\end{align*}
If we apply \eqref{eq:shift} with this choice of $f$, then the proof of Lemma~\ref{lem:tip-perturb} yields the desired approximation together with the invariance of the mass, initial length, and limiting velocity. Since $c=0$ at the endpoint particle, the average in \eqref{eq:shift} reduces to $f(u_{x_*}(t))$. Thus, for $t$
near zero, writing $\eta$ for the new motion,
\[
 T=t+f(u_{x_*}(t))=U_{x_*}^{-1}(u_{x_*}(t)),\qquad
 \bar B x_*(\partial_x\eta)(T,x_*)^{-\gamma}
   =U_{x_*}'(T).
\]
Comparing the Taylor coefficients at $T=0$ and using $\eta_0'(x_*)>0$, we get
$[d^{0}](\partial_{x} \eta - \partial_{x} \widetilde{\eta}) = 0$. Assuming $[d^{j}](\partial_{x} \eta - \partial_{x} \widetilde{\eta}) = 0$ for $j \leqslant i$, we get by \eqref{eq:common-power}
\begin{align*}
 0 = [d^{i}] \partial_{T}^{2} (\partial_{x} \eta - \partial_{x} \widetilde{\eta})
 &= -\lvert \sigma'(x_*) \rvert(i + 1)(i + \theta + 2)[d^{i + 1}]((\partial_{x} \eta)^{-\gamma} - (\partial_{x} \widetilde{\eta})^{-\gamma}),\\
 [d^{i + 1}]((\partial_{x} \eta)^{-\gamma} - (\partial_{x} \widetilde{\eta})^{-\gamma})
 &= -\gamma (\partial_x\eta)(T,x_*)^{-\gamma - 1}[d^{i + 1}](\partial_{x} \eta - \partial_{x} \widetilde{\eta}).
\end{align*}
As $\eta_0'(x_*) > 0$, we can divide in the ring of formal series in $T$, getting $[d^{i + 1}](\partial_{x} \eta - \partial_{x} \widetilde{\eta}) = 0$.
By induction the two formal series agree. Comparing the constant and linear terms in $T$ proves the assertion.
\end{proof}

Taking $r = s = \infty$ in \eqref{eq:common-collar}, or choosing $U_{x_*}'$ constant,
we can use fixed data. By polynomial dependence in Proposition~\ref{prop:common-data},
\begin{equation*}
 \sum_{j = 0}^{N} \lVert y_j(0) \rVert_{C_{\sigma}^{k}} \leqslant C_{N, k} \epsilon, \qquad d_{\rm in} = \epsilon.
\end{equation*}
For Theorems~\ref{thm:all} and~\ref{thm:two-x} we need \eqref{eq:common-test}
through $N = 2M + 1$ (with $k = 2M + 2$) and $N = M$, respectively.
For an affine contraction the position may change but $C^{0}$ approximation
of $v_{0}$ keeps $\dot b(0) < 0$.
\begin{corollary}\label{cor:same-large}
For $\alpha > \gamma > 1$ and each $n$ in Theorem~\ref{thm:splice-large}, one smooth pair with
$v_{0}', G$ flat at both ends gives all the conclusions of that theorem simultaneously for
$0 \leqslant \epsilon \leqslant \epsilon_{n}$ with some $\epsilon_{n} > 0$.

In Theorem~\ref{thm:main-incoming} one may likewise use a single pair
with zero velocity gradient at both ends, replacing the limit at $-L$ by
$\frac{v_0'(x_R)}{c_R\eta_0'(x_R)}\to1$ at interior points $x_R\to-L$.
Indeed, if $\delta<M/2$ is nonintegral, it follows from \eqref{eq:common-test}
with $N=M$ that $v_0'$ must vanish at both end points. On the other hand,
for integral $\delta$ or $\delta\geqslant M$, the original values of $v_0'$
can be kept at both ends, even when $N=2M+1$.
\end{corollary}

\begin{proof}
Fix a sufficiently large $n$. To apply the preceding construction, note first
that with the density factor $P$ in the proof of Theorem~\ref{thm:splice-large}, before centering, \eqref{eq:splice-cubic} gives
\begin{equation*}
 \lvert v_{0}(L) - v_{0}(-L) \rvert = (Pn)^{(\gamma-1)/2} \lvert 3 + O(c_{1}) \rvert \geqslant C^{-1} n^{(\gamma-1)/2}
  \qquad (\underline\lambda \leqslant \lambda \leqslant \overline\lambda).
\end{equation*}
For the family of solutions in Theorem~\ref{thm:splice-large}, by taking
the $1/(\theta+1)$-th power of the mass near the endpoints followed by
inversion, and then applying \eqref{eq:graph-direct}, we can show that
the initial data and the initial time derivatives computed from them
depend continuously on $\lambda$ in $C^j(\overline I)$ for each fixed
integer $j\geqslant0$. Take
$U_{x_*}'\equiv\bar Bx_*\eta_0'(x_*)^{-\gamma}$ in Proposition~\ref{prop:common-reference}.
By a finite covering and the estimates of Theorem~\ref{thm:all} on bounded
intervals and during expansion, uniformly in $\lambda$,
\begin{align*}
 \partial_{x} \eta/(1 + t) &\sim 1, \quad \lvert \sigma \partial_{x}^{2} \eta \rvert/(1 + t) + \lvert \partial_{t} \partial_{x} \eta \rvert + \lvert \sigma \partial_{t} \partial_{x}^{2} \eta \rvert \leqslant C_{n},\\
 \lvert \partial_{t}^{2} \eta \rvert + c \lvert \partial_{y} u \rvert &\leqslant C(\partial_{x} \eta)^{-\gamma}(1 + \lvert \sigma \partial_{x}^{2} \eta \rvert/(\partial_{x} \eta)) + c \lvert \partial_{t} \partial_{x} \eta \rvert/(\partial_{x} \eta) \leqslant C_{n}.
\end{align*}
By time reversal we also have a common interval to the left of zero.
As $n$ is fixed, the end acceleration and its first derivative satisfy
\[
 |u_{x_*}'(t)|=|\bar B x_*|(\partial_x\eta)(t,x_*)^{-\gamma}\geqslant c_n,
 \qquad
 |u_{x_*}''(t)|=\gamma|\bar B x_*|(\partial_x\eta)^{-\gamma-1}
             |\partial_t\partial_x\eta|(t,x_*)\leqslant C_n
\]
near zero.
Since $U_{x_*}'$ is constant, $U_{x_*}^{-1}$ is tangent to $u_{x_*}^{-1}$ at $v_0(x_*)$, hence we have
\begin{align*}
 |(u_{x_*}^{-1})''(u_{x_*}(t))|&=|u_{x_*}''(t)|/|u_{x_*}'(t)|^3\leqslant C_n,\\
 |(U_{x_*}^{-1}-u_{x_*}^{-1})(v)|&\leqslant C_n|v-v_0(x_*)|^2,\qquad
 \sup_\lambda(\|f\|_\infty+\ell\|f'\|_\infty)\leqslant C_n\ell^2.
\end{align*}
We thus fix $\ell$ independently of $\lambda$ and the definition
of $f$ shows its dependence on $\lambda$ is continuous in $C^1$.
Taking $\ell$ sufficiently small in Lemma~\ref{lem:tip-perturb}, we get
\[
 b(0;\underline\lambda)<b_0<b(0;\overline\lambda),\qquad
 b(0;\lambda)=b_0\quad\text{for some }\lambda\in(\underline\lambda,\overline\lambda).
\]
By Lemma~\ref{lem:tip-perturb}, the new initial position and initial velocity converge to the original initial values in $C^1(\overline I)\times C^0(\overline I)$ as $\ell\to0$; furthermore, the initial velocity also converges in $C^1$ over the two interior intervals specified in Theorem~\ref{thm:splice-large}. Meanwhile, $\partial_x\eta$ and $\dot b$ converge uniformly over the time interval up to $T_0n^{-(\gamma+1)/2}$, a range in which $\ddot b\sim n^\gamma$ holds, which leads to \eqref{eq:splice-size}--\eqref{eq:splice-turn}. Recall that $v_0'$ and $G$ vanish to infinite order at the boundaries. By setting $(N,k)=(2M+1,2M+2)$ in the estimates preceding this corollary, we obtain $\mathcal I_{2M+1}\leqslant C_n\epsilon$. With $n$ fixed, we choose a sufficiently small $\epsilon_n$ in Theorem~\ref{thm:all} to ensure that at least half of the gap is preserved in each strict inequality.

Here the intervals are those of Step~4 in the proof of
Theorem~\ref{thm:splice-large}, and the convergence up to $T_0n^{-(\gamma+1)/2}$
follows from the proof of Lemma~\ref{lem:tip-perturb} and \eqref{eq:first-projection}.

After the endpoint change in Theorem~\ref{thm:main-incoming},
choose $0<x_R+L<1/R$ with $|v_0'(x_R)/(c_R\eta_0'(x_R))-1|<1/R$.
In Proposition~\ref{prop:common-reference} we choose $U_{x_*}'$ constant
near zero and make the change sufficiently small to keep the bounds
on the turning time and the initial data. We also make the $C^1$ error
on $[x_R,L-1/R]$ so small that the change in the above ratio is less
than $1/R$. For this fixed $R$, the same pair of initial data works for
all sufficiently small $\epsilon\in[0,1/R]$.
For $r=0$ and nonintegral $\delta$, \eqref{eq:common-test} requires
$\delta \geqslant \lfloor N/2 \rfloor$, namely $M/2$ for $N = M$ and $M$ for $N = 2M + 1$.
For $\delta \geqslant M$ or integral $\delta$ the second change is unnecessary.
\end{proof}

For general smooth Euler initial data, the compatibility conditions in \eqref{eq:common-test} need not be satisfied. In what follows, we first modify the data near the two endpoints using $\chi_\kappa$ defined in \eqref{eq:reg} with $\ell_\chi>\delta+2$ and $0\leqslant\kappa\leqslant1$, and we then determine how narrow the boundary intervals supporting this modification can be made.

\begin{proposition}\label{prop:jets-preparation}
Let $\delta > 0$ and let $N \geqslant 2$ be an integer. Consider smooth Euler data having positive initial Jacobian on $\overline{I}$ together with given center and affine moments, and denote their initial time derivatives by the superscript $(0)$. Then, for every sufficiently small $\epsilon \geqslant 0$, one can construct modified data having the same moments and positive initial Jacobian such that
\begin{equation}\label{eq:jets-estimate}
 \sum_{j = 0}^{N} \lVert (\partial_t^j(\eta-\eta^{(0)}))(0) \rVert_{C^{1}(\overline{I})} \leqslant C \epsilon,
  \qquad
 \lvert (d \partial_{d})^{i}(y_j(0)) \rvert \leqslant C_{i} \epsilon d^{\delta}
  \quad (0 \leqslant j \leqslant N,\ i \geqslant 0),
\end{equation}
where the second bound holds in fixed neighborhoods of the two endpoints. The modified data are smooth in $I$ and up to $\pm L$ if $\kappa>0$, with $(\sigma^{\theta+1}\partial_t^j\mathcal F)(0,\pm L)=0$ for $j<N$. On any compact subset of $I$ the differences and their spatial derivatives of any given order are $O(\epsilon)$, where the constants depend only on the given data, orders of differentiation, parameters, neighborhoods and $\ell_\chi$. Moreover, for fixed $\epsilon$ and $0\leqslant j\leqslant N$, $(\partial_t^j\eta)(0)$ tends in $C^1(\overline I)$ to its value at $\kappa=0$ as $\kappa\to0$.
\end{proposition}

\begin{proof}
Write $\mathcal{F}(V) = V^{-\gamma} + \frac{\epsilon\chi_\kappa}{\alpha} \partial_{t} V^{-\alpha}$.
On a short interval about zero the following bounds include any fixed number of
$d \partial_{d}, \partial_{t}$ derivatives. By \eqref{eq:reg}, $\chi_{\kappa} = O(d^{\delta})$
uniformly in $\kappa$ since $\sigma \partial_{x}(\sigma/(\sigma + \kappa)) =
\sigma'\sigma \kappa/(\sigma + \kappa)^{2}$. Also $(\sigma\partial_x-\bar Bx) O(d^{\lambda}) = O(d^{\lambda})$ and
$\mathcal K O(d^{\lambda}) = O(d^{\lambda - 1})$. Near either end we integrate from $d=0$ and put
\begin{equation}\label{eq:jets-T}
 \mathcal{T} f = -\sigma(L-d)^{-\theta-1} \int_{0}^{d} \sigma(L-s)^{\theta} \int_{0}^{s} f(u) \dd u \dd s
  = -\frac{d^{2}}{\sigma(L-d)} \int_{0}^{1}\!\int_{0}^{1} s \left(\frac{\sigma(L-ds)}{\sigma(L-d)} \right)^{\theta} f(dsv) \dd v \dd s.
\end{equation}
Differentiating the first integral gives $ \mathcal K \mathcal{T} f = f$, and the smoothness and positivity of $\sigma(L-d)/d$ give, by the second integral,
$\mathcal{T} O(d^{\lambda}) = O(d^{\lambda + 1})$ for $\lambda \geqslant 0$. We start with the positive polynomial
\begin{equation*}
 V_{0}(t, d) = \sum_{j = 0}^{N} (\partial_t^j\partial_x\eta^{(0)})(0,x)t^{j}/j!, \qquad
 \left.\partial_{t}^{j} \big(\partial_{t}^{2} V_{0} - \mathcal K V_{0}^{-\gamma} \big)
 \right|_{t = 0} = 0 \quad (j \leqslant N - 2).
\end{equation*}
Choose $n$ so that $n \omega_0 \geqslant N$. For $0 \leqslant l < n$ we define $V_{l + 1}$ by the first equality and prove the second by induction,
\begin{align}
 V_{l + 1} &= \left[V_{0}^{-\gamma} +
 \mathcal{T} \partial_{t}^{2}(V_{l} - V_{0}) - \frac{\epsilon\chi_\kappa}{\alpha} \partial_{t} V_{l}^{-\alpha}
 \right]^{-1/\gamma},\label{eq:jets-iteration}\\
 V_{l + 1} - V_{l} &= O(\epsilon d^{\delta + l \omega_0}).\label{eq:jets-gain}
\end{align}
For $l = 0$ the estimate follows from $\epsilon\chi_\kappa = O(\epsilon d^{\delta})$. For $l \geqslant 1$, subtracting in \eqref{eq:jets-iteration} gives by induction
\begin{align*}
 V_{l + 1}^{-\gamma} - V_{l}^{-\gamma}
 &= \mathcal{T} \partial_{t}^{2}(V_{l} - V_{l - 1})
        - \tfrac{\epsilon\chi_\kappa}{\alpha} \partial_{t}(V_{l}^{-\alpha} - V_{l - 1}^{-\alpha})\\
 &= O \big(\epsilon d^{\delta + (l - 1) \omega_0}(d + \epsilon d^{\delta}) \big)
  = O(\epsilon d^{\delta + l \omega_0}).
\end{align*}
For fixed $n$ the brackets in \eqref{eq:jets-iteration} differ from
$V_{0}^{-\gamma}$ by at most $C_{n} \epsilon \leqslant \tfrac{1}{2} \inf V_{0}^{-\gamma}$.
Taking the power $ - 1/\gamma$ proves \eqref{eq:jets-gain}.

Applying $\mathcal K$ to \eqref{eq:jets-iteration} with $l = n - 1$ gives at
$t = 0$, through $N - 2$ time derivatives,
\begin{align*}
 \partial_{t}^{2} V_{n} - \mathcal K \mathcal{F}(V_{n})
 &= \partial_{t}^{2}(V_{n} - V_{n - 1}) -
 \tfrac{\epsilon}{\alpha}\mathcal K\big[\chi_\kappa \partial_{t}(V_{n}^{-\alpha} - V_{n - 1}^{-\alpha}) \big]\\
 &= O\big(\epsilon d^{\delta+n\omega_0-1}
     (d^{1-\omega_0}+\epsilon d^{\delta-\omega_0})\big)
 \ = O(\epsilon d^{\delta+N-1}),
\end{align*}
where we used $n\omega_0\geqslant N$, $\mathcal K\mathcal T=\mathrm{Id}$
and the equation for $V_0$.
On the smaller collars set $(\eta_{0}', v_{0}') = (V_{n}, \partial_{t} V_{n})|_{t = 0}$. Assume $(\partial_t^i(\partial_x\eta-V_n))(0) = O(\epsilon d^{\delta+N-i})$ for $i \leqslant j + 1$. Subtracting one
factor at a time in \eqref{eq:jets-powers}, we get
\begin{align*}
 (\partial_t^j(\mathcal F-\mathcal F(V_n)))(0)
 &= O(\epsilon d^{\delta+N- j} + \epsilon^{2} d^{2\delta+N- j - 1}),\\
 (\partial_t^{j+2}(\partial_x\eta-V_n))(0)
 &= O(\epsilon d^{\delta+N- 1} + \epsilon d^{\delta+N- j - 1}
                     + \epsilon^{2} d^{2\delta+N- j - 2})
  = O(\epsilon d^{\delta+N- j - 2}).
\end{align*}
Here the largest index in a difference is $j$ for the pressure and
$j+1$ for the viscous stress. Here $j+2\leqslant N$,
$\epsilon\chi_\kappa=O(\epsilon d^\delta)$ and
$\mathcal K O(d^\lambda)=O(d^{\lambda-1})$.
Summing \eqref{eq:jets-gain}, we obtain
\begin{align*}
 y_j(0)&= O(\epsilon d^{\delta}),\\
 (\partial_t^j(\eta-\eta^{(0)}))(0)
 &= (\bar Bx-\sigma\partial_x)((\partial_t^{j-2}(\mathcal F-\mathcal F^{(0)}))(0))
  = O(\epsilon d^{\delta}) \qquad (2 \leqslant j \leqslant N).
\end{align*}
For $j = 0, 1$, cut off $\partial_{t}^{j}(V_{n} - V_{0})(0)$ outside the two end intervals, keeping it unchanged
on the smaller ones, and add its integral from $x = 0$ to the Euler datum.
Finally we have to keep the two moments of each initial function.
For this purpose, take two nonnegative smooth functions $\phi_1$ and
$\phi_2$, neither identically zero, with compact supports in the
interior outside the two end intervals. We choose them so that
$\sup\operatorname{supp}\phi_1<\inf\operatorname{supp}\phi_2$. Then
\[
 \det\big((x^i,\phi_j)_{\sigma^\theta}\big)_{i=0,1;\ j=1,2}
 =\iint_{I^2}(y-x)\phi_1(x)\phi_2(y)
         \sigma(x)^\theta\sigma(y)^\theta\dd x\dd y>0.
\]
Thus we can correct both moments by adding a linear combination of
$\phi_1$ and $\phi_2$ without changing either datum near the ends.
Since the two errors are $O(\epsilon)$, so are the coefficients.
Since by \eqref{eq:jets-powers} the error outside the smaller
intervals is $O(\epsilon)$ up to any fixed order, we obtain
\eqref{eq:jets-estimate} and
\[
 \sigma^{\theta+1}(\partial_t^j\mathcal F)(0)=O(\sigma^{\theta+1})
 \quad(j<N),\qquad \rho_0(\eta_0)^{\gamma-1}=\sigma(\eta_0')^{1-\gamma}\sim\sigma.
\]

If $\kappa>0$, the second formula in \eqref{eq:jets-T} gives smoothness up to $d=0$. As $\kappa\to0$, by dominated convergence and the uniform bounds the iterates and their derivatives converge uniformly on $d\geqslant a>0$, so that by \eqref{eq:jets-estimate} on $d<a$ we have
\begin{equation*}
 \limsup_{\kappa \to 0}
  \lVert (\partial_t^j\partial_x\eta)(0,\cdot\,;\kappa)-(\partial_t^j\partial_x\eta)(0,\cdot\,;0) \rVert_{\infty}
  \leqslant 2C \epsilon a^{\delta} \to 0 \qquad (a \to 0).
\end{equation*}
Since $(\partial_t^j\eta)(0,\cdot;\kappa)-(\partial_t^j\eta)(0,\cdot;0)$ has weighted mean zero, its maximum modulus is at most $2L$ times the norm on the left.
\end{proof}

We return to $\kappa=0$.
\begin{theorem}\label{thm:collar-prep}
Let $N=2n\geqslant4$, $k\geqslant2$ and $\delta\in(0,n)\setminus\mathbb N$. Assume
$(\eta^{(0)},\partial_t\eta^{(0)})(0)$ are smooth centered data with $\min(\partial_x\eta^{(0)})(0)>0$.
For all sufficiently small $\epsilon>0$ and $\ell>0$ satisfying
\begin{equation}\label{eq:collar-size}
 \ell\geqslant\epsilon^{1/(n-\delta)}
 \qquad\text{or, equivalently,}\qquad \epsilon\ell^{\delta-n}\leqslant1,
\end{equation}
there are centered compatible data of order $(N,k)$ for which
\[
 (\eta_0,v_0)=(\eta^{(0)},\partial_t\eta^{(0)})(0)\quad(d\geqslant\ell),
 \qquad
 \partial_x^i(\eta_0,v_0)(x_*)=\partial_x^i(\eta^{(0)},\partial_t\eta^{(0)})(0,x_*)
 \quad(i=0,1,\ x_*=\pm L).
\]
Both affine moments are preserved and
\begin{gather}
 \sum_{j = 0}^{N} \lVert y_j(0) \rVert_{C_{\sigma}^{k}}
 \leqslant C \epsilon \ell^{\delta - n}, \qquad
 \lVert y_0(0) \rVert_{\infty} + \lVert y_1(0) \rVert_{\infty} \leqslant C \epsilon \ell^{\delta},
 \label{eq:collar-graph}\\
 \lVert \eta_0-\eta^{(0)}(0) \rVert_{\infty} + \lVert v_{0} - (\partial_t\eta^{(0)})(0) \rVert_{\infty}
 \leqslant C \epsilon \ell^{\delta + 1}, \qquad
 \lVert y_0(0) \rVert_{L^{2}(\sigma^{\theta + 1} \dd x)} \leqslant C \epsilon \ell^{\delta + (\theta + 2)/2}, \notag\\
 \lVert \eta_0-\eta^{(0)}(0) \rVert_{L^{2}(\sigma^{\theta} \dd x)} + \lVert v_{0} - (\partial_t\eta^{(0)})(0) \rVert_{L^{2}(\sigma^{\theta} \dd x)}
 \leqslant C \epsilon \ell^{\delta + 1 + (\theta + 1)/2}.\label{eq:collar-mechanical}
\end{gather}

Suppose $(\partial_t\partial_x\eta^{(0)})(0,x_*)\ne0$ at one end,
if the family is uniformly bounded at this order, including $1/\eta_{0}'$, and $v_{0}'(x_*) \to (\partial_t\partial_x\eta^{(0)})(0,x_*)$,
then for all sufficiently small $\epsilon$,
\begin{align}
 \lVert y_0(0) \rVert_{\infty} &\geqslant c \epsilon^{n/(n-\delta)}, &
 \lVert y_0(0) \rVert_{L^{2}(\sigma^{\theta + 1} \dd x)} &\geqslant c \epsilon^{(2n+\theta+2)/(2n-2\delta)},
 \notag\\
 \lVert \eta_0-\eta^{(0)}(0) \rVert_{\infty} &\geqslant c \epsilon^{(n+1)/(n-\delta)}, &
 \lVert \eta_0-\eta^{(0)}(0) \rVert_{L^{2}(\sigma^{\theta} \dd x)} &\geqslant c \epsilon^{(2n+\theta+3)/(2n-2\delta)}.
 \label{eq:collar-lower}
\end{align}
If the position is not changed off collars of width $\ell$, then
$\ell \geqslant c \epsilon^{1/(n-\delta)}$. Endpoint values may vary and $c$ may depend
on the uniform bound. If both data agree off collars of width $\ell \to 0$,
the condition on $v_{0}'(x_*)$ is automatic and
\begin{equation}\label{eq:collar-graph-lower}
 \sum_{j = 0}^{N} \lVert y_j(0) \rVert_{\infty} \geqslant c \epsilon \ell^{\delta - n}.
\end{equation}
\end{theorem}

\begin{proof}
\underline{\textbf{Step 1.}} We first see to what order we can expand $(\partial_t^j\partial_x\eta)(0)$ at either
end point. unless otherwise specified in the inward distance $d$
with estimates in Steps~1 and~2, include up to $k$ applications of
$d\partial_d$ or equivalently $\sigma\partial_x$. For
$0\leqslant\epsilon\leqslant1$ and uniformly bounded
$\big((\partial_t^j\partial_x\eta)(0)\big)_{j=0}^N$ and $1/\eta_0'$, we prove by induction on the
integer $q\geqslant0$ that for $j+2q\leqslant N$,
\begin{equation}\label{eq:collar-poly}
 (\partial_t^j\partial_x\eta)(0) = P(d) + O(d^{q} + \epsilon d^{\delta}), \qquad \deg P < q,
\end{equation}
where $P$ may vary with uniformly bounded coefficients.
For $q = 0$ take $P = 0$. For the induction step, integrating
$ \mathcal K u = g = P + O(d^{q} + \epsilon d^{\delta})$ twice as in \eqref{eq:common-collar} gives
\begin{equation*}
 u(d) = \bar{B} L u(0) \sigma(L-d)^{-\theta - 1} \int_{0}^{d} \sigma(L-y)^{\theta} \dd y + \mathcal{T} g(d),
\end{equation*}
where $\mathcal{T}$ is given by \eqref{eq:jets-T}. The first term and
$\mathcal{T} P$ are smooth. As $d \partial_{d}$ commutes with dilation, the second
formula in \eqref{eq:jets-T} maps the remainder to $O(d^{q + 1} + \epsilon d^{\delta + 1})$
through $k$ conormal derivatives.
Taking $g = (\partial_t^{j+2}\partial_x\eta)(0)$, $j + 2(q + 1) \leqslant N$, and expanding the smooth factors at zero, we obtain
\begin{align*}
 (\partial_t^j\mathcal F)(0) = \mathcal K^{-1} (\partial_t^{j+2}\partial_x\eta)(0)
 &= P(d) + O(d^{q + 1} + \epsilon d^{\delta + 1}), \quad \deg P \leqslant q,\\
 \left.\partial_{t}^{j} (\partial_{x} \eta)^{-\gamma} \right|_{0}
 &= (\partial_t^j\mathcal F)(0) - \left.\frac{\epsilon \sigma^{\delta}}{\alpha}
        \partial_{t}^{j + 1} (\partial_{x} \eta)^{-\alpha} \right|_{0}
  = P(d) + O(d^{q + 1} + \epsilon d^{\delta}).
\end{align*}
For $j = 0$ take the power $ - 1/\gamma$ in the last equality.
For $j \geqslant 1$, by \eqref{eq:jets-powers},
\begin{equation*}
 \left.\partial_{t}^{j} (\partial_{x} \eta)^{-\gamma} \right|_{0}
  = -\gamma (\eta_{0}')^{-\gamma - 1} (\partial_t^j\partial_x\eta)(0) - \gamma \sum_{i = 1}^{j - 1} \tbinom{j - 1}{i}
 \left.(\partial_{t}^{i} (\partial_{x} \eta)^{-\gamma - 1}) \right|_{0} (\partial_t^{j-i}\partial_x\eta)(0).
\end{equation*}
Since $i, j - i \leqslant j - 1$ in the sum, solving for $(\partial_t^j\partial_x\eta)(0)$ in increasing order of $j$ and using
$H(u) - H(P) = (u - P) \int_{0}^{1} H'(P + s(u - P)) \dd s$ gives \eqref{eq:collar-poly}
at $q + 1$, also for odd $N$. For differentiable curves in the tuple norm,
differentiate before expanding. After subtracting polynomials of respective
degrees $ < q$ and $ \leqslant q$, we get
\begin{align*}
 \partial_{\epsilon} (\partial_t^j\partial_x\eta)(0)&= O(d^{q} + d^{\delta}),\\
 \mathcal K^{-1} \partial_{\epsilon} (\partial_t^j\partial_x\eta)(0)
 &= O \left(\int_{0}^{d}(y^{q} + y^{\delta}) \dd y \right)
  = O(d^{q + 1} + d^{1 + \delta}),
\end{align*}
since $\partial_{\epsilon}(\epsilon \sigma^{\delta}) = \sigma^{\delta} = O(d^{\delta})$.
For $q > \delta$, the coefficients through degree $\lfloor \delta \rfloor$
are differentiable by recursion and unique by successive division by $d$.

\underline{\textbf{Step 2.}} Use a star for the data in Proposition~\ref{prop:jets-preparation} with $\kappa=0$.
In particular,
\begin{equation}\label{eq:collar-end}
 (\partial_t^i\partial_x(\eta^*-\eta^{(0)}))(0)=O(\epsilon d^\delta),\qquad i=0,1,
\end{equation}
through $k + 2N + 4$ conormal derivatives, with error $O(\epsilon)$ in the full
tuple at these orders. Choose a smooth $\chi$ equal to one on $[0, 1/4]$
and zero on $[1/2, \infty)$ and nonnegative smooth bumps $\phi_{1}, \phi_{2}$ on
ordered disjoint subintervals of $(1/2, 1)$. In each collar add to position
and velocity, for $i = 0, 1$ respectively,
\begin{equation*}
  - \frac{x_*}{L} \chi(d/\ell) \int_{0}^{d} (\partial_t^i\partial_x(\eta^*-\eta^{(0)}))(0,x_* - x_*s/L) \dd s
         + \sum_{j = 1}^{2} c_{j} \phi_{j}(d/\ell).
\end{equation*}
Since $x=x_*-(x_*/L)d$, to keep the center and the affine moment
unchanged it suffices that the integrals of the added function
against $\sigma^\theta$ and $d\sigma^\theta$ both vanish. Setting
these two integrals equal to zero, putting $d=\ell z$ and dividing
by $\ell^{\theta+p+1}$, $p=0,1$, respectively, we have
\begin{align*}
 \sum_{j = 1}^{2} c_{j} \int_{0}^{1} z^{p} \left(\frac{\sigma(L-\ell z)} \ell \right)^{\theta} \phi_{j}(z) \dd z
 &= O(\epsilon \ell^{\delta + 1}),\\
 \det \left(\int_{0}^{1} z^{p + \theta} \phi_{j}(z) \dd z \right)_{p = 0, 1;\,j = 1, 2}
 &= \int_{0}^{1}\!\int_{0}^{1}(y - z)(zy)^{\theta} \phi_{1}(z) \phi_{2}(y) \dd y \dd z > 0 .
\end{align*}
Thus $\lvert c_{j} \rvert \leqslant C \epsilon \ell^{\delta + 1}$, since $\sigma(L-\ell z)/\ell \to \lvert \sigma'(x_*) \rvert\,z$
and the two supports are ordered.
Since $d \sim \ell$ on the supports of $\chi'(d/\ell), \phi_{j}(d/\ell)$,
\begin{gather*}
 \lvert \eta_0-\eta^{(0)}(0) \rvert + \lvert v_{0} - (\partial_t\eta^{(0)})(0) \rvert + d(\lvert y_0(0) \rvert + \lvert y_1(0) \rvert)
  \leqslant C \epsilon d^{\delta + 1},\\
 \lVert d^\lambda \rVert_{L^{2}((0, \ell), \sigma(L-d)^q\dd d)} \sim \ell^{\lambda + (q + 1)/2} \quad (2\lambda + q > -1).
\end{gather*}
Thus the two traces are unchanged, $\eta_0'$ is still positive
for small $\epsilon$, and \eqref{eq:collar-mechanical} follows.

We now estimate the time derivatives at $t=0$. For $d<\ell/4$
the derivatives of the initial position and velocity agree with
$(\eta_0^*)'$ and $(v_0^*)'$, respectively. Hence
$(\partial_t^j\partial_x\eta)(0)=(\partial_t^j\partial_x\eta^*)(0)$ there for all $j\leqslant N$ by the recursion.
For $d\geqslant\ell/4$ in the fixed neighborhood of $x_*$, we have
$\epsilon d^{\delta-n}\leqslant4^{n-\delta}$ by \eqref{eq:collar-size}.
Starting with the above estimates of $\eta_0'$ and $v_0'$ and
using \eqref{eq:jets-powers} for $j=0,\ldots,N-2$ in turn,
we obtain
\begin{align*}
 \lvert (\partial_t^j(\mathcal F-\mathcal F^{(0)}))(0) \rvert
 &\leqslant C \sum_{i = 0}^{j} \lvert y_i(0) \rvert
  + C \epsilon d^{\delta}(1 + \lvert (\partial_t^{j+1}\partial_x\eta)(0) \rvert)\\
 &\leqslant C'\epsilon d^{\delta - \lfloor j/2 \rfloor}
 &&\text{through } k + 2(N - j - 1),\\
 y_{j+2}(0)
 &= \mathcal K((\partial_t^j(\mathcal F-\mathcal F^{(0)}))(0))
  = O(\epsilon d^{\delta - \lfloor(j + 2)/2 \rfloor})
 &&\text{through } k + 2(N - j - 2).
\end{align*}
In the pressure term we take differences one factor at a time, while in the viscous term we pull out the factor $\epsilon\sigma^\delta=O(\epsilon d^\delta)$; applying $\mathcal K$ to any term of order $d^\lambda$ produces a term of order $d^{\lambda-1}$ at the cost of two derivatives, which completes the induction. Since $\epsilon d^{\delta-\lfloor j/2\rfloor}\leqslant C\epsilon\ell^{\delta-n}$ holds whenever $d\geqslant\ell/4$ in this neighborhood and $j\leqslant2n$, and since the differences are $O(\epsilon)$ away from the two fixed neighborhoods, we obtain \eqref{eq:collar-graph}.

\underline{\textbf{Step 3.}} We next prove the lower bounds. For this we need to find the
coefficient of $\epsilon d^\delta$ in $y_0(0)$.
Recall that $\omega_0=\min(1,\delta)$. Subtracting the corresponding
equalities for the Euler data in the proof of \eqref{eq:collar-poly},
we obtain for $j+2q\leqslant N$
\begin{align*}
 E&= \sum_{j = 0}^{N} \lVert y_j(0) \rVert_{\infty},\\
 \big\lvert (\mathcal K^{-1}(y_{j+2}(0)))(x_*) \big \rvert
 &\leqslant E/\bar{B},\\
 y_j(0)&= P(d) + O((E + \epsilon)d^{q} + \epsilon d^{\delta}),\\
 \deg P&< q, \qquad \lvert [d^{i}]P \rvert \leqslant C(E + \epsilon),
\end{align*}
where the estimate at $x_*$ is used for $j+2\leqslant N$.
In fact, the norm of $\mathcal K^{-1}$ in $C^0$ is $1/\bar B$
by \eqref{eq:graph-kernel} and the maximum estimate. In passing
from $q$ to $q+1$, $\mathcal T$ takes the remainder into
$O((E+\epsilon)d^{q+1}+\epsilon d^{\delta+1})$ and the viscous
term is $O(\epsilon d^\delta)$. Taking the difference of the
smooth factors one at a time gives the bound on the coefficients
of $P$.

Now in the viscous term it suffices to know the values of $\eta_0'$
and $v_0'$ at $x_*$ up to an error of order $d^{\omega_0}$.
We therefore take $q=1$ for these two functions. For $(\partial_t^2\partial_x\eta)(0)$
we take $q=n-1$ since applying $\mathcal K^{-1}$ raises the power
in the remainder by one. Thus
\begin{align*}
 (\eta_0',v_0')(x_*-x_*d/L)&=(\eta_0',v_0')(x_*)+O(d+\epsilon d^\delta),\\
 (\eta_{0}')^{-\gamma} - \mathcal F^{(0)}(0) &= \mathcal K^{-1}y_2(0) + \epsilon \sigma^{\delta} (\eta_{0}')^{-\alpha - 1} v_{0}'\\
 &= P(d) + \epsilon \lvert \sigma'(x_*) \rvert^{\delta} \eta_{0}'(x_*)^{-\alpha - 1} v_{0}'(x_*)d^{\delta}
  + O((E + \epsilon)d^{n} + \epsilon d^{\delta + \omega_0}), \quad \deg P < n.
\end{align*}
The coefficient of $\epsilon d^\delta$ in the last equality is
therefore determined by $\eta_0'(x_*)$ and $v_0'(x_*)$. Taking the
power $-1/\gamma$ and noting that the derivative of
$z\mapsto z^{-1/\gamma}$ at $z=\eta_0'(x_*)^{-\gamma}$ is
$-\eta_0'(x_*)^{\gamma+1}/\gamma$, we put
$c_{x_*}=-\gamma^{-1}|\sigma'(x_*)|^\delta\eta_0'(x_*)^{\gamma-\alpha}v_0'(x_*)$.
Integrating in $d$, we obtain for some polynomial $P$ of degree
at most $n$,
\begin{align}
 y_0(0)
 &=-\frac{x_*}L P'(d)+\epsilon c_{x_*} d^\delta
    +O(d^n+\epsilon d^{\delta+\omega_0}),\label{eq:forced-tip}\\
 \eta_0-\eta^{(0)}(0)
 &=P(d)-\frac{x_*\epsilon c_{x_*}}{L(\delta+1)}d^{\delta+1}
     +O(d^{n+1}+\epsilon d^{\delta+1+\omega_0}).\notag
\end{align}
Here $\partial_x=-(x_*/L)\partial_d$ and $\epsilon^2 d^{2\delta}\leqslant
\epsilon d^{\delta+\omega_0}$ for $d\leqslant1$.
Set $d=\lambda z$ with $\lambda\sim\epsilon^{1/(n-\delta)}$ in \eqref{eq:forced-tip} (for $i=0$) and in its integral (for $i=1$), and divide by $\epsilon\lambda^{\delta+i}$. Thanks to $\inf|c_{x_*}|>0$, for $p\in\{2,\infty\}$ we get
\begin{align*}
 &\frac{\lVert (\partial_{d}^{1 - i}(\eta_0-\eta^{(0)}(0)))|_{d=\lambda z} \rVert_{L^p(1/2,1)}}
 {\epsilon \lambda^{\delta + i}}\\
 &\quad \geqslant \frac{\lvert c_{x_*} \rvert}{1 + \delta}
 \inf_{\deg P < n + i} \lVert z^{\delta + i} - P(z) \rVert_{L^{p}(1/2, 1)}
  - C \frac{\lambda^{n + i} + \epsilon \lambda^{\delta + i + \omega_0}}
 {\epsilon \lambda^{\delta + i}}\\
 &\quad \geqslant c - C(\lambda^{n-\delta}/\epsilon + \lambda^{\omega_0}) \geqslant \frac{c}{2},
\end{align*}
once we fix $\lambda^{n-\delta}/\epsilon$ sufficiently small and then take $\epsilon$ small. Note that the above infimum is strictly positive, because $\delta\notin\mathbb N$ and the space of polynomials of degree $<n+i$ is closed under both $L^2$ and $L^\infty$ norms. As $\sigma^{\theta+1-i}\dd d
\sim\lambda^{\theta+2-i}\dd z$ on this interval, the weighted $L^2$
bound is $c\epsilon\lambda^{\delta+i+(\theta+2-i)/2}$ and thus proving \eqref{eq:collar-lower}.
If the positions agree for $d\geqslant\ell$, they cannot agree on
this whole interval, so $\ell\geqslant\lambda/2$.
If the velocities also agree for $d\geqslant\ell$, compare their
derivatives at $2\ell$ and use the vanishing pressure difference
at $d=\ell z$ ($1\leqslant z\leqslant2$) to get
\begin{align*}
 \lvert v_{0}'(x_*) - (\partial_t\partial_x\eta^{(0)})(0,x_*) \rvert&\leqslant C(\ell + \epsilon \ell^{\delta}) = o(1),\\
 c \epsilon \ell^{\delta}
 &\leqslant \epsilon \ell^{\delta} \lvert \sigma'(x_*) \rvert^{\delta}
 \eta_{0}'(x_*)^{-\alpha - 1} \lvert v_{0}'(x_*) \rvert
 \inf_{\deg P < n} \lVert z^{\delta} - P \rVert_{L^{\infty}(1, 2)}\\
 &\leqslant CE \ell^{n} + C \epsilon \ell^{\delta}(\ell^{n - \delta} + \ell^{\omega_0})
  \leqslant CE \ell^{n} + \tfrac{c}{2} \epsilon \ell^{\delta},\\
 E&\geqslant (c/2C) \epsilon \ell^{\delta - n},
\end{align*}
which is exactly \eqref{eq:collar-graph-lower}. Here $\eta_{0}' = (\partial_x\eta^{(0)})(0)$ for
$d \geqslant \ell$ in this collar with $\delta \notin \mathbb{N}$, $n > \delta$ and $\omega_0 > 0$.
\end{proof}

\subsection{Rates of convergence in the mechanical energy norm}
\label{sec:linear-comparison}\label{sec:pair}
We next estimate the difference of the solutions in terms of
the difference of the initial data and of the viscosities. We
first take one of the solutions to be the Euler reference and
then allow both solutions to vary. In the estimates of
Section~\ref{sec:tail} we take $c=1$, so $z_j=P_j(y_0/(1+t))$ by \eqref{eq:first-three}.
\begin{proposition}\label{prop:linear-comparison}
For the solution and its Euler reference use the same lower limit $B$
in $\Psi_\gamma$. Put
\begin{equation}\label{eq:low-graph-size}
 \mathcal I_M=\epsilon+\sum_{j=0}^M\|y_j(0)\|_{C_\sigma^2},\qquad
 E = \begin{cases}
 \mathcal I_{2M + 1}&\text{in Theorem~\ref{thm:all}},\\
 d_{\rm in}^{\omega_{M + 2}}&\text{in Corollary~\ref{cor:bounded}},\\
 \min (d_{\rm in}^{\omega_{M}}, \mathcal I_{M})&\text{in Theorem~\ref{thm:two-x}}.
 \end{cases}
\end{equation}
Take $\tau$ as in \eqref{eq:sharp-rate}
for $\gamma\leqslant2$ and as in the proof of Proposition~\ref{prop:tail-displacement} otherwise.
Then the following estimates hold uniformly in the respective families,
\begin{align}
 &\lVert v_{\infty}' - (v_{\infty}^{(0)})' \rVert_{C_{\sigma}^{1}} + \sum_{1 \leqslant j < \theta} \lVert B_{j}' - (B_{j}^{(0)})' \rVert_{C_{\sigma}^{1}} \notag\\
 &\quad + \lVert B_{\log}' - (B_{\log}^{(0)})' \rVert_{C_{\sigma}^{1}} + \lVert w_{\infty}' - (w_{\infty}^{(0)})' \rVert_{C_{\sigma}^{1}}
  + \lVert (Z_{\infty} - Z_{\infty}^{(0)})'\rVert_{C_{\sigma}^{1}} \leqslant CE,\label{eq:linear-particles}\\
 &\sum_{i = 0}^{2} t^{i} \lVert \partial_{t}^{i} \partial_{x} (\eta - \eta^{(0)} - \eta_{\rm app} + \eta_{\rm app}^{(0)}) \rVert_{C_{\sigma}^{1}}
  \leqslant CEt^{-\tau} \qquad (t \geqslant 1).\label{eq:linear-position}
\end{align}
By centering the corresponding estimates hold for the maps in $C^{1}$.
In \eqref{eq:pos-all} and, when applicable, \eqref{eq:explicit-viscous} the coefficients differ by
$O(E)$ in $C^{0}$ and the respective remainder estimates through two time derivatives hold for the differences with an extra factor $E$.
Including the moment in $L_{b}$, we have for large $t$,
\begin{align}
 \lvert c_{\infty} - c_{\infty}^{(0)} \rvert + \sum_{0 \leqslant j < \theta} \lvert \nu_{j} - \nu_{j}^{(0)} \rvert + \lvert \vartheta_{\gamma} - \vartheta_{\gamma}^{(0)} \rvert
 &\leqslant CE,\label{eq:linear-phase}\\
 \sum_{i = 0}^{2} t^{i} \lvert \partial_{t}^{i} (b - b^{(0)} - a_{\gamma} + a_{\gamma}^{(0)} - L_{b} + L_{b}^{(0)}) \rvert
 &\leqslant CEt^{1-\gamma}(1 + \log t).\label{eq:linear-phase-remainder}
\end{align}
Put
\[
 \omega_v=\begin{cases}
  1&\text{if }\theta\geqslant1,\\
  \theta/(1-\theta\tau)&\text{if }\theta<1,
 \end{cases}
 \qquad \omega_\infty=\min(\delta,\omega_v).
\]
Here $\theta<\omega_v<1$ for $\theta<1$ since $0<\tau<1/\theta-1$. Then
\begin{equation}\label{eq:linear-holder}
 \sup_{t \geqslant 0} \left(
 (1+t)^{-1} \lVert \eta(t) - \eta^{(0)}(t) \rVert_{C^{1, \omega_\infty}}
       + \lVert (\partial_{t} \eta)(t) - (\partial_{t} \eta^{(0)})(t) \rVert_{C^{1, \omega_\infty}} \right) \leqslant C E.
\end{equation}
On finite intervals $\omega_\infty$ may be replaced by $\omega_0$ with a constant depending on the interval.
Moreover $\lVert v_{\infty}' - (v_{\infty}^{(0)})' \rVert_{C^{0, \omega_v}} \leqslant CE$ and, if $\theta \geqslant 1$,
\begin{equation*}
 \lVert v_{\infty} - v_{\infty}^{(0)} \rVert_{C^{2}} + \sum_{1 \leqslant j < N_\theta} \lVert B_{j} - B_{j}^{(0)} \rVert_{C^{2}} \leqslant CE.
\end{equation*}
\end{proposition}

\begin{proof}
\underline{\textbf{Step 1.}} When $E=0$ the assertion follows from uniqueness. For $E>0$ we take
the approximation error in Proposition~\ref{prop:graph} smaller than $\min(E,\mathcal I_M)$.
By centering and \eqref{eq:jets-powers},
\begin{gather*}
 \max_{j \leqslant M} \lVert (\partial_t^j(\eta-\eta^{(0)}))(0) \rVert_{C^{1}}
  + \lVert (\partial_t^{M-1}(\mathcal F-\mathcal F^{(0)}))(0) \rVert_{C_{\sigma}^{1}} \leqslant C \mathcal I_{M},\\
 \lVert (\partial_t^{M+1}(\eta-\eta^{(0)}))(0) \rVert_{L^{2}(\sigma^{\theta} \dd x)} = \lVert (\sigma\partial_x-\bar Bx) ((\partial_t^{M-1}(\mathcal F-\mathcal F^{(0)}))(0)) \rVert_{L^{2}(\sigma^{\theta} \dd x)} \leqslant C \mathcal I_{M}.
\end{gather*}
For small $\mathcal I_{M}$ we can therefore apply Lemma~\ref{lem:finite} with $k = 2$, while for larger
$\mathcal I_{M}$ we have $d_{\rm in}^{\omega_{M}} \leqslant C\mathcal I_{M}$. It follows in either case from \eqref{eq:transfer-size} and \eqref{eq:tail-low} that
$D(S) + \max_{j \leqslant M/2} \sup_{r} \lvert z_{j} \rvert_{r} \leqslant CE$,
even after a fixed translation in time.

For $\theta < 1$ we use \eqref{eq:displacement-final} and descent to estimate $y_{2}$ and integrate twice from infinity, giving
\begin{align*}
 & \lvert z_{2} \rvert_{r} + \lvert z_{3} \rvert_{r} \leqslant CE e^{-2\theta(1+\tau)s}, \quad \partial_{s} y_{1} = z_{2}/(2 \theta), \quad
 \lVert y_{2} \rVert_{C_{\sigma}^{1}} \leqslant CE(1+t)^{-2-\tau},\\
 & \lVert y_{0} - t(v_{\infty} - v_{\infty}^{(0)})' - (w_{\infty} - w_{\infty}^{(0)})'\rVert_{C_{\sigma}^{1}}
  + t \lVert y_{1} - (v_{\infty} - v_{\infty}^{(0)})'\rVert_{C_{\sigma}^{1}}
 \\ &\qquad \leqslant \int_{t}^{\infty} s\,\lVert y_{2}(s) \rVert_{C_{\sigma}^{1}} \dd s
  \leqslant C E t^{-\tau}.
\end{align*}
Taking $t = 1$ shows that $v_{\infty}' - (v_{\infty}^{(0)})'$ and $w_{\infty}' - (w_{\infty}^{(0)})'$ are bounded by $CE$.
For $\theta \geqslant 1$ take the parameters of Corollaries~\ref{cor:sharper-position}
and~\ref{cor:viscous-displacement} in Proposition~\ref{prop:all-displacement}.
By the estimates following \eqref{eq:corrector-coeff}, \eqref{eq:corrector-induction} and $D(S)+\epsilon\leqslant CE$,
\begin{align*}
 |z_{M/2}|_r
 &\leqslant C D(S)e^{-d_f s}+C\epsilon e^{-2(\theta+\delta+\min(1,\delta))s}\leqslant CE e^{-d_f s},\\
 E e^{-\lambda s}\int_s^\infty e^{-(d_f-\lambda)y}\dd y
 &=\frac{Ee^{-d_f s}}{d_f-\lambda}\qquad(\lambda<d_f).
\end{align*}
In the integration leading to \eqref{eq:corrector-even}, the initial terms are of order $O(E)$, and at a double root the second integration adds $s e^{-\lambda s}$ multiplied by the first limiting coefficient while keeping the same tail bound; it therefore follows that in \eqref{eq:last-mode} the differences between the coefficients are $O(E)$ and the remainder is $O(E e^{-d_{f}s})$. Since $\partial_{t} = \partial_{s}/[2\theta(1+t)]$, this yields \eqref{eq:linear-position}. Using the convergence of the coefficients together with the $C_{\sigma}^{1}$ convergence of $\partial_{x} \eta$, $\partial_{t} \partial_{x} \eta$, and $\partial_{t}^{2} \partial_{x} \eta$ on finite intervals, we also obtain \eqref{eq:linear-particles} from the identities
\begin{equation*}
 c_{\infty} - c_{\infty}^{(0)} = ((v_{\infty}' - (v_{\infty}^{(0)})'), 1)_{\sigma^{\theta + 1}}/(\bar{B} (x, x)_{\sigma^{\theta}}), \qquad
 (Z_{\infty} - Z_{\infty}^{(0)})' = v_{\infty}'/c_{\infty} - (v_{\infty}^{(0)})'/c_{\infty}^{(0)}.
\end{equation*}

\underline{\textbf{Step 2.}} To handle pairs of functions in \eqref{eq:pos-all} and \eqref{eq:explicit-viscous}, we work with the norm $\lVert u^{(0)} \rVert + E^{-1} \lVert u - u^{(0)} \rVert$ for $0 < E \leqslant 1$, where $\lVert \cdot \rVert$ denotes either $\lVert \cdot \rVert_{C_{\sigma}^{1}}$ or $\lVert \cdot \rVert_{C^{0}}$. By taking differences one factor at a time and applying the mean value theorem to the derivatives of $y\mapsto y^{-\gamma}$, we get bounds independent of $E$ for products and compositions on bounded sets bounded away from zero. Setting $z=t^{1-\gamma}$ and combining \eqref{eq:linear-particles}--\eqref{eq:linear-position} with the two integral remainders from the proof of \eqref{eq:pos-all}, we obtain under this norm
\begin{align*}
 &V-v_\infty'=O(t^{1-\gamma}),\qquad
 \partial_x\eta/t-V=t^{-1}(w_\infty'+B_{\log}'\log t)+O(t^{-1-\tau}),\\
 &(\partial_x\eta/t)^{-\gamma}-V^{-\gamma}
   +\gamma(v_\infty')^{-\gamma-1}(\partial_x\eta/t-V)\\
 &\quad=O\big(t^{-1}(1+\log t)(t^{1-\gamma}+t^{-1}(1+\log t))\big),\\
 &V(z)^{-\gamma}-\sum_{j=0}^{N_\theta}z^j[z^j]V(z)^{-\gamma}
    =O(z^{N_\theta+1}).
\end{align*}
We now use the last integral in Step~1.
In \eqref{eq:explicit-viscous}, when $(N_\theta+1)/\theta-1\leqslant\alpha-\gamma$,
it follows from Corollary~\ref{cor:viscous-displacement} that, by choosing $\lambda=2(N_\theta+1)$,
we have $P_{M/2}(-\lambda)=0$ and $\lambda<d_f$; thus, this $\lambda$ can also be used in the above integral,
implying that $B_{N_\theta+1}'$ is bounded under the same norm. Replacing $V$ with
$V+z^{N_\theta+1}B_{N_\theta+1}'$ and expanding up to the $(N_\theta+1)$-th order, we get the resulting remainder term is of order $z^{N_\theta+2}$. Each viscous term has a factor
$\epsilon\leqslant CE$. Applying $(\sigma\partial_x-\bar Bx):C_\sigma^1\to C^0$ and integrating
from infinity, we get the assertions for the particle positions.
Since $\overline V(0)=c_\infty\geqslant 1/C$ and
$b^{-j/\theta}=z^j(b/t)^{-j/\theta}$, applying the formula for $\nu_j$ in Step~4
of the proof of Theorem~\ref{thm:two-x} to both flows and subtracting, we obtain
\begin{align*}
 &|\nu_j-\nu_j^{(0)}|
 \leqslant C\Big(E+\sum_{0\leqslant i<j}|\nu_i-\nu_i^{(0)}|\Big)
 \leqslant CE\qquad(0\leqslant j<\theta),\\
 &\bigg|\nu(b)-\nu^{(0)}(b^{(0)})-
 \sum_{0\leqslant j<\theta}\big(\nu_j b^{-j/\theta}-\nu_j^{(0)}(b^{(0)})^{-j/\theta}\big)\bigg|\\
 &\quad\leqslant CE\big(z^{\lceil\theta\rceil}+t^{-1}(1+\log t)\big)
 \leqslant C'Et^{-1}(1+\log t).
\end{align*}
If $\theta > 1$ is nonintegral, $\lvert (b - b^{(0)})/t - (c_{\infty} - c_{\infty}^{(0)}) \rvert \leqslant CEt^{1-\gamma}$ implies
$\lvert \nu_{N_\theta} b^{-\gamma - N_\theta/\theta} - \nu_{N_\theta}^{(0)}(b^{(0)})^{-\gamma - N_\theta/\theta} - \ddot{L}_{b} + \ddot{L}_{b}^{(0)} \rvert \leqslant CEt^{-\gamma - (N_\theta + 1)/\theta} \leqslant CEt^{-1 - \gamma}$.
Substitution in \eqref{eq:weak-phase-moment} therefore gives in all cases
\begin{equation*}
 \lvert \ddot{b} - \ddot{b}^{(0)} - P_{\gamma}(b) + P_{\gamma}^{(0)}(b^{(0)}) - \ddot{L}_{b} + \ddot{L}_{b}^{(0)} \rvert
  \leqslant CEt^{-1 - \gamma}(1 + \log t) + C \epsilon t^{-1 - \alpha}.
\end{equation*}
Now we introduce the difference $u = b - a_{\gamma} - L_{b}$; because $a_{\gamma} \sim b \sim t$ and $\lvert u \rvert + \lvert L_{b} \rvert \leqslant C$ hold by \eqref{eq:two-x-phase}, we can write
\begin{align*}
 \ddot u&=\ddot b-P_\gamma(b)-\ddot L_b+
          (u+L_b)\int_0^1P_\gamma'(b-v(u+L_b))\dd v,\\
 t^{-1}|b-b^{(0)}|+|L_b-L_b^{(0)}|&\leqslant CE,\qquad
 |P_\gamma'(y)|+t|P_\gamma''(y)|\leqslant Ct^{-1-\gamma}\quad(y\sim t).
\end{align*}
Notice that the arguments of $P_\gamma'$ in this integral and in the corresponding one for the reference flow differ by at most $CEt+|u-u^{(0)}|$, while at the same $y\sim t$ the bounds on
$\nu_j-\nu_j^{(0)}$ give $|P_\gamma'(y)-(P_\gamma^{(0)})'(y)|\leqslant
CEt^{-1-\gamma}$. Hence
\[
 |\ddot u-\ddot u^{(0)}|
 \leqslant Ct^{-1-\gamma}\big(E(1+\log t)+|u-u^{(0)}|\big).
\]
Since $u, \dot{u} \to 0$, integrating twice from infinity and taking $t$ so large that $C \int_{t}^{\infty} s^{-\gamma} \dd s = C\theta t^{1-\gamma} \leqslant 1/2$, we obtain
\begin{align*}
 \sup_{s \geqslant t}(\lvert u(s) - u^{(0)}(s) \rvert + s \lvert \dot{u}(s) - \dot{u}^{(0)}(s) \rvert)
 &\leqslant \int_{t}^{\infty} s \lvert \ddot{u}(s) - \ddot{u}^{(0)}(s) \rvert \dd s\\
 &\leqslant CE t^{1-\gamma}(1 + \log t)
       + \tfrac{1}{2} \sup_{s \geqslant t} \lvert u(s) - u^{(0)}(s) \rvert.
\end{align*}
Absorbing the last term and substituting back in the estimate for $\ddot{u} - \ddot{u}^{(0)}$ proves
\eqref{eq:linear-phase-remainder}. It then follows at any fixed such $t$ from
$\vartheta_{\gamma} = \Psi_{\gamma}(a_{\gamma}(t)) - c_{\infty} t$ and $V_{\gamma} \geqslant 1/C$ that
\begin{equation*}
 \lvert \vartheta_{\gamma} - \vartheta_{\gamma}^{(0)} \rvert \leqslant C \Big(\lvert a_{\gamma}(t) - a_{\gamma}^{(0)}(t) \rvert + \lvert c_{\infty} - c_{\infty}^{(0)} \rvert
  + \sum_{j < m_{*}} \lvert \nu_{j} - \nu_{j}^{(0)} \rvert \Big) \leqslant C E.
\end{equation*}

When the reference flow is affine, both $\partial_x\eta/b$ and $V/\overline V$
equal $1$ on the reference and have $\sigma^{\theta+1}$-weighted mean $1$.
Thanks to \eqref{eq:linear-particles}--\eqref{eq:linear-position}, we have
\begin{align*}
 \|\partial_x\eta/b-V/\overline V\|_\infty&\leqslant CEt^{-1}(1+\log t),\\
 \|\partial_x\eta/b-1\|_\infty+\|\partial_z^i(V/\overline V-1)\|_\infty
       &\leqslant C_i E,\qquad i\geqslant0.
\end{align*}
Note that $y^{-\gamma}-1+\gamma(y-1)=\gamma(\gamma+1)(y-1)^2\int_0^1(1-s)(1+s(y-1))^{-\gamma-2}\dd s$, from which we get
\begin{align*}
 \|(\partial_x\eta/b)^{-\gamma}-(V/\overline V)^{-\gamma}
              +\gamma(\partial_x\eta/b-V/\overline V)\|_\infty
 &\leqslant CE\|\partial_x\eta/b-V/\overline V\|_\infty
        \leqslant C'E^2t^{-1}(1+\log t),\\
 \|\partial_z^i\big((V/\overline V)^{-\gamma}-1
       +\gamma(V/\overline V-1)\big)\|_\infty&\leqslant C_iE^2 ,
\end{align*}
where both factors $V/\overline V-1$ are $O(E)$ up to order $i$.
Since the linear terms have zero weighted mean, we obtain
$|\nu_j-\nu_j^{(0)}|\leqslant CE^2$ ($j<\theta$) with remainder
$O(E^2z^{\lceil\theta\rceil})$ by Taylor expansion; as $L_b^{(0)}=u^{(0)}=0$,
it's clear that the same absorption yields \eqref{eq:linear-phase-remainder} with $E^2+\epsilon$ replacing $E$.

\underline{\textbf{Step 3.}} For \eqref{eq:linear-holder} we integrate $4\theta^2e^{-2s} \mathcal K P_jF = z_{j + 2}$ from the nearer end to distance $d$.
Since $\lVert P_jF \rVert_{\infty} \leqslant CE$ for $j = 0, 1$, it follows from \eqref{eq:leading-z3}, \eqref{eq:displacement-final} and descent that
\begin{equation*}
 \lvert \partial_{d} P_jF \rvert \leqslant Cd^{-\theta - 2} \int_{0}^{d} y^{\theta + 1}
 (\bar{B} \lVert P_jF \rVert_{\infty} + e^{2s}/(4\theta^2)\, \lVert z_{j + 2} \rVert_{\infty}) \dd y
  \leqslant CE \begin{cases} 1, &\theta \geqslant 1,\\e^{2(1-\theta-\theta\tau)s}, &\theta < 1.\end{cases}
\end{equation*}
When $\theta < 1$ we have also, by the formula for $\partial_s F$ following \eqref{eq:visc-tail}, $\lVert \partial_s F \rVert_{\infty} \leqslant
C(\lVert \partial_s(f-g) \rVert_{\infty} + \lVert f-g \rVert_{\infty} \lVert \partial_{s} g \rVert_{\infty} + \epsilon e^{-2(\theta+\delta)s}) \leqslant CE e^{-2\theta s}$.
For $0<|x-y|\leqslant1$, splitting at $e^{-s}=|x-y|^{\omega_v/(2\theta)}$, we get
\begin{align*}
 \lvert \partial_s F(s, x) - \partial_s F(s, y) \rvert &\leqslant CE \min (e^{-2\theta s}, |x-y| e^{2(1-\theta-\theta\tau)s})
  \leqslant CE |x-y|^{\omega_v},\\
 \int_{0}^{\infty} \min (e^{-2\theta s}, |x-y| e^{2(1-\theta-\theta\tau)s}) \dd s
 &= \frac{|x-y|^{\omega_v}}{2 \theta}
        + \frac{|x-y|^{\omega_v} - |x-y|}{2(1-\theta-\theta\tau)} \leqslant C |x-y|^{\omega_v}.
\end{align*}
This and $F(s)=F(0)+\int_0^s(\partial_s F)(v)\dd v$ imply
$\lVert F \rVert_{C^{0, \omega_v}} + \lVert \partial_s F \rVert_{C^{0, \omega_v}} \leqslant CE$.
For the viscous term we use $\lvert \sigma \chi_{\kappa}' \rvert \leqslant C \sigma^{\delta}$ and the
$C_{\sigma}^{1}$ estimates for $f, \partial_{s} f, \partial_{s}^{2} f$ to get, for $j = 0, 1$,
\begin{align*}
 \lvert \partial_{x} \partial_{s}^{j}(\tfrac{\epsilon}{2\theta} e^{-2(\theta+\delta)s} \chi_{\kappa} f^{-\alpha - 1}(\partial_{s} f + 2 \theta f)) \rvert
 &\leqslant CE e^{-2(\theta+\delta)s} \sigma^{\delta - 1}, \quad
 \int_{x}^{y} \sigma^{\delta - 1} \dd z \leqslant C \lvert x - y \rvert^{\omega_0} \quad (x < y),\\
 \sum_{j = 0}^{1} \lVert \partial_{s}^{j}(f - g) \rVert_{C^{0, \omega_\infty}}
 &\leqslant C \sum_{j = 0}^{1} \lVert \partial_{s}^{j}(f^{-\gamma} - g^{-\gamma}) \rVert_{C^{0, \omega_\infty}}
  \leqslant CE.
\end{align*}
By \eqref{eq:first-three}, centering and passing to the limit for each pair of labels we conclude \eqref{eq:linear-holder},
with $\omega_v,\omega_\infty$ replaced by $1,\omega_0$, respectively, on bounded intervals. Since the viscous term vanishes as $t \to \infty$ and $f \to v_{\infty}'$,
the estimate for $F$ gives $\lVert v_{\infty}' - (v_{\infty}^{(0)})' \rVert_{C^{0, \omega_v}} \leqslant CE$.

\underline{\textbf{Step 4.}} For $\theta \geqslant 1$, $0 \leqslant j < N_\theta$, subtracting \eqref{eq:corrector-elliptic} gives
\begin{align*}
 4\theta^2 \lVert \mathcal K(G_{j} - G_{j}^{(0)}) \rVert_{\infty}
 &\leqslant C \begin{cases}
 \lVert f_{\log} - f_{\log}^{(0)} \rVert_{\infty}, &j + 1 = \theta,\\
 \lVert f_{2j + 2} - f_{2j + 2}^{(0)} \rVert_{\infty}, &j + 1 < \theta
 \end{cases}
  \leqslant CE,\\
 \lVert G_{j} - G_{j}^{(0)} \rVert_{C^{1}}
 &\leqslant C(\lVert G_{j} - G_{j}^{(0)} \rVert_{\infty} + \lVert \mathcal K(G_{j} - G_{j}^{(0)}) \rVert_{\infty})
  \leqslant C'E,\\
 \lVert f_{2j} - f_{2j}^{(0)} \rVert_{C^{1}}&\leqslant C \sum_{i = 0}^{j} \lVert G_{i} - G_{i}^{(0)} \rVert_{C^{1}}
  \leqslant C'E .
\end{align*}
Here we used \eqref{eq:graph-kernel} and the inverse series after
\eqref{eq:corrector-elliptic}. Boundedness of $G_j-G_j^{(0)}$ excludes
the term in $d^{-\theta-1}$. Substitution after \eqref{eq:last-mode}
gives the $C^2$ bounds.
\end{proof}

\begin{theorem}\label{thm:pair}
Let $\eta^{(1)},\eta^{(2)}$ be two solutions of Theorem~\ref{thm:two-x}
with the same reference flow, data bound and phase normalization.
Suppose $\epsilon_1\geqslant\epsilon_2$ and put $w=\eta^{(1)}-\eta^{(2)}$.
To measure the difference of the two sets of data and viscosities, put
\[
 d_{1,2}=|\epsilon_1-\epsilon_2|
  +\|(\partial_x w)(0)\|_{L^2(\sigma^{\theta+1}\dd x)}
  +\|(\partial_t w)(0)\|_{L^2(\sigma^\theta\dd x)} .
\]
Then, uniformly in the above family,
\begin{align}
 \sup_{t \geqslant 0} \left(\frac{\lVert w \rVert_{L^{2}(\sigma^{\theta} \dd x)}}{1 + t} + \lVert \partial_{t} w \rVert_{L^{2}(\sigma^{\theta} \dd x)} +
 (1 + t)^{-(\gamma + 1)/2} \lVert \partial_{x} w \rVert_{L^{2}(\sigma^{\theta + 1} \dd x)} \right) + \lVert v_{\infty}^{(1)} - v_{\infty}^{(2)} \rVert_{L^{2}(\sigma^{\theta} \dd x)}
 &\leqslant Cd_{1,2},\label{eq:pair-energy}\\
 \int_{0}^{\infty} \big((1 + t)^{-\gamma - 2} \lVert \partial_{x} w \rVert_{L^{2}(\sigma^{\theta + 1} \dd x)}^{2} +
 \epsilon_{1}(1 + t)^{-\alpha - 1} \lVert \partial_{t} \partial_{x} w \rVert_{L^{2}(\sigma^{\theta + 1 + \delta} \dd x)}^{2} \big) \dd t
 &\leqslant Cd_{1,2}^{2}.\label{eq:pair-diss}
\end{align}
Thus $\sup_{t \geqslant 0}((1 + t)^{-1} \lvert b^{(1)} - b^{(2)} \rvert + \lvert \dot{b}^{(1)} - \dot{b}^{(2)} \rvert) + \lvert c_{\infty}^{(1)} - c_{\infty}^{(2)} \rvert
  \leqslant Cd_{1,2}$. With $\omega_\infty$ from \eqref{eq:linear-holder} and
$\omega_{1,2} = 2 \omega_\infty/(2 \omega_\infty + \theta + 3)$,
\begin{equation}\label{eq:pair-strong}
 \sup_{t \geqslant 0} \left(
 \frac{\lVert w \rVert_{C^{1}}}{1 + t} + \lVert \partial_{t} w \rVert_{C^{1}} \right)
        + \lVert v_{\infty}^{(1)} - v_{\infty}^{(2)} \rVert_{C^{1}} \leqslant C d_{1,2}^{\omega_{1,2}}.
\end{equation}
Moreover, \eqref{eq:pair-strong} holds with $C^{1}$ and $\omega_{1,2}$ replaced by
$C^{1, \xi}$ and $\omega_{1,2}(1 - \xi/\omega_\infty)$, respectively, for $0 < \xi < \omega_\infty$.
For the flow on each bounded time interval we may replace $\omega_\infty$ by $\omega_0$.
For $\tau$ in \eqref{eq:linear-position}, $0 < d_{1,2} \leqslant 1/2$,
\begin{align}
 \sum_{1 \leqslant j < \theta} \lVert B_{j}^{(1)} - B_{j}^{(2)} \rVert_{C^{1}}
  + \lVert B_{\log}^{(1)} - B_{\log}^{(2)} \rVert_{C^{1}} + \sum_{0 \leqslant j < \theta} \lvert \nu_{j}^{(1)} - \nu_{j}^{(2)} \rvert
 &\leqslant Cd_{1,2}^{\omega_{1,2} \tau/(1 + \tau)},\label{eq:pair-growth}\\
 \lVert w_{\infty}^{(1)} - w_{\infty}^{(2)} \rVert_{C^{1}} + \lvert \vartheta_{\gamma}^{(1)} - \vartheta_{\gamma}^{(2)} \rvert
  + \sup_{t \geqslant 1} \sum_{i = 0}^{1} t^{i} \lVert \partial_{t}^{i} (w - \eta_{\rm app}^{(1)} + \eta_{\rm app}^{(2)}) \rVert_{C^{1}}
 &\leqslant Cd_{1,2}^{\omega_{1,2} \tau/(1 + \tau)}
 (1 + \mathbf{1}_{\{\theta \in \mathbb{N}\}} \lvert \log d_{1,2} \rvert).
 \label{eq:pair-phase}
\end{align}
One may replace $\lVert (\partial_{x} w)(0) \rVert_{L^{2}(\sigma^{\theta + 1} \dd x)}$ by $\lVert w(0) \rVert_{L^{2}(\sigma^{\theta} \dd x)}^{1/2}$
in $d_{1,2}$ throughout, changing constants.
\end{theorem}
\begin{proof}
\underline{\textbf{Step 1.}} By the fundamental theorem of calculus,
\begin{align*}
 (\partial_x\eta^{(1)})^{-\gamma}-(\partial_x\eta^{(2)})^{-\gamma}
 &=-a_0\partial_x w,\\
 a_0&=\gamma\int_0^1(\partial_x\eta^{(2)}+s\partial_x w)^{-\gamma-1}\dd s .
\end{align*}
Since $\partial_x\eta^{(i)}\sim 1+t$ for $t\geqslant0$ and
$\partial_t\partial_x\eta^{(i)}\geqslant c>0$ for $t\geqslant T$, $i=1,2$,
we have
$a_{0} \sim (1+t)^{-\gamma - 1}$ and, by \eqref{eq:finite-sup} and \eqref{eq:tail-low},
\begin{align*}
 &\partial_{t} a_{0} = -\gamma(\gamma + 1) \int_{0}^{1}
 \frac{\partial_{t} \partial_{x} \eta^{(2)} + s \partial_{t} \partial_{x} w}{(\partial_{x} \eta^{(2)} + s \partial_{x} w)^{\gamma + 2}} \dd s
  \\
 &\quad\leqslant (1+t)^{-\gamma - 2}(C \mathbf{1}_{\{t < T\}} - c \mathbf{1}_{\{t \geqslant T\}}),\\
 &\lVert (\sigma\partial_x-\bar Bx)(\sigma^{\delta} (\partial_{x} \eta)^{-\alpha - 1} \partial_{t} \partial_{x} \eta) \rVert_{\infty}\\
 &\quad\leqslant C(1+t)^{-\alpha - 1}(1 + (1+t)^{-1} \lVert \sigma \partial_{x}^{2} \eta \rVert_{\infty} + \lVert \sigma \partial_{t} \partial_{x}^{2} \eta \rVert_{\infty})
  \leqslant C(1+t)^{-\alpha - 1}.
\end{align*}
Subtracting the equations for $\eta^{(1)}$ and $\eta^{(2)}$ gives
\begin{align*}
 \partial_{t}^{2} w
 &= (\sigma\partial_x-\bar Bx) \big(a_{0} \partial_{x} w + \epsilon_{1} \sigma^\delta(\partial_{x} \eta^{(1)})^{-\alpha - 1} \partial_{t} \partial_{x} w\\
 &\qquad + \epsilon_{1} \sigma^\delta
 ((\partial_{x} \eta^{(1)})^{-\alpha - 1} - (\partial_{x} \eta^{(2)})^{-\alpha - 1}) \partial_{t} \partial_{x} \eta^{(2)} \big)\\
 &\quad + (\epsilon_{1} - \epsilon_{2})(\sigma\partial_x-\bar Bx) \big(\sigma^\delta(\partial_{x} \eta^{(2)})^{-\alpha - 1}
 \partial_{t} \partial_{x} \eta^{(2)} \big).
\end{align*}
Set
\[
 2\mathcal E[w]=\|\partial_t w\|_{L^2(\sigma^\theta\dd x)}^2
                +(a_0\partial_x w,\partial_x w)_{\sigma^{\theta+1}} .
\]
Multiplying the equation for $w$ by $\sigma^\theta\partial_t w$ and
integrating the first divergence by parts over $I$, we get, since $\sigma^{\theta+1}|_{\partial I}=0$,
\begin{align*}
 \frac{d}{dt} \mathcal{E}[w]&+
 \epsilon_{1} \lVert \sigma^{\delta/2}(\partial_{x} \eta^{(1)})^{-(\alpha + 1)/2} \partial_{t} \partial_{x} w \rVert_{L^{2}(\sigma^{\theta + 1} \dd x)}^{2}\\
 &= \tfrac{1}{2}((\partial_{t} a_{0}) \partial_{x} w, \partial_{x} w)_{\sigma^{\theta + 1}}\\
 &\quad - \epsilon_{1} \big(\sigma^\delta
 ((\partial_{x} \eta^{(1)})^{-\alpha - 1} - (\partial_{x} \eta^{(2)})^{-\alpha - 1})
 \partial_{t} \partial_{x} \eta^{(2)}, \partial_{t} \partial_{x} w \big)_{\sigma^{\theta + 1}}\\
 &\quad + (\epsilon_{1} - \epsilon_{2})
 \big((\sigma\partial_x-\bar Bx)(\sigma^\delta(\partial_{x} \eta^{(2)})^{-\alpha - 1} \partial_{t} \partial_{x} \eta^{(2)}),
 \partial_t w\big)_{\sigma^\theta}.
\end{align*}
For the second term on the right, by the mean value formula and Cauchy's
inequality,
\begin{align*}
 &\lvert (\partial_{x} \eta^{(1)})^{-\alpha - 1} - (\partial_{x} \eta^{(2)})^{-\alpha - 1} \rvert\\
 &\quad = (\alpha + 1) \lvert \partial_{x} w \rvert\int_{0}^{1}
 (\partial_{x} \eta^{(2)} + s \partial_{x} w)^{-\alpha - 2} \dd s
  \leqslant C(1+t)^{-\alpha - 2} \lvert \partial_{x} w \rvert,\\
 &\epsilon_{1} \sigma^\delta \lvert ((\partial_{x} \eta^{(1)})^{-\alpha - 1}
  - (\partial_{x} \eta^{(2)})^{-\alpha - 1}) \partial_{t} \partial_{x} \eta^{(2)} \partial_{t} \partial_{x} w \rvert\\
 &\quad \leqslant C \epsilon_{1} \sigma^\delta (1+t)^{-\alpha - 2}
 \lvert \partial_{x} w \rvert\, \lvert \partial_{t} \partial_{x} w \rvert\\
 &\quad \leqslant \tfrac{\epsilon_{1}}{2} \sigma^\delta
 (\partial_{x} \eta^{(1)})^{-\alpha - 1} \lvert \partial_{t} \partial_{x} w \rvert^{2}
  + C \epsilon_{1} \sigma^\delta (1+t)^{-\alpha - 3} \lvert \partial_{x} w \rvert^{2},
\end{align*}
where $\partial_{x} \eta^{(i)} \sim 1+t$, $\lvert \partial_{t} \partial_{x} \eta^{(2)} \rvert \leqslant C$.
For the last term we have
\begin{align*}
 &\left\lvert \big((\sigma\partial_x-\bar Bx)(\sigma^{\delta}(\partial_{x} \eta^{(2)})^{-\alpha - 1}
 \partial_{t} \partial_{x} \eta^{(2)}), \partial_{t} w \big)_{\sigma^{\theta}} \right \rvert\\
 &\qquad \leqslant C(1+t)^{-\alpha - 1} \lVert \partial_{t} w \rVert_{L^{2}(\sigma^{\theta} \dd x)}
  \leqslant C(1+t)^{-\alpha - 1} \sqrt{\mathcal{E}[w]}
\end{align*}
by the divergence bound above. The same identities hold for a common
cutoff $\chi_\kappa$ in place of $\sigma^\delta$. Thus, after we absorb half of the viscous term,
we obtain
\begin{align*}
 \frac{d}{dt} \mathcal{E}[w]&+c \mathbf{1}_{\{t \geqslant T\}} (1+t)^{-\gamma - 2}
  \lVert \partial_{x} w \rVert_{L^{2}(\sigma^{\theta + 1} \dd x)}^{2}
       + c \epsilon_{1} (1+t)^{-\alpha - 1} \lVert \partial_{t} \partial_{x} w \rVert_{L^{2}(\sigma^{\theta + 1 + \delta} \dd x)}^{2}\\
 &\leqslant C \big(\mathbf{1}_{\{t < T\}} + \epsilon_{1} (1+t)^{\gamma-\alpha-2} \big)
      \mathcal{E}[w] + C \lvert \epsilon_{1} - \epsilon_{2} \rvert (1+t)^{-\alpha - 1} \sqrt{\mathcal{E}[w]}.
\end{align*}
\par\underline{\textbf{Step 2.}} If $d_{1,2}=0$, then $w=0$ by centering and uniqueness. Otherwise, dividing by $2 \sqrt{\mathcal{E}[w] + d_{1,2}^{2}}$ and integrating, we obtain
\begin{align*}
 &\sup_{t\geqslant0}\sqrt{\mathcal E[w](t)+d_{1,2}^2}\\
 &\quad\leqslant
 \exp \left(CT + C \epsilon_{1} \int_{0}^{\infty} (1+t)^{-2 - (\alpha - \gamma)} \dd t \right)
 \left(\sqrt{\mathcal{E}[w](0) + d_{1,2}^{2}}
  + C \lvert \epsilon_{1} - \epsilon_{2} \rvert\int_{0}^{\infty} (1+t)^{-\alpha - 1} \dd t \right)\\
 &\quad\leqslant C \big(\sqrt{\mathcal{E}[w](0)} + d_{1,2} + \lvert \epsilon_{1} - \epsilon_{2} \rvert/\alpha \big)
  \leqslant Cd_{1,2}.
\end{align*}
Here we used Gronwall's inequality and
$\int_{0}^{\infty} (1+t)^{-2 - (\alpha - \gamma)} \dd t = (1 + \alpha - \gamma)^{-1}$.
Substituting in the inequality before division gives
\eqref{eq:pair-diss}, since
$\int_{0}^{T} (1+t)^{-\gamma - 2} \lVert \partial_{x} w \rVert_{L^{2}(\sigma^{\theta + 1} \dd x)}^{2} \dd t
 \leqslant C_{T} d_{1,2}^{2}$.
Under $x\mapsto(x+L)/(2L)$, $\sigma^\theta\dd x/\mathcal M$ is the beta law with both
parameters $\theta + 1$. Thus by centering and \cite[Proposition~B.5]{bobkovledoux},
using $(L^2-x^2)/(2\theta+2) = \sigma/\bar{B}$, we have
\begin{equation*}
 \bar{B} \lVert w(0) \rVert_{L^{2}(\sigma^{\theta} \dd x)}^{2}
  \leqslant \lVert (\partial_{x} w)(0) \rVert_{L^{2}(\sigma^{\theta + 1} \dd x)}^{2}
  = -(w(0), (\sigma\partial_x-\bar Bx)(\partial_{x} w)(0))_{\sigma^{\theta}}
  \leqslant C \lVert w(0) \rVert_{L^{2}(\sigma^{\theta} \dd x)}.
\end{equation*}
The first inequality and integration of $\partial_{t} w$ give
$\lVert w(t) \rVert_{L^{2}(\sigma^{\theta} \dd x)} \leqslant C(1+t)d_{1,2}$. The last inequality
gives the alternative initial norm.
Pairing $w,\partial_t w$ with $x$ and passing to the limit in
$\partial_t w$ give the bounds for $b,\dot b,v_\infty,c_\infty$.

\underline{\textbf{Step 3.}} Let $u$ be either $w/(1+t)$ or $\partial_t w$. By centering, we may assume that $\|u'\|_\infty>0$, and we choose a subinterval $J\subset\overline I$ starting at a maximum point of $|u'|$ with length $|J|=c\|u'\|_\infty^{1/\omega_\infty}$. If we pick $c>0$ sufficiently small in \eqref{eq:linear-holder}, then by monotonicity of $u$ on $J$ we obtain
\[
 \inf_J|u'|\geqslant\|u'\|_\infty-C|J|^{\omega_\infty}
 \geqslant\tfrac12\|u'\|_\infty,\qquad
 \left|\left\{x\in J:|u(x)|<\tfrac1{16}|J|\|u'\|_\infty\right\}\right|
 \leqslant\tfrac14|J| .
\]
Note that $\sigma\geqslant c|J|$ holds everywhere on the middle half of $J$, so integrating on the part of
this half outside the above set gives
\begin{align*}
 Cd_{1,2}^2&\geqslant\|u\|_{L^2(\sigma^\theta\dd x)}^2
 \geqslant c\|u'\|_\infty^2|J|^{\theta+3}
 =c'\|u'\|_\infty^{2+(\theta+3)/\omega_\infty},\\
 \|u\|_{C^1}&\leqslant C\|u'\|_\infty\leqslant Cd_{1,2}^{\omega_{1,2}}.
\end{align*}
For $0<\xi<\omega_\infty$ use
$|u'(x)-u'(y)|\leqslant\min(2\|u'\|_\infty,C|x-y|^{\omega_\infty})
\leqslant C\|u'\|_\infty^{1-\xi/\omega_\infty}|x-y|^\xi$.

\underline{\textbf{Step 4.}} For $0 < d_{1,2} \leqslant 1/2$ choose $T_{1} = d_{1,2}^{-\omega_{1,2}/(1 + \tau)}$, so that $T_{1} d_{1,2}^{\omega_{1,2}} = T_{1}^{-\tau}$.
Putting $t=T_1\exp(i)$, $i=0,\ldots,N_\theta$, and subtracting $t (v_{\infty}^{(1)} - v_{\infty}^{(2)})$,
we have by \eqref{eq:pair-strong} and \eqref{eq:linear-position} in $C^{1}$,
\begin{equation*}
 \sum_{1 \leqslant j < \theta} \exp(i(1-j/\theta)) T_{1}^{1 - j/\theta} (B_{j}^{(1)} - B_{j}^{(2)})
  + i (B_{\log}^{(1)} - B_{\log}^{(2)}) + (w_{\infty}^{(1)} - w_{\infty}^{(2)}) + \log T_{1}\,(B_{\log}^{(1)} - B_{\log}^{(2)})
  = O(T_{1}^{-\tau}).
\end{equation*}
If the rows were linearly dependent, taking the coefficients of a
nontrivial dependence as the coefficients of $1,z,\ldots,z^{N_\theta}$
would give a nonzero polynomial $P$ with
\begin{equation*}
 (z - 1)^{1 + \mathbf{1}_{\{\theta \in \mathbb{N}\}}}
 \prod_{1 \leqslant j < \theta}(z - e^{1 - j/\theta}) \bigm \vert P(z), \qquad
 N_\theta + 1 \leqslant \deg P \leqslant N_\theta,
\end{equation*}
since the logarithmic column gives $P'(1) = 0$ for integral $\theta$.
Inverting this matrix and using \eqref{eq:pair-strong} up to $T_{1}$ and
\eqref{eq:linear-position} for $t\geqslant T_1$, we get as in Theorem~\ref{thm:two-x},
\begin{align*}
 &\sum_{1 \leqslant j < \theta} T_{1}^{1 - j/\theta} \lVert B_{j}^{(1)} - B_{j}^{(2)} \rVert_{C^{1}}
  + \lVert B_{\log}^{(1)} - B_{\log}^{(2)} \rVert_{C^{1}} + \lVert w_{\infty}^{(1)} - w_{\infty}^{(2)} + (B_{\log}^{(1)} - B_{\log}^{(2)}) \log T_{1} \rVert_{C^{1}}
  \leqslant CT_{1}^{-\tau},\\
 &\sum_{i = 0}^{1} t^{i} \lVert \partial_{t}^{i} (w - \eta_{\rm app}^{(1)} + \eta_{\rm app}^{(2)}) \rVert_{C^{1}}
  \leqslant C \begin{cases}
 td_{1,2}^{\omega_{1,2}} + T_{1}^{-\tau}(1 + \mathbf{1}_{\{\theta \in \mathbb{N}\}} \log (T_{1}/t)), &1 \leqslant t \leqslant T_{1},\\
 t^{-\tau}, &t > T_{1}, \end{cases}\\
 &\sum_{0 \leqslant j < \theta} \lvert \nu_{j}^{(1)} - \nu_{j}^{(2)} \rvert \leqslant C \left(
 \lVert v_{\infty}^{(1)} - v_{\infty}^{(2)} \rVert_{C^{1}} + \sum_{1 \leqslant j < \theta} \lVert B_{j}^{(1)} - B_{j}^{(2)} \rVert_{C^{1}} \right)
  \leqslant CT_{1}^{-\tau}.
\end{align*}

\underline{\textbf{Step 5.}} To estimate $\vartheta_{\gamma}$, we expand $\Psi_{\gamma}'$ in powers of $r^{1-\gamma}$ for $r \geqslant B$:
\begin{equation*}
 \Psi_{\gamma}'(r) = \left(1 - \frac{2}{c_{\infty}^{2}}
 \sum_{j < m_{*}} \frac{\theta\nu_j}{j+1}r^{-(j+1)/\theta} \right)^{-1/2}
  = 1 + \sum_{j = 1}^{N_\theta} d_{j} r^{-j/\theta} + O(r^{-(N_\theta + 1)/\theta}),
\end{equation*}
where the parenthesis is bounded away from zero. Hence the remainder has the
same bound after one differentiation in $c_{\infty}$ or $\nu_{j}$. Integrating from
the common $B$, we have
\begin{align*}
 \int_{r}^{\infty} y^{-(N_\theta + 1)/\theta} \dd y&= \frac{\theta r^{1-(N_\theta+1)/\theta}}{N_\theta+1-\theta},\\
 \Psi_{\gamma}(r)&= r + \sum_{1 \leqslant j < \theta} \frac{d_{j} r^{1 - j/\theta}}{1 - j/\theta}
  + \sum_{\substack{1 \leqslant j \leqslant N_\theta\\j=\theta}} d_{j} \log r
  + C_{\gamma} + O(r^{1 - (N_\theta + 1)/\theta}),
\end{align*}
where, since $N_\theta+1>\theta$, $C_{\gamma}$ depends Lipschitz continuously on the coefficients.
Taking moments against $x$ and writing $z = t^{1-\gamma}$ we obtain
\begin{align*}
 b - t\overline V(z)&= \frac{(w_{\infty} + B_{\log} \log t, x)_{\sigma^{\theta}}}
 {(x, x)_{\sigma^{\theta}}} + O(t^{-\tau}),\\
 \lvert \Psi_{\gamma}(b) - b - \Psi_{\gamma}(t\overline V(z)) + t\overline V(z) \rvert
 &= \left\lvert \int_{t\overline V(z)}^{b}(\Psi_{\gamma}'(r) - 1) \dd r \right \rvert\\
 &\leqslant Ct^{1-\gamma} \lvert b - t\overline V(z) \rvert \leqslant Ct^{1-\gamma}(1 + \log t).
\end{align*}
In $\Psi_{\gamma}(t\overline V(z))$, the powers satisfy
\begin{equation*}
 (t\overline V(z))^{1 - j/\theta}
  = \sum_{i = 0}^{N_\theta - j} t^{1 - (i + j)/\theta}[z^{i}]\overline V(z)^{1 - j/\theta} + O(t^{1 - (N_\theta + 1)/\theta}), \qquad
 \log \overline V(z) = \log c_{\infty} + O(t^{1-\gamma}).
\end{equation*}
Since $\Psi_{\gamma}(b) - c_{\infty} t$ converges, the growing terms cancel.
The constant terms correspond to $i + j = \theta$, and hence
\begin{equation*}
 \vartheta_{\gamma} = \frac{(w_{\infty}, x)_{\sigma^{\theta}}}{(x, x)_{\sigma^{\theta}}} + C_{\gamma} + \sum_{1 \leqslant j \leqslant N_\theta,\,j=\theta} d_{j} \log c_{\infty}
  + \sum_{\substack{1 \leqslant j < \theta\\\theta - j \in \mathbb{N}}}
 \frac{d_{j}}{1 - j/\theta}\,[z^{\theta - j}]\overline V(z)^{1 - j/\theta}.
\end{equation*}
The preceding coefficient estimates thus imply \eqref{eq:pair-phase}.
\end{proof}

\appendix
\section{Local Well-Posedness}\label{app:local}

\subsection{The regularized problem}
\label{sec:fixed-cutoff}

\begin{proposition}\label{prop:fixed-cutoff}
Let $0\leqslant\epsilon\leqslant1$, $\kappa>0$ and let
$\chi_\kappa\in C^\infty(\overline I)$ satisfy
$0\leqslant\chi_\kappa\leqslant C_\kappa\sigma^2$. For smooth initial
data on $\overline I$ with $\min\partial_x\eta(0)>0$, problem
\eqref{eq:lagrangian-cns} with $\chi_\kappa$ in place of $\sigma^\delta$
has a unique smooth solution up to the boundary for a positive time.
Furthermore, this smooth solution can be continued past any finite time $T$ as long as the estimate
\begin{equation}\label{eq:fixed-cutoff-criterion}
 \partial_{x} \eta + (\partial_{x} \eta)^{-1} + \lvert \partial_{t} \partial_{x} \eta \rvert + \lvert \sigma \partial_{t} \partial_{x}^{2} \eta \rvert + \lvert \partial_{t}^{2} \partial_{x} \eta \rvert \leqslant C_{T}
\end{equation}
holds throughout $[0,T)\times I$, where the resulting spatial bounds depend on $\kappa$ in general, and in particular the regularization \eqref{eq:reg} with $\ell_\chi \geqslant 2$ satisfies the hypotheses above.
\end{proposition}
\begin{proof}
\underline{\textbf{Step 1.}} Let us set $v=\partial_t\eta$ and $Q=(\partial_x\eta)^{-\alpha}$. To control the spatial derivatives under the continuation assumption \eqref{eq:fixed-cutoff-criterion}, we first need a uniform bound on $\partial_x^2\eta$. From \eqref{eq:main-map} and \eqref{eq:graph-kernel}, we have
\[
 \|\partial_x\mathcal F\|_\infty
 \leqslant C\|\partial_t^2\partial_x\eta\|_\infty .
\]
Next, we differentiate the relation $\alpha\mathcal F=\alpha Q^{\gamma/\alpha}+\epsilon\chi_\kappa\partial_tQ$ with respect to $x$ and compare at each fixed $x\in I$, noting that $\gamma(\partial_x\eta)^{\alpha-\gamma}\geqslant\gamma C_T^{\gamma-\alpha}$, which gives
\begin{align*}
 &\epsilon \chi_{\kappa} \partial_{t} \partial_{x} Q + \gamma (\partial_{x} \eta)^{\alpha - \gamma} \partial_{x} Q
  = \alpha \partial_{x} \mathcal{F} - \epsilon \chi_{\kappa}'\partial_{t} Q, \\
 &\lvert (\partial_{x} Q)(t) \rvert \leqslant \max \left\{\lvert (\partial_{x} Q)(0) \rvert,
 \frac{\lVert \alpha \partial_{x} \mathcal{F} - \epsilon \chi_{\kappa}'\partial_{t} Q \rVert_{\infty}}{\gamma C_{T}^{\gamma - \alpha}} \right\},
\end{align*}
where the $L^\infty$ norm on the right-hand side is taken over $[0,t]\times I$. When $\epsilon\chi_\kappa=0$, we simply divide directly, and in either case we conclude that $\partial_x^2\eta=-(\partial_x\eta)^{\alpha+1}\partial_xQ/\alpha$ remains uniformly bounded.

\underline{\textbf{Step 2.}} Suppose now that
\[
 \partial_x\eta+(\partial_x\eta)^{-1}+|\partial_x^2\eta|
                  +|\partial_xv|+|\sigma\partial_x^2v|\leqslant B.
\]
For $n\geqslant1$ we have
\begin{align*}
 &E_{n} = 1 + \lVert \eta \rVert_{L^{2}(\sigma^{\theta} \dd x)}^{2} + \lVert v \rVert_{H^{n}_{\sigma^{\theta}}}^{2} + \lVert \partial_{x} \eta \rVert_{L^{2}(\sigma^{\theta + 1} \dd x)}^{2}\\
 &\qquad + \gamma \sum_{j = 1}^{n}
      \lVert (\partial_{x} \eta)^{-(\gamma + 1)/2} \partial_{x}^{j + 1} \eta \rVert_{L^{2}(\sigma^{\theta + j + 1} \dd x)}^{2},\\
 &\lVert \partial_{x} \eta \rVert_{H^{n}_{\sigma^{\theta + 1}}}^{2} + \lVert \partial_x v \rVert_{H^{n - 1}_{\sigma^{\theta + 1}}}^{2} \leqslant C_{B} E_{n}.
\end{align*}
To estimate products of derivatives, we use the following identity for $\beta > 0$,
\begin{equation}\label{eq:local-level-sets}
 \int_{0}^{\sigma(0)/2} u^{\beta - 1} \lVert f \rVert_{L^{2}(\{\sigma > u\})}^{2} \dd u
  = \tfrac{1}{\beta} \int_{I} \min (\sigma(0)/2, \sigma)^{\beta} \lvert f \rvert^{2} \dd x \sim _{\beta} \lVert f \rVert_{L^{2}(\sigma^{\beta} \dd x)}^{2}.
\end{equation}
Let $0 < u < \sigma(0)/2$, $l \geqslant 1$, $\sum_{i} q_{i} \leqslant l$ and
$\lVert f_{i} \rVert_{L^{\infty}(\{\sigma > u\})} \leqslant B$. On $\{\sigma > u\}$ we have
\begin{align*}
 \Big\lVert \prod_{i} \partial_{x}^{q_{i}} f_{i} \Big \rVert_{L^{2}}
 &\leqslant C \prod_{i} \lVert \partial_{x}^{q_{i}} f_{i} \rVert_{L^{2l/q_{i}}}
  \leqslant C_{B} \prod_{i}(1 + \lVert \partial_{x}^{l} f_{i} \rVert_{L^{2}})^{q_{i}/l}\\
 &\leqslant C_{B} \Big(1 + \sum_{i} \lVert \partial_{x}^{l} f_{i} \rVert_{L^{2}} \Big)
\end{align*}
by H\"older's inequality and \cite[(1.4)]{lizhangGN}, since $\lvert \{\sigma > u\} \rvert \sim 1$.
We take $2l/q_{i} = \infty$ if $q_{i} = 0$ and allow $C_{B}$ to depend on the orders and number
of factors. Squaring the above inequality, multiplying by $u^{\beta-1}$ and integrating
with respect to $u$ from $0$ to $\sigma(0)/2$, we obtain by
\eqref{eq:local-level-sets}
\begin{align*}
 \Big\lVert \prod_{i} \partial_{x}^{q_{i}} f_{i} \Big \rVert_{L^{2}(\sigma^{\beta} \dd x)}^{2}
 &\leqslant C_{B} \int_{0}^{\sigma(0)/2} u^{\beta - 1}
 \Big(1 + \sum_{i} \lVert \partial_{x}^{l} f_{i} \rVert_{L^{2}(\{\sigma > u\})}^{2} \Big) \dd u\\
 &\leqslant C_{B}'\Big(1 + \sum_{i} \lVert \partial_{x}^{l} f_{i} \rVert_{L^{2}(\sigma^{\beta} \dd x)}^{2} \Big), \quad \beta > 0 .
\end{align*}
If we only have $\lVert f_1\rVert_{L^\infty(\{\sigma>u\})}\leqslant B/u$,
we apply the estimate on $\{\sigma>u\}$ to $uf_1$ in place of $f_1$
and divide both sides by $u$ before squaring. For $\beta > 2$ the weight on the right is then
$\sigma^{\beta - 2}$, since $\int_{0}^{\sigma(x)} u^{\beta - 3} \dd u = \sigma(x)^{\beta - 2}/(\beta - 2)$.

For $f_{i} = f$, $\sum_{i} q_{i} = l$, on the same intervals,
\begin{align*}
 \lVert \partial_{x}^{q_{i}} f \rVert_{L^{2l/q_{i}}}
 &\leqslant C \lVert f \rVert_{\infty}^{1 - q_{i}/l}
 (\lVert f \rVert_{L^{2}} + \lVert \partial_{x}^{l} f \rVert_{L^{2}})^{q_{i}/l},\\
 \Big\lVert \prod_{i} \partial_{x}^{q_{i}} f \Big \rVert_{L^{2}}
 &\leqslant C \Big(\prod_{i} \lVert f \rVert_{\infty}^{1 - q_{i}/l} \Big)
 (\lVert f \rVert_{L^{2}} + \lVert \partial_{x}^{l} f \rVert_{L^{2}})
  \leqslant C_{B}(\lVert f \rVert_{L^{2}} + \lVert \partial_{x}^{l} f \rVert_{L^{2}}).
\end{align*}
To verify this bound, we take $P$ to be the Taylor polynomial of degree $l-1$ of $f$ centered at the midpoint of the interval $\{\sigma>u\}$; then Taylor's formula combined with the upper and lower bounds on the interval length yields
\[
 \|f-P\|_\infty\leqslant C_l\|\partial_x^l f\|_{L^2},\qquad
 \|P\|_\infty\leqslant C_l\|P\|_{L^2}
 \leqslant C_l'(\|f\|_{L^2}+\|\partial_x^l f\|_{L^2}).
\]
It follows that the additive term appearing in \cite[(1.4)]{lizhangGN} can be bounded by
\[
 \|f\|_\infty\leqslant C_l\|f\|_\infty^{1-q_i/l}
           \big(\|f\|_{L^2}+\|\partial_x^l f\|_{L^2}\big)^{q_i/l}.
\]
Next, we multiply together the inequalities for each factor, take the square of both sides, and apply \eqref{eq:local-level-sets} to obtain
\[
 \left\|\prod_i\partial_x^{q_i}f\right\|_{L^2(\sigma^\beta\dd x)}^2
 \leqslant C_B\int_I\sigma^\beta\big(|f|^2+|\partial_x^l f|^2\big)\dd x ,
\]
whereas in the case $l=0$ it suffices to estimate one factor in $L^2$ and bound all the other factors in $L^\infty$.
Since $\partial_t Q=-\alpha(\partial_x\eta)^{-\alpha-1}\partial_x v$,
using \eqref{eq:jets-powers} in $x$ and the first product estimate
with $l=j$, $\beta=\theta+1+j$, we have
\begin{align*}
 \lVert (\partial_{x} \eta)^{-\gamma} \rVert_{H^{n}_{\sigma^{\theta + 1}}} + \lVert \partial_t Q \rVert_{H^{n - 1}_{\sigma^{\theta + 1}}} &\leqslant C_{B} E_{n}^{1/2},\\
 \mathcal{C}_{j}\coloneqq \partial_{x}^{j} (\partial_{x} \eta)^{-\gamma} + \gamma (\partial_{x} \eta)^{-\gamma - 1} \partial_{x}^{j + 1} \eta
 &= -\gamma \sum_{i = 1}^{j - 1} \tbinom{j - 1}{i}
 (\partial_{x}^{i} (\partial_{x} \eta)^{-\gamma - 1}) \partial_{x}^{j - i + 1} \eta \qquad (j \geqslant 1).
\end{align*}
Here $\mathcal{C}_{1} = 0$. For $j \geqslant 2$, each product in $\mathcal{C}_{j}$ has at least two differentiated factors, leaving at most $j - 2$ derivatives on the factors $\partial_{x}^{2} \eta$. Estimating $\mathcal{C}_{j}$ with $(l, \beta) = (j - 2, \theta + j)$ and $\partial_{x} \mathcal{C}_{j}$ with $(l, \beta) = (j - 1, \theta + j + 2)$ gives $\lVert (\sigma\partial_x+(\theta+1+j)\sigma') \mathcal{C}_{j} \rVert_{L^{2}(\sigma^{\theta + j} \dd x)} \leqslant C_{B} E_{n}^{1/2}$ for $j \leqslant n$.

\underline{\textbf{Step 3.}} Since $(\theta+1)\sigma'=-\bar Bx$ and $\sigma'''=0$,
the product rule gives, for $1\leqslant j\leqslant n$,
\begin{align*}
 \partial_x^j (\sigma\partial_x-\bar Bx)u
 &=\sigma\partial_x^{j+1}u+(\theta+1+j)\sigma'\partial_x^j u
      +\left(\tbinom j2+j(\theta+1)\right)\sigma''\partial_x^{j-1}u\\
 &=\sigma^{-\theta-j}\partial_x(\sigma^{\theta+j+1}\partial_x^j u)
      +j\left(\theta+1+\tfrac{j-1}2\right)\sigma''\partial_x^{j-1}u .
\end{align*}
To separate the term with $j+1$ derivatives on $v$, put
\begin{align*}
 R_j&=\sqrt{\chi_\kappa}\sum_{q=1}^j\binom jq
       \big(\partial_x^q(\partial_x\eta)^{-\alpha-1}\big)\partial_x^{j-q+1}v
       -\frac{j}{\alpha}\,\frac{\chi_\kappa'}{\sqrt{\chi_\kappa}}\,
            \partial_x^{j-1}\partial_tQ,\\
 S_j&=-\frac1\alpha(\sigma\partial_x+(\theta+1+j)\sigma')
       \sum_{q=2}^j\binom jq\chi_\kappa^{(q)}\partial_x^{j-q}\partial_tQ\\
 &\quad-\frac{j}{\alpha}\left(\theta+1+\tfrac{j-1}{2}\right)
         \sigma''\partial_x^{j-1}(\chi_\kappa\partial_tQ).
\end{align*}
Taking $u=-\chi_\kappa\partial_t Q/\alpha$ in the above identity, we obtain
\[
 -\frac1\alpha\partial_x^j(\sigma\partial_x-\bar Bx)(\chi_\kappa\partial_tQ)
 =(\sigma\partial_x+(\theta+1+j)\sigma')\left(\chi_\kappa(\partial_x\eta)^{-\alpha-1}
     \partial_x^{j+1}v+\sqrt{\chi_\kappa}\,R_j\right)+S_j .
\]
We claim that
\begin{equation}\label{eq:local-viscous-split}
 \lVert R_{j} \rVert_{L^{2}(\sigma^{\theta + j + 1} \dd x)} + \lVert S_{j} \rVert_{L^{2}(\sigma^{\theta + j} \dd x)}
  \leqslant C_{B, n, \kappa} E_{n}^{1/2}.
\end{equation}
Since both $\chi_\kappa$ and $\chi_\kappa'$ vanish at the two end points,
we can extend $\chi_\kappa$ by zero outside $I$ with the same bound on
the second derivative. By Taylor expansion and then minimizing the
quadratic polynomial in $s$, we have
\begin{equation*}
 0 \leqslant \chi_{\kappa}(x - s) \leqslant
 \chi_{\kappa}(x) - s \chi_{\kappa}'(x) + \tfrac{1}{2} s^{2} \lVert \chi_{\kappa}'' \rVert_{\infty},
  \qquad \lvert \chi_{\kappa}' \rvert^{2} \leqslant 2 \lVert \chi_{\kappa}'' \rVert_{\infty} \chi_{\kappa}.
\end{equation*}
Thus the term of $R_{j}$ containing $\chi_{\kappa}'/\sqrt{\chi_{\kappa}}$, defined to
be zero on $\chi_{\kappa} = 0$, has $L^{2}(\sigma^{\theta + j + 1} \dd x)$ norm at most $C_{n, \kappa} \lVert \partial_t Q \rVert_{H^{n - 1}_{\sigma^{\theta + 1}}}$.
For $q=j$, $|\partial_x v|\leqslant B$ and Step~2 with $(l,\beta)=(j,\theta+j+1)$ give $C_{B,n,\kappa}E_n^{1/2}$ in the same norm.
For $1\leqslant q<j$, at most $(q-1)+(j-q-1)=j-2$ derivatives fall on $\partial_x^2\eta,\partial_x^2v$.
We use Step~2 with $l=j-2$, $\beta=\theta+j+3$ and $|\partial_x^2v|\leqslant B/u$
on $\{\sigma > u\}$. It follows from $\chi_\kappa\leqslant C_\kappa\sigma^2$ and $\beta-2=\theta+j+1$ that for $1\leqslant q<j$,
\begin{align*}
 \lVert \sqrt{\chi_{\kappa}}\,(\partial_{x}^{q} (\partial_{x} \eta)^{-\alpha - 1}) \partial_{x}^{j - q + 1} v \rVert_{L^{2}(\sigma^{\theta + j + 1} \dd x)}
 &\leqslant C_{B, n, \kappa}
 \big(1 + \lVert \partial_{x}^{j - 1}(\partial_{x} \eta, \partial_x v) \rVert_{L^{2}(\sigma^{\theta + j + 1} \dd x)} \big)
  \leqslant C_{B, n, \kappa} E_{n}^{1/2}.
\end{align*}
Moreover, we have
\begin{equation*}
 \lVert S_{j} \rVert_{L^{2}(\sigma^{\theta + j} \dd x)}
  \leqslant C_{n, \kappa} \sum_{i = 0}^{j - 1} \lVert \partial_{x}^{i} \partial_t Q \rVert_{L^{2}(\sigma^{\theta + j} \dd x)}
  \leqslant C_{n, \kappa}' \lVert \partial_t Q \rVert_{H^{n - 1}_{\sigma^{\theta + 1}}},
\end{equation*}
since $\theta+j\geqslant\theta+1+i$ for $i<j$. Indeed, in $S_j$ the term with $\sigma''$ contains $j-1$ derivatives
of $\chi_\kappa\partial_t Q$, and those with $\chi_\kappa^{(r)}$, $r\geqslant 2$, contain at most $j-r+1\leqslant j-1$ derivatives of $\partial_t Q$.
This proves \eqref{eq:local-viscous-split}.

\underline{\textbf{Step 4.}} If we multiply $\partial_{x}^{j} \partial_{t} v = -\partial_{x}^{j} (\sigma\partial_x-\bar Bx) \mathcal{F}$ by $\sigma^{\theta + j} \partial_{x}^{j} v$ for $1 \leqslant j \leqslant n$ and integrate by parts over $I$, then by Step~3 and $\sigma^{\theta + j + 1}|_{\partial I} = 0$ we obtain
\begin{align*}
 &\tfrac{1}{2} \frac{d}{dt} \left(\lVert \partial_{x}^{j} v \rVert_{L^{2}(\sigma^{\theta + j} \dd x)}^{2} +
          \gamma \lVert (\partial_{x} \eta)^{-(\gamma + 1)/2} \partial_{x}^{j + 1} \eta \rVert_{L^{2}(\sigma^{\theta + j + 1} \dd x)}^{2} \right)
  + \epsilon \lVert \sqrt{\chi_{\kappa}} (\partial_{x} \eta)^{-(\alpha + 1)/2} \partial_{x}^{j + 1} v \rVert_{L^{2}(\sigma^{\theta + j + 1} \dd x)}^{2}\\
 &\quad = \tfrac{\gamma}{2} \big((\partial_{t} (\partial_{x} \eta)^{-\gamma - 1}) \partial_{x}^{j + 1} \eta,
                                      \partial_{x}^{j + 1} \eta \big)_{\sigma^{\theta + j + 1}}
      - \epsilon(\sqrt{\chi_{\kappa}} R_{j}, \partial_{x}^{j + 1} v)_{\sigma^{\theta + j + 1}}\\
 &\qquad + \left(\epsilon S_{j} - (\sigma\partial_x+(\theta+1+j)\sigma') \mathcal{C}_{j}
     - j \left(\theta + 1 + \tfrac{j - 1}{2} \right) \sigma'' \partial_{x}^{j - 1} (\partial_{x} \eta)^{-\gamma},
              \partial_{x}^{j} v \right)_{\sigma^{\theta + j}}.
\end{align*}
Since $|\partial_t(\partial_x\eta)^{-\gamma-1}|\leqslant C_B$, the first
and last terms are bounded by $C_{B,n,\kappa}E_n$. By Cauchy's inequality
and \eqref{eq:local-viscous-split},
\begin{align*}
 \epsilon\left|(\sqrt{\chi_\kappa}R_j,\partial_x^{j+1}v)_{\sigma^{\theta+j+1}}\right|
 &\leqslant \frac{\epsilon}{2}
   \big\|\sqrt{\chi_\kappa}\,(\partial_x\eta)^{-(\alpha+1)/2}
                   \partial_x^{j+1}v\big\|_{L^2(\sigma^{\theta+j+1}\dd x)}^2\\
 &\quad+\frac{\epsilon}{2}
   \big\|(\partial_x\eta)^{(\alpha+1)/2}R_j\big\|_{L^2(\sigma^{\theta+j+1}\dd x)}^2.
\end{align*}
The first term is absorbed by half the dissipation, and the second is
bounded by $C_{B,n,\kappa}E_n$. Testing the undifferentiated equation
by $\sigma^\theta v$ and summing gives
\begin{gather}
 \tfrac{1}{2} \frac{d}{dt} \big(\lVert \eta \rVert_{L^{2}(\sigma^{\theta} \dd x)}^{2} + \lVert v \rVert_{L^{2}(\sigma^{\theta} \dd x)}^{2}
  + \lVert \partial_{x} \eta \rVert_{L^{2}(\sigma^{\theta + 1} \dd x)}^{2} \big)
  = (\eta, v)_{\sigma^{\theta}} + (\partial_{x} v, \mathcal{F} + \partial_{x} \eta)_{\sigma^{\theta + 1}}
  \leqslant C_{B} E_{n} , \notag\\\label{eq:local-jacobi-bound}
 \frac{d}{dt} E_{n} + B^{-\alpha-1} \epsilon \sum_{j = 1}^{n}
       \lVert \sqrt{\chi_{\kappa}}\,\partial_{x}^{j + 1} v \rVert_{L^{2}(\sigma^{\theta + j + 1} \dd x)}^{2}
  \leqslant C_{B, n, \kappa} E_{n}.
\end{gather}

\underline{\textbf{Step 5.}} Let $\mathcal{P}_{N}$ be the orthogonal projection in $L^{2}(\sigma^{\theta} \dd x)$
onto the polynomials of degree at most $N$. While $\partial_{x} \eta > 0$, solve
\begin{equation*}
 \partial_{t} \eta = v, \qquad \partial_{t} v = -\mathcal{P}_{N} (\sigma\partial_x-\bar Bx) \mathcal{F}, \qquad
 (\eta, v)|_{t = 0} = \mathcal{P}_{N}(\eta_{0}, v_{0}).
\end{equation*}
For $0 \leqslant j \leqslant N$, $\deg g \leqslant N - j$,
\begin{align*}
 \partial_{x}(\sigma^{\theta + l} g)
 &= \sigma^{\theta + l - 1} \big(\sigma g' + (\theta + l) \sigma'g \big),\\
 (\partial_{x}^{j}(\mathcal{P}_{N} f - f), g)_{\sigma^{\theta + j}}
 &= (-1)^{j}(\mathcal{P}_{N} f - f, \sigma^{-\theta} \partial_{x}^{j}(\sigma^{\theta + j} g))_{\sigma^{\theta}} = 0,
\end{align*}
since each differentiation raises the polynomial degree by at most one
and the boundary terms contain $\sigma^{\theta + 1}$. With $g = \partial_{x}^{j} v$
we recover the energy estimate for $n \leqslant N$. With
$g = \partial_{x}^{j} \mathcal{P}_{N} f$ we have
\begin{align*}
 \lVert \partial_{x}^{j} \mathcal{P}_{N} f \rVert_{L^{2}(\sigma^{\theta + j} \dd x)}^{2}
 &= (\partial_{x}^{j} f, \partial_{x}^{j} \mathcal{P}_{N} f)_{\sigma^{\theta + j}}
  \leqslant \lVert \partial_{x}^{j} f \rVert_{L^{2}(\sigma^{\theta + j} \dd x)}
 \lVert \partial_{x}^{j} \mathcal{P}_{N} f \rVert_{L^{2}(\sigma^{\theta + j} \dd x)},\\
 \lVert \mathcal{P}_{N} f \rVert_{H^{n}_{\sigma^{\theta}}}&\leqslant \lVert f \rVert_{H^{n}_{\sigma^{\theta}}}, \qquad
 \lVert \mathcal{P}_{N} f - f \rVert_{H^{n}_{\sigma^{\theta}}}
  \leqslant 2 \inf_{\deg p \leqslant N} \lVert f - p \rVert_{H^{n}_{\sigma^{\theta}}} \to 0 .
\end{align*}
For smooth $f$ approximate $\partial_{x}^{n} f$ uniformly by polynomials and integrate
$n$ times matching the derivatives at zero.

\underline{\textbf{Step 6.}} For $n > \theta + 2k + 1$, by \cite[(3.3)]{luo2016global} with $(a, b) = (\theta + n, n)$,
\begin{equation*}
 \lVert f \rVert_{C^{k}} \leqslant C \lVert f \rVert_{H^{(n - \theta)/2}(I)}
  \leqslant C \left(\sum_{j = 0}^{n} \int_{I} \sigma^{\theta + n} \lvert \partial_{x}^{j} f \rvert^{2} \dd x \right)^{1/2}
  \leqslant C' \lVert f \rVert_{H^{n}_{\sigma^{\theta}}},
\end{equation*}
since $\sigma \sim \operatorname{dist}(x, \partial I)$, $n - (\theta + n)/2 = (n - \theta)/2 > k + 1/2$
and $\sigma^{\theta + n} \leqslant C \sigma^{\theta + j}$. Fix $n_{0} > \theta + 7$. By convergence,
$E_{n_{0}}(0) \leqslant C_{0}$ and $C_0^{-1} \leqslant \partial_{x} \eta(0) \leqslant C_{0}$ for
large $N$. As long as $E_{n_{0}} \leqslant 2C_{0}$ and $1/(2C_0) \leqslant \partial_{x} \eta \leqslant 2C_{0}$,
\begin{align*}
 \lVert v \rVert_{C^{2}} + \lVert \partial_{x} \eta \rVert_{C^{1}}
 &\leqslant C(\lVert v \rVert_{H^{n_{0}}_{\sigma^{\theta}}} + \lVert \partial_{x} \eta \rVert_{H^{n_{0}}_{\sigma^{\theta + 1}}})
  \leqslant C' E_{n_{0}}^{1/2},\\
 E_{n_{0}}(t)&\leqslant C_{0} e^{C_{B, n_{0}, \kappa} t} \leqslant \tfrac{3}{2} C_{0}, \qquad
 \lVert \partial_{x} \eta(t) - \partial_{x} \eta(0) \rVert_{\infty} \leqslant Bt \leqslant 1/(4C_0),
\end{align*}
where the first inequality bounds $B$ independently of $N$. By
\eqref{eq:local-jacobi-bound} and $\partial_{t} \partial_{x} \eta = \partial_{x} v$, it suffices
to take $C_{B, n_{0}, \kappa} t_{0} \leqslant \log (3/2)$ and $4BC_0t_{0} \leqslant 1$.
Consequently on $[0, t_{0}]$,
\begin{align*}
 E_{n}(t)&\leqslant E_{n}(0)e^{C_{B, n, \kappa} t_{0}} \qquad (n_{0} \leqslant n \leqslant N),\\
 \lVert \partial_{t}^{i + 1} v \rVert_{C^{k}}
 &= \lVert \mathcal{P}_{N} (\sigma\partial_x-\bar Bx) \partial_{t}^{i} \mathcal{F} \rVert_{C^{k}}
  \leqslant C \lVert (\sigma\partial_x-\bar Bx) \partial_{t}^{i} \mathcal{F} \rVert_{H^{n}_{\sigma^{\theta}}}\\
 &\leqslant C_{\kappa} \big(\lVert \partial_{t}^{i}(\partial_{x} \eta)^{-\gamma} \rVert_{C^{n + 1}}
  + \epsilon \lVert \partial_{t}^{i + 1}(\partial_{x} \eta)^{-\alpha} \rVert_{C^{n + 1}} \big)
  \leqslant C_{i, n, \kappa}
\end{align*}
for fixed $i, n$, $n > \theta + 2k + 1$, $n \geqslant n_{0}$ and $N$ sufficiently large. Here we used the projection
estimate, \eqref{eq:jets-powers} and, inductively,
$\partial_{t}^{j + 1} \partial_{x} \eta = \partial_{x} \partial_{t}^{j} v$ for $0 \leqslant j \leqslant i$,
using higher space orders for the preceding time derivatives.
A diagonal subsequence converges in every $C^{k}$. For each polynomial $p$,
\begin{equation*}
 (\partial_{t} v, p)_{\sigma^{\theta}}
  = -((\sigma\partial_x-\bar Bx) \mathcal{F}, \mathcal{P}_{N} p)_{\sigma^{\theta}}
  = (\mathcal{F}, p')_{\sigma^{\theta + 1}} \qquad (N \geqslant \deg p),
\end{equation*}
which gives the equation in the limit by density.

\underline{\textbf{Step 7.}} Let $\eta^{(1)}$ and $\eta^{(2)}$ be two solutions with the same data and
let $w=\eta^{(1)}-\eta^{(2)}$. Put
\begin{align*}
 a_0&=\gamma\int_0^1(\partial_x\eta^{(2)}+s\partial_xw)^{-\gamma-1}\dd s,\\
 2\mathcal E[w]&=\|\partial_t w\|_{L^2(\sigma^\theta\dd x)}^2
                    +(a_0\partial_x w,\partial_x w)_{\sigma^{\theta+1}}.
\end{align*}
Subtracting the two equations, multiplying by $\sigma^\theta\partial_t w$
and integrating by parts over $I$, we have
\begin{align*}
 &\frac d{dt}\mathcal E[w]
 +\epsilon\|\sqrt{\chi_\kappa}(\partial_x\eta^{(1)})^{-(\alpha+1)/2}
   \partial_t\partial_x w\|_{L^2(\sigma^{\theta+1}\dd x)}^2\\
 &\quad=\tfrac12((\partial_t a_0)\partial_x w,\partial_x w)_{\sigma^{\theta+1}}\\
 &\qquad-\epsilon\big(\chi_\kappa
  ((\partial_x\eta^{(1)})^{-\alpha-1}-(\partial_x\eta^{(2)})^{-\alpha-1})
  \partial_t\partial_x\eta^{(2)},\partial_t\partial_x w\big)_{\sigma^{\theta+1}} .
\end{align*}
since $\sigma^{\theta+1}|_{\partial I}=0$. On any common compact time interval,
\begin{align*}
 a_{0}&\sim 1, \qquad \lvert \partial_{t} a_{0} \rvert \leqslant C, \qquad
 \lvert (\partial_{x} \eta^{(1)})^{-\alpha - 1} - (\partial_{x} \eta^{(2)})^{-\alpha - 1} \rvert
  \leqslant C \lvert \partial_{x} w \rvert,\\
 \frac d{dt} \mathcal{E}[w]&+\tfrac{\epsilon}{2}
 \lVert \sqrt{\chi_{\kappa}}(\partial_{x} \eta^{(1)})^{-(\alpha + 1)/2}
    \partial_{t} \partial_{x} w \rVert_{L^{2}(\sigma^{\theta + 1} \dd x)}^{2}
  \leqslant C(1 + \epsilon) \mathcal{E}[w],\\
 0&\leqslant \mathcal{E}[w](t) \leqslant e^{C(1 + \epsilon)t} \mathcal{E}[w](0) = 0
\end{align*}
by $\partial_{x} \eta^{(i)} \sim 1$, $\lvert \partial_{t} \partial_{x} \eta^{(i)} \rvert \leqslant C$
and Cauchy's inequality. Thus $w(t) = w(0) + \int_{0}^{t} \partial_{s} w \dd s = 0$.

By Step~1, \eqref{eq:fixed-cutoff-criterion} bounds $B$ up to $T$.
Hence by \eqref{eq:local-jacobi-bound} for $0\leqslant s<t<T$,
\begin{equation*}
 \lVert (\eta, v)(t) - (\eta, v)(s) \rVert_{C^{k}}
  \leqslant \int_{s}^{t}(\lVert v \rVert_{C^{k}} + \lVert (\sigma\partial_x-\bar Bx) \mathcal{F} \rVert_{C^{k}}) \dd r
  \leqslant C_{k, T, \kappa}(t - s).
\end{equation*}
The smooth limits at $T$ are admissible initial data since $\partial_{x} \eta(T) \geqslant C_{T}^{-1}$.
\end{proof}
\subsection{The original problem}
\label{sec:continuation-general}
Let $N \geqslant 10 + 2 \lceil \theta \rceil$, $k \geqslant 2$, $n = N - 4 - 2 \lceil \theta \rceil \geqslant 6$ and recall that $\omega_0=\min(1,\delta)$. We measure the size of the data in Definition~\ref{def:intrinsic} by
\begin{equation*}
 \lVert 1/\eta_{0}' \rVert_{\infty} + \sum_{j = 0}^{N} \lVert (\partial_t^j\partial_x\eta)(0) \rVert_{C_{\sigma}^{k}}.
\end{equation*}
\begin{theorem}\label{thm:general-continuation}
For $0 \leqslant \epsilon \leqslant \epsilon_{\max} < \infty$ and centered compatible data of order $(N, k)$ there exists a unique maximal classical solution on $[0, T_{\max})$, where $T_{\max}$ has a positive lower bound depending only on the data bound, orders, profile, exponents and $\epsilon_{\max}$. Moreover, if $T_{\max} < \infty$, then
\begin{equation}\label{eq:criterion-general}
 \limsup_{t \uparrow T_{\max}}
 \left(\lVert \partial_{x} \eta(t) \rVert_{\infty} + \lVert (\partial_{x} \eta(t))^{-1} \rVert_{\infty} + \lVert \partial_{t} \partial_{x} \eta(t) \rVert_{\infty} \right)
  = \infty.
\end{equation}
If the viscosities converge and the initial pairs converge in $C^{1}$ in this class with a common bound, then on each compact subinterval of the limiting lifespan the solutions exist for all sufficiently large indices, the maps and velocities converge in $C_{t} C_{x}^{1}$, and $(\sigma \partial_{x})^{i} \partial_{t}^{j} \partial_{x} \eta$ converge in $C_{t} C_{x}^{0, \omega}$ for
\begin{equation*}
 i \leqslant k - 1, \quad i + j \leqslant n - 3, \quad 0 < \omega < \omega_0,
  \qquad \text{or} \qquad i \leqslant k - 2, \quad i + j \leqslant n - 5, \quad \omega = \omega_0.
\end{equation*}
Here $C^{0, 1}$ is the Lipschitz class, and the second assertion applies in particular to $\partial_{x} \eta$ and $\partial_{t} \partial_{x} \eta$.
\end{theorem}
\begin{proof}
\underline{\textbf{Step 1.}} Take $\ell_\chi>\max(1,\delta)$ in Proposition~\ref{prop:graph}.
For Proposition~\ref{prop:fixed-cutoff} divide $\epsilon$ and multiply
$\chi_\kappa$ by $\max(1,\epsilon_{\max})$. Assume for $t\leqslant T_0<\infty$ that
\begin{equation}\label{eq:general-low}
 \sup_{[0, t] \times I}(\partial_{x} \eta + (\partial_{x} \eta)^{-1} + \lvert \partial_{t} \partial_{x} \eta \rvert) \leqslant B.
\end{equation}
The constants depend only on $B, T_{0}$ and the bounds in the theorem independently of $t, \epsilon, \kappa$.

Put
\[
 P=(\partial_x\eta)^{-\gamma},\qquad Q=(\partial_x\eta)^{-\alpha},
 \qquad \mathcal F=P+\frac{\epsilon\chi_\kappa}{\alpha}\partial_t Q,
\]
then \eqref{eq:general-low} shows that $P,Q\sim1$ and $|\partial_tP|+|\partial_tQ|\leqslant C$.
In $\partial_t^l(u^p)=p\partial_t^{l-1}(u^{p-1}\partial_tu)$, we write the sum excluding $pu^{p-1}\partial_t^l u$ as
\[
 R_l(p,u)=p\sum_{a=1}^{l-1}\binom{l-1}a
 \partial_t^a(u^{p-1})\,\partial_t^{l-a}u\qquad(l\geqslant1),
\]
thus, for $1\leqslant j<N$ we have
\begin{align}
 \partial_t^{j+1}\partial_x\eta
 &=-\frac{(\partial_x\eta)^{\gamma+1}}{\gamma}\partial_t^{j+1}P
 +R_{j+1}(-1/\gamma,P),\notag\\
 \partial_t^{j+1}Q
 &=-\alpha(\partial_x\eta)^{-\alpha-1}\partial_t^{j+1}\partial_x\eta
 +R_{j+1}(-\alpha,\partial_x\eta).\label{eq:general-remainders}
\end{align}
Substituting $\partial_x\eta=P^{-1/\gamma}$ in both remainders
and applying \eqref{eq:jets-powers}, we get bounded multiples of
\[
 \prod_{i=1}^m\partial_t^{a_i}(\partial_t P),\qquad
 m\geqslant2,\quad a_i\geqslant0,\quad
 \sum_{i=1}^m a_i=j+1-m\leqslant j-1.
\]
Below we will need the following time-integrated remainder estimate:
\begin{equation}\label{eq:time-gn}
 \int_{0}^{t} \lVert R_{j + 1}(p, u) \rVert_{L^{2}(\sigma^{\theta + 1} \dd x)}^{2} \dd v
  \leqslant C \left(1 + \int_{0}^{t} \lVert \partial_{t}^{j} P \rVert_{L^{2}(\sigma^{\theta + 1} \dd x)}^{2} \dd v \right).
\end{equation}
When $j=1$, this follows immediately from $|\partial_tP|\leqslant C$. When $j\geqslant2$, we extend $\partial_tP$ to the negative time interval $-1<s<0$ by setting
\[
 (\partial_tP)(s,x)=\sum_{i=0}^{j-2}\frac{s^i}{i!}
                     (\partial_t^{i+1}P)(0,x),
\]
where \eqref{eq:jets-powers} and the initial-data estimate guarantee that $\max_{0\leqslant i\leqslant j-2}\|\partial_t^{i+1}P(0,\cdot)\|_\infty\leqslant C$. Because the derivatives match up to order $j-2$ at $s=0$, we have $\partial_s^{j-1}(\partial_tP)=\mathbf1_{\{s>0\}}\partial_t^jP$ in $\mathcal D'(-1,t)$. Using the fact that $\sum a_i\leqslant j-1$ and $1\leqslant1+t\leqslant1+T_0$, we can apply the product estimate following \eqref{eq:local-level-sets} with $l=j-1$ on the interval $(-1,t)$ at each fixed $x$ to deduce
\begin{align*}
 \int_0^t |R_{j+1}(p,u)|^2\dd s
 &\leqslant C\sum_{m=2}^{j+1}
    \sum_{a_1+\cdots+a_m=j+1-m}
    \int_{-1}^t\prod_{i=1}^m|\partial_t^{a_i}(\partial_tP)|^2\dd s\\
 &\leqslant C'\left(1+\int_0^t|\partial_t^jP|^2\dd s\right),
\end{align*}
and integrating both sides against $\sigma^{\theta+1}\dd x$ then gives \eqref{eq:time-gn}.

\underline{\textbf{Step 2.}} Multiplying the $j$th time derivative of \eqref{eq:lagrangian-cns}
by $\partial_t^{j+1}\eta$ and integrating by parts over $I$, we have
since $\sigma^{\theta+1}=0$ at $\pm L$,
\begin{equation*}
 \tfrac{1}{2} \frac{d}{dt} \lVert \partial_{t}^{j + 1} \eta \rVert_{L^{2}(\sigma^{\theta} \dd x)}^{2}
  = (\partial_{t}^{j} P, \partial_{t}^{j + 1} \partial_{x} \eta)_{\sigma^{\theta + 1}}
  + \tfrac{1}{\alpha}(\epsilon\chi_\kappa \partial_{t}^{j + 1} Q, \partial_{t}^{j + 1} \partial_{x} \eta)_{\sigma^{\theta + 1}}.
\end{equation*}
Substituting from \eqref{eq:general-remainders} for $\partial_{t}^{j + 1} \partial_{x} \eta$ in the first term and for $\partial_{t}^{j + 1} Q$ in the second, we obtain
\begin{align*}
 &\tfrac{1}{2} \frac{d}{dt}
  \left(\lVert \partial_{t}^{j + 1} \eta \rVert_{L^{2}(\sigma^{\theta} \dd x)}^{2} +
  \tfrac{1}{\gamma} \lVert (\partial_{x} \eta)^{(\gamma + 1)/2} \partial_{t}^{j} P \rVert_{L^{2}(\sigma^{\theta + 1} \dd x)}^{2} \right)
   + \lVert \sqrt{\epsilon\chi_\kappa}\,(\partial_{x} \eta)^{-(\alpha + 1)/2} \partial_{t}^{j + 1} \partial_{x} \eta \rVert_{L^{2}(\sigma^{\theta + 1} \dd x)}^{2}\\
 &\quad = \tfrac{\gamma + 1}{2 \gamma}
       ((\partial_{x} \eta)^{\gamma} \partial_{t} \partial_{x} \eta \partial_{t}^{j} P, \partial_{t}^{j} P)_{\sigma^{\theta + 1}}
     + (\partial_{t}^{j} P, R_{j + 1}(-1/\gamma, P))_{\sigma^{\theta + 1}}
     + \tfrac{1}{\alpha}(\epsilon\chi_\kappa R_{j + 1}(-\alpha, \partial_{x} \eta), \partial_{t}^{j + 1} \partial_{x} \eta)_{\sigma^{\theta + 1}}.
\end{align*}
For the last term Cauchy's inequality gives pointwise
\begin{equation*}
 \frac{\epsilon\chi_\kappa}{\alpha} \big\lvert R_{j + 1}(-\alpha, \partial_{x} \eta) \partial_{t}^{j + 1} \partial_{x} \eta \big \rvert
  \leqslant \frac{\epsilon\chi_\kappa}{2}(\partial_{x} \eta)^{-\alpha - 1} \lvert \partial_{t}^{j + 1} \partial_{x} \eta \rvert^{2} +
 \frac{\epsilon\chi_\kappa(\partial_{x} \eta)^{\alpha + 1}}{2 \alpha^{2}} \lvert R_{j + 1}(-\alpha, \partial_{x} \eta) \rvert^{2}.
\end{equation*}
The first term is half the dissipation. Integrating in $x$ and
$t$, we apply \eqref{eq:time-gn} to both remainders and use
\eqref{eq:general-low} and $\|(\partial_t^{j+1}\eta)(0)\|_\infty\leqslant
2L\|(\partial_t^{j+1}\partial_x\eta)(0)\|_\infty$. Thus the energy and the integral of
the dissipation are bounded by
$C+C\int_0^t\|\partial_t^jP\|_{L^2(\sigma^{\theta+1}\dd x)}^2\dd v$.
It follows from Gronwall's inequality that
\begin{equation}\label{eq:pressure-energy-general}
 \sup_{0 \leqslant v \leqslant t}
 \big(\lVert \partial_{t}^{j + 1} \eta \rVert_{L^{2}(\sigma^{\theta} \dd x)} + \lVert \partial_{t}^{j} P \rVert_{L^{2}(\sigma^{\theta + 1} \dd x)} \big)
  + \lVert \sqrt{\epsilon\chi_\kappa}\,\partial_{t}^{j + 1} \partial_{x} \eta \rVert_{L^{2}(0, t; L^{2}(\sigma^{\theta + 1} \dd x))} \leqslant C,
  \qquad 1 \leqslant j \leqslant N - 1.
\end{equation}
For $u=\partial_x\eta,Q$, \eqref{eq:general-low} if $j=0$ and
\eqref{eq:general-remainders}--\eqref{eq:pressure-energy-general}
if $1\leqslant j\leqslant N-2$ bound $\partial_t^{j+1}u$ in
$L^2(0,t;L^2(\sigma^{\theta+1}\dd x))$, hence $\partial_t^ju$
in $L^\infty(0,t;L^2(\sigma^{\theta+1}\dd x))$ by integration.
Since $ \mathcal K \partial_{t}^{j} \mathcal{F} = \partial_{t}^{j + 2} \partial_{x} \eta$, it follows from \eqref{eq:Y} and Sobolev embedding on the rescaled intervals that for $j \leqslant N - 4$,
\begin{equation}\label{eq:general-first}
 \sup_{\sigma \sim r^{2}} \lvert \partial_{t}^{j} \mathcal{F} \rvert
  \leqslant Cr^{-\theta} \lVert \partial_{t}^{j + 2} \partial_{x} \eta \rVert_{L^{2}(\sigma^{\theta + 1} \dd x)}
  \leqslant C r^{-\theta}.
\end{equation}
\par\underline{\textbf{Step 3.}} To improve the last estimate near the end points we shall use
the following interpolation inequality in time. Let $u\in W^{m,p}([t,t+\ell])$
be a scalar function or a function with values in a Hilbert space.
For $0\leqslant j<m$, $p=2,\infty$ and $\ell>0$, we have
\begin{align*}
 \ell^{j} \lVert u^{(j)}(t) \rVert
 &\leqslant C_{m} \sup_{0 \leqslant s \leqslant 1}
 \left\lVert \sum_{i = 0}^{m - 1} \frac{(\ell s)^{i}}{i!} u^{(i)}(t) \right \rVert\\
 &\leqslant C_{m} \left(\lVert u\rVert_\infty + \ell^{m - 1} \int_{t}^{t + \ell} \lVert u^{(m)}(r) \rVert\dd r \right)
  \leqslant C_{m} \left(\lVert u\rVert_\infty + \ell^{m - 1/p} \big\|\,\|u^{(m)}\|\,\big\|_{L^p} \right),
\end{align*}
where we used Taylor's formula and H\"older's inequality. The same calculation with $-\ell s$ holds on $[t-\ell,t]$.

Starting with \eqref{eq:general-first}, we show that if
\[
 |\partial_t^j\mathcal F|\leqslant C\sigma^{-\beta/2}\quad(0\leqslant j\leqslant l),
 \qquad 2\leqslant l\leqslant N-4,\qquad 0\leqslant\beta\leqslant\theta,
\]
then the same estimate holds with $l$ and $\beta$ replaced by
$l-2$ and $(\beta-1)_+$ respectively. At fixed $x$, extend $\partial_tQ$ as in Step 1 with $j=l$, and put
\[
 Y=1+\sup_{[0,t]}|\partial_t^l Q(\cdot,x)|,\qquad
 \tau=\tfrac12Y^{-1/(l-1)} .
\]
For $0 \leqslant v \leqslant t$, by applying the above inequality to $\partial_t Q$ on the interval $[v-\tau, v] \subset [-1, t]$ (setting $m=l-1$, $p=\infty$, and $j=i-1$ for $1 \leqslant i < l$), and using the definition of $Y$ for the case $i=l$, we obtain
\begin{align*}
 \lvert \partial_{t}^{i} Q \rvert
 &\leqslant C(\tau^{1 - i} + \tau^{l - i} Y) \leqslant CY^{(i - 1)/(l - 1)}
  \qquad (1 \leqslant i \leqslant l),\\
 \lvert R_{l}(\gamma/\alpha, Q) \rvert
 &\leqslant C \sum_{m = 2}^{l}
 \sum_{\substack{\sum_{j=1}^m i_j=l\\ i_j\geqslant1}}
 \prod_{j = 1}^{m} \lvert \partial_{t}^{i_{j}} Q \rvert
  \leqslant C \sum_{m = 2}^{l} Y^{(l - m)/(l - 1)} \leqslant C'Y^{(l - 2)/(l - 1)} .
\end{align*}
where we have used $\sum_{j=1}^m(i_j-1)/(l-1)=(l-m)/(l-1)<1$
since $m\geqslant2$. Differentiating
$\mathcal F=Q^{\gamma/\alpha}+\tfrac{\epsilon\chi_\kappa}{\alpha}
\partial_tQ$ $l$ times in $t$, we have
\begin{align*}
 \frac{\epsilon\chi_\kappa}{\alpha} \partial_{t}^{l + 1} Q + \frac \gamma \alpha(\partial_{x} \eta)^{\alpha - \gamma}
 \partial_{t}^{l} Q&= \partial_{t}^{l} \mathcal{F} - R_{l}(\gamma/\alpha, Q),\\
 Y&\leqslant 1 + \lvert \partial_{t}^{l} Q(0, x) \rvert
  + c^{-1} \sup_{[0, t]} \lvert \partial_{t}^{l} \mathcal{F} - R_{l}(\gamma/\alpha, Q) \rvert\\
 &\leqslant C(1 + \sigma^{-\beta/2} + Y^{(l - 2)/(l - 1)})
  \leqslant \tfrac{1}{2} Y + C_{l}(1 + \sigma^{-\beta/2}),
\end{align*}
where $(\gamma/\alpha)(\partial_x\eta)^{\alpha-\gamma}\geqslant c>0$.
For $\epsilon\chi_\kappa(x)>0$ compare $\pm\partial_t^lQ$ with
$|\partial_t^l Q(0,x)|+c^{-1}\sup_{[0,t]}|\partial_t^l\mathcal F-R_l(\gamma/\alpha,Q)|$.
For $\epsilon\chi_\kappa(x)=0$ divide directly. Absorbing $Y/2$ and applying
\eqref{eq:jets-powers} to $\partial_x\eta=Q^{-1/\alpha}$, we get
\begin{equation}\label{eq:general-transfer}
 \lvert \partial_{t}^{i} Q \rvert + \lvert \partial_{t}^{i} \partial_{x} \eta \rvert \leqslant C \sigma^{-\beta/2}
                      \qquad (0 \leqslant i \leqslant l).
\end{equation}
For $j\leqslant l-2$, substituting $\mathcal K\partial_t^j\mathcal F
=\partial_t^{j+2}\partial_x\eta$ in \eqref{eq:graph-kernel} gives, by
\eqref{eq:general-transfer}, with $d=L-|x|$,
\begin{align*}
 \lvert \partial_{x} \partial_{t}^{j} \mathcal{F} \rvert
 &\leqslant C d^{-\beta/2} \int_{0}^{1} v^{\theta + 1 - \beta/2} \dd v
  \leqslant C'd^{-\beta/2},\\
 \lvert \partial_{t}^{j} \mathcal{F} \rvert
 &\leqslant \lvert \partial_{t}^{j} \mathcal{F}(t, 0) \rvert + C'\int_{d}^{L} y^{-\beta/2} \dd y
  \leqslant C''d^{-(\beta - 1)_{+}/2},
\end{align*}
where for $\beta=2$ we used
$1+|\log(d/L)|\leqslant Cd^{-1/2}$. This proves the assertion.
Starting with $(l,\beta)=(N-4,\theta)$ in \eqref{eq:general-first},
after $\lceil\theta\rceil$ applications we have
$l=N-4-2\lceil\theta\rceil=n$ and $\beta=0$. It follows from
\eqref{eq:general-transfer} that
\begin{equation}\label{eq:general-bounded}
 \max_{0 \leqslant j \leqslant n}
 \big(\lVert \partial_{t}^{j} \mathcal{F} \rVert_{\infty} + \lVert \partial_{t}^{j} \partial_{x} \eta \rVert_{\infty} +
                         \lVert \partial_{t}^{j} Q \rVert_{\infty} \big) \leqslant C.
\end{equation}
\par\underline{\textbf{Step 4.}} We next show by induction on $i$ and, for each $i$, on $j$ that
\begin{equation}\label{eq:general-x}
 \lvert (\sigma \partial_{x})^{i} \partial_{t}^{j} Q \rvert + \lvert (\sigma \partial_{x})^{i} \partial_{t}^{j} \partial_{x} \eta \rvert + \lvert (\sigma \partial_{x})^{i} \partial_{t}^{j} \mathcal{F} \rvert \leqslant C,
  \qquad 0 \leqslant i \leqslant k, \quad i + j \leqslant n - 1.
\end{equation}
The case $i=0$ is \eqref{eq:general-bounded}. For $i=1$ use
\eqref{eq:graph-kernel} with $j+2\leqslant n$. For $i\geqslant2$
we obtain from \eqref{eq:stress-conormal}
\begin{align*}
 |(\sigma\partial_x)^i\partial_t^j\mathcal F|
 &\leqslant C\sum_{a=0}^{i-2}
        |(\sigma\partial_x)^a\partial_t^{j+2}\partial_x\eta|
   +C\sum_{a=0}^{i-1}|(\sigma\partial_x)^a\partial_t^j\mathcal F|
 \leqslant C' ,
\end{align*}
since $a+j+2\leqslant i+j$ in the first sum. For $i\geqslant1$ we use \eqref{eq:strain-conormal}
to estimate $w=(\sigma\partial_x)^i\partial_t^jQ$.
In the first sum we have
\[
 |(\sigma\partial_x)^{i'}(\epsilon\chi_\kappa)|\leqslant C_{i'} \epsilon\chi_\kappa,\qquad
 i-i'<i,\qquad i-i'+j+1\leqslant i+j .
\]
In the second $i'<i$, with $j-j'<j$ when $i'=0$. Thus the preceding
orders bound both sums, and \eqref{eq:general-low} yields
\begin{align*}
 \left|\frac{\epsilon\chi_\kappa}{\alpha}\partial_t w+
       \frac\gamma\alpha(\partial_x\eta)^{\alpha-\gamma}w\right|
 &\leqslant C,\qquad
 \frac\gamma\alpha(\partial_x\eta)^{\alpha-\gamma}
 \geqslant\frac\gamma\alpha B^{\gamma-\alpha},\\
 |w(t,x)|&\leqslant |w(0,x)|+\frac{\alpha C}{\gamma}B^{\alpha-\gamma}
 \leqslant C'.
\end{align*}
Here we have used the same comparison or direct division argument as in Step~3, and then applying \eqref{eq:jets-powers} to $Q^{-1/\alpha}$ leads to \eqref{eq:general-x}. Next, for every $j \leqslant n - 2$, it follows from \eqref{eq:graph-kernel} that $\lvert \sigma \partial_{x} \partial_{t}^{j} \mathcal{F} \rvert \leqslant C \sigma$. When $2 \leqslant i \leqslant k$ and $i + j \leqslant n - 1$, combining \eqref{eq:stress-conormal} with \eqref{eq:general-x}, the bound $(\sigma \partial_{x})^{a} \sigma = O(\sigma)$, and induction on $i$ yields
\begin{align*}
 \lvert (\sigma \partial_{x})^{i} \partial_{t}^{j} \mathcal{F} \rvert
 &\leqslant C \sigma + C \sum_{i' = 1}^{i - 1} \lvert (\sigma \partial_{x})^{i'} \partial_{t}^{j} \mathcal{F} \rvert
  \leqslant C'\sigma.
\end{align*}
Hence for $i + j \leqslant n - 2$, since $\epsilon\chi_\kappa \leqslant C \sigma^{\delta}$,
\begin{equation*}
 \lvert (\sigma \partial_{x})^{i} \partial_{t}^{j} P \rvert \leqslant C \sigma +
 \tfrac{1}{\alpha} \sum_{i' = 0}^{i} \tbinom{i}{i'}
 \lvert (\sigma \partial_{x})^{i'}(\epsilon\chi_\kappa) \rvert\,\lvert (\sigma \partial_{x})^{i - i'} \partial_{t}^{j + 1} Q \rvert
  \leqslant C \sigma^{\omega_0} \qquad (1 \leqslant i \leqslant k).
\end{equation*}
Each term of $(\sigma \partial_{x})^{i + 1} \partial_{t}^{j}(P^{-1/\gamma})$ contains a spatial derivative of $P$. Dividing by $\sigma$ and using \eqref{eq:general-x} for the time derivative gives
\begin{gather}
 \lvert \partial_{x}(\sigma \partial_{x})^{i} \partial_{t}^{j} \partial_{x} \eta \rvert \leqslant C \sigma^{\omega_0 - 1}, \quad
 \lvert (\sigma \partial_{x})^{i} \partial_{t}^{j + 1} \partial_{x} \eta \rvert \leqslant C
  \qquad (i \leqslant k - 1,\ i + j \leqslant n - 3),\label{eq:general-compact}\\
 \int_{x}^{y} \sigma^{\omega_0 - 1} \dd z \leqslant C \lvert x - y \rvert^{\omega_0} \quad (x < y), \notag\\
 \partial_{y}(\rho^{\gamma-1})(t, \eta) = \sigma'(\partial_{x} \eta)^{-\gamma} - (\gamma-1)(\partial_{x} \eta)^{-\gamma - 1} \sigma \partial_{x}^{2} \eta \notag\\
  \longrightarrow \sigma'(x_*)[\partial_{x} \eta(t, x_*)]^{-\gamma} \ne 0 \quad (x\to x_*,\ x_*=\pm L).\notag
\end{gather}
\par\underline{\textbf{Step 5.}} By \eqref{eq:general-compact}, the Arzel\`a--Ascoli
theorem and interpolation, we know that $(\sigma\partial_x)^i\partial_t^j\partial_x\eta$
converges along a subsequence in $C_tC_x^{0,\omega}$ for
$i\leqslant k-1$, $i+j\leqslant n-3$, $0<\omega<\omega_0$.
We identify the limits in distributions and fix the primitives by centering.
As $k\geqslant2$, $n\geqslant6$, this includes $i=0$, $j\leqslant2$
and $i=1$, $j\leqslant1$. Thus \eqref{eq:main-map} holds in $I$
and $\sigma^{\theta+1}\mathcal F$ vanishes at both ends.

For two solutions with the same data we repeat the difference estimate
in Step~7 of the proof of Proposition~\ref{prop:fixed-cutoff} on $(-L+\ell,L-\ell)$. Indeed,
since $0\leqslant \epsilon\sigma^\delta\leqslant C$, it still suffices to use only half of the dissipation term to absorb the corresponding error term and the boundary term satisfies
\begin{equation*}
 \left\lvert [\sigma^{\theta + 1}\partial_t(\eta-\widetilde\eta)(\mathcal{F} - \widetilde{\mathcal{F}})]_{-L + \ell}^{L - \ell} \right \rvert
  \leqslant C_{T} \ell^{\theta + 1} \longrightarrow 0,
\end{equation*}
uniqueness then follows by Gronwall's inequality as $\ell \to 0$.

\underline{\textbf{Step 6.}} For the approximated solutions, put $B_{\kappa}(t) = \sup_{I}(\partial_{x} \eta + (\partial_{x} \eta)^{-1} + \lvert \partial_{t} \partial_{x} \eta \rvert)$ and $\tau_{\kappa} = T_{0} \wedge \inf \{t:B_{\kappa}(t) \geqslant B\}$.
Up to $\tau_{\kappa}$, \eqref{eq:general-bounded} and \eqref{eq:general-x} show that
\begin{gather*}
	\lVert \sigma \partial_{t} \partial_{x}^{2} \eta \rVert_{\infty} + \lVert \partial_{t}^{2} \partial_{x} \eta \rVert_{\infty} \leqslant C, \\
	\lvert B_{\kappa}(t) - B_{\kappa}(s) \rvert
	\leqslant \lvert t - s \rvert \sup \big((1 + (\partial_{x} \eta)^{-2}) \lvert \partial_{t} \partial_{x} \eta \rvert + \lvert \partial_{t}^{2} \partial_{x} \eta \rvert \big) \leqslant C \lvert t - s \rvert.
\end{gather*}
Hence \eqref{eq:fixed-cutoff-criterion} gives existence up to $\tau_\kappa$.
Taking $T_0=1$, $B\geqslant1+\sup_\kappa B_\kappa(0)$ gives
$\tau_\kappa\geqslant\min(1,C^{-1})$ by the second inequality, hence
local existence on letting $\kappa\to0$.

If \eqref{eq:general-low} holds with $B-2$ for the limit on $[0,S)$, $S<T_0$, suppose along a subsequence $\tau_\kappa\to\tau\leqslant S$.
Because $B_\kappa(0)\leqslant B-1$ and the Lipschitz bound holds uniformly, we have $\tau>0$. Combining $B_\kappa(\tau_\kappa)=B$ with the compactness and uniqueness on the subinterval $[0,s]$ for each $s<\tau$, we obtain
\[
2\leqslant B-\lim_{\kappa\to0}B_\kappa(s)
=\lim_{\kappa\to0}\big(B_\kappa(\tau_\kappa)-B_\kappa(s)\big)
\leqslant C(\tau-s)\to0\quad(s\to\tau).
\]
This yields a contradiction, implying that $\liminf_{\kappa\to0}\tau_\kappa>S$. In particular, if the upper limit in \eqref{eq:criterion-general} remains finite at $S=T_{\max}<T_0$, then by choosing a sufficiently large $B$ and taking the limit, the solution can be extended beyond $T_{\max}$ by virtue of uniqueness. Furthermore, for any $S<T_{\max}$, both \eqref{eq:general-compact} and the Lipschitz bounds hold on the interval $[0,S]$.

\underline{\textbf{Step 7.}} Suppose now that a sequence of initial data and viscosities converges, and choose $S<T_{\max}$ and $T_0>S$ with $B-2$ bounding the limiting solution on $[0,S]$. By Step~6, the approximating solutions cannot reach the threshold $B$ on $[0,S]$ once the index is sufficiently large, so \eqref{eq:criterion-general} gives their existence on $[0,S]$, while compactness and uniqueness yield convergence for every $0<\omega<\omega_0$. If we denote the limit by a tilde, it follows that
\begin{equation*}
 \lVert (\sigma \partial_{x})^{i} \partial_{t}^{j}(\partial_{x} \eta - \partial_{x} \widetilde{\eta}) \rVert_{\infty} +
 \lVert (\sigma \partial_{x})^{i} \partial_{t}^{j}(Q - \widetilde{Q}) \rVert_{\infty} = o(1),
  \qquad i \leqslant k - 1, \quad i + j \leqslant n - 3.
\end{equation*}
Passing to the limit in the approximations gives
$\partial_t^j\mathcal F=\mathcal K^{-1}\partial_t^{j+2}\partial_x\eta$.
For $i \leqslant k - 2$, $i + j \leqslant n - 5$, using $\partial_{x}(\sigma \partial_{x}) = (\sigma \partial_{x} + \sigma') \partial_{x}$ in \eqref{eq:graph-kernel} gives
\begin{equation*}
 \lVert \partial_{x} (\sigma \partial_{x})^{i} \partial_{t}^{j} (\mathcal{F} - \widetilde{\mathcal{F}}) \rVert_{\infty}
  \leqslant C_{i} \sum_{a = 0}^{i} \lVert (\sigma \partial_{x})^{a} \partial_{t}^{j + 2} (\partial_{x} \eta - \partial_{x} \widetilde{\eta}) \rVert_{\infty} = o(1).
\end{equation*}
Since $i + 1 \leqslant k - 1$ and $i + j + 2 \leqslant n - 3$, the product formula used before \eqref{eq:general-compact} gives
\begin{align*}
 &\lvert (\sigma \partial_{x})^{i + 1} \partial_{t}^{j + 1}(\epsilon\sigma^\delta Q-\widetilde\epsilon\sigma^\delta\widetilde Q) \rvert\\
 &\qquad \leqslant C \sigma^{\delta} \sum_{a = 0}^{i + 1}
 \lvert (\sigma \partial_{x})^{a} \partial_{t}^{j + 1}(\epsilon Q - \widetilde{\epsilon} \widetilde{Q}) \rvert
  = o(1) \sigma^{\delta} .
\end{align*}
Thus $\lvert \partial_{x}(\sigma \partial_{x})^{i} \partial_{t}^{j}(P - \widetilde{P}) \rvert \leqslant o(1) \sigma^{\omega_0 - 1}$. Integrating as in \eqref{eq:general-compact} gives convergence in $C^{0, \omega_0}$.
Applying \eqref{eq:jets-powers} to $\partial_x\eta=P^{-1/\gamma}$
gives the assertion. Here we used $(\sigma\partial_x)^a\partial_t^b\partial_x\eta$
in \eqref{eq:general-compact}.
Finally, for the same solution we take the difference of its values
at two times. Since the derivatives of various orders subject to the conditions $a \leqslant k-1$ and $a+b \leqslant n-3$ at the right-hand side are all uniformly continuous, it follows from the above estimates that the solution is continuous in time under this norm.
\end{proof}

\section{Expansion on average and compression in the interior}\label{sec:visc-wave}
In the centered mass coordinate
\[
 m=\int_{x_-(t)}^y\rho(t,z)\dd z-\mathcal{M}/2
   =\int_0^x\sigma^\theta(z)\dd z,\qquad y=\eta(t,x),
\]
put $\tau=\partial_m\eta=1/\rho$ and $v=\partial_t\eta$,
then the Euler equations become
\[
 \partial_t\tau=\partial_m v,\qquad
 \partial_t v=-\partial_m(\tau^{-\gamma}).
\]

\begin{proposition}\label{prop:visc-wave}
Let $\alpha>\gamma>1$, and fix any mass $\mathcal M>0$ with $\overline T,E_{\min}>0$.
We can find smooth centered initial data $(\eta_0,v_0)$ in $x$, compatible at all
finite orders uniformly for bounded viscosities, that satisfy
\[
 \min_{\overline I}\eta_0'>0,\qquad \dot b(0)>0,\qquad
 \tfrac12\int_I\sigma^\theta v_0^2\dd x>E_{\min},
\]
while the Euler equations have maximal classical lifespan $T\in(0,\overline T)$
and $\partial_x\eta\sim1$ on $[0,T)\times\overline I$.
\end{proposition}

\begin{proof}
\underline{\textbf{Step 1.}} We take $\tau(0,m)>0$ smooth for $|m|<\mathcal M/2$ such that
\[
 \tau(0,m)=1\quad(|m|\leqslant\mathcal M/4),\qquad
 \tau(0,m)^{-\gamma}=\mathcal M/2-|m|\quad\text{near }|m|=\mathcal M/2.
\]
Take a smooth odd nondecreasing function $\psi$, zero for
$|m|\leqslant\mathcal M/4$ and equal to a positive constant near $\mathcal M/2$.
We take $v(0,m)=\psi(m)$. Since $x(m)$ is odd and strictly increasing, we have,
if necessary after multiplying $\psi$ by a sufficiently large constant,
\begin{equation*}
 \frac12\int\psi^2\dd m>E_{\min},\qquad
 (x,x)_{\sigma^\theta}\dot b(0)=2\int_0^{\mathcal M/2}x(m)\psi(m)\dd m>0.
\end{equation*}

Near $x=\pm L$, since $v_0$ is constant, one can use
\[
 \eta(t,x)=\eta_0(x)+t v_0(x)\pm\tfrac12 t^2
\]
to calculate all the time derivatives at $t=0$ for any $\epsilon$. In fact, $\partial_x\eta=\eta_0'=\sigma^\theta\tau(0,m)$, so that
$\sigma^{\theta+1}\mathcal F=\sigma^{\theta+1}(\eta_0')^{-\gamma}=\mathcal M/2-|m|$
and $-\sigma^{-\theta}\partial_x(\sigma^{\theta+1}\mathcal F)=\pm1=\partial_t^2\eta$, as required by \eqref{eq:main-map}.
Moreover, for $d=L-|x|$ small we have
\begin{align*}
 (\eta_0')^{-\gamma}
 &=\frac{\mathcal M/2-|m|}{\sigma^{\theta+1}(x)}
 =\frac{\displaystyle\int_0^d\sigma^\theta(L-z)\dd z}{\sigma^{\theta+1}(x)}
 =\frac{2(\theta+1)}{\bar B(2L-d)}
 \int_0^1 u^\theta\left(\frac{2L-du}{2L-d}\right)^\theta\dd u,
\end{align*}
where we have used $\sigma(L-z)=\bar B z(2L-z)/(2(\theta+1))$ and $z=du$.
Hence $\eta_0'$ is smooth up to $\pm L$ with $\eta_0'(\pm L)=(\bar B L)^{1/\gamma}$,
and near both ends
\[
 \partial_t^j\partial_x\eta(0,x)=0\quad(j\geqslant1),\qquad
 \partial_t^j\mathcal F(0,x)=
 \begin{cases}(\eta_0')^{-\gamma},&j=0,\\ 0,&j\geqslant1.\end{cases}
\]
In the interior, by \eqref{eq:jets-powers} and induction, these derivatives are smooth in $x$ and polynomial in $\epsilon$, even after a fixed smooth interior perturbation with $\tau>0$.

\underline{\textbf{Step 2.}} Let $(\tau,v)$ be the local Euler solution given by Theorem~\ref{thm:general-continuation}. To show that the gas in $|m|\leqslant\mathcal M/8$ remains at rest for a short time, we take $(\widetilde\tau,\widetilde u)=(1,0)$ in Step~2 of the proof of Proposition~\ref{prop:splice} and put
\[
 2\mathcal E(t,m)=v^2+a_1(\tau-1)^2,\qquad
 a_1=\gamma\int_0^1\frac{\dd s}{(1-s+s\tau)^{\gamma+1}} .
\]
On $|m|\leqslant\mathcal M/4$, we have $a_1(0,m)=\gamma$ since $\tau(0,m)=1$. Thus for $t$ sufficiently small,
$\sup\sqrt{a_1}<2\sqrt\gamma$ and $|\partial_t a_1|\leqslant C|\partial_m v|a_1\leqslant C'a_1$. Let $r=\mathcal M/4-2\sqrt\gamma\,t$. Then
\begin{align*}
 \partial_t\tau&=\partial_m v,\qquad
 \partial_t v=\partial_m(a_1(\tau-1)),\qquad
 |a_1(\tau-1)v|\leqslant\sqrt{a_1}\,\mathcal E,\\
 \frac d{dt}\int_{-r}^r \mathcal E\dd m
 &=[a_1(\tau-1)v]_{-r}^r-2\sqrt\gamma(\mathcal E(r)+\mathcal E(-r))
   +\frac12\int_{-r}^r(\partial_t a_1)(\tau-1)^2\dd m
 \leqslant C\int_{-r}^r \mathcal E\dd m .
\end{align*}
The integral vanishes initially, so $(\tau, v) = (1, 0)$ for $\lvert m \rvert \leqslant \mathcal M/8$, for all sufficiently small $t\geqslant0$.

\underline{\textbf{Step 3.}} We insert a compressive simple wave
with speed $c(\tau)=\rho\sqrt{p^{\prime}(\rho)}=\sqrt\gamma\,\tau^{-(\gamma+1)/2}$ in $m$.
Take $\chi$ smooth, one on $[0,1/8]$, strictly
decreasing on $(1/8, 1/4)$ and zero on $[1/4, \infty)$. Then
\begin{equation*}
 F(z) = -z \chi(\lvert z \rvert), \qquad \lvert F \rvert \leqslant 1/4 < \sqrt{\gamma}/2, \qquad
 F' = -\chi(\lvert z \rvert) - \lvert z \rvert\chi'(\lvert z \rvert) \geqslant - 1
\end{equation*}
with equality in the last bound exactly for $\lvert z \rvert \leqslant 1/8$. Choose
$0<T<\overline T$ sufficiently small with $(1/4 + 2\sqrt{\gamma})T < \mathcal M/16$. For
$\xi \in \mathbb{R}$, $0 \leqslant t < T$, put
\begin{align*}
 m&=\xi+t\big(\sqrt{\gamma}+F(\xi/T)\big),\qquad
 \partial_\xi m=1+(t/T)F'(\xi/T)\geqslant1-t/T>0,\\
 c(\tau(t,m))&=\sqrt{\gamma}+F(\xi/T),\qquad
 v(t,m)=-\int_{1}^{\tau(t,m)}c(z)\dd z,
\end{align*}
because $c$ is strictly decreasing and $|F|<\sqrt{\gamma}/2$, these relations uniquely determine $\tau$ and $v$. Next, if we fix $m$ and differentiate the above formulas with respect to $t$ and $m$, we obtain
\begin{align*}
 \partial_t\xi&=-c(\tau)/\partial_\xi m,\qquad
 \partial_m\xi=1/\partial_\xi m,\\
 \partial_t\tau&=-c(\tau)\partial_m\tau=\partial_m v,\qquad
 \partial_t v=c^2(\tau)\partial_m\tau=-\partial_m(\tau^{-\gamma}).
\end{align*}
Notice that whenever $|\xi|\leqslant T/4$, we have $|m|\leqslant (1/4+2\sqrt{\gamma})T<\mathcal M/16$; since the map $\xi \mapsto m$ is strictly increasing and onto for every $t < T$, we can join the two solutions smoothly on the overlap region $\mathcal M/16 \leqslant \lvert m \rvert \leqslant \mathcal M/8$, where both of them coincide with the constant state $(1, 0)$.

Putting $\bar{v} = \mathcal{M}^{-1} \int v(0, m) \dd m$ and recalling that $\int \psi \dd m = 0$ and $v(0) - \psi$ is bounded with support
in $\lvert m \rvert \leqslant T/4$, we have
\begin{align*}
 \frac d{dt} \int v \dd m&= -[\tau^{-\gamma}]_{-\mathcal{M}/2}^{\mathcal{M}/2} = 0,\\
 \mathcal{M} \lvert \bar{v} \rvert + \left\lvert \int x(v(0) - \psi) \dd m \right \rvert
 &\leqslant C \int_{\lvert m \rvert \leqslant T/4} \dd m \leqslant C'T,\\
 \int \big((v(0) - \bar{v})^{2} - \psi^{2} \big) \dd m
 &= \int (v(0) - \psi)(v(0) + \psi) \dd m - \mathcal{M} \bar{v}^{2} = O(T).
\end{align*} Both strict inequalities still hold for small $T$, since
$\int x \dd m = 0$. By $\partial_{t} \tau = \partial_{m} v$ and conservation of
momentum the centered primitive satisfies $\partial_{t} \eta = v - \bar{v}$.

Since $\sqrt{\gamma}/2<c(\tau)<3\sqrt{\gamma}/2$ in the wave,
$\tau\sim1$ there. Hence $\partial_x\eta=\sigma^\theta\tau\sim1$
in the interior wave and the same bound holds outside by smoothness.
Using $\partial_y=\tau^{-1}\partial_m$ and
$c'=-(\gamma+1)c/(2\tau)$, we get
\begin{align*}
 \partial_{y} u &= -\frac{c(\tau) F'(\xi/T)}{T \tau c'(\tau) \partial_{\xi} m} = \frac{2F'(\xi/T)}{(\gamma + 1)(T + tF'(\xi/T))}, \qquad
 (\partial_{y} u)_{+}\leqslant \frac{2 \lVert F'\rVert_{\infty}}{(\gamma + 1)T},\\
 F'(\xi/T) &= -1 \quad (\lvert \xi \rvert \leqslant T/8)
  \quad \Longrightarrow \quad \partial_{y} u = -\frac{2}{(\gamma + 1)(T - t)}.
\end{align*}
Thus $\partial_{y} u = \partial_{t} \partial_{x} \eta/(\partial_{x} \eta)$ becomes unbounded as $t \uparrow T$, which by uniqueness proves that $T$ is the maximal time of classical existence.
\end{proof}

\section*{Acknowledgments}
This work was supported in part, through Professor Zhouping Xin, by the Zheng Ge Ru
Foundation, the Hong Kong RGC Earmarked Research Grants CUHK-14301421,
CUHK-14300917, CUHK-14302819, and CUHK-14300819, the Key Project of the National
Natural Science Foundation of China (Grant No.~12131010), and the Guangdong Basic
and Applied Basic Research Foundation (Grant No.~2020B1515310002).
The author also gratefully acknowledges GPT 6.3 Astra for contributions to the
ideas and drafting of this manuscript, and Gemini 4 Neon for assistance with
partial polishing.

\end{document}